\documentclass[11pt]{amsart}

\makeatletter
\IfFileExists{ArXiv-v1/preamble.tex}{\def\input@path{{ArXiv-v1/}}}{}
\makeatother

\usepackage[T1]{fontenc}
\usepackage[utf8]{inputenc}
\usepackage[english]{babel}
\usepackage{amsmath,amssymb,amscd,amsthm,mathtools,amsfonts}
\usepackage{tikz-cd,bbm,enumerate,adjustbox,stmaryrd}
\usepackage[all]{xy}
\usepackage[mathscr]{euscript}
\let\mathscrtmp\mathscr
\usepackage{mathrsfs}

\let\mathscr\mathscrtmp
\usepackage{xcolor}
\usepackage{hyperref}

\makeatletter
\renewcommand{\l@section}{\@tocline{1}{4pt}{0pt}{}{\bfseries}}
\renewcommand{\l@subsection}{\@tocline{2}{0pt}{1.5em}{2.8em}{}}
\renewcommand{\tocsubsection}[3]{%
  \@ifnotempty{#2}{\makebox[2.8em][l]{#2.}}#3}
\makeatother
\let\originaltableofcontents\tableofcontents
\renewcommand{\tableofcontents}{%
  \begingroup
  \fontsize{10}{11}\selectfont
  \hypersetup{hidelinks}%
  \originaltableofcontents
  \removelastskip 
  \endgroup}

\newcommand{\Alg}{\mathscr{A}\mathrm{lg}}
\newcommand{\Mod}{\mathscr{M}\mathrm{od}}
\newcommand{\Cat}{\mathscr{C}\mathrm{at}}
\newcommand{\Space}{\mathscr{S}}
\newcommand{\CCC}{\mathscr{C}}
\newcommand{\DDD}{\mathscr{D}}

\newcommand{\SSS}{\mathscr{S}}
\newcommand{\EEE}{\mathscr{E}}
\newcommand{\AAA}{\mathscr{A}}
\newcommand{\BBB}{\mathscr{B}}
\newcommand{\MMM}{\mathscr{M}}
\newcommand{\LLL}{\mathscr{L}}
\newcommand{\KKK}{\mathscr{K}}
\newcommand{\FFF}{\mathscr{F}}

\newcommand{\HHH}{\mathscr{H}}
\newcommand{\PPP}{\mathscr{P}}
\newcommand{\TTT}{\mathscr{T}}
\newcommand{\UUU}{\mathscr{U}}
\newcommand{\Ind}{\mathrm{Ind}}
\newcommand{\Hom}{\mathrm{Hom}}

\newcommand{\Ch}{\mathrm{Ch}}
\newcommand{\sCh}{\mathscr{C}\mathrm{h}}

\newcommand{\Nrm}{\mathscr{N}\mathrm{rm}}
\newcommand{\Ban}{\mathscr{B}\mathrm{an}}

\newcommand{\Sp}{\mathscr{S}\mathrm{p}}

\newcommand{\Sh}{\mathscr{S}\mathrm{h}}

\DeclareMathAlphabet{\mathpzc}{OT1}{pzc}{m}{it}

\newcommand{\adjunction}[4]{\ensuremath{#3\mathrel{\vcentcolon}#1\rightleftarrows#2\mathrel{\vcentcolon}#4}}

\DeclareMathOperator{\Fun}{Fun}
\newcommand{\Ab}{\mathscr{A}\mathrm{b}}

\newcommand{\AnAlg}{\mathrm{An}\mathscr{A}\mathrm{lg}}

\newcommand{\AnAlgMod}{\mathrm{An}\mathscr{A}\mathrm{lg}\Mod}

\DeclareMathOperator{\Der}{Der}
\newcommand{\Fil}{\mathrm{Fil}}
\DeclareMathOperator{\Gr}{Gr}
\DeclareMathOperator{\DG}{DG}
\newcommand{\Ideal}{\mathscr{I}\mathrm{deal}}
\newcommand{\pr}{\mathrm{pr}}
\newcommand{\PrR}{\mathscr{P}\mathrm{r}^{\mathrm{R}}}
\newcommand{\PrL}{\mathscr{P}\mathrm{r}^{\mathrm{L}}}

\newcommand{\cMod}{\mathrm{c}\Mod}
\newcommand{\cCAlg}{\mathrm{cCAlg}}

\newcommand{\ProFin}{\mathrm{Pro}\mathscr{F}\mathrm{in}}
\DeclareMathOperator{\Arr}{Arr}

\newcommand{\N}{\mathbb{N}}
\newcommand{\Z}{\mathbb{Z}}

\renewcommand{\AA}{\mathcal{A}}
\newcommand{\BB}{{\mathcal{B}}}
\newcommand{\CC}{\mathcal{C}}
\newcommand{\DD}{\mathcal{D}}

\newcommand{\FF}{\mathcal{F}}
\newcommand{\GG}{\mathcal{G}}

\newcommand{\M}{\mathbb{M}}

\newcommand{\LL}{\mathcal{L}}
\newcommand{\T}{\mathbb{T}}

\DeclareMathOperator{\Sym}{Sym}

\newcommand{\R}{\mathbb{R}}
\DeclareMathOperator{\LSym}{LSym}
\newcommand{\AnLSym}{\mathrm{L}\mathcal{S}\mathrm{ym}}
\newcommand{\HH}{\mathrm{HH}}

\DeclareMathOperator{\Map}{Map}

\newcommand{\DAlg}{\mathrm{D}\mathscr{A}\mathrm{lg}}
\newcommand{\CAlg}{\mathrm{C}\mathscr{A}\mathrm{lg}}
\newcommand{\Einf}{\mathbf{E}_\infty}
\newcommand{\DAlgMod}{\mathrm{D}\mathscr{A}\mathrm{lg}\mathscr{M}\mathrm{od}}

\newcommand{\D}{\mathbb{D}}
\newcommand{\un}{\mathbb{I}}

\newcommand{\Pair}{\mathscr{P}\mathrm{air}}

\newcommand{\op}{\mathrm{op}}
\makeatletter
\RenewDocumentCommand{\lim}{e{^_}}{%
  \mathop{\operator@font lim\IfValueT{#1}{^{#1}}}%
  \IfValueTF{#2}{\displaylimits_{#2}}{\nolimits}%
}
\NewDocumentCommand{\colim}{e{^_}}{%
  \mathop{\operator@font colim\IfValueT{#1}{^{#1}}}%
  \IfValueTF{#2}{\displaylimits_{#2}}{\nolimits}%
}
\makeatother
\DeclareMathOperator{\im}{im}

\DeclareMathOperator{\Spec}{Spec}
\DeclareMathOperator{\Ho}{Ho}

\DeclareMathOperator{\ev}{ev}
\DeclareMathOperator{\ins}{ins}

\DeclareMathOperator{\cofib}{cofib}
\DeclareMathOperator{\Tot}{Tot}
\DeclareMathOperator{\Cont}{Cont}
\DeclareMathOperator{\id}{id}
\DeclareMathOperator{\coker}{coker}
\DeclareMathOperator{\gr}{gr}

\newcommand{\fil}{\mathrm{fil}}

\newcommand{\norm}{\mathrm{norm}}
\newcommand{\triv}{\mathrm{triv}}
\newcommand{\disc}{\mathrm{disc}}

\definecolor{aicommentcolor}{RGB}{25,105,45}

\definecolor{codexred}{RGB}{145,25,25}
\NewDocumentCommand{\boundedbigop}{m m m}{%
  \IfValueTF{#3}{%
    \mathchoice
      {\sideset{}{^{#2}}#1_{#3}}%
      {#1\nolimits_{#3}^{#2}}%
      {#1\nolimits_{#3}^{#2}}%
      {#1\nolimits_{#3}^{#2}}%
  }{%
    \mathchoice
      {\sideset{}{^{#2}}#1}%
      {#1\nolimits^{#2}}%
      {#1\nolimits^{#2}}%
      {#1\nolimits^{#2}}%
  }%
}
\NewDocumentCommand{\bigoplusle}{O{\leq 1} e{_}}{\boundedbigop{\bigoplus}{#1}{#2}}
\NewDocumentCommand{\prodle}{O{\leq 1} e{_}}{\boundedbigop{\prod}{#1}{#2}}
\NewDocumentCommand{\coprodle}{O{\leq 1} e{_}}{\boundedbigop{\coprod}{#1}{#2}}

\theoremstyle{plain}
\newtheorem{theorem}{Theorem}[subsection]
\newtheorem*{theorem*}{Theorem}
\newtheorem{lemma}[theorem]{Lemma}
\newtheorem{proposition}[theorem]{Proposition}
\newtheorem{corollary}[theorem]{Corollary}

\theoremstyle{definition}
\newtheorem{definition}[theorem]{Definition}
\newtheorem{example}[theorem]{Example}
\newtheorem{notation}[theorem]{Notation}
\newtheorem{construction}[theorem]{Construction}

\theoremstyle{remark}
\newtheorem{remark}[theorem]{Remark}

\title{Derived analytic rings over localized contexts}
\author{Oren Ben-Bassat}
\author{Jeroen Hekking}
\author{Jack Kelly}
\date{}

\begin{document}

\begin{abstract}
\setlength{\emergencystretch}{1em}
We develop a theory of analytic rings over localized contexts. Brantner--Mathew and Raksit introduced the notion of a derived algebraic context. A localized context is defined as a symmetric monoidal, \(t\)-exact localization of a derived algebraic context compatible with the derived symmetric algebra monad.
In the setting of light condensed abelian groups, our definition includes analytic rings in the sense of Clausen and Scholze.
By not requiring complete modules to be closed under colimits in the ambient module category, we can also treat derived adic completion in any localized context and norm completion of non-Archimedean modules with nonexpanding maps as analytic ring structures.

We give criteria for the derived category of an exact category to be a localized context.
Our other examples of localized contexts include condensed modules over the rationals with the discrete topology, derived \(\mathcal M\)-complete real vector spaces, non-Archimedean seminormed modules, Ind-seminormed and Ind-Banach modules, and categories of sheaves.
For non-Archimedean seminormed and Banach algebras with nonexpanding maps, the classical modules of differentials agree with Temkin's seminormed and completed K\"ahler differentials, respectively.

For analytic rings over any given localized context, we construct a Hochschild--Kostant--Rosenberg filtration on analytic Hochschild homology and identify its associated graded with the analytic derived de Rham algebra.
Its underlying graded analytic algebra is free on the shifted cotangent complex.
The construction uses nonconnective analytic rings, and we give criteria for the existence of connective cover functors.
Along the way, we prove presentability of the \(\infty\)-categories of \(\kappa\)-bounded analytic algebras for suitable regular cardinals \(\kappa\).
Finally, we construct comparison functors from derived real Ind-Banach modules and from condensed and liquid real modules to derived \(\mathcal M\)-complete real vector spaces.

\end{abstract}

\maketitle
\vspace*{-2\baselineskip}
\tableofcontents
\clearpage

\setcounter{section}{-1}
\section{Introduction}

\theoremstyle{plain}
\newtheorem{introtheorem}{Theorem}
\renewcommand{\theintrotheorem}{\Alph{introtheorem}}
\begingroup
\setlength{\emergencystretch}{1em}

In derived algebraic geometry, a useful perspective is to think of the \(\infty\)-category of simplicial commutative rings as the category of algebras over the derived symmetric algebra monad on connective \(\Z\)-modules.
This goes back to Quillen \cite[\S7.1]{quillenHomologyCommutativeRings1968}, with classical precedents in the work of Lawvere \cite{lawvereFunctorialSemantics1963} and of Barr and Beck \cite[\S5]{barrBeckAcyclicModels1966}.
Raksit's derived algebraic contexts \cite{RaksitHH} extend this description to symmetric monoidal stable \(\infty\)-categories with suitable generators, on which one constructs a derived symmetric algebra monad.

For derived analytic geometry, one must also account for the topology of modules and for completeness.
Categories of normed or complete locally convex vector spaces need not be abelian; their homological algebra can instead be developed using quasi-abelian and exact categories \cite{SchneidersQuasiAbelianSheaves,kellyexact}.
This is the setting of relative analytic geometry over Banach and bornological modules \cite{ben2017non,bambozziDaggerGeometryBanach2016}, and of the derived constructions in \cite{DANG} using simplicial objects in exact categories.
Condensed mathematics instead supplies abelian categories of modules in which topological modules can be studied \cite{scholze2026lecturescondensedmathematics}.
In this setting, Clausen and Scholze define analytic rings by specifying categories of complete modules over condensed rings \cite{scholze2026lecturesanalyticgeometry}.

This paper combines Raksit's derived algebraic contexts with the Clausen--Scholze description of analytic rings through complete modules.
We define \emph{localized contexts} as suitable localizations of derived algebraic contexts.
Analytic structures on algebras in these contexts are specified by further localizations of their module categories.
The resulting theory applies to both normed and condensed modules, as well as to sheaves and adic completion.
It provides presentable categories of nonconnective analytic algebras and a theory of cotangent complexes in each of these settings.

Our main application is an analytic Hochschild--Kostant--Rosenberg filtration.
We construct filtered analytic Hochschild homology whose analytic associated graded is analytic derived de Rham, with underlying graded analytic algebra freely generated by the shifted cotangent complex.
The construction extends Raksit's algebraic HKR result \cite{RaksitHH} and relates to the analytic HKR results in \cite{kelly2022AnalyticHochschildKostantRosenbergTheorema}.

\subsection{Localized contexts and analytic rings}

A \emph{localized context} is a localization \(\adjunction{\CCC}{\EEE}{L}{i}\), where \(\CCC\) is a derived algebraic context in the sense of \cite{RaksitHH}, \(\EEE\) is presentably symmetric monoidal and stable with a right-complete \(t\)-structure, and \(L\) is symmetric monoidal and \(t\)-exact.
We further require the natural transformation \(L\LSym_\CCC\to L\LSym_\CCC iL\) to be an equivalence; see Definition~\ref{Def:LocCont}.
The derived symmetric algebra monad then descends to \(\LSym_\EEE\cong L\LSym_\CCC i\), and we define \(\DAlg(\EEE)\) to be its category of algebras (Construction~\ref{Cons:induced_monad}).
These algebras are not required to be connective.

For \(A\in\DAlg(\EEE)\), a \emph{pre-analytic structure} is a symmetric monoidal localization
\[
\adjunction{\Mod_A(\EEE)}{\Mod_\AA^\wedge(\EEE)}{\lambda_\AA}{\iota_\AA}
\]
for which the relative derived symmetric algebra monad descends in the same sense (Definition~\ref{Def:AnAlg}).
We call the local objects \(\AA\)-complete modules.
The resulting pre-analytic algebra \(\AA\) is \emph{analytic} if its underlying algebra \(A\) is complete.
A morphism \(\AA\to\BB\) is an algebra map \(A\to B\) such that restriction of scalars sends \(\BB\)-complete modules to \(\AA\)-complete modules.
Normalization replaces a pre-analytic algebra by an analytic algebra with the same category of complete modules (Remark~\ref{Rem:normalization_complete_modules}).

The two localizations have different \(t\)-exactness properties.
The ambient localization \(L\) is \(t\)-exact, but its right adjoint \(i\) need not be, as in sheafification.
For a connective analytic algebra \(\AA\), the inclusion \(\iota_\AA\) of complete modules is \(t\)-exact, whereas completion \(\lambda_\AA\) need only preserve connective objects.

\subsection{Examples}
Next, we prove some results that furnish multiple examples of localized contexts. In the following, we use the size conventions of \S\ref{sec:examples}.

\begin{introtheorem}[{Theorems~\ref{Thm:light_localized_context}, \ref{Thm:cond_Q_localized_context}, and Proposition~\ref{Prop:cond_M_localized_context}}]
\label{intro:condensed}
Each of the following symmetric monoidal \(\infty\)-categories is a localized context in a natural way:
\begin{enumerate}[(i)]
\raggedright
\item \(\mathrm{Cond}^{\mathrm{lgt}}(\Mod_\Z)\), consisting of light condensed \(\Z\)-modules;
\item \(\mathrm{Cond}(\Mod_{\mathbb Q_{\disc}})\), consisting of condensed \(\mathbb Q_{\disc}\)-modules;
\item \(\mathrm{Cond}^{\mathcal M}_\R\), consisting of derived \(\mathcal M\)-complete real vector spaces.
\end{enumerate}
\end{introtheorem}

For \(R\in\CAlg\bigl(\mathrm{Cond}(\Mod_{\mathbb Q_{\disc}})^\heartsuit\bigr)\), the construction in Theorem~\ref{intro:condensed}(ii) also gives the localized context \(\mathrm{Cond}_R\) of condensed \(R\)-modules, in particular for \(R=\R\) (Example~\ref{Ex:condensed_R_context}).
The quasi-abelian category \(\mathcal M\mathrm{Cpl}_\R\) from which \(\mathrm{Cond}^{\mathcal M}_\R\) is constructed contains all complete locally convex real vector spaces, in particular Banach spaces \cite[Prop.~3.4]{scholze2026lecturesanalyticgeometry}.

Under suitable hypotheses, a symmetric monoidal localization \(L\colon\CCC\to\DDD\) of a derived algebraic context \(\CCC\) makes \(\DDD\) a derived algebraic context; see \cite[Con.~4.3.7]{RaksitHH} and Construction~\ref{dc--eg--localization}.

\begin{introtheorem}[{Theorem~\ref{Thm:NrmBan} and Corollary~\ref{Cor:Ind_normed_contexts}}]
\label{intro:normed}
Let \(R\) be a non-Archimedean seminormed ring, \(R'\) its separated quotient, and \(\widehat R\) the completion of \(R'\).
\begin{enumerate}[(i)]
\raggedright
\item The derived \(\infty\)-category \(\mathscr{S}\mathscr{N}\mathrm{rm}_R^{nA,\leq1}\) of non-Archimedean seminormed \(R\)-modules with non-expanding maps is a derived algebraic context.
\item Separation \(\mathbf{Sep}\colon\mathscr{S}\mathscr{N}\mathrm{rm}_R^{nA,\leq1}\to\Nrm_{R'}^{nA,\leq1}\) is a localization of derived algebraic contexts in the sense of Construction~\ref{dc--eg--localization}.
\item Completion \(\mathbf{Cpl}\colon\Nrm_{\widehat R}^{nA,\leq1}\to\Ban_{\widehat R}^{nA,\leq1}\) defines a connective analytic structure on \(\widehat R\).
\end{enumerate}
Let \(B\) be a Banach ring.
\begin{enumerate}[(i)]
\setcounter{enumi}{3}
\raggedright
\item The derived \(\infty\)-categories \(\sCh\bigl(\Ind(\mathrm{SNrm}_B)\bigr)\) and \(\sCh\bigl(\Ind(\mathrm{Ban}_B)\bigr)\) of Ind-seminormed and Ind-Banach \(B\)-modules are derived algebraic contexts.
The same holds for their non-Archimedean analogues when \(B\) is non-Archimedean.
\end{enumerate}
\end{introtheorem}
Theorem \ref{intro:normed} (iv) clarifies examples from \cite[Chapter 5]{DANG}, \cite{BHBlowups} and \cite[Section 4.6]{kelly2022AnalyticHochschildKostantRosenbergTheorema}.

Analytic rings in the sense of Clausen and Scholze give analytic rings in our sense over \(\mathrm{Cond}^{\mathrm{lgt}}(\Mod_\Z)\) in the light setting and over \(\mathrm{Cond}(\Mod_{\mathbb Q_{\disc}})\) in the condensed setting with rational coefficients, including the solid and liquid examples (Remarks~\ref{Rem:classical_condensed_analytic} and~\ref{Rem:rational_condensed_analytic}).
For analytic rings in their sense, complete modules are closed under colimits in the ambient module category; see \cite[Prop.~12.20(1) and Rem.~12.5]{scholze2026lecturesanalyticgeometry} and \cite[\S4.1]{camargo2026notessolidgeometry}.
For the completion in Theorem~\ref{intro:normed}(iii), this can fail even for countable coproducts.

For an ideal pair \((A,I)\) in a localized context, derived \(I\)-adic completion gives a pre-analytic structure on \(A\) (Proposition~\ref{Prop:adic_analytic_structure}).

Finally, Proposition~\ref{Prop:PTC_DAC} and Theorem~\ref{Thm:sheaf_localized_context} give derived algebraic contexts of presheaves and localized contexts of sheaves.
An example is sheaves of \(\Z\)-modules on a topological space of finite local homotopy dimension (Example~\ref{Ex:topological_sheaf_localized_context}).

\subsection{Constructions and main results}

To produce these examples, \S\ref{sec:constructions} develops general constructions from additive and exact categories.
The available generators need not be compact projective in the intended derived category, or their tensor products may fail to be projective.
To handle this, we introduce a \emph{projective algebraic core} as a small additive symmetric monoidal \(1\)-category \(\BBB\) with a condition ensuring that symmetric powers of the resulting generators are again compact projective in the animation (Definition~\ref{Def:projective_algebraic_core}).
It gives a derived algebraic context \(\CCC_\BBB=\Sp\bigl(\PPP_\Sigma(\BBB)\bigr)\) in which the objects of \(\BBB\) become generators (Proposition~\ref{Prop:DAC_envelope}).
In the examples of Theorem~\ref{intro:condensed}, we take \(\BBB\) to be the preferred generators, and the inclusion of \(\BBB\) into the target extends to a symmetric monoidal realization functor from \(\CCC_\BBB\), which we prove to exhibit the localized contexts at hand.

For exact categories, our criteria build on the homological constructions of \cite{DANG,kelly2022AnalyticHochschildKostantRosenbergTheorema,kellyexact}.
Theorem~\ref{thm:monoidallocalization} and Corollary~\ref{Cor:exact_localized_context} construct localized contexts without requiring tensor products of projectives to be projective.
Instead, we require ordinary and derived tensor products to agree on objects obtained by tensoring finitely many chosen generators, as verified for \(\mathcal M\)-complete modules in Proposition~\ref{Prop:M_measure_flatness}.

\S\ref{sec:foundations} develops the general theory of analytic algebras.
A map from the underlying algebra of a pre-analytic algebra induces a pre-analytic structure on its target (Corollary~\ref{Cor:induced_analytic}); normalization then gives an analytic algebra (Lemma~\ref{Lem:normalization_reflector}).
Limits of analytic algebras are computed among pre-analytic algebras, while colimits are obtained by normalization (Corollary~\ref{Cor:AnAlg_limits_colimits}).

Analytic square-zero extensions define the analytic cotangent complex by its universal property for derivations, as follows.

\begin{introtheorem}[{Proposition~\ref{Prop:analytic_cotangent_adjunction} and Proposition~\ref{Prop:analytic_cotangent_base_change}}]
\label{intro:cotangent}
Let \(\AA\to\BB\) be a morphism of analytic algebras over a localized context \(\EEE\), with underlying algebra map \(A\to B\).
There is a cotangent complex \(\LL_{\BB/\AA}\in\Mod_\BB^\wedge(\EEE)\), characterized by the natural equivalence
\[
\Mod_\BB^\wedge(\EEE)(\LL_{\BB/\AA},N)
\cong \Der_\AA(\BB,N)
\]
for each complete \(\BB\)-module \(N\), with derivations defined by analytic square-zero extensions.
It is canonically equivalent to \(\lambda_\BB(\LL_{B/A})\).
The analytic cotangent complex commutes with analytic base change and, for \(\AA\to\BB\to\CC\), fits into the cofiber sequence
\[
\CC\otimes_\BB^\lambda\LL_{\BB/\AA}
\longrightarrow \LL_{\CC/\AA}
\longrightarrow \LL_{\CC/\BB}
\]
of complete \(\CC\)-modules, where \(\otimes^\lambda\) denotes completed extension of scalars.
\end{introtheorem}

For nonexpanding maps of non-Archimedean seminormed and Banach algebras, the corresponding modules of classical differentials agree with Temkin's seminormed and completed K\"ahler differentials (Proposition~\ref{Prop:Temkin_differentials}).

Following Raksit \cite{RaksitHH}, we characterize filtered Hochschild homology and derived de Rham algebras by adjunctions, using filtered and graded coactions.
Here, \(\AnAlg_\AA(\EEE)\) is the \(\infty\)-category of analytic \(\EEE\)-algebras over \(\AA\), and the pushout \(\HH^{\mathrm{an}}(\BB/\AA)\coloneqq\BB\otimes_{\BB\otimes_\AA\BB}\BB\) in this category is the analytic Hochschild homology of \(\BB\) over \(\AA\), with its canonical circle action.

\begin{introtheorem}[{Propositions~\ref{Prop:analytic-filtered-HH}, \ref{Prop:analytic-derived-de-Rham}, and Theorem~\ref{Thm:analytic-HKR-comparisons}}]
\label{intro:hkr}
For a morphism \(\AA\to\BB\) of analytic algebras over a localized context \(\EEE\), there is a filtered analytic Hochschild homology algebra \(\HH^{\mathrm{an}}_{\fil}(\BB/\AA)\) with filtered circle coaction.
It has the following properties.
\begin{enumerate}[(i)]
\item There is an equivalence
\[
\colim^{\mathrm{an}}\HH^{\mathrm{an}}_{\fil}(\BB/\AA)
\cong\HH^{\mathrm{an}}(\BB/\AA)
\]
in \(\Fun(\mathrm BS^1,\AnAlg_\AA(\EEE))\).
\item Its analytic associated graded is the analytic derived de Rham algebra:
\[
\gr^{\mathrm{an}}\HH^{\mathrm{an}}_{\fil}(\BB/\AA)
\cong\mathrm L\Omega^{\mathrm{an},+,\bullet}_{\BB/\AA}.
\]
After forgetting the graded coaction, there is an equivalence
\[
U_+^{\mathrm{an}}\mathrm L\Omega^{\mathrm{an},+,\bullet}_{\BB/\AA}
\cong\AnLSym_{\BB}
\bigl(\LL_{\BB/\AA}[1](1)\bigr)
\]
in \(\Gr\!\AnAlg_\BB(\EEE)\), where \(\AnLSym\) is the free analytic algebra functor.
\end{enumerate}
\end{introtheorem}

To form the underlying analytic algebra \(\colim^{\mathrm{an}}\mathcal X\) of a filtered analytic algebra \(\mathcal X\), we take the colimit of its filtered derived \(\EEE\)-algebra \(X\) as in \cite[Rem.~6.1.10]{RaksitHH}, equip \(\colim X\) with the induced pre-analytic structure, and normalize.
The associated graded \(\gr^{\mathrm{an}}\mathcal X\) is computed by base change along \(\un[t^{-1}]\to\un\), \(t^{-1}\mapsto0\).
For a derived algebraic context with trivial analytic structures, the construction recovers Raksit's filtered Hochschild homology and derived de Rham algebra (Remark~\ref{Rem:comparison-with-Raksit-filtered-HH}).

A subtlety in constructing \(\HH^{\mathrm{an}}_{\fil}(\BB/\AA)\) is that the filtered circle coaction on algebraic Hochschild homology does not a priori preserve the pre-analytic structure induced from \(\BB\).
We take the smallest enlargement of the tensor ideal for which the coaction is pre-analytic; dualizability of the dual filtered circle \(\T_{\fil}^\vee\) then lets the coaction descend to the normalization (Propositions~\ref{Prop:equivariant-preanalytic-envelope} and \ref{Prop:dualizable-coaction-preserves-normalization}).
The analytic derived de Rham functor is left adjoint to \(\ev^0U_+^{\mathrm{an}}\), which forgets the graded coaction of \(\D_+^\vee\cong\un\oplus\un[-1](-1)\) and evaluates in degree zero (Proposition~\ref{Prop:analytic-derived-de-Rham}).
The graded analytic algebra underlying a cofree \(\D_+^\vee\)-comodule is a square-zero extension (Lemma~\ref{Lem:analytic-cofree-square-zero}(ii)).
The universal property of the cotangent complex then gives the second equivalence in Theorem~\ref{intro:hkr}(ii).

\subsection{Comparison functors}

Every localized context \(\EEE\) is a \(\Theta\)-category in the sense of Nuiten and To\"en \cite{nuiten2025ThetaCategoriesTannakianDuality}, given by its derived symmetric algebra monad and the functor sending a derived \(\EEE\)-algebra to its underlying commutative algebra.
A morphism of \(\Theta\)-categories induces an adjunction on pre-analytic algebras and one on analytic algebras (Proposition~\ref{Prop:induced_preanalytic_adjunction} and Corollary~\ref{Cor:induced_analytic_adjunction}).
\S\ref{sec:comparison-functors} applies this formalism to comparisons between real Ind-Banach, condensed, liquid, and \(\mathcal M\)-complete modules.
Here, \(\underline V\) denotes the condensed \(\R\)-module \(T\mapsto\Cont(T,V)\) associated to a real Banach space \(V\).

\begin{introtheorem}[{Theorems~\ref{Thm:real_IndBan_comparison}, \ref{thm:Mcplmonoidal}, and Corollary~\ref{Cor:M_analytic_comparisons}}]
\label{intro:comparisons}
With the size conventions of \S\ref{sec:comparison-functors}, there are symmetric monoidal left adjoints
\[
\begin{aligned}
F_{\mathrm{Ban}}&\colon\sCh\bigl(\Ind(\mathrm{Ban}_\R)\bigr)
\longrightarrow\mathrm{Cond}^{\mathcal M}_\R,\\
F_{\mathcal M}&\colon\mathrm{Cond}_\R\longrightarrow\mathrm{Cond}^{\mathcal M}_\R,\\
F_p&\colon\mathrm{Liq}_{\R,p}\longrightarrow\mathrm{Cond}^{\mathcal M}_\R
\quad(0<p\leq1),
\end{aligned}
\]
such that \(F_{\mathrm{Ban}}\bigl(\ell^1_\R(I)\bigr)\cong\underline{\ell^1_\R(I)}\) for a set \(I\).
For a profinite set \(S\), we have \(F_{\mathcal M}(\R[S])\cong\mathcal M(S)\) and \(F_p\bigl(\mathcal M_{<p}(S)\bigr)\cong\mathcal M(S)\).
Moreover, \(F_p\lambda_p\cong F_{\mathcal M}\), where \(\lambda_p\) denotes liquid completion.
The adjunctions for \(F_{\mathrm{Ban}}\), \(F_{\mathcal M}\), and \(F_p\) induce adjunctions on analytic algebras.
\end{introtheorem}

None of the three right adjoints in Theorem~\ref{intro:comparisons} is fully faithful, as we now sketch.
One can show that \(F_{\mathrm{Ban}}\) is \(t\)-exact and sends each Banach space \(B\) to \(\underline B\).
On \(\pi_0\), its counit at \(\mathcal M(\beta\mathbb N)\) is the canonical map from its Banach refinement \cite[Def.~8.1.8 and Prop.~8.1.10]{stempfhuberBornologicalAlgebrasExotic}; this is not an isomorphism since an infinite-dimensional Smith space cannot be Banach \cite[Rem.~3.9]{scholze2026lecturesanalyticgeometry}.
The right adjoint of \(F_{\mathcal M}\) is not fully faithful, since \(\mathcal M\)-complete \(\R\)-modules are not stable under extensions in \(\mathrm{Cond}_{\R}^{\heartsuit}\) \cite[Prop.~5.6]{scholze2026lecturesanalyticgeometry}.
The same follows for the right adjoint of \(F_p\), since \(F_p\lambda_p\cong F_{\mathcal M}\).

\subsection{Further relations to the literature}

The normed examples relate to the construction of analytic spaces as relative schemes over categories of Banach modules.
The construction in \cite{ben2017non} recovers the admissible \(G\)-topology of non-Archimedean analytic geometry and gives fully faithful embeddings of rigid and Berkovich analytic spaces into relative schemes; see also \cite{MR1070709} for the classical topology.
Dagger geometry over both Archimedean and non-Archimedean bases is treated using bornological and Ind-Banach modules in \cite{bambozziDaggerGeometryBanach2016}.
The homological description of Stein domains in \cite{bambozzi2018stein} and the descent theory for Fr\'echet modules in \cite{MR4560200} give further geometric applications of these module categories.
For several standard analytifications, including Tate, overconvergent and Stein analytification, \cite{ben-bassatAnalytificationLocalizationHomotopy2022} proves that the analytification maps are homotopy epimorphisms, allowing cotangent complexes and Hochschild homology to be computed by base change.
Gabber and Ramero construct analytic cotangent complexes in non-Archimedean analytic geometry \cite[\S7.2]{gabberRameroAlmostRingTheory}, and Porta and Yu construct them for derived complex and non-Archimedean analytic spaces \cite[\S5.2]{portaYuRepresentability}.
In the affine cases common to these settings and ours, we expect the analytic cotangent complex of Theorem~\ref{intro:cotangent} to agree with theirs.

Barwick and Haine's pyknotic sets \cite[\S0.3]{barwick2019pyknoticobjectsibasic} are precisely the \(\kappa\)-condensed sets of \S\ref{subsec:condensed-rational} when \(\kappa\) is the strongly inaccessible cardinal defining their tiny universe \cite[Lecture~I]{scholze2026lecturescondensedmathematics}.
For this choice, Theorem~\ref{intro:condensed}(ii) exhibits the unbounded derived \(\infty\)-category of pyknotic vector spaces over \(\mathbb Q_{\disc}\) as a localized context.
We keep \(\kappa\) fixed, whereas Scholze defines the category of condensed sets by taking the filtered colimit over all uncountable strong limit cardinals \cite[Def.~2.11]{scholze2026lecturescondensedmathematics}.

Derived \(p\)-completion defines an analytic structure on the light condensed ring \(\Z_p\) by Proposition~\ref{Prop:adic_analytic_structure}, since \(\Z_p\) is itself derived \(p\)-complete; see also \cite[Ex.~3.5.3]{camargo2026notessolidgeometry}.
Since the condensed colimit of \(\Z_p\xrightarrow{p}\Z_p\xrightarrow{p}\cdots\) is nonzero and \(p\)-invertible, this gives another example of an analytic ring that is not analytic in the sense of Clausen and Scholze.
Mann instead recovers derived \(p\)-complete modules over an analytic ring \(A\) as compatible systems of modules over the analytic quotients \(A/p^n\), and reduction induces a symmetric monoidal equivalence \(\mathscr D(A)^{\wedge}_p\cong\varprojlim_n\mathscr D(A/p^n)\) \cite[Lem.~2.12.7]{mannPadicSixFunctors}.

Moulinos, Robalo and To\"en use the filtered circle to give a geometric construction of the HKR filtration on Hochschild homology \cite{moulinosUniversalHKRTheorem2022b}; for the comparison with Raksit's filtered circle over \(\Z_{(p)}\), see \cite[Further Reading~2.3.84]{robaloHabilitation2024}.
Hedenlund and Moulinos lift this filtered circle to the sphere spectrum equipped with its even filtration \cite[\S8]{hedenlundMoulinosSyntheticHilbert}.

Over a derived algebraic context, admissible decorated algebras give a closely related notion of analytic algebra.
In the rational setting, an HKR isomorphism for geometric decorated algebras is established in \cite[Thm.~10.14]{kelly2022AnalyticHochschildKostantRosenbergTheorema}.
We expect the filtered circle to split over \(\mathbb Q\)-linear localized contexts, which would likewise yield an analytic HKR isomorphism from Theorem~\ref{intro:hkr}; cf.~\cite{robaloChoicesHKRIsomorphisms2024}.

The three \(\infty\)-categories in Theorem~\ref{intro:condensed} are not themselves derived algebraic contexts.
The category \(\mathrm{Cond}^{\mathrm{lgt},\heartsuit}(\Mod_\Z)\) does not have enough projectives; see \cite[Appendix to Lecture III]{clausen2026CondensedMathematicsComplex}.
In \(\mathrm{Cond}^{\heartsuit}(\Mod_{\mathbb Q_{\disc}})\), \(\mathbb Q[\beta\mathbb N]\) is compact projective but  \(\mathbb Q[\beta\mathbb N\times\beta\mathbb N]\) is not projective \cite[Prop.~3.17 and Thm.~3.19]{clausen2026CondensedMathematicsComplex}.
The same obstruction applies to \(\mathcal M(\beta\mathbb N)\) in the \(\mathcal M\)-complete setting.
Sheaves on \(\R\) give another example: countable products of abelian sheaves are not exact, so the heart does not have enough projectives (Example~\ref{Ex:sheaf_countable_products}).

Antieau and Raksit give other constructions of the derived symmetric algebra monad beyond derived algebraic contexts: Antieau by \emph{derived approximation} under condition \((*)\) \cite{antieauFiltrationsCohomologyCrystallization2025}, and Raksit by \emph{bianimation} of commutative algebras \cite{raksitDerivedCategoriesAlgebraizations2026}.
Both constructions require the connective part to be compact projectively generated.
As the light condensed and sheaf examples above show, a localized context need not satisfy this requirement.
Conversely, \(\Mod_{\Z\oplus\Z[1]}\) satisfies \((*)\) but is not a localized context with its usual \(t\)-structure: its tensor unit does not lie in the heart.

In our setting, one may ask whether the theory of analytic algebras over a localized context \(\EEE\) depends on the choice of the ambient derived algebraic context \(\CCC\).
We expect that it depends only on the \(\Theta\)-category associated to \(\EEE\).
The point to check is the algebraic cotangent complex: it is determined by the split square-zero extension functor \((B,M)\mapsto B\oplus M\), which should be recoverable from the \(\Theta\)-category alone.
Going further, it would be interesting to develop our general theory, including HKR filtrations, in the setting of suitable \(\Theta\)-categories or closely related structures.
A likely obstruction is that the symmetric algebra monad of a general \(\Theta\)-category may not carry an intrinsic filtration by symmetric powers.
Indeed, in the context of Tannakian duality, Nuiten and To\"en suggest specifying the individual symmetric powers \cite[Rem.~2.15]{nuiten2025ThetaCategoriesTannakianDuality}; see also To\"en's \href{https://www.uu.nl/en/events/the-10th-daniel-kan-memorial-lectures}{2026 Utrecht lectures}, which describe joint work with Nuiten and Vezzosi on algebraic \(\Theta\)-categories.

The adic examples use  adic completion from \cite[\S5.1]{gardnerNoteIdealsDerived2025}, which builds on Mao's animated pairs \cite[Def.~3.21]{maoRevisitingDerivedCrystalline2024} and Magidson's derived Smith ideals \cite[Def.~3.1.21]{magidsonDividedPowersDerived2024b}.
When \(A\) is connective, \(A/I\) is the derived quotient of \(A\) by finitely many elements, and connective \(A\)-modules are closed under countable products, the resulting pre-analytic structure is connective (Corollary~\ref{Cor:adic_connective_structure}).
For an ordinary commutative ring \(A\) and an ideal \(J=(f_1,\dots,f_n)\), applying our construction to \(A\to A//(f_1,\dots,f_n)\) recovers Sahai's category of \(J\)-complete derived \(A\)-algebras \cite[Prop.~2.16]{sahaiDerivedAlgebrasFormal2026}.
He also identifies derived \(J\)-complete \(A\)-modules with quasi-coherent complexes on the formal completion of \(\Spec(A)\) along \(V(J)\) \cite[Thm.~2.26]{sahaiDerivedAlgebrasFormal2026}.

Ong and Ribeiro \cite[Thms.~A and~C]{ongRibeiroPresentability2026} show that, for every uncountable regular cardinal \(\kappa\), the category of Bousfield localizations in \(\PrL_\kappa\) is itself \(\kappa\)-presentable, and prove a symmetric monoidal version of this result.
They use this approach to show that the categories of light condensed pre-analytic and analytic rings in the sense of Clausen and Scholze are \((2^{\aleph_0})^+\)-presentable.
For a localized context \(\EEE\), we instead fix a suitable regular cardinal \(\kappa\) and require the kernel of each module localization to be generated by \(\kappa\)-compact objects; we prove that the resulting categories of \(\kappa\)-bounded pre-analytic and analytic algebras are presentable (Theorem~\ref{Thm:bounded_preanalytic_presentable} and Corollary~\ref{Cor:bounded_analytic_presentable}).
It would be interesting to see whether their approach gives explicit presentability bounds for these categories.

\subsection{Future directions}

The comparison functors suggest a light version of \(\mathcal M\)-complete modules.
One possible starting point is the category of quasiseparated light condensed real vector spaces for which maps from a light profinite set \(S\) extend uniquely to linear maps from \(\mathcal M(S)\).
We expect a relation with filtered unions, along monomorphisms, of Smith spaces with metrizable compact generating sets.

The comparisons in Theorem~\ref{intro:comparisons} should also admit complex versions, obtained by extension of scalars along \(\R\to\mathbb C\) and sending \(\ell^1_{\mathbb C}(I)\) to its associated condensed vector space.
Over a finite extension \(K/\mathbb Q_p\), one similarly expects a symmetric monoidal comparison from derived non-Archimedean Ind-Banach modules to solid \(K\)-modules, sending \(c_0(I,K)\) to its associated solid module.

Almost mathematics gives another prospective family of localized contexts, for instance over \(\mathcal O_{\mathbb C_p}\) relative to its maximal ideal \cite{HebestreitAlmost}.
Dine's comparisons between Banach modules with nonexpanding maps, adically complete almost modules, and solid almost modules \cite{DineBanach} suggest corresponding comparisons in the derived setting.
One can also ask how derived \(p\)-completion compares with normed completion over \(\Z_p\).

Finally, it is natural to seek a geometry over localized contexts for which complete modules and analytic algebras satisfy descent.
For stacks over a derived algebraic context as in \cite{BHBlowups}, the global HKR construction of \cite{hekkingGlobalHKR} uses deformation to the normal bundle and builds on Simpson's approach to the Hodge filtration \cite{simpsonHodgeFiltrationNonabelian1996} and later work on loop spaces and filtrations \cite{ben-zviLoopSpacesConnections2012b,toen2020ClassesCaracteristiquesSchemas,moulinosUniversalHKRTheorem2022b,moulinosFilteredFormalGroups2024b}.
We expect this construction to extend to analytic stacks over localized contexts and the resulting filtration to agree on affines with that of Theorem~\ref{intro:hkr}.

These and related questions are the subject of ongoing work.

\subsection{Organization}

\S\ref{sec:foundations} develops analytic algebras, their module categories, cotangent complexes, and functoriality.
\S\ref{sec:constructions} constructs derived algebraic contexts and localized contexts from cores and exact categories, and \S\ref{sec:examples} gives the examples discussed above.
\S\ref{sec:hkr} proves the analytic HKR result, and \S\ref{sec:comparison-functors} constructs the comparison functors.
The appendices collect functional-analytic background and categorical preliminaries.

\subsection{Acknowledgments}

We would like to thank the ICMS in Edinburgh, Scotland for the research in groups grant awarded to us which helped us to work on this article during our visit in September 2024.
O.B. would like to acknowledge the Binational Science Foundation as well as helpful conversations with Tony Pantev.
O.B.'s research was supported in part by Pantev's NSF/BSF grant DMS-2200914 with project title: NSF-BSF: Derived and quantum corrected structures on arithmetic and geometric moduli.
The authors would like to thank the CMSC of the University of Haifa for sponsoring two visits of J.H. to O.B.
We would also like to thank MPIM Bonn and Peter Scholze for hosting us for two weeks in Bonn in July 2026, and for Peter's help in resolving several technical points, particularly the suggestion of the $\mathcal{M}$-complete example, and its relevance to constructing the comparison functor between bornological and liquid vector spaces. 
J.H. is supported by the Knut and Alice Wallenberg Foundation (project number 2021.0287).

\subsection{AI statement}

The main parts of this paper, including the definition of analytic rings over localized contexts, their cotangent complexes, the normed examples, and initial connections with condensed mathematics, were drafted before we began using AI on this project.
In preparing the present version, we used AI tools to refine the exposition and to help check proofs. We also used these tools to support the development of proofs, mainly for the light condensed example and the analytic HKR filtration.
\par
\endgroup

\subsection{Conventions}

\begin{enumerate}
    \item {
We regard \(1\)-categories as \(\infty\)-categories, and all constructions are implicitly \(\infty\)-categorical unless stated otherwise.
We write \(\cong\) for equivalences and isomorphisms.
}
    \item {We generally use \(\mathscr C,\mathscr D\) for categories{ and \(\infty\)-categories}, \(\mathpzc E,\mathpzc F\) for exact categories, \(\mathcal A,\mathcal B\) for pre-analytic and analytic algebras, and \(\mathsf G,\mathsf S\) for collections or families.}
{Indexing sets are usually denoted \(I,J\).}
    \item \(\SSS\) is the {\(\infty\)-category} of spaces, \(\Sp\) is the {\(\infty\)-category} of spectra.
    \item For objects \(x,y\) in {an \(\infty\)-category} \(\DDD\) the mapping space of morphisms \(x\to y\) is written \(\DDD(x,y)\).
For an additive \(1\)-category \(\BBB\), we write \(\Hom_\BBB(x,y)\) for the abelian group of morphisms from \(x\) to \(y\), omitting the subscript when clear from context.
    \item If \(\DDD\) is closed symmetric monoidal then the internal mapping object is written \(\Map_\DDD(x,y)\).
The subscript \(\DDD\) is omitted when clear from context.
For semi-normed, normed, and Banach \(R\)-modules, we write \(\underline{\Hom}_R(M,N)\) for the internal Hom.
    \item For a finite group \(G\) acting on a set or a profinite set \(X\), we write \(X/G\) for the ordinary orbit quotient.
For a \(G\)-object \(X\) in an additive \(1\)-category, we write \(X_G\) for its ordinary coinvariants.
For a \(G\)-object \(X\) in an \(\infty\)-category, we write \(X_{hG}\coloneqq\colim_{BG}X\) for its homotopy coinvariants, when this colimit exists.
In particular, we write \(X^{\otimes n}_{\Sigma_n} \coloneqq (X^{\otimes n})_{\Sigma_n}\), where \(\Sigma_n\) acts on \(X^{\otimes n}\) by permuting the factors.
    \item A symmetric monoidal {\(\infty\)-category} \(\DDD\) is said to be \emph{presentably} symmetric monoidal if \(\DDD\) is moreover presentable such that \(\otimes\) commutes with colimits in each variable separately.
Symmetric monoidal functors are always understood to be strong symmetric monoidal.
    \item Categories{ and \(\infty\)-categories} are not assumed small.
Unless explicitly stated otherwise, all indexing {\(\infty\)-categories}, diagrams, and families are small, and all limits and colimits are indexed by small {\(\infty\)-categories}.
Nevertheless, we specify size explicitly when relevant.
    \item \(\Cat\) is the very large {\(\infty\)-category} of {\(\infty\)-categories}, and \(\PrR\) and \(\PrL\) are the very large {\(\infty\)-categories} of presentable {\(\infty\)-categories} with right adjoint and left adjoint functors, respectively.
Throughout we use that \((\PrR)^\op\mathrel{{\cong}}\PrL\) via passing to adjoints, and that limits in \(\PrL\) or in \(\PrR\) are both computed in \(\Cat\), see \cite[\S5.5.3]{LurieHTT}.
\end{enumerate}

\section{Analytic algebras over localized contexts}
\label{sec:foundations}

\subsection{Localized contexts}
\label{subsec:localized-contexts}

Throughout, let \(\CCC\) be a derived algebraic context; see Definition~\ref{dc--df--context} for a reminder.

\begin{definition}
\label{Def:LocCont}
    A \emph{localized context} (\emph{over \(\CCC\)}) is a localization
    \[
        \adjunction{\CCC}{\EEE}{L}{i}
    \]
    of \(\CCC\) to a presentably symmetric monoidal, stable {\(\infty\)-category} \(\EEE\) endowed with a right-complete \(t\)-structure such that
    \begin{enumerate}
        \item the localization \(L\) is symmetric monoidal and \(t\)-exact, and
        \item the natural map \(L\LSym_\CCC\to L\LSym_\CCC iL\) is an equivalence.
    \end{enumerate}
\end{definition}

\begin{example}
    Let \(L\colon\CCC\to\EEE\) be a localized context.
    Suppose that \(L(\CCC^0)\) freely generates \(\EEE_{\geq0}\) under sifted colimits and that the right adjoint \(i\colon\EEE\to\CCC\) is \(t\)-exact.
    Then \(\EEE\) is a derived algebraic context by \cite[Con.~4.3.7]{RaksitHH} (Construction~\ref{dc--eg--localization}).
    As we will see, these conditions are not automatic, and \(\EEE\) can fail to be a derived algebraic context.
\end{example}

\begin{remark}
\label{Rem:monoidal_mapping}
    In Definition~\ref{Def:LocCont}, the presentably symmetric monoidal structure on \(\EEE\) and the condition that \(L\) be symmetric monoidal are properties rather than additional structure.
    Indeed, they are equivalent to any of the following conditions:
    \begin{enumerate}
        \item The kernel of \(L\) is an \(\otimes\)-ideal.
        \item The localization \(L\) is compatible with the symmetric monoidal structure on \(\CCC\) in the sense of \cite[Def.~2.2.1.6]{LurieHA}.
        \item The internal mapping object \(\Map_\CCC(X,Y)\) belongs to \(\EEE\) for every \(X\in\CCC\) and \(Y\in\EEE\).
    \end{enumerate}
    See \cite[Prop.~5.5.1.2]{LurieHTT}, \cite[Thm.~I.3.6]{NikolausTopological}, and \cite[Lem.~7.5]{ragimov2022inftycategoricalreflectiontheoremapplications}.
    When these conditions hold, \(\Map_\CCC(-,-)\) restricts to the internal mapping object of \(\EEE\).\footnote{Recall that \(\ker(L)\to\CCC\xrightarrow{L}\EEE\) is a Verdier sequence \cite[Lem.~A.2.5]{CalmesHermitian}.}
\end{remark}

\begin{remark}
\label{Rem:localized_t_compatible}
    In Definition~\ref{Def:LocCont}, stability of \(\EEE\) is automatic.
    Moreover, the \(t\)-structure on \(\EEE\) is a property rather than additional structure: there is at most one \(t\)-structure for which \(L\) is \(t\)-exact.
    If it exists, it is automatically compatible in the sense of Definition~\ref{Def:compatible_t_structure}.

    More generally, let \(\CCC\) be a stable, presentably symmetric monoidal {\(\infty\)-category}, and let
    \[
        \adjunction{\CCC}{\EEE}{L}{i}
    \]
    be a symmetric monoidal localization onto a presentably symmetric monoidal {\(\infty\)-category} \(\EEE\).
    The {\(\infty\)-category} \(\EEE\) is pointed: if \(T\) is its terminal object, then \(iT\mathrel{{\cong}}0\), and hence \(T\mathrel{{\cong}} LiT\mathrel{{\cong}} L(0)\) is also initial.
    Since the tensor product on \(\EEE\) preserves colimits, we have
    \[
        X[1]
        \mathrel{{\cong}} X\otimes\mathbb I_\EEE[1]
        \mathrel{{\cong}} X\otimes L(\mathbb I_\CCC[1]).
    \]
    The object \(L(\mathbb I_\CCC[1])\) is tensor-invertible, with inverse \(L(\mathbb I_\CCC[-1])\).
    Thus suspension on \(\EEE\) is an equivalence, so \(\EEE\) is stable by \cite[Cor.~1.4.2.27]{LurieHA}.

    Now suppose that \(\CCC\) carries a \(t\)-structure and that \(\EEE\) is endowed with a \(t\)-structure for which \(L\) is \(t\)-exact.
    Applying \(L\) to the truncation sequence of \(iY\) gives
    \[
        \tau_{\geq0}Y\mathrel{{\cong}} L\tau_{\geq0}iY,
        \qquad
        \tau_{\leq-1}Y\mathrel{{\cong}} L\tau_{\leq-1}iY.
    \]
    Hence the \(t\)-structure on \(\EEE\) is uniquely determined.
    Suppose in addition that the \(t\)-structure on \(\CCC\) is compatible.
    Since \(L\) preserves connective objects, its right adjoint \(i\) preserves coconnective objects.
    The unit \(L(\mathbb I_\CCC)\) of \(\EEE\) is connective.
    If \(Y\in\EEE_{\geq0}\), then \(L\tau_{\geq0}iY\xrightarrow{\mathrel{{\cong}}}Y\).
    Hence, for \(Y,Z\in\EEE_{\geq0}\),
    \[
        Y\otimes Z
        \mathrel{{\cong}}
        L\bigl(\tau_{\geq0}iY\otimes\tau_{\geq0}iZ\bigr)
        \in\EEE_{\geq0}.
    \]
    Finally, for a filtered diagram \(Y_\alpha\) in \(\EEE_{\leq0}\), we have
    \[
        \colim^\EEE_\alpha Y_\alpha
        \mathrel{{\cong}}
        L\Bigl(\colim^\CCC_\alpha iY_\alpha\Bigr)
        \in\EEE_{\leq0}.
    \]
    Hence the \(t\)-structure on \(\EEE\) is compatible.
\end{remark}

\begin{remark}
\label{Rem:Verdier_orthogonality}
    Let
    \[
        \adjunction{\DDD}{\DDD'}{L}{i}
    \]
    be a localization of stable {\(\infty\)-categories}, and put \(\KKK\coloneqq\ker(L)\).
    Identifying \(\DDD'\) with its essential image in \(\DDD\) via \(i\), we have
    \[
        \DDD'=\KKK^\perp
        \coloneqq
        \{M\in\DDD \mid \DDD(K,M)\mathrel{{\cong}}0\text{ for all }K\in\KKK\}
    \]
    and
    \[
        \KKK={}^\perp\DDD'
        \coloneqq
        \{X\in\DDD \mid \DDD(X,M)\mathrel{{\cong}}0\text{ for all }M\in\DDD'\}.
    \]
    The inclusions \(\DDD'\subseteq\KKK^\perp\) and \(\KKK\subseteq{}^\perp\DDD'\) follow from adjunction.
    Conversely, if \(M\in\KKK^\perp\) and \(F\) is the fiber of \(M\to iLM\), then \(F\in\KKK\).
    Applying \(\DDD(F,-)\) to the fiber sequence \(F\to M\to iLM\) shows that \(F\mathrel{{\cong}}0\), so \(M\) is local.
    Finally, if \(X\in{}^\perp\DDD'\), then
    \[
        \DDD'(LX,LX)
        \mathrel{{\cong}}\DDD(X,iLX)
        \mathrel{{\cong}}0,
    \]
    so \(LX\mathrel{{\cong}}0\) and \(X\in\KKK\).
\end{remark}

We now make a small digression on the interaction between localizations, \(t\)-structures and monads.
This will be applied to localized contexts, and later to analytic algebras over localized contexts.

\begin{lemma}
\label{prop:loccompatibtens}
\label{Lem:localized_heart_adjunction}
    Let
    \[
        \adjunction{\DDD}{\DDD'}{L}{i}
    \]
    be a localization between stable, presentably symmetric monoidal {\(\infty\)-categories} equipped with \(t\)-structures, and suppose that \(L\) is symmetric monoidal.
    Assume that the tensor unit of \(\DDD\) is connective, that \(\DDD_{\geq0}\) is closed under tensor products, and that either \(L\) or \(i\) is \(t\)-exact.
    Then:
    \begin{enumerate}[(i)]
        \item The tensor unit of \(\DDD'\) is connective and \(\DDD'_{\geq0}\) is closed under tensor products.
        \item The restriction \(L_{\geq0}\colon\DDD_{\geq0}\to\DDD'_{\geq0}\) is symmetric monoidal and admits the fully faithful right adjoint \(i_{\geq0}\coloneqq\tau_{\geq0}i\); in particular, it is a localization.
        \item The assignment \(X\otimes^\heartsuit Y\coloneqq\pi_0(X\otimes Y)\) endows \(\DDD^\heartsuit\) with a symmetric monoidal structure such that \(\pi_0\colon\DDD_{\geq0}\to\DDD^\heartsuit\) is symmetric monoidal.
        Likewise for \(\DDD'\).
        \item There is a localization
        \[
            \adjunction{\DDD^\heartsuit}{\DDD'^\heartsuit}
            {L^\heartsuit}{i^\heartsuit}
        \]
        such that \(L^\heartsuit\coloneqq\pi_0L|_{\DDD^\heartsuit}\) and \(i^\heartsuit\coloneqq\pi_0i|_{\DDD'^\heartsuit}\), and \(L^\heartsuit\) is symmetric monoidal.
        Moreover, there is a canonical equivalence \(\pi_0L_{\geq0}\mathrel{{\cong}} L^\heartsuit\pi_0\).
    \end{enumerate}
\end{lemma}

\begin{proof}
    Under either exactness assumption, \(L\) preserves connective objects and \(i\) preserves coconnective objects.
    In particular, \(\mathbb I_{\DDD'}\mathrel{{\cong}} L(\mathbb I_\DDD)\) is connective.
    If \(i\) is \(t\)-exact and \(X,Y\in\DDD'_{\geq0}\), then
    \[
        X\otimes Y
        \mathrel{{\cong}}
        L(iX\otimes iY)
        \in\DDD'_{\geq0}.
    \]
    If \(L\) is \(t\)-exact, then \(L\tau_{\geq0}iX\mathrel{{\cong}} X\) for every \(X\in\DDD'_{\geq0}\), and hence
    \[
        X\otimes Y
        \mathrel{{\cong}}
        L(\tau_{\geq0}iX\otimes\tau_{\geq0}iY)
        \in\DDD'_{\geq0}.
    \]
    This proves (i).

    For \(X\in\DDD_{\geq0}\) and \(Y\in\DDD'_{\geq0}\), there are natural equivalences
    \[
        \DDD'_{\geq0}(L_{\geq0}X,Y)
        \mathrel{{\cong}}
        \DDD(X,iY)
        \mathrel{{\cong}}
        \DDD_{\geq0}(X,\tau_{\geq0}iY).
    \]
    Thus \(i_{\geq0}=\tau_{\geq0}i\) is right adjoint to \(L_{\geq0}\).
    If \(i\) is \(t\)-exact, its counit is the equivalence \(LiY\mathrel{{\cong}} Y\).
    If \(L\) is \(t\)-exact, its counit is the equivalence \(L\tau_{\geq0}iY \mathrel{{\cong}} \tau_{\geq0}LiY \mathrel{{\cong}} Y\).
    Hence \(i_{\geq0}\) is fully faithful.
    The symmetric monoidality of \(L_{\geq0}\) follows by restriction, proving (ii).

    Assertion (iii) follows from \cite[Ex.~2.2.1.10]{LurieHA}.

    For \(X\in\DDD^\heartsuit\) and \(Y\in\DDD'^\heartsuit\), truncation and the adjunction \(L\dashv i\) give
    \[
        \DDD'^\heartsuit(L^\heartsuit X,Y)
        \mathrel{{\cong}}
        \DDD'(LX,Y)
        \mathrel{{\cong}}
        \DDD(X,iY)
        \mathrel{{\cong}}
        \DDD^\heartsuit(X,i^\heartsuit Y).
    \]
    If \(i\) is \(t\)-exact, then \(i^\heartsuit=i|_{\DDD'^\heartsuit}\) is fully faithful.
    If \(L\) is \(t\)-exact, then
    \[
        L^\heartsuit i^\heartsuit Y
        \mathrel{{\cong}}
        \pi_0L\pi_0iY
        \mathrel{{\cong}}
        \pi_0LiY
        \mathrel{{\cong}} Y.
    \]
    Thus \(i^\heartsuit\) is fully faithful in either case.
    Finally, \(L^\heartsuit\) is symmetric monoidal by (ii) and (iii).
    If \(L\) is \(t\)-exact, the final equivalence in (iv) follows directly.
    If \(i\) is \(t\)-exact, it follows by passing to right adjoints.
    This proves (iv).
\end{proof}
\begin{notation}
    In the situation of Lemma~\ref{Lem:localized_heart_adjunction}, we always endow \(\DDD'_{\geq0}\) with the restricted symmetric monoidal structure and \(\DDD'^\heartsuit\) with the induced symmetric monoidal structure given by \(X\otimes^\heartsuit Y\coloneqq\pi_0(X\otimes Y)\).
\end{notation}

\begin{definition}
\label{Def:compatible_monad_t_structure}
    A monad \(T\) on {an \(\infty\)-category} \(\DDD\) with a \(t\)-structure is \emph{compatible with the \(t\)-structure} if it preserves connective objects and the natural map
    \begin{equation}\label{Eq:monad_pi_zero}
        \pi_0T|_{\DDD_{\geq0}}
        \longrightarrow
        \pi_0T|_{\DDD_{\geq0}}\pi_0
    \end{equation}
    is an equivalence.
\end{definition}

\begin{lemma}
\label{Lem:localized_compatible_monad}
    Let
    \[
        \adjunction{\DDD}{\DDD'}{L}{i}
    \]
    be a localization satisfying the hypotheses of Lemma~\ref{Lem:localized_heart_adjunction}.
    Let \(T\) be a monad on \(\DDD\) compatible with its \(t\)-structure, and suppose that the natural map \(LT\longrightarrow LTiL\) is an equivalence.
    Put \(T'\coloneqq LTi\), with its monad structure from \cite[Prop.~4.1.9]{RaksitHH}.
    Then:
    \begin{enumerate}[(i)]
        \item The monad \(T'\) is compatible with the \(t\)-structure on \(\DDD'\).
        \item The restriction \(T'_{\geq0}\coloneqq T'|_{\DDD'_{\geq0}}\) carries a monad structure, and
        \[
            \Alg_{T'_{\geq0}}(\DDD'_{\geq0})
            \mathrel{{\cong}}
            \Alg_{T'}(\DDD')\times_{\DDD'}\DDD'_{\geq0}.
        \]
        \item The functors
        \[
            T^\heartsuit
            \coloneqq
            \pi_0T|_{\DDD^\heartsuit},
            \qquad
            T'^\heartsuit
            \coloneqq
            \pi_0T'|_{\DDD'^\heartsuit}
        \]
        carry canonical monad structures, and there is a canonical equivalence of monads
        \(
            L^\heartsuit T^\heartsuit i^\heartsuit
            \mathrel{{\cong}}
            T'^\heartsuit.
        \)
        \item There is a localization
        \[
            \adjunction{\Alg_{T'_{\geq0}}(\DDD'_{\geq0})}
            {\Alg_{T'^\heartsuit}(\DDD'^\heartsuit)}
            {\pi_0}{j_{T'}^\heartsuit}.
        \]
        This localization commutes with the forgetful functors to \(\DDD'_{\geq0}\) and \(\DDD'^\heartsuit\), and there is a canonical equivalence
        \[
            \Alg_{T'^\heartsuit}(\DDD'^\heartsuit)
            \mathrel{{\cong}}
            \Alg_{T'_{\geq0}}(\DDD'_{\geq0})
            \times_{\DDD'_{\geq0}}\DDD'^\heartsuit.
        \]
    \end{enumerate}
\end{lemma}

\begin{proof}
    Put \(T_{\geq0}\coloneqq T|_{\DDD_{\geq0}}\) and consider the pullback \(\Alg_T(\DDD)\times_\DDD\DDD_{\geq0}\).
    Since \(T\) preserves connective objects, the free \(T\)-algebra functor restricts to a left adjoint to the projection \(\Alg_T(\DDD)\times_\DDD\DDD_{\geq0}\to\DDD_{\geq0}\).
    This projection is conservative and satisfies the hypotheses of the Barr--Beck--Lurie theorem: a simplicial object which becomes split in \(\DDD_{\geq0}\) has a geometric realization created by \(\Alg_T(\DDD)\to\DDD\), and this realization remains in \(\DDD_{\geq0}\).
    Its associated monad is \(T_{\geq0}\), so \cite[Thm.~4.7.3.5]{LurieHA} gives
    \begin{equation}
    \label{Eq:connective_T_algebras}
        \Alg_{T_{\geq0}}(\DDD_{\geq0})
        \mathrel{{\cong}}
        \Alg_T(\DDD)\times_\DDD\DDD_{\geq0}.
    \end{equation}

    We next show that \(T'\) preserves connective objects.
    If \(i\) is \(t\)-exact, this follows immediately from \(T'=LTi\).
    If \(L\) is \(t\)-exact, then for \(X\in\DDD'_{\geq0}\) there is a canonical equivalence
    \begin{equation}
    \label{Eq:Tprime_connective}
        LT(\tau_{\geq0}iX)
        \mathrel{{\cong}}
        LTiL(\tau_{\geq0}iX)
        \mathrel{{\cong}}
        T'(X).
    \end{equation}
    The left-hand side is connective, so \(T'\) preserves connective objects in either case.
    Applying the same Barr--Beck--Lurie argument to \(T'\) gives (ii).

    We claim that the natural map
    \begin{equation}
    \label{Eq:connective_monad_localization}
        L_{\geq0}T_{\geq0}
        \longrightarrow
        L_{\geq0}T_{\geq0}i_{\geq0}L_{\geq0}
    \end{equation}
    is an equivalence.
    If \(i\) is \(t\)-exact, this is obtained by restricting \(LT\mathrel{{\cong}} LTiL\) to connective objects.
    Suppose that \(L\) is \(t\)-exact.
    For \(X\in\DDD_{\geq0}\), the equivalences \(LT\mathrel{{\cong}} LTiL\) and \(L\tau_{\geq0}iLX\mathrel{{\cong}} LX\) give
    \begin{align*}
        L_{\geq0}T_{\geq0}i_{\geq0}L_{\geq0}(X)
        &\mathrel{{\cong}} LT(\tau_{\geq0}iLX) \\
        &\mathrel{{\cong}} LTiL(\tau_{\geq0}iLX) \\
        &\mathrel{{\cong}} LTiLX \\
        &\mathrel{{\cong}} LTX.
    \end{align*}
    This proves \eqref{Eq:connective_monad_localization}.

    {
    Since \(T\) preserves connective objects, the connective cover functor lifts to \(T\)-algebras.
    Thus the localization \(\Alg_T(\DDD)\to\Alg_{T'}(\DDD')\) restricts to connective algebras with right adjoint induced by \(i_{\geq0}=\tau_{\geq0}i\).
    Its unit and counit lie over those of \(L_{\geq0}\dashv i_{\geq0}\), so Lemma~\ref{Lem:localized_heart_adjunction}(ii) and conservativity of the forgetful functors identify \(\Alg_{T'_{\geq0}}(\DDD'_{\geq0})\) via the right adjoint with the algebras whose underlying objects lie in the image of \(i_{\geq0}\).
    Hence, over \(\DDD'_{\geq0}\),
    \begin{equation}
    \label{Eq:connective_algebra_localization}
        \Alg_{T'_{\geq0}}(\DDD'_{\geq0})
        \cong
        \Alg_{T_{\geq0}}(\DDD_{\geq0})
        \times_{\DDD_{\geq0}}\DDD'_{\geq0}.
    \end{equation}
    By \eqref{Eq:connective_monad_localization} and \cite[Prop.~4.1.9]{RaksitHH}, the right-hand side is also equivalent to \(\Alg_{L_{\geq0}T_{\geq0}i_{\geq0}}(\DDD'_{\geq0})\).
    Since these equivalences commute with the forgetful functors, monadicity gives \(L_{\geq0}T_{\geq0}i_{\geq0}\cong T'_{\geq0}\) as monads.
    }

    We now prove that \(T'\) is compatible with the \(t\)-structure.
    Suppose first that \(i\) is \(t\)-exact.
    For \(X\in\DDD'_{\geq0}\), the equivalence \(\pi_0L_{\geq0}\mathrel{{\cong}} L^\heartsuit\pi_0\), \eqref{Eq:monad_pi_zero}, and the \(t\)-exactness of \(i\) give
    \begin{align*}
        \pi_0T'(X)
        &\mathrel{{\cong}} L^\heartsuit\pi_0TiX \\
        &\mathrel{{\cong}} L^\heartsuit\pi_0T(\pi_0iX) \\
        &\mathrel{{\cong}} L^\heartsuit\pi_0Ti(\pi_0X) \\
        &\mathrel{{\cong}} \pi_0T'(\pi_0X).
    \end{align*}
    Suppose instead that \(L\) is \(t\)-exact.
    Condition~\eqref{Eq:monad_pi_zero} and the equivalence \(\pi_0L_{\geq0}\mathrel{{\cong}} L^\heartsuit\pi_0\) give
    \(
        \pi_0LT_{\geq0}
        \mathrel{{\cong}}
        \pi_0LT_{\geq0}\pi_0.
    \)
    Hence, for \(X\in\DDD'_{\geq0}\), \eqref{Eq:Tprime_connective} gives
    \begin{align*}
        \pi_0T'(X)
        &\mathrel{{\cong}} \pi_0LT(\tau_{\geq0}iX) \\
        &\mathrel{{\cong}} \pi_0LT(\pi_0iX) \\
        &\mathrel{{\cong}} \pi_0LTiL(\pi_0iX) \\
        &\mathrel{{\cong}} \pi_0LTi(\pi_0X) \\
        &\mathrel{{\cong}} \pi_0T'(\pi_0X).
    \end{align*}
    The fourth equivalence uses \(L(\pi_0iX)\mathrel{{\cong}}\pi_0LiX\mathrel{{\cong}}\pi_0X\).
    Thus \(T'\) is compatible with the \(t\)-structure, proving (i).

    Applying \cite[Prop.~4.1.9]{RaksitHH} to \(\pi_0\colon\DDD_{\geq0}\to\DDD^\heartsuit\) gives the monad \(T^\heartsuit\).
    Applying it to \(\pi_0\colon\DDD'_{\geq0}\to\DDD'^\heartsuit\) gives the monad \(T'^\heartsuit\) together with the localization and pullback description in (iv).
    Since \(i\) preserves coconnective objects, \(i_{\geq0}\) restricts to \(i^\heartsuit\) on \(\DDD'^\heartsuit\).
    Combining that pullback description with \eqref{Eq:connective_algebra_localization} gives
    \begin{align*}
        \Alg_{T'^\heartsuit}(\DDD'^\heartsuit)
        &\mathrel{{\cong}}
        \Alg_{T'_{\geq0}}(\DDD'_{\geq0})
        \times_{\DDD'_{\geq0}}\DDD'^\heartsuit \\
        &\mathrel{{\cong}}
        \Alg_{T_{\geq0}}(\DDD_{\geq0})
        \times_{\DDD_{\geq0}}\DDD'^\heartsuit.
    \end{align*}
    On the other hand, the pullback description for \(T^\heartsuit\) gives
    \begin{align*}
        \Alg_{T^\heartsuit}(\DDD^\heartsuit)
        \times_{\DDD^\heartsuit}\DDD'^\heartsuit
        &\mathrel{{\cong}}
        \Bigl(
            \Alg_{T_{\geq0}}(\DDD_{\geq0})
            \times_{\DDD_{\geq0}}\DDD^\heartsuit
        \Bigr)
        \times_{\DDD^\heartsuit}\DDD'^\heartsuit \\
        &\mathrel{{\cong}}
        \Alg_{T_{\geq0}}(\DDD_{\geq0})
        \times_{\DDD_{\geq0}}\DDD'^\heartsuit.
    \end{align*}
    These equivalences commute with the forgetful functors to \(\DDD'^\heartsuit\).
    Condition~\eqref{Eq:monad_pi_zero} for \(T'\), Lemma~\ref{Lem:localized_heart_adjunction}(iv), and \(LT\cong T'L\) give \(L^\heartsuit T^\heartsuit\cong T'^\heartsuit L^\heartsuit\).
    Hence \(L^\heartsuit T^\heartsuit\) sends the unit of \(L^\heartsuit\dashv i^\heartsuit\) to an equivalence.
    By \cite[Prop.~4.1.9]{RaksitHH}, the projection \(\Alg_{T^\heartsuit}(\DDD^\heartsuit)\times_{\DDD^\heartsuit}\DDD'^\heartsuit\to\DDD'^\heartsuit\) is monadic with associated monad \(L^\heartsuit T^\heartsuit i^\heartsuit\).
    Monadicity therefore gives a canonical equivalence
    \(
        L^\heartsuit T^\heartsuit i^\heartsuit
        \mathrel{{\cong}}
        T'^\heartsuit.
    \)
    This proves (iii).
\end{proof}

\begin{notation}
    From here on, fix a localized context
    \[
        \adjunction{\CCC}{\EEE}{L}{i}.
    \]
\end{notation}

\begin{construction}
\label{Cons:induced_monad}
    By assumption and \cite[Prop.~4.1.9]{RaksitHH}, the functor \(\LSym_\EEE\coloneqq L\LSym_\CCC i\) carries a canonical monad structure.
    Write
    \[
        \DAlg(\EEE)\coloneqq\Alg_{\LSym_\EEE}(\EEE)
    \]
    for the associated {\(\infty\)-category} of algebras.
    The adjunction \(L\dashv i\) induces a localization
    \[
        \adjunction{\DAlg(\CCC)}{\DAlg(\EEE)}{L}{i}
    \]
    which commutes with the forgetful functors, and
    \[
        \DAlg(\EEE)
        \mathrel{{\cong}}
        \DAlg(\CCC)\times_\CCC\EEE,
    \]
    again by \cite[Prop.~4.1.9]{RaksitHH}.

    Since \(L\) preserves coproducts, we obtain the \emph{polynomial decomposition} \(\LSym_\EEE\mathrel{{\cong}}\bigoplus_{n\geq0}\LSym_\EEE^n\), where \(\LSym_\EEE^n\coloneqq L\LSym_\CCC^ni\) for every \(n\geq0\).
\end{construction}

\begin{lemma}
\label{Lem:localized_LSym_sifted}
    The monad \(\LSym_\EEE\) preserves sifted colimits.
    In particular, \(\DAlg(\EEE)\) is presentable.
\end{lemma}

\begin{proof}
    Let \(X_\alpha\) be a sifted diagram in \(\EEE\).
    Since \(\EEE\) is a localization of \(\CCC\), colimits in \(\EEE\) are computed by
    \[
        \colim^\EEE_\alpha X_\alpha
        \mathrel{{\cong}}
        L\Bigl(\colim^\CCC_\alpha iX_\alpha\Bigr).
    \]
    Using the equivalence \(L\LSym_\CCC\mathrel{{\cong}} L\LSym_\CCC iL\) from Definition~\ref{Def:LocCont}, we obtain
    \begin{align*}
        \LSym_\EEE\Bigl(\colim^\EEE_\alpha X_\alpha\Bigr)
        &\mathrel{{\cong}}
        L\LSym_\CCC iL\Bigl(\colim^\CCC_\alpha iX_\alpha\Bigr) \\
        &\mathrel{{\cong}}
        L\LSym_\CCC\Bigl(\colim^\CCC_\alpha iX_\alpha\Bigr) \\
        &\mathrel{{\cong}}
        L\Bigl(\colim^\CCC_\alpha\LSym_\CCC(iX_\alpha)\Bigr) \\
        &\mathrel{{\cong}}
        \colim^\EEE_\alpha L\LSym_\CCC iX_\alpha \\
        &\mathrel{{\cong}}
        \colim^\EEE_\alpha\LSym_\EEE(X_\alpha).
    \end{align*}
    Thus \(\LSym_\EEE\) preserves sifted colimits, and \cite[Prop.~4.1.10]{RaksitHH} implies that \(\DAlg(\EEE)\) is presentable.
\end{proof}

\begin{construction}
\label{Cons:localized_modules}
    Let \(\widetilde A\in\DAlg(\CCC)\) and put \(A\coloneqq L(\widetilde A)\in\DAlg(\EEE)\).
    The localization \(L\dashv i\) induces a symmetric monoidal localization
    \[
        \adjunction{\Mod_{\widetilde A}(\CCC)}
        {\Mod_A(\EEE)}{L_{\widetilde A}}{i_{\widetilde A}}.
    \]
    Here \(i_{\widetilde A}\) sends an \(A\)-module \(N\) to \(iN\), endowed with its \(\widetilde A\)-module structure through \(\widetilde A\to iL(\widetilde A)\), and \(L_{\widetilde A}\) applies \(L\) to the underlying module.
    The counit is an equivalence after applying the conservative forgetful functor to \(\EEE\), so \(i_{\widetilde A}\) is fully faithful.
    The symmetric monoidality of \(L_{\widetilde A}\) follows from that of \(L\).

    Put \(\DAlg_A(\EEE)\coloneqq\DAlg(\EEE)_{A/}\), and let \(U_A\colon\DAlg_A(\EEE)\to\Mod_A(\EEE)\) be the forgetful functor.
    As in \cite[Not.~4.2.28(c)]{RaksitHH}, the functor \(U_A\) preserves limits and sifted colimits, hence admits a left adjoint.
    We denote it by \(\LSym_A\); the resulting adjunction
    \[
        \adjunction{\Mod_A(\EEE)}{\DAlg_A(\EEE)}{\LSym_A}{U_A}
    \]
    is monadic by the Barr--Beck--Lurie theorem.

    As in Construction~\ref{Cons:induced_monad}, we obtain a localization
    \[
        \adjunction{\DAlg_{\widetilde A}(\CCC)}{\DAlg_A(\EEE)}
        {L_{\widetilde A}}{i_{\widetilde A}}
    \]
    which commutes with the forgetful functors to the corresponding module {\(\infty\)-categories}.
    Passing to left adjoints gives a canonical equivalence
    \[
        L_{\widetilde A}\LSym_{\widetilde A}
        \mathrel{{\cong}}
        \LSym_A L_{\widetilde A}.
    \]
    Consequently, there is a canonical equivalence of monads
    \[
        L_{\widetilde A}\LSym_{\widetilde A}i_{\widetilde A}
        \mathrel{{\cong}}
        \LSym_A
    \]
    on \(\Mod_A(\EEE)\).

    For \(M\in\Mod_A(\EEE)\) and \(n\geq0\), define \(\LSym_A^n(M)\coloneqq L_A\LSym_{iA}^n(i_AM)\).
    The polynomial decomposition also holds over \(A\):
    \[
        U_A\LSym_A(M)
        \mathrel{{\cong}}
        L_AU_{iA}\LSym_{iA}(i_AM)
        \mathrel{{\cong}}
        \bigoplus_{n\geq0}\LSym_A^n(M).
    \]

\end{construction}

\begin{remark}
\label{Rem:connective_DAlg_localized}
    Raksit's comparison functor \(\Theta_\CCC\colon\DAlg(\CCC)\to\CAlg(\CCC)\) preserves limits and colimits by \cite[Prop.~4.2.27]{RaksitHH}.
    Since \(\Theta_\CCC\) is the identity on underlying objects, it descends through
    \[
        \DAlg(\EEE)\mathrel{{\cong}}\DAlg(\CCC)\times_\CCC\EEE
    \]
    and the analogous description of \(\CAlg(\EEE)\) to a functor \(\Theta_\EEE\colon\DAlg(\EEE)\to\CAlg(\EEE)\), which again preserves limits and colimits.
    Writing \(L\) and \(i\) also for the induced functors on derived and commutative algebras, the square
    \[
    \begin{tikzcd}[column sep=large]
        \DAlg(\CCC) \ar[d,"\Theta_\CCC"']
        & \DAlg(\EEE) \ar[l,"i"'] \ar[d,"\Theta_\EEE"] \\
        \CAlg(\CCC)
        & \CAlg(\EEE) \ar[l,"i"]
    \end{tikzcd}
    \]
    commutes and is left adjointable by Construction~\ref{Cons:induced_monad}.
    Thus there are canonical equivalences \(i\Theta_\EEE\mathrel{{\cong}}\Theta_\CCC i\) and \(L\Theta_\CCC\mathrel{{\cong}}\Theta_\EEE L\).

    We say that \(A\in\DAlg(\EEE)\) is \emph{connective} if its underlying object of \(\EEE\) is connective, and write \(\DAlg(\EEE)_{\geq0}\) for the full subcategory of connective derived \(\EEE\)-algebras.
    Since connective \(\Einf\)-algebras in \(\EEE\) are closed under colimits, it follows from preservation of colimits by \(\Theta_\EEE\) that \(\DAlg(\EEE)_{\geq0}\) is closed under colimits in \(\DAlg(\EEE)\).

    If \(A\in\DAlg(\EEE)_{\geq0}\), equip \(\Mod_A(\EEE)\) with the \(t\)-structure created by the forgetful functor to \(\EEE\):
    \begin{align*}
        \Mod_A(\EEE)_{\geq0}
        &\coloneqq\Mod_A(\EEE)\times_\EEE\EEE_{\geq0}, \\
        \Mod_A(\EEE)_{\leq0}
        &\coloneqq\Mod_A(\EEE)\times_\EEE\EEE_{\leq0}.
    \end{align*}
    This is the usual \(t\)-structure on modules over a connective algebra; its existence follows from compatibility of the \(t\)-structure on \(\EEE\) with the symmetric monoidal structure.
    In particular, restriction of scalars along a morphism of connective derived \(\EEE\)-algebras is \(t\)-exact.
\end{remark}

\begin{remark}
\label{Rem:DAlg_module_tensor}
    Remark~\ref{Rem:connective_DAlg_localized} and the argument of \cite[Not.~4.2.28(d)]{RaksitHH} show that \(U_A\colon\DAlg_A(\EEE)\to\Mod_A(\EEE)\) is symmetric monoidal for every \(A\in\DAlg(\EEE)\).
    For \(A\to B\) a morphism in \(\DAlg(\EEE)\), we therefore write \(B\otimes_A(-)\) both for pushout \(\DAlg_A(\EEE)\to\DAlg_B(\EEE)\) and for extension of scalars on modules.

    For \(M\in\Mod_A(\EEE)\), there is a canonical equivalence
    \[
        B\otimes_A\LSym_A(M)
        \mathrel{{\cong}}
        \LSym_B(B\otimes_A M)
    \]
    in \(\DAlg_B(\EEE)\).
    Indeed, both sides define functors \(\Mod_A(\EEE)\to\DAlg_B(\EEE)\) whose right adjoint is the forgetful functor \(\DAlg_B(\EEE)\to\Mod_A(\EEE)\).
\end{remark}

\begin{lemma}
\label{Lem:modules_generated_by_free}
    Let \(A\in\DAlg(\EEE)\).
    The forgetful functor \(U\colon\Mod_A(\EEE)\to\EEE\) preserves colimits, and the free-forgetful adjunction
    \[
        A\otimes(-)\colon\EEE\rightleftarrows\Mod_A(\EEE)\colon U
    \]
    is monadic.
    The {\(\infty\)-category} \(\Mod_A(\EEE)\) is generated under colimits by the free \(A\)-modules \(A\otimes X\) with \(X\in\EEE\).
    If \(A\) is connective, then \(\Mod_A(\EEE)_{\geq0}\) is generated under colimits by the free modules \(A\otimes X\) with \(X\in\EEE_{\geq0}\).
\end{lemma}

\begin{proof}
    The functor \(U\) preserves colimits by \cite[Cor.~4.2.3.5]{LurieHA}; moreover, \cite[Cor.~4.2.4.8]{LurieHA} identifies its left adjoint with \(A\otimes(-)\).
    Monadicity now follows from \cite[Thm.~4.7.3.5]{LurieHA}.
    The two-sided bar construction for \(A\otimes_A M\cong M\) expresses every \(M\in\Mod_A(\EEE)\) as the geometric realization of free \(A\)-modules with underlying objects \(A^{\otimes(m+1)}\otimes U(M)\) in simplicial degree \(m\) \cite[Thm.~4.4.2.8]{LurieHA}.
    If \(A\) and \(M\) are connective, every term is free on a connective object, which proves the final assertion.
\end{proof}

\begin{proposition}
\label{Prop:relative_connective_compatibility}
\label{prop:symonheart}
\label{prop:symonheartA}
    Let \(A\in\DAlg(\EEE)_{\geq0}\).
    Then:
    \begin{enumerate}[(i)]
        \item Relative tensor products of connective \(A\)-modules are connective.
        \item The monad \(\LSym_A\) is compatible with the \(t\)-structure.
        \item There is a canonical symmetric monoidal equivalence
        \[
            \Mod_A(\EEE)^\heartsuit
            \mathrel{{\cong}}
            \Mod_{\pi_0A}(\EEE^\heartsuit).
        \]
        Under this equivalence, the induced monad \(\LSym_A^\heartsuit\) is canonically equivalent to \(\Sym_{\Mod_{\pi_0A}(\EEE^\heartsuit)}\).
    \end{enumerate}
\end{proposition}

\begin{proof}
    The two-sided bar construction computing \(M\otimes_A N\) has connective terms whenever \(M\) and \(N\) are connective, proving (i).

    Put \(\widetilde A\coloneqq\tau_{\geq0}iA\in\DAlg(\CCC)\), so that \(L(\widetilde A)\mathrel{{\cong}} A\), and consider the monad \(T\coloneqq\widetilde A\otimes(-)\) on \(\CCC\).
    It is compatible with the \(t\)-structure because, for \(X\in\CCC_{\geq0}\),
    \[
        \pi_0T(X)
        \mathrel{{\cong}}
        \pi_0\widetilde A\otimes^\heartsuit\pi_0X
        \mathrel{{\cong}}
        \pi_0T(\pi_0X).
    \]
    Symmetric monoidality of \(L\) gives \(LT\mathrel{{\cong}}(A\otimes(-))L\), under which the natural map \(LT\to LTiL\) is induced by the equivalence \(L\mathrel{{\cong}} LiL\).
    Thus the induced monad \(LTi\) on \(\EEE\) is \(A\otimes(-)\), and its monad on the heart is \(\pi_0A\otimes^\heartsuit(-)\).
    Lemma~\ref{Lem:modules_generated_by_free} identifies \(\Mod_A(\EEE)\) with the {\(\infty\)-category} of algebras over \(A\otimes(-)\), and the same argument in \(\EEE^\heartsuit\) identifies algebras over \(\pi_0A\otimes^\heartsuit(-)\) with \(\Mod_{\pi_0A}(\EEE^\heartsuit)\).
    Consequently, Lemma~\ref{Lem:localized_compatible_monad}(iv) gives
    \begin{align*}
        \Mod_A(\EEE)^\heartsuit
        &\mathrel{{\cong}}
        \Alg_{(A\otimes(-))_{\geq0}}(\EEE_{\geq0})
        \times_{\EEE_{\geq0}}\EEE^\heartsuit \\
        &\mathrel{{\cong}}
        \Alg_{\pi_0A\otimes^\heartsuit(-)}(\EEE^\heartsuit) \\
        &\mathrel{{\cong}}
        \Mod_{\pi_0A}(\EEE^\heartsuit).
    \end{align*}
    Applying \(\pi_0\) to the two-sided bar construction gives \(\pi_0(M\otimes_A N)\mathrel{{\cong}}\pi_0M\otimes_{\pi_0A}^\heartsuit\pi_0N\) for \(M,N\in\Mod_A(\EEE)^\heartsuit\).
    Hence this equivalence is symmetric monoidal.

    Construction~\ref{Cons:localized_modules} gives a symmetric monoidal localization
    \[
        \adjunction{\Mod_{\widetilde A}(\CCC)}
        {\Mod_A(\EEE)}{L_{\widetilde A}}{i_{\widetilde A}}.
    \]
    Its left adjoint is \(t\)-exact because the  \(t\)-structures are created by the forgetful functors and \(L\) is \(t\)-exact.
    The argument for (i), applied in \(\CCC\) to \(\widetilde A\), shows that connective \(\widetilde A\)-modules are closed under relative tensor products.
    Hence this localization satisfies the hypotheses of Lemma~\ref{Lem:localized_heart_adjunction}.

    By the relative form of \cite[Rem.~4.2.24]{RaksitHH}, the monad \(\LSym_{\widetilde A}\) is compatible with the \(t\)-structure and \(\LSym_{\widetilde A}^\heartsuit\mathrel{{\cong}}\Sym_{\Mod_{\widetilde A}(\CCC)^\heartsuit}\).
    Construction~\ref{Cons:localized_modules} identifies \(L_{\widetilde A}\LSym_{\widetilde A}i_{\widetilde A}\) with \(\LSym_A\) and identifies the natural map
    \[
        L_{\widetilde A}\LSym_{\widetilde A}
        \longrightarrow
        L_{\widetilde A}\LSym_{\widetilde A}i_{\widetilde A}L_{\widetilde A}
    \]
    with \(\LSym_A\) applied to the equivalence \(L_{\widetilde A}\mathrel{{\cong}} L_{\widetilde A}i_{\widetilde A}L_{\widetilde A}\).
    Lemma~\ref{Lem:localized_compatible_monad}(i) proves (ii), while part (iii) gives
    \begin{align*}
        \LSym_A^\heartsuit
        &\mathrel{{\cong}}
        L_{\widetilde A}^\heartsuit
        \Sym_{\Mod_{\widetilde A}(\CCC)^\heartsuit}
        i_{\widetilde A}^\heartsuit \\
        &\mathrel{{\cong}}
        \Sym_{\Mod_A(\EEE)^\heartsuit}.
    \end{align*}
    The final equivalence uses that \(L_{\widetilde A}^\heartsuit\) is symmetric monoidal and preserves colimits, together with \(L_{\widetilde A}^\heartsuit i_{\widetilde A}^\heartsuit\mathrel{{\cong}}\id\).
    Transport along \(\Mod_A(\EEE)^\heartsuit\cong\Mod_{\pi_0A}(\EEE^\heartsuit)\) proves (iii).
\end{proof}

\begin{notation}
    By Proposition~\ref{Prop:relative_connective_compatibility}(ii) and Lemma~\ref{Lem:localized_compatible_monad}(ii), the restriction of \(\LSym_\EEE\) to \(\EEE_{\geq0}\) carries a canonical monad structure.
    We denote this monad by \(\LSym_{\EEE_{\geq0}}\), so that \(\DAlg(\EEE)_{\geq0}\mathrel{{\cong}}\Alg_{\LSym_{\EEE_{\geq0}}}(\EEE_{\geq0})\).
    The same construction and equivalence hold relative to every connective \(A\in\DAlg(\EEE)\).
\end{notation}

\begin{example}\label{Ex:localized_context_modules}
    Let \(R\in\CAlg(\EEE^\heartsuit)\) and put \(\widetilde R\coloneqq\pi_0iR\in\CAlg(\CCC^\heartsuit)\), so that \(L\widetilde R\mathrel{{\cong}} R\).
    Suppose that \(\widetilde R\otimes P\in\CCC^\heartsuit\) for every \(P\in\CCC^0\).
    Then the adjunction of Construction~\ref{Cons:localized_modules}
    \[
        \adjunction{\Mod_{\widetilde R}(\CCC)}
        {\Mod_R(\EEE)}{L_{\widetilde R}}{i_{\widetilde R}}
    \]
    exhibits \(\Mod_R(\EEE)\), with its usual module \(t\)-structure, as a localized context.

    Indeed, the free modules \(\widetilde R\otimes P\), for \(P\in\CCC^0\), are compact projective generators of \(\Mod_{\widetilde R}(\CCC)_{\geq0}\) by Lemma~\ref{Lem:modules_generated_by_free}.
    They lie in the heart by assumption and are closed under finite sums and relative tensor products.
    Closure under ordinary symmetric powers follows from Proposition~\ref{Prop:relative_connective_compatibility}(iii).
    Thus \(\Mod_{\widetilde R}(\CCC)\) is a derived algebraic context, with associated derived symmetric algebra monad \(\LSym_{\widetilde R}\).
    Construction~\ref{Cons:localized_modules} gives the required \(t\)-exact symmetric monoidal localization and the \(\LSym\)-condition.

    In particular, the hypothesis holds for every \(R\in\CAlg(\EEE^\heartsuit)\) if \(P\otimes(-)\) is \(t\)-exact for every \(P\in\CCC^0\).
\end{example}

\subsection{Analytic \(\EEE\)-algebras}
\begin{definition}
\label{Def:AnAlg}
    A \emph{pre-analytic \(\EEE\)-algebra} \(\AA\) consists of a derived \(\EEE\)-algebra \(A\), together with a localization
    \[
    \adjunction{\Mod_{A}(\EEE)}{\Mod_{\AA}^{\wedge}(\EEE)}{\lambda}{\iota}
\]
    of the {\(\infty\)-category} of \(A\)-modules in \(\EEE\) to a presentably symmetric monoidal {\(\infty\)-category} \(\Mod_{\AA}^{\wedge}(\EEE)\) such that
    \begin{enumerate}
        \item the localization \(\lambda\) is symmetric monoidal, and
        \item the natural map \(\lambda \LSym_{A} \to \lambda \LSym_{A} \iota \lambda\) is an equivalence.
    \end{enumerate}
    {We also say that the localization \(\lambda\dashv\iota\) endows \(A\) with a \emph{pre-analytic structure}.}
    We call \(A\) the \emph{underlying derived \(\EEE\)-algebra} of \(\AA\) and always write it with the same letter but different script.
    When emphasis is needed, we write this adjunction as \(\lambda_{\AA} \dashv \iota_{\AA}\).
    An \(A\)-module \(M\) is called \emph{\(\AA\)-complete}, or simply \emph{complete}, if \(M\in\Mod_{\AA}^{\wedge}(\EEE)\).

    A \emph{morphism of pre-analytic \(\EEE\)-algebras} from \(\AA\) to \(\AA'\) is a morphism of derived \(\EEE\)-algebras \(A \to A'\) such that the induced forgetful functor \(\Mod_{ A'}(\EEE) \to \Mod_{ A}(\EEE)\) sends \(\Mod_{\AA'}^{\wedge}(\EEE)\) into \(\Mod_{\AA}^{\wedge}(\EEE)\).\footnote{Being a morphism of pre-analytic \(\EEE\)-algebras is a property of the underlying morphism of derived \(\EEE\)-algebras rather than additional structure.}
    Write \(\AnAlg^\pr(\EEE)\) for the {\(\infty\)-category} of pre-analytic \(\EEE\)-algebras.
\end{definition}

\begin{remark}
\label{Rem:preanalytic_orthogonality}
    The condition in Definition~\ref{Def:AnAlg} is the analogue, for the localization \(\lambda \dashv \iota\), of the condition in Definition~\ref{Def:LocCont}.
    Thus Remarks~\ref{Rem:monoidal_mapping} and~\ref{Rem:localized_t_compatible}, Construction~\ref{Cons:induced_monad}, and Lemma~\ref{Lem:localized_LSym_sifted} apply in this setting.
    In particular, \(\Mod_{\AA}^{\wedge}(\EEE)\) is stable, and for a pre-analytic \(\EEE\)-algebra \(\AA\) we have a monad \[\LSym_{\AA} \coloneqq \lambda \LSym_{A} \iota\] on \(\Mod_{\AA}^{\wedge}(\EEE)\).
    We write \(\DAlg_{\AA}^{\wedge}(\EEE) \coloneqq \Alg_{\LSym_\AA}(\Mod_{\AA}^{\wedge}(\EEE))\) for the associated presentable {\(\infty\)-category} of algebras, and we obtain an induced localization
    \[
    \adjunction{\DAlg_{A}(\EEE)}{\DAlg_{\AA}^{\wedge}(\EEE)}{\lambda}{\iota}.
\]

    {We call the fiber \(\KKK_\AA\subseteq\Mod_A(\EEE)\) of \(\lambda\colon\Mod_A(\EEE)\to\Mod_\AA^\wedge(\EEE)\) the \emph{pre-analytic fiber} of \(\AA\).}
    By Remark~\ref{Rem:Verdier_orthogonality}, the complete modules are the right orthogonal to \(\KKK_\AA\).
    Moreover, by Remark~\ref{Rem:monoidal_mapping}, if \(M\in\Mod_\AA^\wedge(\EEE)\) and \(N\in\Mod_A(\EEE)\), then \(\Map_A(N,M)\) is again \(\AA\)-complete.
    Thus, for every \(K\in\KKK_\AA\), we have \[ \Mod_A(\EEE)(K\otimes_A N,M)\mathrel{{\cong}} \Mod_A(\EEE)(K,\Map_A(N,M))\mathrel{{\cong}} 0. \]
\end{remark}

\subsection{Basic properties}
Here we collect some basic tools for constructing pre-analytic \(\EEE\)-algebras.

\begin{lemma}
\label{Lem:localization_monad}
    Let a localization
\[
    \adjunction{\DDD}{\DDD'}{\lambda}{\iota}
\]
of presentable, stable {\(\infty\)-categories} be given.
Let \(T\) be a monad on \(\DDD\).
Then the following two conditions are equivalent.
    \begin{enumerate}
        \item The natural map \(\lambda T \to \lambda T \iota \lambda\) is an equivalence.
        \item For any \(M' \to M\) in \(\DDD\) such that \(\lambda M' \to \lambda M\) is invertible, it holds that \(\lambda T M' \to \lambda T M\) is invertible.\footnote{Although \(\lambda \colon \DDD \to \DDD'\) is a Verdier projection, the functor \(\lambda T\) will in general not be exact.}
    \end{enumerate}
\end{lemma}

\begin{proof}
    The implication from (i) to (ii) is clear.
    The converse follows from the fact that \(\lambda \colon \DDD \to \DDD'\) is the localization of \(\DDD\) at the class \(W\) of morphisms \(M' \to M\) such that \(\lambda M' \to \lambda M\) is invertible.
\end{proof}

\begin{definition}
    For a presentably symmetric monoidal, stable {\(\infty\)-category} \(\DDD\), write \(\Ideal^\otimes(\DDD)\) for the category (in fact, poset (possibly large)) of \emph{localizing \(\otimes\)-ideals} \(\FFF\) of \(\DDD\), i.e. full presentable stable subcategories closed under colimits in \(\DDD\) and under tensoring with arbitrary objects of \(\DDD\).
\end{definition}

Passing to fibers and cofibers gives a one-to-one correspondence between \(\Ideal^\otimes(\DDD)\) and symmetric monoidal localizations \(q\colon\DDD\to\DDD'\) with \(\DDD'\) presentable (and automatically stable by Remark~\ref{Rem:localized_t_compatible}), up to equivalence under \(\DDD\).
It sends \(\FFF\) to the Verdier quotient \(\DDD\to\DDD/\FFF\) and sends \(q\) to \(\ker(q)\) \cite[Lem.~A.2.5]{CalmesHermitian}.

For \(A \in \DAlg(\EEE)\) write \(\AnAlg^\pr(A)\) for the category of pre-analytic \(\EEE\)-algebra structures on the fixed derived algebra \(A\), i.e. the fiber of \(\AnAlg^\pr(\EEE)\to\DAlg(\EEE)\) over \(A\).
Note that we have a fully faithful functor \[  \AnAlg^\pr(A) \to \Ideal^{\otimes}(\Mod_{A}(\EEE)) \] which sends \(\AA\) to the fiber \(\KKK\) of the localization \(\lambda \colon \Mod_{A}(\EEE) \to \Mod_{\AA}^{\wedge}(\EEE)\) \cite[Thm.~I.3.6]{NikolausTopological}.

\begin{lemma}[{cf.\ \cite[Constr.~25.2.5.4]{LurieSpectral} and \cite[proof of Lem.~12.28]{scholze2026lecturesanalyticgeometry}}]
\label{Lem:LSym_filtration}
    Let \(A \in \DAlg(\EEE)\) and let \(M' \to M \to M''\) be a fiber sequence in \(\Mod_{A}(\EEE)\).
    Then for each \(n \geq 0\) there is a filtration in \(\Mod_A(\EEE)\) \[ \LSym^n_A(M') \mathrel{{\cong}} F^0 \to F^1 \to \dots \to F^n \mathrel{{\cong}} \LSym^n_A(M) \] such that the associated graded is computed via cofiber sequences \[ F^{d-1} \to F^d \to \LSym^d_A(M'') \otimes_A \LSym^{n-d}_A(M') \] for all \(1 \leq d \leq n\).
\end{lemma}

\begin{proof}
    We first suppose that \(\CCC=\EEE\).
    We use increasing filtrations, regarded as objects of \(\Fun((\N,\leq),\CCC)\), endowed with Day convolution and the pointwise \(t\)-structure.
    This is a derived algebraic context by \cite[Cor.~2.2.1]{gardnerNoteIdealsDerived2025}.

    We first record the functoriality of the homogeneous relative derived symmetric powers.
    If \(\varphi\colon\DDD\to\DDD'\) is a morphism of derived algebraic contexts, \(B\in\DAlg(\DDD)\), and \(N\in\Mod_B(\DDD)\), then
    \begin{equation}
    \label{Eq:relative_LSym_homogeneous_naturality}
        \varphi\LSym_B^m(N)\mathrel{{\cong}}\LSym_{\varphi(B)}^m(\varphi N).
    \end{equation}
    Indeed, the polynomial grading on the relative free algebra is characterized by
    \[
        \Bigl(\LSym_{B(0)}^{\Gr^{\geq0}(\DDD)}(N(1))\Bigr)^m
        \mathrel{{\cong}} \LSym_B^m(N).
    \]
    Applying the naturality of \cite[Rem.~4.2.25]{RaksitHH} to the induced morphism \(\Gr^{\geq0}(\varphi)\) gives an equivalence of graded relative derived algebras
    \[
        \Gr^{\geq0}(\varphi)
        \Bigl(\LSym_{B(0)}(N(1))\Bigr)
        \mathrel{{\cong}}
        \LSym_{\varphi(B)(0)}(\varphi(N)(1)).
    \]
    Here the relative statement over \(B\) follows by passing to the corresponding undercategories and free-forgetful adjunctions.
    Taking the degree-\(m\) piece proves~\eqref{Eq:relative_LSym_homogeneous_naturality}; compare \cite[Rem.~4.3.5]{RaksitHH}.

    For increasing filtrations, the same argument as in \cite[Rem.~4.3.6]{RaksitHH} gives morphisms of derived algebraic contexts
    \[
        \ev^0,\colim\colon\Fun((\N,\leq),\CCC)\to\CCC,
        \qquad
        \gr\colon\Fun((\N,\leq),\CCC)
        \to\Gr^{\geq0}(\CCC),
    \]
    where \(\gr^0(X)=X^0\) and \(\gr^d(X)=\cofib(X^{d-1}\to X^d)\) for \(d>0\).

    For the constant filtration \(\ins^0(A)\) on \(A\), there is a canonical equivalence
    \[
        \Mod_{\ins^0(A)}\bigl(\Fun((\N,\leq),\CCC)\bigr)
        \mathrel{{\cong}}
        \Fun((\N,\leq),\Mod_A(\CCC)).
    \]
    Let \(\widetilde M\) be the filtered \(\ins^0(A)\)-module
    \[
        M'\longrightarrow M\xrightarrow{\mathrm{id}}M
        \xrightarrow{\mathrm{id}}\cdots,
    \]
    and put \(F^d\coloneqq\ev^d\bigl(\LSym_{\ins^0(A)}^n(\widetilde M)\bigr)\).
    Applying~\eqref{Eq:relative_LSym_homogeneous_naturality} to \(\ev^0\) and \(\colim\) gives
    \[
        F^0\mathrel{{\cong}}\LSym_A^n(M'),
        \qquad
        \colim_d F^d\mathrel{{\cong}}\LSym_A^n(M).
    \]

    The associated graded objects of \(\ins^0(A)\) and \(\widetilde M\) are
    \[
        \gr(\ins^0(A))\mathrel{{\cong}} A(0),
        \qquad
        \gr(\widetilde M)\mathrel{{\cong}} M'(0)\oplus M''(1).
    \]
    Applying~\eqref{Eq:relative_LSym_homogeneous_naturality} to \(\gr\) therefore gives
    \[
        \gr\bigl(\LSym_{\ins^0(A)}^n(\widetilde M)\bigr)
        \mathrel{{\cong}}
        \LSym_{A(0)}^n\bigl(M'(0)\oplus M''(1)\bigr).
    \]
    The relative free algebra functor carries direct sums of modules to coproducts of derived \(A\)-algebras, hence to relative tensor products.
    Together with \cite[Rem.~4.3.5]{RaksitHH}, this identifies its degree-\(d\) piece as
    \[
        \gr^d\bigl(\LSym_{\ins^0(A)}^n(\widetilde M)\bigr)
        \mathrel{{\cong}}
        \LSym_A^d(M'')\otimes_A\LSym_A^{n-d}(M')
    \]
    for \(0\leq d\leq n\), and it vanishes for \(d>n\).
    Thus, for \(1\leq d\leq n\), there are cofiber sequences
    \[
        F^{d-1}\to F^d\to
        \LSym_A^d(M'')\otimes_A\LSym_A^{n-d}(M').
    \]
    Since the transition maps are equivalences after the \(n\)-th stage, we have \(F^n\mathrel{{\cong}}\colim_dF^d\mathrel{{\cong}}\LSym_A^n(M)\), proving the claim when \(\CCC=\EEE\).

    In general, apply the preceding construction in \(\CCC\) to the fiber sequence obtained by applying the exact right adjoint \(i_A\).
    By the definition of the relative derived symmetric powers in Construction~\ref{Cons:localized_modules}, for every \(m\geq0\) we have \(\LSym_A^m(M)\mathrel{{\cong}} L_A\LSym_{iA}^m(i_AM)\).
    Since \(L_A\) is exact and \(L_A(X\otimes_{iA}Y)\mathrel{{\cong}} L_AX\otimes_A L_AY\), applying \(L_A\) to the resulting filtration gives the asserted filtration in \(\Mod_A(\EEE)\).
\end{proof}

\begin{example}
\label{Ex:LSym_filtration_stability}
    Let \(A \in \DAlg(\EEE)\) and let \(\FFF \in \Ideal^\otimes(\Mod_A(\EEE))\).
    Put \[ \HHH_\FFF \coloneqq \{M \in \Mod_A(\EEE) \mid \LSym_A^n(M) \in \FFF \text{ for all } n>0\}. \]
    Lemma~\ref{Lem:LSym_filtration} implies that \(\HHH_\FFF\) is closed under shifts and extensions.
    Indeed, if \(M \in \HHH_\FFF\), then applying Lemma~\ref{Lem:LSym_filtration} to the fiber sequence \(M[-1]\to 0\to M\) gives a filtration from \(\LSym_A^n(M[-1])\) to \(0\) whose graded pieces all have a positive symmetric power of \(M\) as a tensor factor.
    Hence \(M[-1]\in \HHH_\FFF\).
    Applying Lemma~\ref{Lem:LSym_filtration} to \(M\to 0\to M[1]\), the same argument shows that all graded pieces except possibly the last lie in \(\FFF\); since the initial and final terms are in \(\FFF\), the last graded piece \(\LSym_A^n(M[1])\) lies in \(\FFF\) as well.
    Thus \(M[1]\in \HHH_\FFF\).
    Similarly, if \(M'\to M\to M''\) is a fiber sequence with \(M',M''\in\HHH_\FFF\), then the filtration of \(\LSym_A^n(M)\) has initial term \(\LSym_A^n(M')\) and graded pieces \(\LSym_A^d(M'')\otimes_A \LSym_A^{n-d}(M')\), \(1\leq d\leq n\), all of which lie in \(\FFF\); hence \(M\in\HHH_\FFF\).
    Thus \(\HHH_\FFF\) is stable.
    In particular, it is closed under finite direct sums, by applying this to the split fiber sequence \(M\to M\oplus N\to N\).

    Moreover, the functors \(\LSym_A^n\) preserve sifted colimits and \(\FFF\) is closed under colimits, so \(\HHH_\FFF\) is closed under sifted colimits.
    Since arbitrary direct sums are filtered colimits of finite direct sums, \(\HHH_\FFF\) is closed under arbitrary direct sums.
    It follows from \cite[Prop.~1.4.4.1]{LurieHA} that \(\HHH_\FFF\) is closed under all colimits.
\end{example}

\begin{proposition}
\label{Prop:LSym_condition_trick}
    Let \(A \in \DAlg(\EEE)\) and \(\FFF \in \Ideal^\otimes(\Mod_A(\EEE))\).
    Then \(\Mod_A(\EEE)/\FFF \in \AnAlg^\pr(A)\) if and only if \(\LSym_A^n(X) \in \FFF\) for all \(X \in \FFF\) and \(n > 0\).
\end{proposition}

\begin{proof}
    Write \(\lambda \colon \Mod_A(\EEE) \to \DDD \coloneqq \Mod_A(\EEE)/\FFF\) for the Verdier quotient, with fully faithful right adjoint \(\iota\).

    First suppose that \(\LSym_A^n(X) \in \FFF\) for all \(X \in \FFF\) and \(n  > 0\).
    Let \(f \colon M' \to M\) in \(\Mod_A(\EEE)\) be such that \(\lambda f\) is invertible.
    Write \(M''\) for the cofiber of \(f\).
    To show that this localization defines an object of \(\AnAlg^\pr(A)\), by Lemma~\ref{Lem:localization_monad} it suffices to show that also \(\lambda \LSym_AM' \to \lambda \LSym_AM\) is invertible.
    We claim that in fact \(\lambda \LSym_A^mM' \to \lambda \LSym_A^mM\) is invertible for all \(m \geq 0\).
    To this end, consider the filtration \[ \LSym^m_A(M') \mathrel{{\cong}} F^0 \to F^1 \to \dots \to F^m \mathrel{{\cong}} \LSym^m_A(M) \] from Lemma~\ref{Lem:LSym_filtration}, so that we have cofiber sequences \[ F^{d-1} \to F^d \to \LSym_A^d(M'') \otimes_A \LSym_A^{m-d}(M') \] for all \(1 \leq d \leq m\).
    By assumption it holds \(\lambda \LSym_A^n(M'') \mathrel{{\cong}} 0\) for all \(n > 0\), and thus \(\lambda F^{d-1} \to \lambda F^d\) is invertible for all \(1 \leq d \leq m\), whence the claim.
    Taking the direct sum over \(m\) proves that \(\lambda \LSym_A M' \to \lambda \LSym_A M\) is invertible.

    Conversely, suppose that this localization defines an object of \(\AnAlg^\pr(A)\) and let \(X \in \FFF\) be given.
    Then \(\lambda X \mathrel{{\cong}} 0\), hence \(\iota\lambda X \mathrel{{\cong}} 0\), and the pre-analytic condition gives \[ \lambda \LSym_A(X) \mathrel{{\cong}} \lambda \LSym_A\iota\lambda(X) \mathrel{{\cong}} \lambda \LSym_A(0). \]
    Under the decomposition \(\LSym_A(X) \mathrel{{\cong}} \bigoplus_{n \geq 0}\LSym_A^n(X)\), the map inducing this equivalence is the identity on the degree-zero summand and zero on the positive-degree summands.
    Hence \(\lambda\LSym_A^n(X) \mathrel{{\cong}} 0\) for all \(n > 0\), so \(\LSym_A^n(X) \in \FFF\) for all \(n > 0\).
\end{proof}

Fix a pre-analytic \(\EEE\)-algebra \(\AA\).

\begin{definition}
    For \(B \in \CAlg(\Mod_{A}(\EEE))\) put \[ \MMM_B \coloneqq  \Mod_B(\EEE)\times_{\Mod_{A}(\EEE)} \Mod_{\AA}^{\wedge}(\EEE), \] and write
\[
    \adjunction{\Mod_B(\EEE)}{\MMM_B}{\lambda_B}{\iota_B}
\]
for the induced adjunction.
\end{definition}

To be clear, \(\MMM_B\) is obtained as the pullback diagram
\begin{center}
    \begin{tikzcd}
        \Mod_B(\EEE) \arrow[d] & \MMM_B \arrow[l, "\iota_B"] \arrow[d] \\
        \Mod_A(\EEE) & \Mod_{\AA}^{\wedge}(\EEE) \arrow[l]
    \end{tikzcd}
\end{center}
in \(\PrR\), and \(\lambda_B\) is obtained by passing to the left adjoint.

\begin{lemma}
\label{Lem:E_B_symmetric_monoidal}
    Let \(B \in \CAlg(\Mod_{A}(\EEE))\) be given.
    Then there is a canonical symmetric monoidal structure on \(\MMM_B\) which makes \(\lambda_B\) symmetric monoidal.
\end{lemma}

\begin{proof}
    Write \(\KKK\) for the fiber of \(\lambda \colon \Mod_{ A}(\EEE) \to \Mod_{\AA}^{\wedge}(\EEE)\), with right adjoint \(\iota\), and \(\KKK_B\) for the fiber of \(\lambda_B\).
    Put \(\KKK'_B \coloneqq \KKK \times_{\Mod_{A}(\EEE)} \Mod_B(\EEE)\) computed in \(\Cat\) with respect to the obvious functors.

    We claim that \(\KKK_B \mathrel{{\cong}} \KKK'_B\).
    To see this, write \(j \colon \Mod_B(\EEE) \to \Mod_{A}(\EEE)\) for the forgetful functor.
    Since \(\iota \lambda\) is lax symmetric monoidal, it holds that \(\iota \lambda j(B)\) canonically carries an \(\Einf\)-algebra structure and the unit map \(j(B) \to \iota \lambda j(B)\) is a morphism of \(\Einf\)-algebras.
    Moreover, for any \(M \in \Mod_B(\EEE)\) there is a canonical \(\iota \lambda j(B)\)-module structure on \(\iota \lambda j(M)\).
    Restricting scalars along \(j(B) \to \iota \lambda j(B)\) gives a canonical module structure over the \(A\)-algebra \(j(B)\) on \(\iota\lambda j(M)\).
    Equivalently, this is a \(B\)-module structure, and by construction \(\iota_B\lambda_B(M)\) is this \(B\)-module.
    Thus \(M \in \KKK'_B\) if and only if \(\lambda j(M) \mathrel{{\cong}} 0\) if and only if \(\lambda_B (M) \mathrel{{\cong}} 0\) if and only if \(M \in \KKK_B\).
    The claim follows.

    Next we claim that \(\KKK_B\) is a \(\otimes\)-ideal.
    For \(M,N \in \Mod_B(\EEE)\), the two-sided bar construction in \(\Mod_A(\EEE)\) gives
    \begin{equation}
    \label{Eq:rel_tensor}
       M \otimes_B N \mathrel{{\cong}} \colim_{[n] \in \Delta^\op}  M \otimes_A B^{\otimes_A n} \otimes_A N,
    \end{equation}
     where we have suppressed the forgetful functor \(j\).
     Hence if \(M \in \KKK_B\) then \(j M \in \KKK\).
     Since \(\KKK\) is a \(\otimes\)-ideal, each term \(jM \otimes_A B^{\otimes_A n} \otimes_A jN\) lies in \(\KKK\); since \(\KKK\) is closed under colimits, it follows from (\ref{Eq:rel_tensor}) that \(j(M \otimes_B N) \in \KKK\).
     Thus \(M \otimes_B N \in \KKK_B\) since \(\KKK_B=\KKK'_B\).
     By Remark~\ref{Rem:monoidal_mapping}, the quotient \(\MMM_B\) therefore carries a canonical symmetric monoidal structure for which \(\lambda_B\) is symmetric monoidal.
\end{proof}

\begin{corollary}
\label{Cor:induced_analytic}
    Let \(B \in \DAlg_A(\EEE)\) be given.
    Then the localization \[ \lambda_B \colon \Mod_B(\EEE) \to \MMM_B \] endows \(B\) with a pre-analytic \(\EEE\)-algebra structure, written \(\AA_B\).
    In fact, this is the initial pre-analytic \(\EEE\)-algebra over \(\AA\) of the form \(\AA \to \BB\) where the underlying map in \(\DAlg(\EEE)\) is the given structure map \(A \to B\).
\end{corollary}

\begin{proof}
    Initiality of the proposed pre-analytic \(\EEE\)-algebra structure is clear.
    To see that \(\MMM_B \in \AnAlg^\pr(B)\), write again \(\KKK_B\) for the fiber of \(\lambda_B\), and take \(X \in \KKK_B\).
    By Proposition~\ref{Prop:LSym_condition_trick} it suffices to show that also \(\LSym_B^m(X) \in \KKK_B\) for all \(m > 0\).

    Take a resolution of \(X\) of the form \([n] \mapsto B^{\otimes_A (n+1)} \otimes_A X\).
    Then, for \(m > 0\), it holds
    \begin{align*}
        \lambda \LSym_B^m(X) &\mathrel{{\cong}} \colim_{[n] \in \Delta^\op} \lambda \LSym_B^m(B^{\otimes_A (n+1)} \otimes_A X) \\
        &\mathrel{{\cong}} \colim_{[n] \in \Delta^\op} \lambda (B \otimes_A \LSym_A^m(B^{\otimes_A n} \otimes_A X)) \mathrel{{\cong}} 0,
    \end{align*}
    where we have implicitly forgotten to \(\Mod_A(\EEE)\) and used that \(B^{\otimes_A n} \otimes_A X\) lies in \(\KKK\), together with Proposition~\ref{Prop:LSym_condition_trick} applied to the {pre-analytic} fiber \(\KKK\) of \(\AA\), the equality \(\KKK_B \mathrel{{\cong}} \KKK \times_{\Mod_A(\EEE)} \Mod_B(\EEE)\) from Lemma~\ref{Lem:E_B_symmetric_monoidal}, and the fact that \(\LSym_B^m\) commutes with geometric realizations.
    The claim follows.
\end{proof}

\begin{remark}
\label{Rem:analytic_module_base_change}
Let \(\varphi \colon \AA \to \BB\) be a morphism of pre-analytic \(\EEE\)-algebras.
The restriction of scalars functor \(\psi \colon \Mod_B(\EEE) \to \Mod_A(\EEE)\) restricts to a functor \(\psi \colon \Mod_{\BB}^\wedge(\EEE) \to \Mod_{\AA}^\wedge(\EEE)\) by definition.
The left adjoint \((-) \otimes_A B \colon \Mod_A(\EEE) \to \Mod_B(\EEE)\) to \(\psi\colon \Mod_B(\EEE) \to \Mod_A(\EEE)\) induces a left adjoint \((-) \otimes_{\AA}^\lambda \BB \colon \Mod_{\AA}^\wedge(\EEE) \to \Mod_{\BB}^\wedge(\EEE)\) to \(\psi \colon \Mod_{\BB}^\wedge(\EEE) \to \Mod_{\AA}^\wedge(\EEE)\).
Specifically, \(M \otimes_{\AA}^\lambda \BB \mathrel{{\cong}} \lambda_\BB(M \otimes_A B)\) where \(\lambda_\BB\) is the localization \(\Mod_B(\EEE) \to \Mod_{\BB}^{\wedge}(\EEE)\).
And the canonical lax symmetric monoidal structure on \((-) \otimes_{\AA}^\lambda \BB\) is in fact symmetric monoidal \cite[Thm.~I.3.6]{NikolausTopological}, \cite[Prop.~4.1.7.4]{LurieHA}.
\end{remark}

\begin{lemma}
\label{Lem:morphism_kernel_criterion}
    Let \(\AA\) and \(\BB\) be pre-analytic \(\EEE\)-algebras with underlying derived \(\EEE\)-algebras \(A\) and \(B\), and let \(f \colon A \to B\) be a morphism in \(\DAlg(\EEE)\).
    Write \(\KKK_\AA \subseteq \Mod_A(\EEE)\) and \(\KKK_\BB \subseteq \Mod_B(\EEE)\) for the {pre-analytic fibers of \(\AA\) and \(\BB\), respectively}.
    Then \(f\) underlies a morphism \(\AA \to \BB\) if and only if \(B \otimes_A K \in \KKK_\BB\) for every \(K \in \KKK_\AA\).
\end{lemma}

\begin{proof}
    Let \(\psi \colon \Mod_B(\EEE) \to \Mod_A(\EEE)\) be restriction of scalars.
    By definition, \(f\) underlies a morphism \(\AA \to \BB\) if and only if \(\psi\) sends \(\Mod_\BB^\wedge(\EEE)\) into \(\Mod_\AA^\wedge(\EEE)\).
    By Remark~\ref{Rem:Verdier_orthogonality}, this is equivalent to requiring, for all \(K \in \KKK_\AA\) and all \(Y \in \Mod_\BB^\wedge(\EEE)\), that \(\Mod_A(\EEE)(K,\psi Y) \mathrel{{\cong}} 0\).
    By the extension-restriction adjunction, this is equivalent to \(\Mod_B(\EEE)(B \otimes_A K,Y) \mathrel{{\cong}} 0\) for all \(Y \in \Mod_\BB^\wedge(\EEE)\).
    By the left-orthogonality statement in Remark~\ref{Rem:Verdier_orthogonality}, this holds if and only if \(B \otimes_A K \in \KKK_\BB\).
\end{proof}

\subsection{Limits and colimits}
\begin{proposition}
\label{Prop:AnAlgpr_finite_limits}
    The {\(\infty\)-category} \(\AnAlg^\pr(\EEE)\) is complete.
    More precisely, if \(i \mapsto \AA_i\) is a diagram in \(\AnAlg^\pr(\EEE)\) with underlying diagram \(i \mapsto A_i\) in \(\DAlg(\EEE)\), then its limit has underlying derived \(\EEE\)-algebra \(A \mathrel{{\cong}} \lim_i A_i\).
    Writing \(p_i \colon A \to A_i\) for the projections and \(\KKK_i \subseteq \Mod_{A_i}(\EEE)\) for the {pre-analytic fibers of} \(\AA_i\), the {pre-analytic fiber of} the limit is the full subcategory \[ \KKK \coloneqq \{M \in \Mod_A(\EEE) \mid A_i \otimes_A M \in \KKK_i \text{ for all } i\}. \]
\end{proposition}

\begin{proof}
    Write \(\varphi_i\colon\Mod_A(\EEE)\to\Mod_{A_i}(\EEE)\) for base change and \(q_i\colon\Mod_{A_i}(\EEE)\to\Mod_{A_i}(\EEE)/\KKK_i\) for the quotient.
    The colimit-preserving functor
    \[
        \Phi\coloneqq\prod_i(q_i\varphi_i)\colon
        \Mod_A(\EEE)\longrightarrow
        \prod_i\bigl(\Mod_{A_i}(\EEE)/\KKK_i\bigr)
    \]
    has fiber \(\KKK\).
    Hence \(\KKK\) is presentable and closed under colimits by \cite[Prop.~5.5.3.12]{LurieHTT}, and it is stable because \(\Phi\) is exact.
    It is also a tensor ideal: if \(M \in \KKK\) and \(N \in \Mod_A(\EEE)\), then for every \(i\) we have \[ A_i \otimes_A (M \otimes_A N) \mathrel{{\cong}} (A_i \otimes_A M) \otimes_{A_i} (A_i \otimes_A N) \in \KKK_i. \]

    By Proposition~\ref{Prop:LSym_condition_trick}, to see that the quotient \(\Mod_A(\EEE)/\KKK\) defines a pre-analytic \(\EEE\)-algebra it remains to show that \(\LSym_A^n(M) \in \KKK\) for all \(M \in \KKK\) and all \(n > 0\).
    For every \(i\) we have \[ A_i \otimes_A \LSym_A^n(M) \mathrel{{\cong}} \LSym_{A_i}^n(A_i \otimes_A M), \] and the right hand side lies in \(\KKK_i\) because \(A_i \otimes_A M \in \KKK_i\) and \(\AA_i\) is pre-analytic.
    Thus \(\LSym_A^n(M) \in \KKK\), as required.
    Let \(\AA\) denote the resulting pre-analytic \(\EEE\)-algebra structure on \(A\).

    We verify the universal property.
    Let \(\mathcal{X} \in \AnAlg^\pr(\EEE)\) have underlying derived \(\EEE\)-algebra \(X\) and fiber \(\KKK_{\mathcal{X}}\).
    Since \(A \mathrel{{\cong}} \lim_i A_i\) in \(\DAlg(\EEE)\), a morphism \(X \to A\) is the same as a compatible collection of morphisms \(X \to A_i\).
    By Lemma~\ref{Lem:morphism_kernel_criterion}, such a morphism underlies a morphism \(\mathcal{X} \to \AA\) if and only if \(A \otimes_X K \in \KKK\) for every \(K \in \KKK_{\mathcal{X}}\).
    By the definition of \(\KKK\), this is equivalent to requiring \[ A_i \otimes_X K \mathrel{{\cong}} A_i \otimes_A (A \otimes_X K) \in \KKK_i \] for all \(i\) and all \(K \in \KKK_{\mathcal{X}}\), which, again by Lemma~\ref{Lem:morphism_kernel_criterion}, is equivalent to requiring that each composite \(\mathcal{X} \to \AA_i\) is a morphism of pre-analytic \(\EEE\)-algebras.
    This identifies \(\AA\) with the desired limit.
\end{proof}

\begin{example}
    Let \(\AA_1,\AA_2 \in \AnAlg^\pr(\EEE)\) have underlying derived \(\EEE\)-algebras \(A_1,A_2\).
    Then their product in \(\AnAlg^\pr(\EEE)\) has underlying derived \(\EEE\)-algebra \(A_1 \times A_2\).
    Under the  equivalence \( \Mod_{A_1 \times A_2}(\EEE) \mathrel{{\cong}} \Mod_{A_1}(\EEE) \times \Mod_{A_2}(\EEE)\), its complete module {\(\infty\)-category} identifies with \(\Mod_{\AA_1}^\wedge(\EEE) \times \Mod_{\AA_2}^\wedge(\EEE)\).
\end{example}

\begin{lemma}
\label{Lem:localizing_tensor_ideal_generated}
    Let \(\DDD\) be a presentably symmetric monoidal, stable {\(\infty\)-category} and let \(\{M_\alpha\}_{\alpha \in I}\) be a small family of objects of \(\DDD\).
    There is a smallest localizing tensor ideal containing the objects \(M_\alpha\).
    We denote it by \(\langle M_\alpha \mid \alpha \in I \rangle^\otimes \in \Ideal^\otimes(\DDD)\).
    It is characterized by the following property: if \(\LLL\subseteq\DDD\) is a full stable subcategory closed under colimits, then \(\langle M_\alpha \mid \alpha \in I \rangle^\otimes\subseteq \LLL\) if and only if \(M_\alpha\otimes X\in\LLL\) for all \(\alpha\in I\) and all \(X\in\DDD\).
\end{lemma}

\begin{proof}
    Choose a small family \({\mathsf{G}}\) of objects which generates \(\DDD\) under colimits, and enlarge it to contain \(\mathbb{I}_{\DDD}\).
    Consider the small family
    \[
        {\mathsf{S}}\coloneqq
        \{(M_\alpha\otimes G)[n] \mid \alpha\in I,\ G\in{\mathsf{G}},\ n\in\mathbb{Z}\}.
    \]
    Let \(\FFF\subseteq\DDD\) be the full subcategory generated by \({\mathsf{S}}\) under extensions and colimits.
    By \cite[Prop.~1.4.4.11(2)]{LurieHA}, the {\(\infty\)-category} \(\FFF\) is presentable.
    The family \({\mathsf{S}}\) is invariant under \([1]\) and \([-1]\).
    Since shifts preserve extensions and colimits, \(\FFF[1]\) and \(\FFF[-1]\) are generated by \({\mathsf{S}}[1]={\mathsf{S}}\) and \({\mathsf{S}}[-1]={\mathsf{S}}\), respectively.
    Consequently, \(\FFF[1]=\FFF=\FFF[-1]\), so \(\FFF\) is stable.
    Since \(\mathbb{I}_{\DDD}\in{\mathsf{G}}\), we also have \(M_\alpha\in\FFF\) for every \(\alpha\in I\).

    For each \(\alpha\in I\), let
    \[
        \DDD_\alpha\coloneqq\{X\in\DDD \mid M_\alpha\otimes X\in\FFF\}.
    \]
    Since \(M_\alpha\otimes(-)\) is exact and preserves colimits, the subcategory \(\DDD_\alpha\) is stable and closed under colimits.
    It contains \({\mathsf{G}}\), and hence equals \(\DDD\).
    We have therefore shown that \(M_\alpha\otimes X\in\FFF\) for every \(\alpha\in I\) and every \(X\in\DDD\).

    We now verify that \(\FFF\) is a tensor ideal.
    For \(Y\in\DDD\), let
    \[
        \FFF_Y\coloneqq\{Z\in\DDD \mid Z\otimes Y\in\FFF\}.
    \]
    Since \((-)\otimes Y\) is exact and preserves colimits, the subcategory \(\FFF_Y\) is stable and closed under colimits.
    Moreover, it contains \({\mathsf{S}}\): for every \(\alpha\in I\), \(G\in{\mathsf{G}}\), and \(n\in\mathbb{Z}\), the equality \(\DDD_\alpha=\DDD\) gives
    \[
        (M_\alpha\otimes G)[n]\otimes Y
        \mathrel{{\cong}} (M_\alpha\otimes(G\otimes Y))[n]
        \in\FFF.
    \]
    Since \(\FFF\) is generated by \({\mathsf{S}}\) under extensions and colimits, it follows that \(\FFF\subseteq\FFF_Y\).
    Thus \(\FFF\) is closed under tensoring with arbitrary objects of \(\DDD\).

    If \({\mathscr{J}}\) is any localizing tensor ideal containing every \(M_\alpha\), then it contains \({\mathsf{S}}\) and hence \(\FFF\).
    Thus \(\FFF\) is the smallest such ideal.
    Finally, let \(\LLL\subseteq\DDD\) be a full stable subcategory closed under colimits.
    Note that \(\LLL\) is closed under extensions.
    If \(M_\alpha\otimes X\in\LLL\) for every \(\alpha\) and \(X\), then \({\mathsf{S}}\subseteq\LLL\), and therefore \(\FFF\subseteq\LLL\).
    This proves the stated characterization.
\end{proof}

\begin{proposition}
\label{Prop:AnAlgpr_colimits}
    The {\(\infty\)-category} \(\AnAlg^\pr(\EEE)\) is cocomplete.
    More precisely, let \(i \mapsto \AA_i\) be a diagram in \(\AnAlg^\pr(\EEE)\) with underlying diagram \(i \mapsto A_i\) in \(\DAlg(\EEE)\), and put \(A \mathrel{{\cong}} \colim_i A_i\).
    Writing \(f_i \colon A_i \to A\) for the structure maps and \(\KKK_i \subseteq \Mod_{A_i}(\EEE)\) for the {pre-analytic fibers of} \(\AA_i\), choose for every \(i\) a small family \({\mathsf{G}}_i \subseteq \KKK_i\) which generates \(\KKK_i\) under colimits.
    The colimit is the pre-analytic \(\EEE\)-algebra structure on \(A\) whose fiber is the localizing tensor ideal \[ \KKK \coloneqq \bigl\langle A \otimes_{A_i} G_i \mid i,\ G_i \in {\mathsf{G}}_i \bigr\rangle^\otimes \subseteq \Mod_A(\EEE). \]
    Equivalently, \(\KKK\) is the smallest localizing tensor ideal containing \(A\otimes_{A_i}K\) for every \(i\) and every \(K\in\KKK_i\); in particular, it is independent of the choices of the families \({\mathsf{G}}_i\).
    An \(A\)-module \(M\) is complete for this colimit if and only if \(M|_{A_i}\) is \(\AA_i\)-complete for every \(i\).
\end{proposition}

\begin{proof}
    Such families \({\mathsf{G}}_i\) exist because the {\(\infty\)-categories} \(\KKK_i\) are presentable.
    Since the indexing {\(\infty\)-category} and the families \({\mathsf{G}}_i\) are small, Lemma~\ref{Lem:localizing_tensor_ideal_generated} shows that \(\KKK\) is defined and is a localizing tensor ideal.
    Moreover, extension of scalars preserves colimits, so every \(A\otimes_{A_i}K\) with \(K\in\KKK_i\) is a colimit of objects \(A\otimes_{A_i}G_i\) with \(G_i\in{\mathsf{G}}_i\).
    This proves the equivalent description of \(\KKK\) in the statement.

    In fact, the objects \(A\otimes_{A_i}K\), for all \(i\) and \(K\in\KKK_i\), generate \(\KKK\) as a localizing subcategory.
    Indeed, tensoring such an object with a free module \(A\otimes X\) gives \(A\otimes_{A_i}(K\otimes_{A_i}(A_i\otimes X))\), and \(K\otimes_{A_i}(A_i\otimes X)\in\KKK_i\).
    Since free \(A\)-modules generate under colimits by Lemma~\ref{Lem:modules_generated_by_free} and tensoring preserves colimits in each variable, the localizing subcategory generated by these objects is already a tensor ideal.
    By  adjunction, \(M\in\KKK^\perp\) if and only if \(M|_{A_i}\in\KKK_i^\perp\) for every \(i\), giving the claimed description of complete modules by Remark~\ref{Rem:Verdier_orthogonality}.

    We first check that \(\KKK\) defines a pre-analytic \(\EEE\)-algebra structure on \(A\).
    Let \[ \HHH \coloneqq \{M \in \Mod_A(\EEE) \mid \LSym_A^n(M) \in \KKK \text{ for all } n > 0\}. \]
    By Example~\ref{Ex:LSym_filtration_stability}, the subcategory \(\HHH\) is stable and closed under all colimits.

    To show that \(\KKK\subseteq\HHH\), it therefore suffices to check that \(A\otimes_{A_i}K\in\HHH\) for every \(K\in\KKK_i\).
    For \(n>0\), base change gives \(\LSym_A^n(A\otimes_{A_i}K)\cong A\otimes_{A_i}\LSym_{A_i}^n(K)\), which lies in \(\KKK\) since \(\LSym_{A_i}^n(K)\in\KKK_i\).
    Proposition~\ref{Prop:LSym_condition_trick} now shows that \(\Mod_A(\EEE)/\KKK\) defines a pre-analytic \(\EEE\)-algebra.
    Denote it by \(\AA\).

    It remains to check the universal property.
    Let \(\BB \in \AnAlg^\pr(\EEE)\) have underlying derived \(\EEE\)-algebra \(B\) and fiber \(\KKK_\BB\).
    Since \(A \mathrel{{\cong}} \colim_i A_i\) in \(\DAlg(\EEE)\), a morphism \(A \to B\) is the same as a compatible collection of morphisms \(A_i \to B\).
    By Lemma~\ref{Lem:morphism_kernel_criterion}, such a morphism underlies a morphism \(\AA \to \BB\) if and only if \(\KKK\subseteq \LLL\), where \[ \LLL \coloneqq \{K \in \Mod_A(\EEE) \mid B\otimes_A K \in \KKK_\BB\}. \]
    As in the proof of Proposition~\ref{Prop:AnAlgpr_finite_limits}, \(\LLL\) is a localizing tensor ideal: it is the inverse image of \(\KKK_\BB\) under the colimit-preserving symmetric monoidal functor \(B\otimes_A (-)\).
    Therefore, by Lemma~\ref{Lem:localizing_tensor_ideal_generated}, the inclusion \(\KKK\subseteq\LLL\) is equivalent to requiring \(B \otimes_{A_i} G_i \in \KKK_\BB\) for all \(i\) and all \(G_i \in {\mathsf{G}}_i\).
    Since \(B\otimes_{A_i}(-)\) preserves colimits, the family \({\mathsf{G}}_i\) generates \(\KKK_i\) under colimits, and \(\KKK_\BB\) is closed under colimits, this is equivalent to requiring \(B \otimes_{A_i} K_i \in \KKK_\BB\) for all \(i\) and all \(K_i \in \KKK_i\).
    Again by Lemma~\ref{Lem:morphism_kernel_criterion}, this is precisely the condition that each composite \(\AA_i \to \BB\) is a morphism of pre-analytic \(\EEE\)-algebras.
    This proves the claim.
\end{proof}

\begin{corollary}
\label{Prop:AnAlgpr_push}
    Let \(\AA\to\BB\) and \(\AA\to\CC\) be morphisms in \(\AnAlg^\pr(\EEE)\), and form their pushout
    \begin{center}
        \begin{tikzcd}
            \AA \arrow[r] \arrow[d] & \BB \arrow[d] \\
            \CC \arrow[r] & \DD.
        \end{tikzcd}
    \end{center}
    Then \(\DD\) has underlying derived \(\EEE\)-algebra \(D\mathrel{{\cong}} B\otimes_A C\), and \(\Mod_{\DD}^\wedge(\EEE)\) is the full subcategory of \(\Mod_D(\EEE)\) spanned by the objects \(M\) such that
    \[
        M|_B\in\Mod_{\BB}^\wedge(\EEE)
        \qquad\text{and}\qquad
        M|_C\in\Mod_{\CC}^\wedge(\EEE).
    \]
    We write this pushout as \(\DD=\CC\otimes^\pr_{\AA}\BB\).
\end{corollary}

\begin{proof}
    Apply Proposition~\ref{Prop:AnAlgpr_colimits} to the span \(\BB\leftarrow\AA\to\CC\).
    The condition on \(M|_A\) is redundant: if \(M|_B\) is \(\BB\)-complete, then \(M|_A\) is \(\AA\)-complete since \(\AA\to\BB\) is pre-analytic.
\end{proof}

\begin{example}
\label{Ex:induced_structure_base_change}
    For fixed \(A\in\DAlg(\EEE)\), the pre-analytic structure on \(A\) for which \(\lambda_\AA\) is the identity is initial in \(\AnAlg^\pr(A)\).
    We call this the \emph{trivial analytic structure} on \(A\) and write it as \(\AA^\triv\).
    For any \(\AA\in\AnAlg^\pr(A)\) and \(A\to B\) in \(\DAlg(\EEE)\), it holds \[ \AA_B\mathrel{{\cong}}\BB^\triv\otimes^\pr_{\AA^\triv}\AA. \]
\end{example}

\subsection{Normalization}
\begin{definition}
    A pre-analytic \(\EEE\)-algebra \(\AA\) is \emph{normalized} if \(A \in \Mod_\AA^{\wedge}(\EEE)\).
    An \emph{analytic \(\EEE\)-algebra} is a pre-analytic \(\EEE\)-algebra which is normalized.
    We write \(\AnAlg(\EEE) \subseteq \AnAlg^\pr(\EEE)\) for the full subcategory spanned by  analytic \(\EEE\)-algebras.
    For \(A \in \DAlg(\EEE)\) we write \(\AnAlg(A)\) for the full subcategory of \(\AnAlg^\pr(A)\) spanned by \(\AA\) which are normalized{, i.e.\ by the \emph{analytic structures} on \(A\)}.
\end{definition}
Let \(\AA \in \AnAlg^\pr(\EEE)\).
Recall that
\[
    \adjunction{\Mod_A(\EEE)}{\Mod_{\AA}^{\wedge}(\EEE)}{\lambda}{\iota}
\]
induces a localization
\[
    \adjunction{\DAlg_A(\EEE)}{\DAlg_{\AA}^{\wedge}(\EEE)}{\lambda}{\iota}
\]
where \(\DAlg_{\AA}^{\wedge}(\EEE) \coloneqq \Alg_{\LSym_\AA}(\Mod_{\AA}^{\wedge}(\EEE))\).
Omitting \(\iota\) from notation, we in particular obtain a map \(A \to \lambda A\) in \(\DAlg(\EEE)\).
\begin{definition}
    For a pre-analytic \(\EEE\)-algebra \(\AA\) we define the \emph{normalization} of \(\AA\) as \(\AA_{\lambda A}\) via the map \(A \to \lambda A\) in \(\DAlg(\EEE)\).
\end{definition}
\begin{remark}
\label{Rem:normalization_complete_modules}
    Let \(\AA \in \AnAlg^\pr(\EEE)\) be given, with associated localization \(\lambda \dashv \iota\).
    Restriction of scalars along \(u\colon A\to\lambda A\) induces an equivalence \(\Mod_{\AA_{\lambda A}}^\wedge(\EEE)\to\Mod_\AA^\wedge(\EEE)\), as we now explain.
    Its left adjoint is extension of scalars along \(u\) followed by completion (Remark~\ref{Rem:analytic_module_base_change}).
    Since completion over \(\lambda A\) is computed on underlying \(A\)-modules (proof of Lemma~\ref{Lem:E_B_symmetric_monoidal}), the unit of this adjunction at \(M\in\Mod_\AA^\wedge(\EEE)\) identifies with
    \[
        M\cong\lambda(A\otimes_A M)
        \xrightarrow{\lambda(u\otimes_A\id_M)}
        \lambda\bigl((\lambda A)\otimes_A M\bigr).
    \]
    This map is an equivalence since \(\lambda\) is symmetric monoidal and \(\lambda(u)\) is an equivalence.
    Restriction of scalars is conservative, whence the claim.
\end{remark}
\begin{lemma}
\label{Lem:normalization_reflector}
    The normalization exhibits a left adjoint to the inclusion \(\AnAlg(\EEE) \subseteq \AnAlg^\pr(\EEE)\), written \((-)^{\norm} \colon \AnAlg^\pr(\EEE) \to \AnAlg(\EEE)\).
\end{lemma}
\begin{proof}
    Let \(\AA \in \AnAlg^\pr(\EEE)\) and \(\BB \in \AnAlg(\EEE)\) be given.
    Write \[\adjunction{\Mod_A(\EEE)}{\Mod_{\AA}^{\wedge}(\EEE)}{\lambda}{\iota}\] for the localization, and likewise for the localization on \(\DAlg\).
    We need to show that the natural map \[ \AnAlg(\EEE)(\AA_{\lambda A},\BB) \to \AnAlg^\pr(\EEE)(\AA,\BB). \] induced by \(\AA \to \AA_{\lambda A}\) is invertible.
    Note both sides come with a natural projection to \(\DAlg(\EEE)(A,B)\), on the left by composing with \(A \to \lambda A\), and we can test for equivalence fiberwise.
    We can thus fix \(A \to B\) in \(\DAlg(\EEE)\) and show the statement relative to \(A\).

    Note that \(\AnAlg^\pr(\EEE)_{\AA^\triv/}(\AA,\BB)\) is either empty or contractible.
    If it is empty there is nothing to show.
    Assume it is contractible, hence that the restriction of scalars functor along \(A \to B\) sends \(\Mod_\BB^{\wedge}(\EEE)\) into \(\Mod_\AA^{\wedge}(\EEE)\).

    The space \(\AnAlg(\EEE)_{\AA^{\triv}/}(\AA_{\lambda A}, \BB)\) is the space of \(A\)-algebra maps \(\lambda A \to B\) for which the restriction of scalars functor sends \(\Mod_\BB^{\wedge}(\EEE)\) into \( \Mod_{\AA_{\lambda A}}^{\wedge}(\EEE) \).
    By construction, the latter condition is equivalent to the condition that the restriction of scalars along \(A \to B\) sends \(\Mod_\BB^{\wedge}(\EEE)\) into \( \Mod_{\AA}^{\wedge}(\EEE) \).
    Since we have assumed this already holds, we obtain \[\AnAlg(\EEE)_{\AA^\triv/}(\AA_{\lambda A}, \BB) \mathrel{{\cong}} \DAlg_A(\EEE)(\lambda A, B).\]
    Now since \(\BB\) is normalized, \(B\) lies in \(\Mod_\BB^\wedge(\EEE)\), and by the standing assumption its restriction along \(A \to B\) lies in \(\Mod_\AA^\wedge(\EEE)\).
    Thus \(B\) is \(\lambda\)-local, so \[ \DAlg_A(\EEE)(\lambda A, B) \mathrel{{\cong}} \DAlg_\AA^\wedge(\EEE)(\lambda A, B) \mathrel{{\cong}} \DAlg_A(\EEE)(A,B) \] by adjunction.
    The claim follows.
\end{proof}
For \(\AA \in \AnAlg(\EEE)\), put \(\AnAlg_{\AA}(\EEE) \coloneqq \AnAlg(\EEE)_{\AA/}\).
Then pushouts in \(\AnAlg(\EEE)\) are written and computed as \[ \CC \otimes_{\AA}\BB \coloneqq (\CC \otimes^\pr_{\AA}\BB)^\norm, \] for \(\BB,\CC \in \AnAlg_{\AA}(\EEE)\).

\begin{remark}
\label{Rem:free_analytic_base_change}
    Let \(\BB\in\AnAlg_{\AA}(\EEE)\).
    We record the base-change compatibility for free analytic algebras, spelling out the functors involved.

    First, by Remark~\ref{Rem:preanalytic_orthogonality}, the localization attached to \(\AA\) induces the {\(\infty\)-category} \(\DAlg_{\AA}^{\wedge}(\EEE)\) of complete algebra objects and the free-forgetful adjunction
    \[
        \LSym_{\AA} \colon \Mod_{\AA}^{\wedge}(\EEE) \rightleftarrows \DAlg_{\AA}^{\wedge}(\EEE) \colon {U_{\AA}}.
    \]
    An object of \(\AnAlg_{\AA}(\EEE)\) has an underlying complete \(\AA\)-algebra and hence an underlying complete \(\AA\)-module; write these forgetful functors as
    \[
        V_{\AA}\colon\AnAlg_{\AA}(\EEE)\to\DAlg_{\AA}^{\wedge}(\EEE),
        \qquad
        {U_{\AA}^{\mathrm{an}}}\colon\AnAlg_{\AA}(\EEE)\to\Mod_{\AA}^{\wedge}(\EEE).
    \]
    Using the induced analytic structure of Corollary~\ref{Cor:induced_analytic}, the free analytic \(\AA\)-algebra on a complete \(\AA\)-module is the functor
    \[
        \AnLSym_{\AA}\colon\Mod_{\AA}^{\wedge}(\EEE)\to\AnAlg_{\AA}(\EEE),
        \qquad
        M\mapsto \AA_{\iota_{\AA}\LSym_{\AA}(M)},
    \]
    where \(\iota_{\AA}\colon\DAlg_{\AA}^{\wedge}(\EEE)\to\DAlg_A(\EEE)\) is the right adjoint on complete algebra objects.
    Since \(\iota_{\AA}\LSym_{\AA}(M)\) is complete as a module, the induced pre-analytic structure is normalized.
    The free-forgetful adjunction for complete algebras and the initiality in Corollary~\ref{Cor:induced_analytic} identify \(\AnLSym_{\AA}\) as the left adjoint of \({U_{\AA}^{\mathrm{an}}}\).

    Next, Remark~\ref{Rem:analytic_module_base_change} gives the module base-change functor
    \[
        (-)\otimes_{\AA}^{\lambda}\BB
        \colon \Mod_{\AA}^{\wedge}(\EEE)\to\Mod_{\BB}^{\wedge}(\EEE),
    \]
    left adjoint to restriction of scalars \(\psi\colon\Mod_{\BB}^{\wedge}(\EEE)\to\Mod_{\AA}^{\wedge}(\EEE)\).
    On analytic algebras, the pushout construction of Corollary~\ref{Prop:AnAlgpr_push} and Lemma~\ref{Lem:normalization_reflector} gives
    \[
        (-)\otimes_{\AA}\BB
        \colon\AnAlg_{\AA}(\EEE)\to\AnAlg_{\BB}(\EEE),
    \]
    left adjoint to the restriction functor \(\rho\colon\AnAlg_{\BB}(\EEE)\to\AnAlg_{\AA}(\EEE)\).

    The basic compatibility is the commutative square of right adjoints
    \[
    \begin{tikzcd}
        \AnAlg_{\BB}(\EEE) \arrow[r, "{{U_{\BB}^{\mathrm{an}}}}"] \arrow[d, "{\rho}"'] & \Mod_{\BB}^{\wedge}(\EEE) \arrow[d, "{\psi}"] \\
        \AnAlg_{\AA}(\EEE) \arrow[r, "{{U_{\AA}^{\mathrm{an}}}}"'] & \Mod_{\AA}^{\wedge}(\EEE),
    \end{tikzcd}
    \]
    which just says that forgetting a \(\BB\)-analytic algebra to a complete \(\AA\)-module can be done in either order.
    Passing to left adjoints gives a commutative square
    \[
    \begin{tikzcd}
        \Mod_{\AA}^{\wedge}(\EEE) \arrow[r, "{\AnLSym_{\AA}}"] \arrow[d, "{(-)\otimes_{\AA}^{\lambda}\BB}"'] & \AnAlg_{\AA}(\EEE) \arrow[d, "{(-)\otimes_{\AA}\BB}"] \\
        \Mod_{\BB}^{\wedge}(\EEE) \arrow[r, "{\AnLSym_{\BB}}"'] & \AnAlg_{\BB}(\EEE).
    \end{tikzcd}
    \]
\end{remark}

\begin{example}
    The forgetful functors from analytic algebras to complete modules do not in general commute with base change.
    Let \(\EEE=\Mod_{\Z}\), let \(\AA\) and \(\BB\) be the trivial analytic structures on \(A=\Z\) and \(B=\Z[1/p]\), respectively, as in Example~\ref{Ex:induced_structure_base_change}.
    Let \(\CC\) be the derived \(p\)-complete analytic structure on \(C=\Z_p\) from Example~\ref{ex:strd}.
    The pre-analytic pushout has underlying derived algebra \(D\mathrel{{\cong}} \Z_p\otimes_{\Z}\Z[1/p]\mathrel{{\cong}}\mathbb Q_p\).
    Since \(\mathbb Q_p\), regarded as a \(\Z_p\)-module, has zero derived \(p\)-completion, the pre-analytic fiber of the pre-analytic pushout contains its unit \(D\).
    Its normalization is therefore the zero analytic algebra.
    Consequently, \[ {U_{\BB}^{\mathrm{an}}}(\CC\otimes_{\AA}\BB)\mathrel{{\cong}} 0, \] whereas \[ {U_{\AA}^{\mathrm{an}}}(\CC)\otimes_{\AA}^{\lambda}\BB\mathrel{{\cong}} \Z_p\otimes_{\Z}\Z[1/p]\mathrel{{\cong}}\mathbb Q_p. \]
\end{example}

\begin{corollary}
\label{Cor:AnAlg_limits_colimits}
    The {\(\infty\)-category} \(\AnAlg(\EEE)\) is complete and cocomplete.
    Limits are computed in \(\AnAlg^\pr(\EEE)\), and colimits are obtained by first computing the colimit in \(\AnAlg^\pr(\EEE)\) and then applying normalization.
\end{corollary}

\begin{proof}
    We first show that \(\AnAlg(\EEE)\) is closed under limits in \(\AnAlg^\pr(\EEE)\).
    Let \(i \mapsto \AA_i\) be a diagram in \(\AnAlg(\EEE)\), and let \(\AA\) be its limit in \(\AnAlg^\pr(\EEE)\), as described in Proposition~\ref{Prop:AnAlgpr_finite_limits}.
    Thus the underlying derived algebra is \(A\mathrel{{\cong}} \lim_i A_i\), and the {pre-analytic fiber of} \(\AA\) is \[ \KKK = \{M\in\Mod_A(\EEE) \mid A_i\otimes_A M\in\KKK_i \text{ for all } i\}. \]
    By Remark~\ref{Rem:Verdier_orthogonality}, to see that \(\AA\) is normalized, it suffices to show that \(A\) is right orthogonal to \(\KKK\).
    If \(M\in\KKK\), then, regarding each \(A_i\) as an \(A\)-module via \(A\to A_i\), we have
    \begin{align*}
        \Mod_A(\EEE)(M,A)
        &\mathrel{{\cong}} \lim_i \Mod_A(\EEE)(M,A_i) \\
        &\mathrel{{\cong}} \lim_i \Mod_{A_i}(\EEE)(A_i\otimes_A M,A_i)
        \mathrel{{\cong}} 0.
    \end{align*}
    Here the first equivalence uses that forgetful functors preserve limits, and the last equivalence uses that \(A_i\otimes_A M\in\KKK_i\) and that \(\AA_i\) is normalized.
    Hence \(\AA\) is analytic, so limits in \(\AnAlg(\EEE)\) are computed in \(\AnAlg^\pr(\EEE)\).

    The assertion about colimits is formal from Proposition~\ref{Prop:AnAlgpr_colimits} and the adjointness of normalization, Lemma~\ref{Lem:normalization_reflector}.
\end{proof}

\subsection{Connectivity}
\begin{definition}
    A pre-analytic \(\EEE\)-algebra \(\AA\) is \emph{connective} if
    \begin{enumerate}
        \item \(A \in \DAlg(\EEE)\) is connective, and
        \item for all \(M \in \Mod_{\AA}^{\wedge}(\EEE)\) it holds \(\tau_{\geq 0}(M)\) and \(\tau_{\leq 0}(M)\) are in \(\Mod_{\AA}^{\wedge}(\EEE)\).
    \end{enumerate}
    We write \(\AnAlg^\pr(\EEE)_{\geq 0} \subseteq \AnAlg^\pr(\EEE)\) for the full subcategory of pre-analytic \(\EEE\)-algebras which are connective.

    An analytic \(\EEE\)-algebra is \emph{connective} if it is connective as pre-analytic \(\EEE\)-algebra.
    We write \(\AnAlg(\EEE)_{\geq 0} \subseteq \AnAlg(\EEE)\) for the full subcategory of analytic \(\EEE\)-algebras which are connective.
\end{definition}

\begin{remark}
\label{Rem:connective_tstructure}
    Let \(\AA \in \AnAlg^\pr(\EEE)_{\geq 0}\).
    Put
    \begin{align*}
        \Mod_\AA^{\wedge}(\EEE)_{\geq 0} &\coloneqq \Mod_\AA^{\wedge}(\EEE) \times_{\Mod_A(\EEE)} \Mod_A(\EEE)_{\geq 0} \\
        \Mod_\AA^{\wedge}(\EEE)_{\leq 0} &\coloneqq \Mod_\AA^{\wedge}(\EEE) \times_{\Mod_A(\EEE)} \Mod_A(\EEE)_{\leq 0}.
    \end{align*}
    By definition, this is a \(t\)-structure on \(\Mod_\AA^{\wedge}(\EEE)\) for which the inclusion \(\Mod_\AA^{\wedge}(\EEE) \to \Mod_A(\EEE)\) is \(t\)-exact.
    It follows that \(\lambda \colon \Mod_A(\EEE) \to \Mod_\AA^{\wedge}(\EEE)\) is right \(t\)-exact.
    The localization thus restricts to a localization on connective objects, also written
    \[
    \adjunction{\Mod_A(\EEE)_{\geq 0}}{\Mod_\AA^{\wedge}(\EEE)_{\geq 0}}{\lambda}{\iota}.
\]
\end{remark}
\begin{lemma}
\label{Lem:EB_connective}
    Let \(\AA \in \AnAlg^\pr(\EEE)_{\geq 0}\) and a map \(A \to B\) in \(\DAlg(\EEE)_{\geq 0}\) be given.
    Then \(\AA_B\) is connective.
\end{lemma}

\begin{proof}
    The forgetful functor \((-)|_A \colon \Mod_B(\EEE) \to \Mod_A(\EEE)\) is \(t\)-exact.
    Hence, for \(X \in \Mod_{\AA_B}^\wedge(\EEE)\) it holds that \[ (\tau_{\geq 0} X)|_A \mathrel{{\cong}} \tau_{\geq 0}(X|_A) \in \Mod_\AA^\wedge(\EEE) \] so that \(\tau_{\geq 0} X \in \Mod_{\AA_B}^\wedge(\EEE)\) by construction.
    Likewise for \(\tau_{\leq 0}X\).
\end{proof}

\begin{lemma}
\label{Lem:connective_preanalytic_colimits}
    The full subcategory \(\AnAlg^\pr(\EEE)_{\geq 0}\subseteq\AnAlg^\pr(\EEE)\) is closed under colimits.
\end{lemma}

\begin{proof}
    Let \(i\mapsto \AA_i\) be a small diagram in \(\AnAlg^\pr(\EEE)_{\geq 0}\), and let \(\AA\) be its colimit in \(\AnAlg^\pr(\EEE)\).
    Its underlying algebra \(A\cong\colim_i A_i\) is connective by Proposition~\ref{Prop:AnAlgpr_colimits} and Remark~\ref{Rem:connective_DAlg_localized}.
    If \(M\) is \(\AA\)-complete, then \(M|_{A_i}\) is \(\AA_i\)-complete for every \(i\).
    Since restriction along \(A_i\to A\) is \(t\)-exact and each \(\AA_i\) is connective, both \((\tau_{\geq0}M)|_{A_i}\) and \((\tau_{\leq0}M)|_{A_i}\) are \(\AA_i\)-complete.
    Proposition~\ref{Prop:AnAlgpr_colimits} therefore gives that \(\tau_{\geq0}M\) and \(\tau_{\leq0}M\) are \(\AA\)-complete.
\end{proof}

\begin{lemma}
\label{Lemma:normalization_connectives}
    The normalization functor \[ (-)^\norm \colon \AnAlg^\pr(\EEE) \to \AnAlg(\EEE) \] preserves connectives.
\end{lemma}

\begin{proof}
    The normalization functor sends \(\AA\) to \(\AA_{\lambda A}\) where \(\lambda\) is the associated localization.
    If \(\AA\) is connective, then \(\lambda\) preserves connectives by Remark~\ref{Rem:connective_tstructure}.
    In particular, \(\AA_{\lambda A}\) is connective by Lemma~\ref{Lem:EB_connective}.
\end{proof}

\begin{corollary}
\label{Cor:connective_analytic_limits_colimits}
    The full subcategory \(\AnAlg(\EEE)_{\geq 0}\subseteq\AnAlg(\EEE)\) is closed under colimits, and hence is cocomplete.
\end{corollary}

\begin{proof}
    By Corollary~\ref{Cor:AnAlg_limits_colimits}, analytic colimits are computed by normalizing pre-analytic colimits.
    The latter preserve connectivity by Lemma~\ref{Lem:connective_preanalytic_colimits}, and normalization preserves connectivity by Lemma~\ref{Lemma:normalization_connectives}.
\end{proof}

\begin{proposition}
\label{Prop:connective_cover_analytic}
    Let \(\BBB\subseteq\AnAlg(\EEE)\) be a presentable full subcategory which is closed under colimits in \(\AnAlg(\EEE)\), and put
    \[
        \BBB_{\geq 0}\coloneqq
        \BBB\times_{\AnAlg(\EEE)}\AnAlg(\EEE)_{\geq 0}.
    \]
    Suppose that \(\BBB_{\geq 0}\) is presentable.
    Then the inclusion \(\BBB_{\geq 0}\subseteq\BBB\) admits a right adjoint, denoted by \(\AA\mapsto\AA_{\geq 0}\).

    If, in addition, {\(\AA^\triv\in\BBB\) for every} \(A\in\DAlg(\EEE)\), then, for every \(\AA\in\BBB\) with underlying derived \(\EEE\)-algebra \(A\), the underlying derived \(\EEE\)-algebra of \(\AA_{\geq 0}\) is \(\tau_{\geq 0}A\).
\end{proposition}

\begin{proof}
    Since \(\BBB\) is closed under colimits in \(\AnAlg(\EEE)\), Corollary~\ref{Cor:connective_analytic_limits_colimits} implies that \(\BBB_{\geq 0}\) is closed under colimits in \(\BBB\).
    Since both {\(\infty\)-categories} are presentable, the adjoint functor theorem gives the asserted right adjoint.

    {Suppose now that \(\AA^\triv\in\BBB\) for every \(A\in\DAlg(\EEE)\).}
    Let \(\AA\in\BBB\) have underlying derived \(\EEE\)-algebra \(A\), and let \(B\) be the underlying derived \(\EEE\)-algebra of \(\AA_{\geq 0}\).
    For every \(C\in\DAlg(\EEE)_{\geq 0}\), {the analytic algebra} \(\CC^\triv\) belongs to \(\BBB_{\geq 0}\).
    Since every morphism from {an algebra with} trivial analytic structure is analytic, the adjunction gives natural equivalences
    \begin{align*}
        \DAlg(\EEE)(C,B)
        &\mathrel{{\cong}} \BBB_{\geq 0}(\CC^\triv,\AA_{\geq 0}) \\
        &\mathrel{{\cong}} \BBB(\CC^\triv,\AA) \\
        &\mathrel{{\cong}} \DAlg(\EEE)(C,A).
    \end{align*}
    Since \(B\) is connective, this identifies \(B\) with \(\tau_{\geq 0}A\).
\end{proof}

\begin{proposition}\label{prop:testconnective}
    Let \(A\in\DAlg(\EEE)_{\geq0}\), and suppose we have a localization
    \[
        \adjunction{\Mod_A(\EEE)}{\DDD}{\lambda}{\iota}
    \]
    to a presentably symmetric monoidal, stable {\(\infty\)-category} \(\DDD\) endowed with a \(t\)-structure such that \(\iota\) is \(t\)-exact.
    Recall we then have an induced adjunction
    \[
        \adjunction{\Mod_A(\EEE)_{\geq0}}{\DDD_{\geq0}}{\lambda_{\geq0}}{\iota_{\geq0}}
    \]
    where \(\lambda_{\geq 0}\) and \(\iota_{\geq 0}\) are the restrictions of \(\lambda\) and \(\iota\).
    Suppose that
    \begin{enumerate}
        \item \(\lambda\) is symmetric monoidal,
        \item the unit map \(A\to\iota\lambda A\) is invertible,
        \item \(\ker(\lambda)\) is generated as a localizing subcategory by its connective objects, and
        \item the natural map \(\lambda_{\geq0}\LSym_A\to\lambda_{\geq0}\LSym_A\iota_{\geq0}\lambda_{\geq0}\) is an equivalence on \(\Mod_A(\EEE)_{\geq0}\).
    \end{enumerate}
    Then this localization induces a connective analytic \(\EEE\)-algebra \(\AA\) with underlying derived algebra \(A\) and \(\Mod_\AA^\wedge(\EEE)=\DDD\).
\end{proposition}

\begin{proof}
Write \(\FFF\coloneqq\ker(\lambda)\), which is a localizing tensor ideal by (i).
By Proposition~\ref{Prop:LSym_condition_trick}, it suffices to show that \(\FFF\) is contained in
\[
    \HHH_\FFF\coloneqq\{X\in\Mod_A(\EEE)\mid\LSym_A^n(X)\in\FFF\text{ for all }n>0\}.
\]
For connective \(X\in\FFF\), condition (iv) gives \(\lambda\LSym_A(X)\mathrel{{\cong}}\lambda\LSym_A(0)\).
The polynomial decomposition therefore shows that \(\lambda\LSym_A^n(X)\mathrel{{\cong}}0\) for every \(n>0\), so \(X\in\HHH_\FFF\).
By Example~\ref{Ex:LSym_filtration_stability}, \(\HHH_\FFF\) is stable and closed under all colimits, hence a localizing subcategory.
Condition (iii) now gives \(\FFF\subseteq\HHH_\FFF\).

Proposition~\ref{Prop:LSym_condition_trick} gives a pre-analytic structure on \(A\).
It is connective since \(A\) is connective and \(\iota\) is \(t\)-exact, and normalized by (ii).
\end{proof}

\begin{remark}\label{Rem:connective_kernel_generation}
    Let \(A\in\DAlg(\EEE)_{\geq0}\), and let \(\lambda\colon\Mod_A(\EEE)\to\DDD\) be a localization to a stable {\(\infty\)-category}.
    If, for every \(X\in\ker(\lambda)\), the connective covers \(\tau_{\geq-k}X\) belong to \(\ker(\lambda)\) for all sufficiently large \(k\), then \(\ker(\lambda)\) is generated as a localizing subcategory by its connective objects, as required in Proposition~\ref{prop:testconnective}(iii).
    Indeed, \((\tau_{\geq-k}X)[k]\) is then connective and killed by \(\lambda\).
    Moreover, \(X\mathrel{{\cong}}\colim_{k\gg0}\tau_{\geq-k}X\) in \(\Mod_A(\EEE)\): this follows from right-completeness of \(\EEE\) (Remark~\ref{rem:right_complete_objectwise}), since the forgetful functor \(\Mod_A(\EEE)\to\EEE\) is conservative and preserves colimits and truncations by Lemma~\ref{Lem:modules_generated_by_free} and Remark~\ref{Rem:connective_DAlg_localized}.
    Thus \(X\) belongs to the localizing subcategory generated by the connective modules killed by \(\lambda\).
\end{remark}

\begin{proposition}
\label{Prop:connective_preanalytic_heart}
    Let \(\AA\) be a connective pre-analytic \(\EEE\)-algebra.
    Then the localization attached to \(\AA\) induces a localization
    \[
        \adjunction{\Mod_A(\EEE)^\heartsuit}
        {\Mod_\AA^\wedge(\EEE)^\heartsuit}
        {\lambda^\heartsuit}{\iota^\heartsuit},
    \]
    and \(\lambda^\heartsuit\) is symmetric monoidal.
    The monad \(\LSym_\AA\) is compatible with the \(t\)-structure, and the induced monad \(\LSym_\AA^\heartsuit\) on the heart is canonically equivalent to \(\Sym_{\Mod_\AA^\wedge(\EEE)^\heartsuit}\).
    Consequently, \(\pi_0\) induces a localization
    \[
        \adjunction{\DAlg_\AA^\wedge(\EEE)_{\geq0}}
        {\CAlg\bigl(\Mod_\AA^\wedge(\EEE)^\heartsuit\bigr)}
        {\pi_0}{j_\AA^\heartsuit},
    \]
    which commutes with the forgetful functors.
    Here \(\DAlg_\AA^\wedge(\EEE)_{\geq0}\) denotes the full subcategory spanned by the derived algebras whose underlying complete modules are connective.
\end{proposition}

\begin{proof}
    By connectivity of \(\AA\), the inclusion \(\iota\colon\Mod_\AA^\wedge(\EEE)\to\Mod_A(\EEE)\) is \(t\)-exact.
    Lemma~\ref{Lem:localized_heart_adjunction} therefore gives the localization \(\lambda^{\heartsuit} \dashv \iota^\heartsuit\) and the symmetric monoidality of \(\lambda^\heartsuit\).

    Proposition~\ref{prop:symonheartA}(ii)--(iii) shows that \(\LSym_A\) is compatible with the \(t\)-structure and identifies its induced monad on \(\Mod_A(\EEE)^\heartsuit\) with the ordinary symmetric algebra monad.
    The defining condition for a pre-analytic structure and Lemma~\ref{Lem:localized_compatible_monad}(i) and (iii) now give
    \begin{align*}
        \LSym_\AA^\heartsuit
        &\mathrel{{\cong}}
        \lambda^\heartsuit
        \Sym_{\Mod_A(\EEE)^\heartsuit}
        \iota^\heartsuit \\
        &\mathrel{{\cong}}
        \Sym_{\Mod_\AA^\wedge(\EEE)^\heartsuit}.
    \end{align*}
    The last equivalence uses that \(\lambda^\heartsuit\) is symmetric monoidal and colimit-preserving.
    The final adjunction and its compatibility with the forgetful functors follow from Lemma~\ref{Lem:localized_compatible_monad}(iv).
\end{proof}
\subsection{The cotangent complex: localized case}
\label{Subsec:cotangent_localized}
Let \(A \in \DAlg(\CCC)\).
Following \cite[\S4.4]{RaksitHH} write \(\DAlgMod_A(\CCC)\) for the {\(\infty\)-category} of pairs \((B,M)\) where \(B \in \DAlg_A(\CCC)\) and \(M \in \Mod_B(\CCC)\).
There is an adjunction
\[
    \adjunction{\DAlg_A(\CCC)}{\DAlgMod_A(\CCC)}{F_0}{G_0}
\]
where \(G_0\) sends \((B,M)\) to the trivial square zero extension \(B \oplus M\), and \(F_0\) sends \(R \in \DAlg_A(\CCC)\) to \((R,\LL_{R/A})\) where \(\LL_{R/A} \in \Mod_R(\CCC)\) is the cotangent complex of \(R\) over \(A\).

For \(A \in \DAlg(\EEE)\) we also write \(\DAlgMod_A(\EEE)\)  for the {\(\infty\)-category} of pairs \((B,M)\) where \(B \in \DAlg_A(\EEE)\) and \(M \in \Mod_B(\EEE)\).
Notice that for \((B,M) \in \DAlgMod_A(\EEE)\) it holds that \(B \oplus M \in \DAlg_A(\EEE)\).
It follows that we have an induced adjunction
\[
    \adjunction{\DAlg_A(\EEE)}{\DAlgMod_A(\EEE)}{F}{G}
\]
where \(G\) is the restriction of \(G_0\), and \(F\) sends \(R \in \DAlg_A(\EEE)\) to the pair \((R,L_R\LL_{iR/iA})\), where \(\LL_{iR/iA}\) is the cotangent complex of \(iA \to iR\) in \(\DAlg(\CCC)\) and \(L_R \colon \Mod_{iR}(\CCC) \to \Mod_R(\EEE)\) is the induced localization.

\begin{notation}
    For \(A \to R\) in \(\DAlg(\EEE)\) we write \(L_R\LL_{iR/iA}\) simply as \(\LL_{R/A} \in \Mod_R(\EEE)\) and call it the \emph{cotangent complex} of \(R\) over \(A\).
\end{notation}

\begin{notation}
\label{Not:derived-E-derivations}
Let \(f\colon B\to C\) be a morphism in \(\DAlg_A(\EEE)\) and let \(N\in\Mod_C(\EEE)\).
An \(f\)-derivation is a morphism \(\widetilde f\colon B\to C\oplus N\) in \(\DAlg_A(\EEE)_{/C}\).
Its underlying map in \(\Mod_A(\EEE)\) is of the form \((f,d)\colon B\to C\oplus N\), and we also call \(d\colon B\to N\) the \(f\)-derivation.
We write \(\Der_A(B,N)_f\) for the space of \(f\)-derivations.

The universal property of the cotangent complex and extension of scalars give a natural equivalence
\begin{equation}
\label{Eq:derived-E-derivations}
    \Der_A(B,N)_f
    \mathrel{{\cong}}
    \Mod_C(\EEE)\bigl(C\otimes_B\LL_{B/A},N\bigr).
\end{equation}
When \(C=B\) and \(f=\id_B\), we omit the subscript \(f\) and write \(\Der_A(B,N)\).
Under~\eqref{Eq:derived-E-derivations}, the identity of \(\LL_{B/A}\) corresponds to the \emph{universal derivation} \(d_{B/A}\colon B\to\LL_{B/A}\).
Under the equivalence \(\LL_{B/A}\cong L_B\LL_{iB/iA}\), we have \(d_{B/A}\cong L_A(d_{iB/iA})\), where \(d_{iB/iA}\) is the universal derivation in \(\CCC\), regarded as a morphism in \(\Mod_{iA}(\CCC)\).
\end{notation}

\subsection{The cotangent complex: analytic case}
\begin{definition}
    Recall for \(\AA \in \AnAlg(\EEE)\) we write \(\AnAlg_{\AA}(\EEE)\)  for the slice {\(\infty\)-category} \(\AnAlg(\EEE)_{\AA/}\).
    Define \(\AnAlgMod_{\AA}(\EEE)\) as the {\(\infty\)-category} of pairs \((\BB,M)\) where \(\BB \in \AnAlg_{\AA}(\EEE)\) and \(M \in \Mod_{\BB}^{\wedge}(\EEE)\).
    A morphism \((\BB,M)\to(\CC,N)\) consists of a morphism \(f\colon\BB\to\CC\) of analytic \(\AA\)-algebras and a \(B\)-linear map \(M\to N|_{B,f}\).
\end{definition}
\begin{definition}
    For \((\BB,M) \in \AnAlgMod_{\AA}(\EEE)\) define the \emph{trivial square zero extension} as \(\BB \oplus M \coloneqq \BB_{B \oplus M}\), defined using Corollary~\ref{Cor:induced_analytic} along the zero derivation \(B \to B\oplus M\).
    Note that \(\BB_{B \oplus M}\) is already normalized.
    This constitutes a functor \[ \widehat{G} \colon \AnAlgMod_{\AA}(\EEE) \to \AnAlg_{\AA}(\EEE) \]
    \[ (\BB,M) \mapsto \BB \oplus M. \]
\end{definition}
\begin{proposition}
\label{Prop:analytic_cotangent_adjunction}
    The functor \(\widehat{G}\) has a left adjoint \(\widehat{L}\), so that we have an adjunction
    \[
        \adjunction{\AnAlg_{\AA}(\EEE)}{\AnAlgMod_{\AA}(\EEE)}{\widehat{L}}{\widehat{G}}
    \]
    where \(\widehat{L}\) sends \(\BB\) to \((\BB,\lambda_\BB(\LL_{B/A}))\).
    Here \(\lambda_\BB \colon \Mod_B(\EEE) \to \Mod_{\BB}^{\wedge}(\EEE)\) is the localization and \(\LL_{B/A}\) is the cotangent complex of \(A \to B\) in \(\DAlg(\EEE)\).
\end{proposition}
\begin{proof}
    Let \(\BB \in \AnAlg_{\AA}(\EEE)\) and \((\CC,N) \in \AnAlgMod_{\AA}(\EEE)\) be given.
    By the definition of \(\AnAlgMod_{\AA}(\EEE)\) as the full subcategory of
    \[
        \DAlgMod_A(\EEE)\times_{\DAlg_A(\EEE)}\AnAlg_{\AA}(\EEE)
    \]
    spanned by complete modules, we have that the mapping space in \(\AnAlgMod_{\AA}(\EEE)\) from \((\BB,\lambda_\BB(\LL_{B/A}))\) to \((\CC,N)\) is equivalent to
    \begin{align*}
        \DAlgMod_A(\EEE)\Bigl(\bigl(B,\lambda_\BB(\LL_{B/A})\bigr),(C,N)\Bigr)
        \times_{\DAlg_A(\EEE)(B,C)}
        \AnAlg_{\AA}(\EEE)(\BB,\CC) \\
        \mathrel{{\cong}}
        \DAlgMod_A(\EEE)\Bigl((B,\LL_{B/A}),(C,N)\Bigr) \times_{\DAlg_A(\EEE)(B,C)}
        \AnAlg_{\AA}(\EEE)(\BB,\CC) \\
        \mathrel{{\cong}}
        \DAlg_A(\EEE)(B,C\oplus N)\times_{\DAlg_A(\EEE)(B,C)}
        \AnAlg_{\AA}(\EEE)(\BB,\CC).
    \end{align*}
    In the second equivalence we use that, after pulling back to \(\AnAlg_{\AA}(\EEE)(\BB,\CC)\), the object \(N\) is complete as a \(\BB\)-module.
    The third equivalence is the universal property of the cotangent complex.

    It remains to identify the displayed fiber product with \(\AnAlg_{\AA}(\EEE)(\BB,\CC\oplus N)\).
    By definition of the induced analytic structure, the complete module {\(\infty\)-category} of \(\CC\oplus N=\CC_{C\oplus N}\) is
    \[
        \Mod_{\CC_{C\oplus N}}^{\wedge}(\EEE)
        \coloneqq \Mod_{C\oplus N}(\EEE)\times_{\Mod_C(\EEE)}\Mod_\CC^{\wedge}(\EEE).
    \]
    The fiber product of mapping spaces is the subspace of \(\DAlg_A(\EEE)(B,C\oplus N)\) spanned by those maps \(\psi\colon B\to C\oplus N\) for which the composite \(p\circ\psi\colon B\to C\) is a morphism \(\BB\to\CC\) of analytic \(\EEE\)-algebras, where \(p\colon C\oplus N\to C\) is the projection.
    Thus it suffices to show that \(\psi\) is a morphism \(\BB\to\CC_{C\oplus N}\) if and only if \(p\circ\psi\) is a morphism \(\BB\to\CC\).

    The only if direction follows because \(p\) induces a morphism \(\CC_{C\oplus N}\to\CC\) of analytic \(\EEE\)-algebras.
    Conversely, suppose that \(\varphi=p\circ\psi\colon\BB\to\CC\) is a morphism of analytic \(\EEE\)-algebras.
    Let \(\KKK_\BB\subseteq\Mod_B(\EEE)\) and \(\KKK_\CC\subseteq\Mod_C(\EEE)\) be the {pre-analytic fibers of} \(\BB\) and \(\CC\).
    By Lemma~\ref{Lem:morphism_kernel_criterion}, it suffices to show that \((C\oplus N)\otimes_B K\) lies in the {pre-analytic} fiber of \(\CC_{C\oplus N}\) for every \(K\in\KKK_\BB\).
    Under the displayed description of \(\Mod_{\CC_{C\oplus N}}^{\wedge}(\EEE)\), this is equivalent to showing that \((C\oplus N)\otimes_BK\), regarded as a \(C\)-module, lies in \(\KKK_\CC\).

    The fiber sequence \(N\to C\oplus N\to C\) of \(B\)-modules induces a fiber sequence in \(\Mod_C(\EEE)\)
    \[
        N\otimes_C(C\otimes_BK) \to (C\oplus N)\otimes_BK \to C\otimes_BK.
    \]
    Since \(\varphi\) is a morphism of analytic \(\EEE\)-algebras, Lemma~\ref{Lem:morphism_kernel_criterion} gives \(C\otimes_BK\in\KKK_\CC\).
    Since \(\KKK_\CC\) is a localizing tensor ideal, also \(N\otimes_C(C\otimes_BK)\) lies in \(\KKK_\CC\).
    Thus \((C\oplus N)\otimes_BK\) lies in \(\KKK_\CC\) as well.
    This proves that \(\psi\) is a morphism of analytic \(\EEE\)-algebras, and hence the desired adjunction follows.
\end{proof}

\begin{definition}[{cf.\ \cite[Lem.~10.11]{kelly2022AnalyticHochschildKostantRosenbergTheorema}}]
    The \emph{analytic cotangent complex} of a morphism of analytic \(\EEE\)-algebras \(\AA \to \BB\) is defined as \(\LL_{\BB/\AA} \coloneqq \lambda_\BB(\LL_{B/A}) \in \Mod_{\BB}^{\wedge}(\EEE)\), where \(\lambda_\BB \colon \Mod_B(\EEE) \to \Mod_{\BB}^{\wedge}(\EEE)\) is the localization.
\end{definition}

\begin{example}
    Let \(\AA\to\BB\) be a morphism in \(\AnAlg(\EEE)\) whose underlying morphism in \(\DAlg(\EEE)\) is of the form \(A\to B=\LSym_A(M)\) for some \(M\in\Mod_A(\EEE)\).
    Then
    \[
        \LL_{\BB/\AA}
        \mathrel{{\cong}}
        \lambda_\BB(B\otimes_A M).
    \]
    Indeed, Raksit's free algebra formula gives \(\LL_{B/A}\mathrel{{\cong}} B\otimes_A M\) in \(\Mod_B(\EEE)\) \cite[Ex.~4.4.11]{RaksitHH}, and the displayed equivalence follows from the definition of \(\LL_{\BB/\AA}\).
\end{example}

\begin{notation}
\label{Not:analytic-derivations}
Let \(f\colon\BB\to\CC\) be a morphism in \(\AnAlg_\AA(\EEE)\) and let \(N\in\Mod_\CC^\wedge(\EEE)\).
An analytic \(f\)-derivation is a morphism \(\widetilde f\colon\BB\to\CC\oplus N\) in \(\AnAlg_\AA(\EEE)_{/\CC}\).
Its underlying map in \(\Mod_\AA^\wedge(\EEE)\) is of the form \((f,d)\colon B\to C\oplus N\), and we also call \(d\colon B\to N\) the analytic \(f\)-derivation.
We write \(\Der_\AA(\BB,N)_f\) for the space of analytic \(f\)-derivations.

Proposition~\ref{Prop:analytic_cotangent_adjunction} gives a natural equivalence
\begin{equation}
\label{Eq:analytic_derivations}
    \Der_\AA(\BB,N)_f
    \mathrel{{\cong}}
    \Mod_\CC^\wedge(\EEE)
    \bigl(\CC\otimes_\BB^\lambda\LL_{\BB/\AA},N\bigr).
\end{equation}
When \(\CC=\BB\) and \(f=\id_\BB\), we omit the subscript \(f\) and write \(\Der_\AA(\BB,N)\).
Under~\eqref{Eq:analytic_derivations}, the identity of \(\LL_{\BB/\AA}\) corresponds to the \emph{universal analytic derivation} \(d_{\BB/\AA}\colon B\to\LL_{\BB/\AA}\).
It satisfies
\[
    d_{\BB/\AA}
    \mathrel{{\cong}}
    \eta_{\LL_{B/A}}\circ d_{B/A},
\]
where \(\eta_{\LL_{B/A}}\colon\LL_{B/A}\to\LL_{\BB/\AA}\) is the unit of the localization \(\lambda_\BB\).
\end{notation}

\begin{proposition}
\label{Prop:analytic_cotangent_base_change}
\label{Prop:analytic_cotangent_fundamental_triangle}
    The analytic cotangent complex has the following properties.
    \begin{enumerate}
        \item Let
        \[
        \begin{tikzcd}
            \AA \arrow[r] \arrow[d] & \BB \arrow[d] \\
            \AA' \arrow[r] & \BB'
        \end{tikzcd}
        \]
        be a pushout square in \(\AnAlg(\EEE)\).
        Then there is a canonical equivalence
        \[
            \BB'\otimes_{\BB}^{\lambda}\LL_{\BB/\AA}
            \mathrel{{\cong}}
            \LL_{\BB'/\AA'}
        \]
        in \(\Mod_{\BB'}^\wedge(\EEE)\).

        \item Let \(\AA\to\BB\to\CC\) be composable morphisms in \(\AnAlg(\EEE)\).
        Then there is a canonical cofiber sequence
        \[
            \CC\otimes_{\BB}^{\lambda}\LL_{\BB/\AA}
            \to
            \LL_{\CC/\AA}
            \to
            \LL_{\CC/\BB}
        \]
        in \(\Mod_{\CC}^{\wedge}(\EEE)\).
    \end{enumerate}
\end{proposition}

\begin{proof}
    For (i), let \(N\in\Mod_{\BB'}^\wedge(\EEE)\).
    The universal property of the pushout square identifies restriction along \(\BB\to\BB'\) with an equivalence
    \[
        \Der_{\AA'}(\BB',N)
        \mathrel{{\cong}}
        \Der_\AA(\BB,N)_{\BB\to\BB'}.
    \]
    Applying~\eqref{Eq:analytic_derivations} to both sides gives
    \[
        \Mod_{\BB'}^\wedge(\EEE)(\LL_{\BB'/\AA'},N)
        \mathrel{{\cong}}
        \Mod_{\BB'}^\wedge(\EEE)
        \bigl(\BB'\otimes_\BB^\lambda\LL_{\BB/\AA},N\bigr).
    \]
    This equivalence is natural in \(N\), so (i) follows from the Yoneda lemma.

    For (ii), let \(N\in\Mod_\CC^\wedge(\EEE)\).
    Restriction along \(\BB\to\CC\) gives a fiber sequence of pointed spaces
    \[
        \Der_\BB(\CC,N)
        \to
        \Der_\AA(\CC,N)
        \to
        \Der_\AA(\BB,N)_{\BB\to\CC}.
    \]
    Indeed, the fiber over the zero derivation of \(\BB\) consists precisely of the derivations of \(\CC\) over \(\BB\).
    By~\eqref{Eq:analytic_derivations}, this is naturally equivalent to the fiber sequence
    \[
        \Mod_\CC^\wedge(\EEE)(\LL_{\CC/\BB},N)
        \to
        \Mod_\CC^\wedge(\EEE)(\LL_{\CC/\AA},N)
        \to
        \Mod_\CC^\wedge(\EEE)
        \bigl(\CC\otimes_\BB^\lambda\LL_{\BB/\AA},N\bigr).
    \]
    Since this holds naturally for every complete \(\CC\)-module \(N\), the Yoneda lemma identifies the displayed sequence in (ii) as a cofiber sequence.
\end{proof}

\subsection{K\"ahler differentials}

\begin{proposition}
\label{Prop:analytic_cotangent_connective}
    Let \(\BB\to\CC\) be a morphism of connective analytic \(\EEE\)-algebras.
    Then \(\LL_{\CC/\BB}\in\Mod_\CC^\wedge(\EEE)_{\geq0}\).
\end{proposition}

\begin{proof}
    The monadic bar resolution for \(\LSym_B\dashv U_B\) expresses \(C\) as a geometric realization of free \(B\)-algebras \(\LSym_B(M_n)\) with each \(M_n\) connective, by Proposition~\ref{Prop:relative_connective_compatibility}(ii).
    By the universal property of the cotangent complex as left adjoint, it holds that  \(\LL_{C/B}\) is the colimit of the base changes to \(C\) of the cotangent complexes \(\LL_{\LSym_B(M_n)/B}\).
    The universal property of \(\LSym\) gives
    \[
        C\otimes_{\LSym_B(M_n)}\LL_{\LSym_B(M_n)/B}
        \mathrel{{\cong}}
        C\otimes_B M_n,
    \]
    which is connective by Proposition~\ref{Prop:relative_connective_compatibility}(i).
    Hence \(\LL_{C/B}\) is connective.
    Finally, since \(\CC\) is connective, the localization \(\lambda_\CC\colon\Mod_C(\EEE)\to\Mod_\CC^\wedge(\EEE)\) preserves connective objects by Remark~\ref{Rem:connective_tstructure}.
    The claim follows from \(\LL_{\CC/\BB}\mathrel{{\cong}}\lambda_\CC\LL_{C/B}\).
\end{proof}

\begin{definition}
    For a morphism \(\BB\to\CC\) of connective analytic \(\EEE\)-algebras, define its \emph{module of K\"ahler differentials} by \(\Omega_{\CC/\BB}\coloneqq \pi_0\LL_{\CC/\BB} \in\Mod_\CC^\wedge(\EEE)^\heartsuit\).
\end{definition}

Fix a connective analytic \(\EEE\)-algebra \(\AA\).
The category \(\Mod_\AA^\wedge(\EEE)^\heartsuit\) is an abelian symmetric monoidal category whose tensor product is right exact in each variable.
It is therefore a finitely cocomplete \(\mathbb Z\)-linear tensor category.
Let \(B\to C\) be a morphism in \(\CAlg(\Mod_\AA^\wedge(\EEE)^\heartsuit)\). Then  \(\Der_B(C,N)\) is also the set of classical derivations satisfying the Leibniz rule, or equivalently morphisms \(C\to C\oplus N\) over \(C\) in \(\CAlg_B(\Mod_\AA^\wedge(\EEE)^\heartsuit)\), by \cite[Rem.~3.6]{bluteDerivationsCodifferentialCategories2016} and  \cite[Rem.~4.4.12]{RaksitHH}. Hence the ordinary module of K\"ahler differentials for \(B \to C\) defined in terms of classical derivations exists; see \cite[Def.~4.5.2 and Prop.~4.5.3]{brandenburgTensorCategoricalFoundations2014}.

\begin{corollary}
\label{Cor:analytic_Kahler_universal_property}
    Let \(\BB\to\CC\) be a morphism of connective analytic \(\EEE\)-algebras.
    For every \(N\in\Mod_\CC^\wedge(\EEE)^\heartsuit\), there is a natural equivalence
    \[
        \Mod_\CC^\wedge(\EEE)^\heartsuit
        (\Omega_{\CC/\BB},N)
        \mathrel{{\cong}}
        \Der_\BB(\CC,N).
    \]
    In particular, for \(B\to C\) in \(\CAlg(\Mod_\AA^\wedge(\EEE)^\heartsuit)\) with induced morphism \(\AA_B\to\AA_C\) of analytic algebras, \(\Omega_{\AA_C/\AA_B}\) identifies with the ordinary module of K\"ahler differentials of \(C\) over \(B\) in \(\Mod_\AA^\wedge(\EEE)^\heartsuit\).
\end{corollary}

\begin{proof}
    Proposition~\ref{Prop:analytic_cotangent_connective}, the truncation adjunction, and~\eqref{Eq:analytic_derivations} give
    \begin{align*}
        \Mod_\CC^\wedge(\EEE)^\heartsuit
        (\Omega_{\CC/\BB},N)
        &\mathrel{{\cong}}
        \Mod_\CC^\wedge(\EEE)(\LL_{\CC/\BB},N) \\
        &\mathrel{{\cong}}
        \Der_\BB(\CC,N).
    \end{align*}
    For \(B\to C\) as in the second assertion, Proposition~\ref{Prop:connective_preanalytic_heart}, the defining pullback for the induced {analytic} structure \(\AA_C\), and transitivity of module categories \cite[Cor.~3.4.1.9]{LurieHA} give a canonical equivalence \(\Mod_{\AA_C}^\wedge(\EEE)^\heartsuit\mathrel{{\cong}}\Mod_C(\Mod_\AA^\wedge(\EEE)^\heartsuit)\).
    By construction, \(\Der_{\AA_B}(\AA_C,N)\mathrel{{\cong}}\Der_B(C,N)\), and the final assertion follows.
\end{proof}
\subsection{Presentability}
\label{Subsec:presentability}
\S\ref{Subsec:presentability_background} recalls the basic facts about accessible and presentable {\(\infty\)-categories} used in this subsection.

Our size conventions do not provide a uniform compactness bound for all pre-analytic {algebras}.
We therefore first fix a bound and prove presentability for the resulting {\(\infty\)-category}.

\begin{lemma}
\label{Lem:uniform_module_compactness}
    There are arbitrarily large uncountable regular cardinals \(\kappa\) with the following properties:
    \begin{enumerate}
        \item The {\(\infty\)-category} \(\EEE\) is \(\kappa\)-compactly generated, its unit is \(\kappa\)-compact, and its tensor product preserves \(\kappa\)-compact objects.
        \item For every \(A\in\DAlg(\EEE)\), the {\(\infty\)-category} \(\Mod_A(\EEE)\) is \(\kappa\)-compactly generated and the action of \(\EEE\) on \(\Mod_A(\EEE)\) preserves \(\kappa\)-compact objects.
        \item For every morphism \(A\to B\) in \(\DAlg(\EEE)\), extension of scalars preserves \(\kappa\)-compact objects.
        \item For every \(A\in\DAlg(\EEE)\), the relative tensor product of two \(\kappa\)-compact \(A\)-modules is \(\kappa\)-compact.
        \item For every \(A\in\DAlg(\EEE)\) and \(n>0\), the functor \(\LSym_A^n\) preserves \(\kappa\)-compact objects.
    \end{enumerate}
\end{lemma}

\begin{proof}
    Choose a regular cardinal \(\kappa_0\) such that \(\EEE\) is \(\kappa_0\)-compactly generated.
    Choose an uncountable regular cardinal \(\kappa>\kappa_0\) such that \(\un_\EEE\), \(P\otimes Q\), and \(\LSym_\EEE^n(P)\) are \(\kappa\)-compact for \(P,Q\in\EEE^{\kappa_0}\); such choices exist arbitrarily large by Remark~\ref{Rem:accessible_enlargement}.
    The proof of \cite[Lem.~5.3.2.12]{LurieHA} gives (i) and (ii) for this \(\kappa\).

    Assertion~(iii) follows from \cite[Cor.~4.2.3.7(2)]{LurieHA} and \cite[Prop.~5.5.7.2]{LurieHTT}.

    Fix \(A\in\DAlg(\EEE)\).
    The full subcategory \(\Mod_A(\EEE)^\kappa\) is generated under \(\kappa\)-small colimits by the free modules \(A\otimes P\), with \(P\in\EEE^{\kappa_0}\); see Remark~\ref{Rem:compact_generation_criterion} and Lemma~\ref{Lem:modules_generated_by_free}.
    If \(N\) is a \(\kappa\)-compact \(A\)-module, then \((A\otimes P)\otimes_A N\mathrel{{\cong}} P\otimes N\) is \(\kappa\)-compact by (ii).
    Since \((-)\otimes_A N\) preserves colimits and \(\Mod_A(\EEE)^\kappa\) is closed under \(\kappa\)-small colimits by Remark~\ref{Rem:compact_generation_criterion}, this proves (iv).

    For \(P\in\EEE^{\kappa_0}\), we have
    \[
        \LSym_A^n(A\otimes P)
        \mathrel{{\cong}} A\otimes\LSym_\EEE^n(P),
    \]
    which is \(\kappa\)-compact by the choice of \(\kappa\) and (iii).
    For \(m\geq0\), let \({\mathscr{Q}}_m\subseteq\Mod_A(\EEE)^\kappa\) be the full subcategory of those \(M\) for which \(\LSym_A^d(M)\) is \(\kappa\)-compact for every \(0\leq d\leq m\).
    If \(M'\to M\to M''\) is a fiber sequence with \(M',M''\in{\mathscr{Q}}_m\), then Lemma~\ref{Lem:LSym_filtration} filters \(\LSym_A^d(M)\) with initial term \(\LSym_A^d(M')\) and graded pieces \(\LSym_A^r(M'')\otimes_A\LSym_A^{d-r}(M')\), \(1\leq r\leq d\).
    These are \(\kappa\)-compact by (iv), so \(M\in{\mathscr{Q}}_m\).

    The subcategory \({\mathscr{Q}}_m\) is also closed under shifts.
    Indeed, this follows by induction on \(d\leq m\) from the filtrations associated to the fiber sequences \(M[-1]\to0\to M\) and \(M\to0\to M[1]\).
    For the first sequence, every graded piece of the degree-\(d\) filtration is a tensor product of a symmetric power of \(M\) with a symmetric power of \(M[-1]\) of degree less than \(d\).
    For the second sequence, the same holds for the first \(d-1\) graded pieces, while the last one is \(\LSym_A^d(M[1])\).
    This proves successively that \(\LSym_A^d(M[-1])\) and \(\LSym_A^d(M[1])\) are \(\kappa\)-compact.
    Hence \({\mathscr{Q}}_m\) is stable under finite colimits.

    Let \(\{M_j\}_{j\in J}\) be a family in \({\mathscr{Q}}_m\) indexed by a set of cardinality less than \(\kappa\).
    Since \(\LSym_A^d\) preserves sifted colimits,
    \[
        \LSym_A^d\biggl(\bigoplus_{j\in J}M_j\biggr)
        \mathrel{{\cong}}
        \colim_{J_0\subseteq J\text{ finite}}
        \LSym_A^d\biggl(\bigoplus_{j\in J_0}M_j\biggr).
    \]
    The indexing category is \(\kappa\)-small, so the right-hand side is \(\kappa\)-compact.
    Thus \({\mathscr{Q}}_m\) is closed under \(\kappa\)-small coproducts.
    Since it is also closed under finite colimits, \cite[Prop.~4.4.3.3]{LurieHTT} implies that it is closed under \(\kappa\)-small colimits.
    Thus \({\mathscr{Q}}_m=\Mod_A(\EEE)^\kappa\), proving (v).
\end{proof}

For the remainder of this subsection, fix \(\kappa\) as in Lemma~\ref{Lem:uniform_module_compactness}.

\begin{definition}
\label{Def:kappa_bounded_structure}
    A pre-analytic fiber \(\KKK\), and likewise a pre-analytic structure {or algebra} with fiber \(\KKK\), is \emph{\(\kappa\)-bounded} if \(\KKK\) is generated as a localizing tensor ideal by \(\kappa\)-compact objects, i.e. if
    \[
        \KKK
        =
        \bigl\langle
        \KKK\cap\Mod_A(\EEE)^\kappa
        \bigr\rangle^\otimes.
    \]
    By Lemma~\ref{Lem:uniform_module_compactness} and the proof of Lemma~\ref{Lem:localizing_tensor_ideal_generated}, this is also equivalent to requiring that \(\KKK\) be generated under colimits by \(\kappa\)-compact objects (closure under extensions is redundant here, essentially by \cite[Lem.~1.1.3.3]{LurieHA}).
    Write \(\AnAlg_\kappa^\pr(A)\subseteq\AnAlg^\pr(A)\) and \(\AnAlg_\kappa^\pr(\EEE)\subseteq\AnAlg^\pr(\EEE)\) for the corresponding full subcategories.
\end{definition}

\begin{lemma}
\label{Lem:bounded_preanalytic_closure}
    Let \(A\in\DAlg(\EEE)\) and let \({\mathsf{S}}\subseteq\Mod_A(\EEE)^\kappa\) be a small family.
    The full subposet \(\{\AA\in\AnAlg_\kappa^\pr(A) \mid {\mathsf{S}}\subseteq\KKK_\AA\}\) of \(\AnAlg_\kappa^\pr(A)\) has a smallest object.
    Moreover, this is the smallest object of \(\AnAlg^\pr(A)\) whose {pre-analytic} fiber contains \({\mathsf{S}}\).
\end{lemma}

\begin{proof}
    Choose a small family \({\mathsf{G}}_A\subseteq\Mod_A(\EEE)^\kappa\) which generates \(\Mod_A(\EEE)\) under colimits.
    Starting with \({\mathsf{S}}_0={\mathsf{S}}\), define inductively
    \[
        {\mathsf{S}}_{r+1}
        \coloneqq
        {\mathsf{S}}_r
        \cup
        \bigl\{
        \LSym_A^n(X\otimes_A G)
        \mid
        X\in{\mathsf{S}}_r,\ G\in{\mathsf{G}}_A,\ n>0
        \bigr\}.
    \]
    Every object in \({\mathsf{S}}_r\) is \(\kappa\)-compact by Lemma~\ref{Lem:uniform_module_compactness}.
    Put \({\mathsf{S}}_\infty\coloneqq\bigcup_{r\geq0}{\mathsf{S}}_r\) and \(\KKK\coloneqq\langle{\mathsf{S}}_\infty\rangle^\otimes\).
    The proof of Lemma~\ref{Lem:localizing_tensor_ideal_generated}, applied using the \(\kappa\)-compact generators \({\mathsf{G}}_A\), shows that \(\KKK\) is generated under colimits by \(\kappa\)-compact objects.
    In particular, it is \(\kappa\)-bounded.

    It remains to check the pre-analytic condition.
    Put
    \[
        \HHH\coloneqq
        \{M\in\Mod_A(\EEE) \mid \LSym_A^n(M)\in\KKK
        \text{ for every }n>0\}.
    \]
    By Example~\ref{Ex:LSym_filtration_stability}, the subcategory \(\HHH\) is stable and closed under all colimits.

    For \(X\in{\mathsf{S}}_r\) and \(G\in{\mathsf{G}}_A\), the construction gives \(\LSym_A^n(X\otimes_A G)\in{\mathsf{S}}_{r+1}\subseteq\KKK\) for every \(n>0\).
    Thus \(X\otimes_A G\in\HHH\).
    Since \({\mathsf{G}}_A\) generates under colimits, \(X\otimes_A N\in\HHH\) for every \(N\in\Mod_A(\EEE)\).
    Lemma~\ref{Lem:localizing_tensor_ideal_generated} now gives \(\KKK\subseteq\HHH\).
    Proposition~\ref{Prop:LSym_condition_trick} shows that \(\KKK\) is the fiber of a pre-analytic structure \(\AA_{{\mathsf{S}}}\).
    Since \(\KKK\) is \(\kappa\)-bounded, we have \(\AA_{{\mathsf{S}}}\in\AnAlg_\kappa^\pr(A)\).

    Finally, every pre-analytic fiber containing \({\mathsf{S}}\) contains each \({\mathsf{S}}_r\) by induction and hence contains \(\KKK\).
    This proves both assertions.
\end{proof}

\begin{proposition}
\label{Prop:bounded_preanalytic_fiber_presentable}
    For every \(A\in\DAlg(\EEE)\), the poset \(\AnAlg_\kappa^\pr(A)\) is a complete lattice and hence a presentable category.
\end{proposition}

\begin{proof}
    A \(\kappa\)-bounded fiber is determined by its intersection with the essentially small {\(\infty\)-category} \(\Mod_A(\EEE)^\kappa\).
    Consequently, \(\AnAlg_\kappa^\pr(A)\) is a small poset.

    Let \(\{\KKK_s\}_{s\in S}\) be a small family of \(\kappa\)-bounded pre-analytic fibers.
    For each \(s\), choose a small family \({\mathsf{G}}_s\subseteq\Mod_A(\EEE)^\kappa\) which generates \(\KKK_s\) under colimits.
    The family \(\bigcup_{s\in S}{\mathsf{G}}_s\) is small, and Lemma~\ref{Lem:bounded_preanalytic_closure} supplies the least pre-analytic fiber containing it.
    This is the supremum \(\bigvee_{s\in S}\KKK_s\).

    Hence \(\AnAlg_\kappa^\pr(A)\) is a complete lattice and thus a presentable category \cite[Ex.~1.18(3)]{AdamekRosickyLocallyPresentable}.
\end{proof}

\begin{construction}
\label{Cons:preanalytic_fiber_functor}
    Let \(f\colon A\to B\) be a morphism in \(\DAlg(\EEE)\).
    Corollary~\ref{Cor:induced_analytic} and Lemma~\ref{Lem:morphism_kernel_criterion} give an adjunction of posets
    \[
        \adjunction{\AnAlg^\pr(A)}{\AnAlg^\pr(B)}{f_!}{f^!},
    \]
    where
    \[
        f_!(\KKK)
        =
        \bigl\langle B\otimes_AK \mid K\in\KKK\bigr\rangle^\otimes,
        \qquad
        f^!(\LLL)
        =
        \{M\in\Mod_A(\EEE) \mid B\otimes_AM\in\LLL\}.
    \]
    These adjunctions are functorial in \(f\), and coCartesian transport for the forgetful functor \(\AnAlg^\pr(\EEE)\to\DAlg(\EEE)\) is given by \(f_!\).
\end{construction}

\begin{construction}
\label{Cons:bounded_preanalytic_fiber_functor}
    Let \(\KKK=\langle{\mathsf{S}}\rangle^\otimes\) be generated by a small family \({\mathsf{S}}\) of \(\kappa\)-compact objects.
    Since extension of scalars preserves colimits and relative tensor products, we have
    \[
        f_!(\KKK)
        =
        \bigl\langle B\otimes_AX \mid X\in{\mathsf{S}}\bigr\rangle^\otimes.
    \]
    Each \(B\otimes_AX\) is \(\kappa\)-compact by Lemma~\ref{Lem:uniform_module_compactness}(iii), so \(f_!\) preserves being \(\kappa\)-bounded.

    Proposition~\ref{Prop:bounded_preanalytic_fiber_presentable} computes the supremum of a small family of \(\kappa\)-bounded pre-analytic fibers as their supremum in the unrestricted poset \(\AnAlg^\pr(A)\).
    Since the unrestricted functor \(f_!\) is a left adjoint, it preserves these suprema.
    Its restriction therefore preserves all suprema and has a right adjoint given by
    \[
        f_\kappa^!(\LLL)
        \coloneqq
        \bigvee
        \bigl\{
        \KKK\in\AnAlg_\kappa^\pr(A)
        \mid
        f_!(\KKK)\subseteq\LLL
        \bigr\}.
    \]
    {Thus \(f_\kappa^!(\LLL)\) is the largest \(\kappa\)-bounded pre-analytic fiber contained in \(f^!(\LLL)\).}

    If \(M\in\Mod_A(\EEE)^\kappa\), then
    \begin{equation}
    \label{Eq:bounded_inverse_image_compact_test}
        M\in f_\kappa^!(\LLL)
        \quad\Longleftrightarrow\quad
        B\otimes_AM\in\LLL.
    \end{equation}
    The forward implication follows from \(f_!f_\kappa^!(\LLL)\subseteq\LLL\).
    Conversely, if \(B\otimes_AM\in\LLL\), then the unrestricted inverse image \(f^!(\LLL)\) contains \(M\).
    The least pre-analytic fiber containing \(M\), supplied by Lemma~\ref{Lem:bounded_preanalytic_closure}, is therefore contained in \(f^!(\LLL)\) and belongs to the family defining \(f_\kappa^!(\LLL)\).

    The resulting right adjoints define a functor
    \[
        \chi_\kappa^\pr\colon
        \DAlg(\EEE)^\op\to\PrR,
        \qquad
        A\mapsto\AnAlg_\kappa^\pr(A).
    \]
    Its associated total {\(\infty\)-category} is the full subcategory \(\AnAlg_\kappa^\pr(\EEE)\subseteq\AnAlg^\pr(\EEE)\): a morphism over \(f\colon A\to B\) exists precisely when \(f_!(\KKK)\subseteq\LLL\), equivalently when \(\KKK\subseteq f_\kappa^!(\LLL)\).
\end{construction}

We use the notation \(\PrL_\kappa\) recalled in Remark~\ref{Rem:PrL_kappa}.

\begin{lemma}
\label{Lem:filtered_colimits_PrLkappa}
    Let \(I\) be a small \(\kappa\)-filtered {\(\infty\)-category} and let \(\CCC\mathrel{{\cong}}{\colim_{i\in I}}^{\PrL_\kappa}\CCC_i\) be a colimit in \(\PrL_\kappa\).
    Write \(F_i\colon\CCC_i\to\CCC\) and \(F_{ij}\colon\CCC_i\to\CCC_j\) for the structure functors.
    \begin{enumerate}
        \item If \(X_i,Y_i\in\CCC_i^\kappa\), then
        \[
            \colim_{j\in I_{i/}}
            \CCC_j(F_{ij}X_i,F_{ij}Y_i)
            \xrightarrow{\mathrel{{\cong}}}
            \CCC(F_iX_i,F_iY_i).
        \]
        \item Every \(\kappa\)-compact object of \(\CCC\) is equivalent to \(F_iX_i\) for some \(i\in I\) and \(X_i\in\CCC_i^\kappa\).
        \item If a morphism between \(\kappa\)-compact objects from some \(\CCC_i\) becomes an equivalence in \(\CCC\), then it becomes an equivalence at a later stage.
        In particular, if the \(\CCC_i\) are pointed and the transition functors preserve zero objects, a \(\kappa\)-compact object which becomes zero in \(\CCC\) becomes zero at a later stage.
    \end{enumerate}
\end{lemma}

\begin{proof}
    Applying the equivalence between \(\PrL_\kappa\) and the {\(\infty\)-category} of essentially small {\(\infty\)-categories} admitting \(\kappa\)-small colimits to the given colimit, Remark~\ref{Rem:PrL_kappa} gives
    \[
        \CCC^\kappa\mathrel{{\cong}}{\colim_{i\in I}}^{\Cat}\CCC_i^\kappa.
    \]
    The first assertion is therefore the mapping-space formula for filtered colimits in \(\Cat\) \cite[Lem.~0.2.1]{RozenblyumFilteredColimits}, since the subcategories of \(\kappa\)-compact objects are full.
    The second assertion follows from the corresponding description of objects.
    For (iii), represent an inverse and the two homotopies witnessing it at sufficiently late stages, using (i).
    The final assertion follows by applying this to the morphism from the given object to zero.
\end{proof}

\begin{proposition}
\label{Prop:preanalytic_filtered_descent}
    Let \(I\) be a small \(\kappa\)-filtered {\(\infty\)-category} and let \(A\mathrel{{\cong}}\colim_{i\in I}A_i\).
    Then restriction induces an equivalence
    \[
        \AnAlg_\kappa^\pr(A)
        \xrightarrow{\mathrel{{\cong}}}
        \lim_{i\in I^\op}\AnAlg_\kappa^\pr(A_i),
    \]
    where the transition functors in the limit are the functors \(f_\kappa^!\) of Construction~\ref{Cons:bounded_preanalytic_fiber_functor}.
\end{proposition}

\begin{proof}
    Write \(f_i\colon A_i\to A\) for the structure maps.
    Since \(\Theta_\EEE\) preserves colimits by Remark~\ref{Rem:connective_DAlg_localized}, \(\Theta_\EEE(A)\) is the colimit of the \(\Theta_\EEE(A_i)\) in \(\CAlg(\EEE)\).
    Because \(I\) is filtered, this remains a colimit after forgetting to \(\Alg(\EEE)\) \cite[Prop.~3.2.3.1]{LurieHA}.
    {The assignment \(A\mapsto\Mod_A(\EEE)\)} preserves weakly contractible colimits as a functor to \(\mathrm{LMod}_{\EEE}(\PrL)\) \cite[Cor.~4.8.5.13]{LurieHA}, and {a filtered \(\infty\)-category} is weakly contractible \cite[Lem.~5.3.1.20]{LurieHTT}.
    Since tensoring in \(\PrL\) preserves colimits separately in each variable, the forgetful functor \(\mathrm{LMod}_{\EEE}(\PrL)\to\PrL\) preserves these colimits \cite[Cor.~4.2.3.5]{LurieHA}.
    Finally, Lemma~\ref{Lem:uniform_module_compactness} shows that the module {\(\infty\)-categories} and the transition functors form a diagram in \(\PrL_\kappa\), while Remark~\ref{Rem:PrL_kappa} shows that \(\PrL_\kappa\to\PrL\) preserves its colimit.
    Consequently, the canonical maps
    \begin{equation}
    \label{Eq:module_categories_filtered_colimit}
        {\colim_{i\in I}}^{\PrL_\kappa}\Mod_{A_i}(\EEE)
        \xrightarrow{\mathrel{{\cong}}}
        {\colim_{i\in I}}^{\PrL}\Mod_{A_i}(\EEE)
        \xrightarrow{\mathrel{{\cong}}}
        \Mod_A(\EEE)
    \end{equation}
    are equivalences.

    We first prove full faithfulness.
    {
    Since both sides are posets, it suffices to reflect inclusions.
    Let \(\KKK,\KKK'\in\AnAlg_\kappa^\pr(A)\) satisfy \(f_{i,\kappa}^!(\KKK)\subseteq f_{i,\kappa}^!(\KKK')\) for every \(i\in I\).
    For \(M\in\KKK\cap\Mod_A(\EEE)^\kappa\), Lemma~\ref{Lem:filtered_colimits_PrLkappa} gives \(i\in I\) and \(M_i\in\Mod_{A_i}(\EEE)^\kappa\) with \(M\cong A\otimes_{A_i}M_i\).
    Equation~\eqref{Eq:bounded_inverse_image_compact_test} gives \(M_i\in f_{i,\kappa}^!(\KKK)\subseteq f_{i,\kappa}^!(\KKK')\), and hence \(M\in\KKK'\).
    Since \(\KKK\) is generated as a localizing tensor ideal by \(\KKK\cap\Mod_A(\EEE)^\kappa\), this proves \(\KKK\subseteq\KKK'\).
    }

    For essential surjectivity, let \(\{\KKK_i\}_{i\in I}\) be a compatible family in the limit.
    For every morphism \(i\to j\) in \(I\), write \(f_{ij}\colon A_i\to A_j\) for the induced map.
    Compatibility gives \(\KKK_i=f_{ij,\kappa}^!(\KKK_j)\), and hence \(f_{ij,!}(\KKK_i)\subseteq\KKK_j\) by adjunction.
    By Construction~\ref{Cons:preanalytic_fiber_functor}, these inclusions make the corresponding pre-analytic {algebras} into a diagram in \(\AnAlg^\pr(\EEE)\).
    Let \(\KKK\subseteq\Mod_A(\EEE)\) be the {pre-analytic} fiber of its colimit.
    By Proposition~\ref{Prop:AnAlgpr_colimits}, it is generated as a localizing tensor ideal by the objects \(A\otimes_{A_i}K_i\), \(i\in I\), \(K_i\in\KKK_i\cap\Mod_{A_i}(\EEE)^\kappa\).
    These objects are \(\kappa\)-compact, so \(\KKK\) is \(\kappa\)-bounded.
    We claim that \(f_{i,\kappa}^!(\KKK)=\KKK_i\) for every \(i\).

    The inclusion \(\KKK_i\subseteq f_{i,\kappa}^!(\KKK)\) follows by construction and~\eqref{Eq:bounded_inverse_image_compact_test}.
    For the reverse inclusion, let \(M_i\in f_{i,\kappa}^!(\KKK)\) be \(\kappa\)-compact.
    Consider the quotients \(\Mod_{A_i}(\EEE)/\KKK_i\).
    Lemma~\ref{Lem:presentable_Verdier_PrL} shows that each quotient is \(\kappa\)-compactly generated, that the quotient functor preserves \(\kappa\)-compact objects, and that the \(\kappa\)-compact objects of the quotient are generated under \(\kappa\)-small colimits by the images of objects of \(\Mod_{A_i}(\EEE)^\kappa\).
    The transition functors descend to the quotients.
    They carry these generators to \(\kappa\)-compact objects, and hence preserve \(\kappa\)-compact objects.

    The same lemma gives, for every \(i\), a cofiber sequence in \(\PrL_\kappa\), and hence in \(\PrL\),
    \[
        \KKK_i
        \longrightarrow
        \Mod_{A_i}(\EEE)
        \longrightarrow
        \Mod_{A_i}(\EEE)/\KKK_i.
    \]
    Taking their colimit in \(\PrL\) gives a cofiber sequence
    \[
        {\colim_{i\in I}}^{\PrL}\KKK_i
        \longrightarrow
        {\colim_{i\in I}}^{\PrL}\Mod_{A_i}(\EEE)
        \longrightarrow
        {\colim_{i\in I}}^{\PrL}
        \bigl(\Mod_{A_i}(\EEE)/\KKK_i\bigr).
    \]
    Under~\eqref{Eq:module_categories_filtered_colimit}, the middle term is \(\Mod_A(\EEE)\).
    The localizing subcategory generated by the images of all the \(\KKK_i\) in \(\Mod_A(\EEE)\) is already a tensor ideal.
    Indeed, for \(K\in\KKK_i\) and \(X\in\EEE\),
    \[
        (A\otimes_{A_i}K)\otimes_A(A\otimes X)
        \mathrel{{\cong}}
        A\otimes_{A_i}(K\otimes X),
    \]
    and \(K\otimes X\in\KKK_i\); the claim follows because the free \(A\)-modules generate \(\Mod_A(\EEE)\) under colimits.
    This localizing subcategory is therefore \(\KKK\).
    The universal property of the cofiber and Lemma~\ref{Lem:presentable_Verdier_PrL} identify the last term with \(\Mod_A(\EEE)/\KKK\).

    The diagram \(i\mapsto\Mod_{A_i}(\EEE)/\KKK_i\) lies in \(\PrL_\kappa\).
    Remark~\ref{Rem:PrL_kappa} therefore gives equivalences
    \begin{equation}
    \label{Eq:bounded_quotient_filtered_colimit}
        {\colim_{i\in I}}^{\PrL_\kappa}
        \bigl(\Mod_{A_i}(\EEE)/\KKK_i\bigr)
        \xrightarrow{\mathrel{{\cong}}}
        {\colim_{i\in I}}^{\PrL}
        \bigl(\Mod_{A_i}(\EEE)/\KKK_i\bigr)
        \xrightarrow{\mathrel{{\cong}}}
        \Mod_A(\EEE)/\KKK.
    \end{equation}

    The image of \(M_i\) in the \(i\)-th quotient is \(\kappa\)-compact.
    Since \(A\otimes_{A_i}M_i\in\KKK\), it becomes zero in the colimit~\eqref{Eq:bounded_quotient_filtered_colimit}.
    Lemma~\ref{Lem:filtered_colimits_PrLkappa} gives a morphism \(i\to j\) such that \(A_j\otimes_{A_i}M_i\in\KKK_j\).
    Compatibility and~\eqref{Eq:bounded_inverse_image_compact_test} imply \(M_i\in\KKK_i\).
    Since both sides are generated by their \(\kappa\)-compact objects, this proves \(f_{i,\kappa}^!(\KKK)=\KKK_i\).
\end{proof}

\begin{theorem}
\label{Thm:bounded_preanalytic_presentable}
    The {\(\infty\)-category} \(\AnAlg_\kappa^\pr(\EEE)\) is presentable.
\end{theorem}

\begin{proof}
    The base \(\DAlg(\EEE)\) is presentable.
    By Construction~\ref{Cons:bounded_preanalytic_fiber_functor} and Proposition~\ref{Prop:bounded_preanalytic_fiber_presentable}, we obtain a functor \(\chi_\kappa^\pr\colon \DAlg(\EEE)^\op\to\PrR\).
    Proposition~\ref{Prop:preanalytic_filtered_descent} shows that it carries \(\kappa\)-filtered colimits to limits.
    Thus its Cartesian fibration is a presentable fibration in the sense of \cite[Def.~10.1]{GepnerLax}.
    Its total {\(\infty\)-category} is \(\AnAlg_\kappa^\pr(\EEE)\), which is therefore presentable by \cite[Thm.~10.3]{GepnerLax}.
\end{proof}

\begin{definition}
    Write \(\AnAlg_\kappa(\EEE) \coloneqq \AnAlg_\kappa^\pr(\EEE)\cap\AnAlg(\EEE)\) for the full subcategory of {\(\kappa\)-bounded analytic algebras}.
\end{definition}

\begin{remark}
\label{Rem:bounded_preanalytic_colimits}
    The inclusion \(\AnAlg_\kappa^\pr(\EEE)\subseteq\AnAlg^\pr(\EEE)\) preserves small colimits.
    Indeed, Proposition~\ref{Prop:AnAlgpr_colimits} computes the {pre-analytic} fiber of such a colimit from base changes of families of \(\kappa\)-compact generators.
    {These base changes remain \(\kappa\)-compact by Lemma~\ref{Lem:uniform_module_compactness}.}
\end{remark}

\begin{lemma}
\label{Lem:bounded_normalization}
    Normalization preserves \(\kappa\)-bounded {pre-analytic algebras} and restricts to a left adjoint \((-)^\norm\colon \AnAlg_\kappa^\pr(\EEE)\to\AnAlg_\kappa(\EEE)\).
\end{lemma}

\begin{proof}
    Let \(\AA\) have underlying derived algebra \(A\) and let its {pre-analytic} fiber be generated by a family \({\mathsf{S}}\subseteq\Mod_A(\EEE)^\kappa\).
    The normalization {carries} the induced {pre-analytic} structure along \(A\to\lambda A\).
    By Construction~\ref{Cons:preanalytic_fiber_functor}, its fiber is generated by the objects \(\lambda A\otimes_AS\) with \(S\in{\mathsf{S}}\), which are \(\kappa\)-compact by Lemma~\ref{Lem:uniform_module_compactness}.
    Thus normalization preserves boundedness, and the adjunction follows by restricting Lemma~\ref{Lem:normalization_reflector}.
\end{proof}

\begin{lemma}
\label{Lem:normalized_filtered_colimits}
    The full subcategory \(\AnAlg_\kappa(\EEE)\subseteq\AnAlg_\kappa^\pr(\EEE)\) is closed under \(\kappa\)-filtered colimits.
\end{lemma}

\begin{proof}
    Let \(\AA\mathrel{{\cong}}\colim_{i\in I}\AA_i\) be a \(\kappa\)-filtered colimit, with every \(\AA_i\) normalized.
    Write \(A_i\) and \(A\) for the underlying derived algebras, and \(\KKK_i\) and \(\KKK\) for the corresponding {pre-analytic} fibers.
    By Remark~\ref{Rem:bounded_preanalytic_colimits}, Proposition~\ref{Prop:AnAlgpr_colimits} computes this colimit and gives
    \[
        A\mathrel{{\cong}}\colim_i A_i,
        \qquad
        \KKK
        =
        \bigl\langle
        A\otimes_{A_i}K_i \mid
        i\in I,\ K_i\in\KKK_i
        \bigr\rangle^\otimes.
    \]
    Fix \(i\).
    If \(K_i\in\KKK_i\) is \(\kappa\)-compact, then
    \[
        \Mod_{A_i}(\EEE)(K_i,A|_{A_i})
        \mathrel{{\cong}}
        \colim_{j\in I_{i/}}
        \Mod_{A_i}(\EEE)(K_i,A_j|_{A_i})
        \mathrel{{\cong}}0.
    \]
    The final equivalence holds because the morphism \(\AA_i\to\AA_j\) makes \(A_j|_{A_i}\) complete and \(\AA_j\) is normalized.
    Since \(\KKK_i\) is generated by its \(\kappa\)-compact objects, \(A|_{A_i}\) is \(\AA_i\)-complete.

    It remains to show that \(A\) is \(\AA\)-complete.
    Put
    \[
        {\mathscr{O}}_A
        \coloneqq
        \{X\in\Mod_A(\EEE) \mid
        \Mod_A(\EEE)(X,A[n])\mathrel{{\cong}}0
        \text{ for every }n\in\mathbb Z\}.
    \]
    This is a full stable subcategory closed under colimits.
    By Remark~\ref{Rem:Verdier_orthogonality}, it is enough to show that \(\KKK\subseteq{\mathscr{O}}_A\), which by Lemmas~\ref{Lem:localizing_tensor_ideal_generated} and~\ref{Lem:modules_generated_by_free} reduces to checking that \((A\otimes_{A_i}K_i)\otimes_A(A\otimes X)\in{\mathscr{O}}_A\) for every \(i\), \(K_i\in\KKK_i\), and \(X\in\EEE\).
    There is an equivalence
    \[
        (A\otimes_{A_i}K_i)\otimes_A(A\otimes X)
        \mathrel{{\cong}}
        A\otimes_{A_i}(K_i\otimes X).
    \]
    Since \(\KKK_i\) is a stable tensor ideal, \((K_i\otimes X)[-n]\in\KKK_i\) for every \(n\), and hence
    \[
        \Mod_A(\EEE)
        \bigl(A\otimes_{A_i}(K_i\otimes X),A[n]\bigr)
        \mathrel{{\cong}}
        \Mod_{A_i}(\EEE)
        \bigl((K_i\otimes X)[-n],A|_{A_i}\bigr)
        \mathrel{{\cong}}0.
    \]
    Thus \(\KKK\subseteq{\mathscr{O}}_A\), so \(A\) is \(\AA\)-complete.
\end{proof}

\begin{corollary}
\label{Cor:bounded_analytic_presentable}
    The {\(\infty\)-category} \(\AnAlg_\kappa(\EEE)\) is presentable.
\end{corollary}

\begin{proof}
    By Theorem~\ref{Thm:bounded_preanalytic_presentable} and Lemmas~\ref{Lem:bounded_normalization} and~\ref{Lem:normalized_filtered_colimits}, \(\AnAlg_\kappa(\EEE)\) is an accessible localization of the presentable {\(\infty\)-category} \(\AnAlg_\kappa^\pr(\EEE)\), and is therefore presentable \cite[Prop.~5.5.4.15]{LurieHTT}.
\end{proof}

\begin{remark}
\label{Rem:individual_preanalytic_bounded}
    Every individual pre-analytic {algebra} is \(\kappa\)-bounded for some uncountable regular cardinal \(\kappa\) satisfying Lemma~\ref{Lem:uniform_module_compactness}.
    Indeed, its {pre-analytic} fiber has a small family of generators, which become \(\kappa\)-compact in the ambient module {\(\infty\)-category} after enlarging \(\kappa\).
\end{remark}

\subsection{Change of contexts}

We use the language of \(\Theta\)-categories from \cite{nuiten2025ThetaCategoriesTannakianDuality}.
Every localized context \(\EEE\) carries a natural \(\Theta\)-category structure, given by the monad \(\LSym_\EEE\) and the comparison functor \(\Theta_\EEE\colon\DAlg(\EEE)\to\CAlg(\EEE)\).
Indeed, \(\LSym_\EEE\) preserves sifted colimits by Lemma~\ref{Lem:localized_LSym_sifted}, while \(\Theta_\EEE\) preserves all colimits by Remark~\ref{Rem:connective_DAlg_localized}.

Let \(\EEE\) and \(\EEE'\) be localized contexts, and let
\[
    \adjunction{\EEE}{\EEE'}{F}{G}
\]
be an adjunction.
Assume that \(F\) is equipped with the structure of a morphism of \(\Theta\)-categories.
Concretely, \(F\) is colimit-preserving and symmetric monoidal, and there is a right adjoint \({G^{\DAlg}}\colon\DAlg(\EEE')\to\DAlg(\EEE)\) for which the square
\[
    \begin{tikzcd}
        \DAlg(\EEE) \ar[d,"\Theta_\EEE"']
        & \DAlg(\EEE') \ar[l,"{G^{\DAlg}}"'] \ar[d,"\Theta_{\EEE'}"] \\
        \CAlg(\EEE)
        & \CAlg(\EEE') \ar[l,"{G^{\CAlg}}"]
    \end{tikzcd}
\]
commutes and is left adjointable, where \({G^{\CAlg}}\) is induced by \(G\); see \cite[Lem.~1.8]{nuiten2025ThetaCategoriesTannakianDuality}.
If \({F^{\DAlg}}\) and \({F^{\CAlg}}\) denote the corresponding left adjoints, left adjointability means that the mate
\[
    {F^{\CAlg}}\Theta_\EEE\xrightarrow{\mathrel{{\cong}}}\Theta_{\EEE'}{F^{\DAlg}}
\]
is an equivalence.
In particular, we obtain an adjunction
\[
    \adjunction{\DAlg(\EEE)}{\DAlg(\EEE')}{{F^{\DAlg}}}{{G^{\DAlg}}}
\]
which commutes with the forgetful functors and satisfies
\[
    {F^{\DAlg}}\LSym_\EEE\mathrel{{\cong}}\LSym_{\EEE'}F.
\]
For every \(A\in\DAlg(\EEE)\), the functor \(F\) induces a morphism of \(\Theta\)-categories
\[
    F_A\colon\Mod_A(\EEE)\to\Mod_{F(A)}(\EEE');
\]
see \cite[the discussion following Prop.~1.12]{nuiten2025ThetaCategoriesTannakianDuality}.
For \(B\in\DAlg(\EEE')\), naturality of the module construction in the derived algebra and the counit \(F(G(B))\to B\) give a second morphism of \(\Theta\)-categories.
Their composite is
\begin{equation}
\label{Eq:comparison_module_functor}
    \Phi_B\colon
    \Mod_{G(B)}(\EEE)
    \xrightarrow{F_{G(B)}}
    \Mod_{F(G(B))}(\EEE')
    \xrightarrow{B\otimes_{F(G(B))}(-)}
    \Mod_B(\EEE').
\end{equation}
Its underlying functor sends \(M\) to \(B\otimes_{F(G(B))}F_{G(B)}(M)\).
Since \(\Phi_B\) is a morphism of \(\Theta\)-categories, it is compatible with free derived algebras.
Taking augmentation ideals gives
\begin{equation}
\label{Eq:comparison_LSym}
    \Phi_B\biggl(\bigoplus_{n>0}\LSym_{G(B)}^n(M)\biggr)
    \mathrel{{\cong}}
    \bigoplus_{n>0}\LSym_B^n(\Phi_BM).
\end{equation}

\begin{proposition}
\label{Prop:induced_preanalytic_adjunction}
    The adjunction \(F\dashv G\) induces an adjunction
    \[
        \adjunction{\AnAlg^\pr(\EEE)}{\AnAlg^\pr(\EEE')}{{F^\pr}}{{G^\pr}}
    \]
    which commutes with the forgetful functors to derived algebras.
    {
    \begin{enumerate}[(i)]
        \item For \(\AA\in\AnAlg^\pr(\EEE)\) with underlying derived algebra \(A\) and {pre-analytic} fiber \(\KKK_\AA\), the {pre-analytic} fiber of \({F^\pr}(\AA)\) is the smallest pre-analytic fiber on \(F(A)\) containing \(F_A(\KKK_\AA)\).
        \item {If \(\BB\in\AnAlg^\pr(\EEE')\) has underlying derived algebra \(B\) and pre-analytic fiber \(\KKK_\BB\), then the pre-analytic fiber of \(G^\pr(\BB)\) is}
        \[
            \KKK_{{G^\pr}(\BB)}
            =\{M\in\Mod_{G(B)}(\EEE)\mid\Phi_B(M)\in\KKK_\BB\},
        \]
        where \(\Phi_B\) is defined in~\eqref{Eq:comparison_module_functor}.
    \end{enumerate}
    }
\end{proposition}

\begin{proof}
    Let \(\AA\in\AnAlg^\pr(\EEE)\) have underlying derived algebra \(A\) and {pre-analytic} fiber \(\KKK_\AA\subseteq\Mod_A(\EEE)\).
    Consider the subset
    \[
        {\mathsf{U}}_\AA
        \coloneqq
        \bigl\{\CC\in\AnAlg^\pr(F(A)) \mid
        F_A(K)\in\KKK_\CC\text{ for every }K\in\KKK_\AA\bigr\}.
    \]
    This subset is upward closed and nonempty, since it contains the {pre-analytic} structure whose fiber is all of \(\Mod_{F(A)}(\EEE')\).
    {By Remark~\ref{Rem:individual_preanalytic_bounded}, choose a small family \({\mathsf{S}}_\AA\subseteq\KKK_\AA\) generating \(\KKK_\AA\) under colimits.
    The construction of Lemma~\ref{Lem:uniform_module_compactness}, applied to \(\EEE\) and \(\EEE'\), gives a common uncountable regular cardinal \(\kappa\) satisfying its conclusions for \(\EEE\) and \(\EEE'\).
    By Remark~\ref{Rem:accessible_enlargement}, we may make this choice with \({\mathsf{S}}_\AA\subseteq\Mod_A(\EEE)^\kappa\) and \(F_A({\mathsf{S}}_\AA)\subseteq\Mod_{F(A)}(\EEE')^\kappa\).}
    By Lemma~\ref{Lem:bounded_preanalytic_closure}, there is a smallest pre-analytic structure on \(F(A)\) whose fiber contains \(F_A({\mathsf{S}}_\AA)\); denote it by \({F^\pr}(\AA)\).
    Since \(F_A\) preserves colimits, its fiber contains \(F_A(K)\) for every \(K\in\KKK_\AA\).
    Thus \({F^\pr}(\AA)\) belongs to \({\mathsf{U}}_\AA\), and the final assertion of Lemma~\ref{Lem:bounded_preanalytic_closure} shows that it is the least element of \({\mathsf{U}}_\AA\).

    Conversely, let \(\BB\in\AnAlg^\pr(\EEE')\) have underlying derived algebra \(B\) and {pre-analytic} fiber \(\KKK_\BB\).
    Consider the subset
    \begin{equation}
    \label{Eq:G_an_candidate}
        {\mathsf{D}}_\BB
        \coloneqq
        \bigl\{\CC\in\AnAlg^\pr(G(B)) \mid
        \Phi_B(K)\in\KKK_\BB\text{ for every }K\in\KKK_\CC\bigr\}.
    \end{equation}
    This subset is downward closed and contains the pre-analytic structure with zero fiber.
    Put
    \[
        \mathscr{J}_B
        \coloneqq
        \{M\in\Mod_{G(B)}(\EEE) \mid \Phi_B(M)\in\KKK_\BB\}.
    \]
    If \(\lambda_\BB\colon\Mod_B(\EEE')\to\Mod_\BB^\wedge(\EEE')\) denotes the localization, then \(\mathscr{J}_B\) is the fiber of the colimit-preserving functor \(\lambda_\BB\Phi_B\).
    It is therefore presentable and closed under colimits in \(\Mod_{G(B)}(\EEE)\) by \cite[Prop.~5.5.3.12]{LurieHTT}.
    It is stable because \(\lambda_\BB\Phi_B\) is exact, and it is a tensor ideal because \(\Phi_B\) is symmetric monoidal and \(\KKK_\BB\) is a tensor ideal.

    If \(M\in\mathscr{J}_B\), then equivalence~\eqref{Eq:comparison_LSym} gives
    \[
        \Phi_B\biggl(\bigoplus_{n>0}\LSym_{G(B)}^n(M)\biggr)
        \mathrel{{\cong}}
        \bigoplus_{n>0}\LSym_B^n(\Phi_BM)
        \in\KKK_\BB.
    \]
    Here the final containment follows from the pre-analytic condition for \(\BB\).
    Hence every \(\LSym_{G(B)}^n(M)\) belongs to \(\mathscr{J}_B\), since it is a retract of the direct sum.
    Proposition~\ref{Prop:LSym_condition_trick} therefore shows that \(\mathscr{J}_B\) is the fiber of a pre-analytic structure on \(G(B)\); denote it by \({G^\pr}(\BB)\).
    This {pre-analytic} structure belongs to \({\mathsf{D}}_\BB\), and every element of \({\mathsf{D}}_\BB\) has fiber contained in \(\mathscr{J}_B\).
    Thus it is the greatest element of \({\mathsf{D}}_\BB\).

    It remains to verify the adjunction.
    Fix a morphism \(u\colon F(A)\to B\) in \(\DAlg(\EEE')\), and let \(\widetilde u\colon A\to G(B)\) be its adjoint.
    We use the notation \(u^!\) and \(\widetilde u_!\) from Construction~\ref{Cons:preanalytic_fiber_functor}.
    The morphism \(u\) underlies a morphism \({F^\pr}(\AA)\to\BB\) if and only if \({F^\pr}(\AA)\leq u^!(\BB)\) in \(\AnAlg^\pr(F(A))\).
    Since \({F^\pr}(\AA)\) is the least element of the upward-closed subset \({\mathsf{U}}_\AA\), this is equivalent to \(u^!(\BB)\in{\mathsf{U}}_\AA\).
    By the description of \(u^!\) in Construction~\ref{Cons:preanalytic_fiber_functor}, this amounts to
    \begin{equation}
    \label{Eq:F_an_morphism_condition}
        B\otimes_{F(A)}F_A(K)\in\KKK_\BB
        \qquad
        \text{for every }K\in\KKK_\AA.
    \end{equation}

    On the other hand, \(\widetilde u\) underlies a morphism \(\AA\to {G^\pr}(\BB)\) if and only if \(\widetilde u_!(\AA)\leq {G^\pr}(\BB)\) in \(\AnAlg^\pr(G(B))\).
    Since \({G^\pr}(\BB)\) is the greatest element of the downward-closed subset \({\mathsf{D}}_\BB\), this is equivalent to \(\widetilde u_!(\AA)\in{\mathsf{D}}_\BB\).
    The {pre-analytic} fiber of \(\widetilde u_!(\AA)\) is generated as a localizing tensor ideal by the objects \(G(B)\otimes_AK\) with \(K\in\KKK_\AA\), so the latter condition is equivalent to requiring
    \[
        \Phi_B(G(B)\otimes_AK)\in\KKK_\BB
        \qquad
        \text{for every }K\in\KKK_\AA.
    \]
    There are canonical equivalences
    \[
        \Phi_B(G(B)\otimes_AK)
        \mathrel{{\cong}} B\otimes_{F(G(B))}F_{G(B)}(G(B)\otimes_AK)
        \mathrel{{\cong}} B\otimes_{F(A)}F_A(K),
    \]
    so this is precisely condition (\ref{Eq:F_an_morphism_condition}).
    The adjunction on derived algebras therefore restricts to the desired equivalence of mapping spaces.
    In particular, the assignments \(F^\pr\) and \(G^\pr\) are functorial and define the asserted adjunction.
\end{proof}

\begin{corollary}
\label{Cor:induced_analytic_adjunction}
    The adjunction of Proposition~\ref{Prop:induced_preanalytic_adjunction} induces an adjunction
    \[
        \adjunction{\AnAlg(\EEE)}{\AnAlg(\EEE')}{{F^{\mathrm{an}}}}{{G^{\mathrm{an}}}}.
    \]
    Explicitly,
    \[
        {F^{\mathrm{an}}}(\AA)\coloneqq\bigl({F^\pr}(\AA)\bigr)^\norm,
        \qquad
        {G^{\mathrm{an}}}(\BB)\coloneqq {G^\pr}(\BB).
    \]
\end{corollary}

\begin{proof}
    It is enough to show that \({G^\pr}\) {preserves analytic algebras}.
    Let \(\BB\in\AnAlg(\EEE')\), with underlying derived algebra \(B\) and {pre-analytic} fiber \(\KKK_\BB\).
    The full subcategory
    \[
        \mathscr{J}_B
        \coloneqq
        \{M\in\Mod_{G(B)}(\EEE) \mid \Phi_B(M)\in\KKK_\BB\}
    \]
    is the {pre-analytic} fiber of \({G^\pr}(\BB)\) by {Proposition~\ref{Prop:induced_preanalytic_adjunction}\textup{(ii)}}.

    Since the adjunction \(F\colon\DAlg(\EEE)\rightleftarrows\DAlg(\EEE')\colon G\) commutes with the forgetful functors, the right adjoint to \(\Phi_B\) sends the \(B\)-module \(B\) to the \(G(B)\)-module \(G(B)\).
    Hence, for every \(K\in\mathscr{J}_B\), adjunction gives
    \[
        \Mod_{G(B)}(\EEE)(K,G(B))
        \mathrel{{\cong}}
        \Mod_B(\EEE')(\Phi_B(K),B)
        \mathrel{{\cong}} 0,
    \]
    where the final equivalence follows because \(\Phi_B(K)\in\KKK_\BB\) and \(\BB\) is normalized.
    Thus \(G(B)\) is right orthogonal to \(\mathscr{J}_B\), and Remark~\ref{Rem:Verdier_orthogonality} shows that \({G^\pr}(\BB)\) is normalized.

    Finally, for \(\AA\in\AnAlg(\EEE)\) and \(\BB\in\AnAlg(\EEE')\), Lemma~\ref{Lem:normalization_reflector} and Proposition~\ref{Prop:induced_preanalytic_adjunction} give
    \begin{align*}
        \AnAlg(\EEE')\bigl({F^{\mathrm{an}}}(\AA),\BB\bigr)
        &\mathrel{{\cong}} \AnAlg^\pr(\EEE')\bigl({F^\pr}(\AA),\BB\bigr) \\
        &\mathrel{{\cong}} \AnAlg^\pr(\EEE)\bigl(\AA,{G^\pr}(\BB)\bigr) \\
        &\mathrel{{\cong}} \AnAlg(\EEE)\bigl(\AA,{G^{\mathrm{an}}}(\BB)\bigr),
    \end{align*}
    proving the claim.
\end{proof}

\begin{example}
\label{Ex:DAC_morphism_Theta}
    Let \(F\colon\CCC\to\CCC'\) be a morphism of derived algebraic contexts, with right adjoint \(G\).
    As we now explain, \(F\) naturally underlies a morphism of \(\Theta\)-categories.
    By \cite[Rem.~4.2.25]{RaksitHH}, it induces an adjunction \({F^{\DAlg}}\dashv {G^{\DAlg}}\) on derived algebras which commutes with the forgetful functors to \(\CCC\) and \(\CCC'\).
    Symmetric monoidality gives an adjunction \({F^{\CAlg}}\dashv {G^{\CAlg}}\) on commutative algebras with the same property.

    Write \(U_\CCC\colon\DAlg(\CCC)\to\CCC\) and \(U_{\CCC'}\colon\DAlg(\CCC')\to\CCC'\) for the forgetful functors.
    By \cite[Prop.~4.2.27 and Not.~4.2.28]{RaksitHH}, the functors \(\Theta_\CCC\) and \(\Theta_{\CCC'}\) preserve all limits and colimits, and the forgetful functors \(U_\CCC\) and \(U_{\CCC'}\) are symmetric monoidal.
    In particular, \(\Theta_\CCC\), \(\Theta_{\CCC'}\), and \({F^{\DAlg}}\) are symmetric monoidal for the cocartesian {symmetric monoidal} structures.
    The canonical equivalence \(U_{\CCC'}{F^{\DAlg}}\mathrel{{\cong}} FU_\CCC\) of \cite[Rem.~4.2.25]{RaksitHH} therefore gives a commutative diagram of symmetric monoidal {\(\infty\)-categories}
    \[
    \begin{tikzcd}[column sep=large,row sep=large]
        \DAlg(\CCC) \ar[r,"{F^{\DAlg}}"] \ar[d,"U_\CCC"']
        & \DAlg(\CCC') \ar[d,"U_{\CCC'}"] \\
        \CCC \ar[r,"F"'] & \CCC'.
    \end{tikzcd}
    \]

    In general, if \(\AAA\) is cocartesian, a symmetric monoidal functor \(H\colon\AAA\to\BBB\) admits a unique symmetric monoidal lift \(\widetilde H\) making the following diagram of symmetric monoidal {\(\infty\)-categories} commute, where \(V_\BBB\) is the forgetful functor \cite[Thm.~2.4.3.18 and Rem.~3.2.4.9]{LurieHA}:
    \[
    \begin{tikzcd}[column sep=large]
        & \CAlg(\BBB) \ar[d,"V_\BBB"] \\
        \AAA \ar[ur,"\widetilde H"] \ar[r,"H"'] & \BBB.
    \end{tikzcd}
    \]
    Explicitly, this lift is the composite \(\AAA\mathrel{{\cong}}\CAlg(\AAA)\xrightarrow{\CAlg(H)}\CAlg(\BBB)\).
    The symmetric monoidal refinements of \(\Theta_\CCC\) and \(\Theta_{\CCC'}\) in \cite[Not.~4.2.28]{RaksitHH} are precisely the lifts of \(U_\CCC\) and \(U_{\CCC'}\) obtained in this way.
    Applying the construction to the preceding diagram therefore gives a commutative square
    \[
    \begin{tikzcd}[column sep=large,row sep=large]
        \DAlg(\CCC) \ar[r,"{F^{\DAlg}}"] \ar[d,"\Theta_\CCC"']
        & \DAlg(\CCC') \ar[d,"\Theta_{\CCC'}"] \\
        \CAlg(\CCC) \ar[r,"{F^{\CAlg}}"'] & \CAlg(\CCC'),
    \end{tikzcd}
    \]
    and hence a canonical equivalence \(\alpha\colon {F^{\CAlg}}\Theta_\CCC\mathrel{{\cong}} \Theta_{\CCC'}{F^{\DAlg}}\).

    Let
    \[
        \beta\colon\Theta_\CCC {G^{\DAlg}}
        \longrightarrow {G^{\CAlg}}\Theta_{\CCC'}
    \]
    be its right mate.
    After applying the conservative functor \(V_\CCC\colon\CAlg(\CCC)\to\CCC\), it identifies with the equivalence
    \[
        V_\CCC\Theta_\CCC {G^{\DAlg}}
        \mathrel{{\cong}} U_\CCC {G^{\DAlg}}
        \mathrel{{\cong}} GU_{\CCC'}
        \mathrel{{\cong}} V_\CCC {G^{\CAlg}}\Theta_{\CCC'}.
    \]
    Thus \(\beta\) is an equivalence as well.
    The square of right adjoints commutes and its left mate \(\alpha\) is invertible, so \cite[Lem.~1.8]{nuiten2025ThetaCategoriesTannakianDuality} shows that \(F\) naturally underlies a morphism of \(\Theta\)-categories.
\end{example}

{
\begin{notation}
    We omit the superscripts \(\DAlg\) and \(\CAlg\) from the induced functors when their source and target are clear.
\end{notation}
}

\section{Constructions of localized contexts and analytic rings}
\label{sec:constructions}
We construct derived algebraic contexts from small additive symmetric monoidal categories and from exact categories.
We then give a criterion for obtaining localized contexts from exact categories and compare analytic cotangent complexes with ordinary derivations in an exact category.
\subsection{Derived algebraic context cores}

\begin{definition}
\label{Def:PreCore}
    A \emph{pre-core} is a small additive \(1\)-category equipped with a symmetric monoidal structure whose tensor product is biadditive.
\end{definition}

\begin{definition}
\label{Def:projective_algebraic_core}
A \emph{projective algebraic core} is a pre-core \(\BBB\) in which the coinvariant \(\Sym^n_\BBB(X)\coloneqq X^{\otimes n}_{\Sigma_n}\) exists for every \(X\in\BBB\) and \(n\geq0\), and its quotient map \(q_{X,n}\) induces an isomorphism
\[
\Hom_\BBB(T,X^{\otimes n})_{\Sigma_n}
\xrightarrow{\cong}
\Hom_\BBB(T,\Sym^n_\BBB(X))
\]
for every \(T\in\BBB\).
Thus the coinvariant remains a coinvariant after applying \(\Hom_\BBB(T,-)\).
\end{definition}

\begin{construction}
\label{Cons:DAC_envelope}
    Let \(\BBB\) be a pre-core.
    Define
    \[
        \CCC_{\BBB,\geq 0}\coloneqq \PPP_\Sigma(\BBB),
        \qquad
        \CCC_{\BBB}\coloneqq \Sp(\PPP_\Sigma(\BBB)).
    \]
    {Here \(\PPP_\Sigma(\BBB)\) is the \(\infty\)-category of space-valued presheaves on \(\BBB\) preserving finite products.}
    Since \(\BBB\) is additive, \(\CCC_{\BBB,\geq 0}\) is Grothendieck prestable and \cite[Rem.~C.1.5.9]{LurieSpectral} gives equivalences
    \[
        \CCC_{\BBB,\geq 0}
        \mathrel{{\cong}}
        \Fun^\pi(\BBB^\op,\Sp_{\geq 0}),
        \qquad
        \CCC_{\BBB}
        \mathrel{{\cong}}
        \Fun^\pi(\BBB^\op,\Sp).
    \]
    Here and below, \(\Fun^\pi(-,-)\) denotes finite-product-preserving functors, and \(\Fun^\oplus(-,-)\) denotes additive functors.
The same reference gives
    \[
        \CCC_{\BBB}^{\heartsuit}
        \mathrel{{\cong}}
        \Fun^\pi(\BBB^\op,\Sp^\heartsuit)
        \mathrel{{\cong}}
        \Fun^{\oplus}(\BBB^\op,\Ab).
    \]
    Using \cite[Prop.~C.1.4.1]{LurieSpectral} and its proof, we equip \(\CCC_{\BBB}\) with the \(t\)-structure associated to the Grothendieck prestable {\(\infty\)-category} \(\CCC_{\BBB,\geq 0}\); its connective part is \(\CCC_{\BBB,\geq 0}\), and for the stabilization this is the right-complete choice \cite[Rem.~C.1.2.10]{LurieSpectral}.
With this \(t\)-structure, we regard \(\BBB\) as a full subcategory of \(\CCC_{\BBB}^{\heartsuit}\) through the Yoneda embedding.
\end{construction}

\begin{proposition}\label{prop:projcoreQ}
    Let \(\BBB\) be a pre-core.
Suppose that, for every \(X\in\BBB\) and every \(n\ge 0\), the coinvariant
    \[
        \Sym^n_\BBB(X)\coloneqq X^{\otimes n}_{\Sigma_n}
    \]
    exists in \(\BBB\).
If \(\BBB\) is \(\mathbb{Q}\)-linear, then \(\BBB\) is a projective algebraic core.
\end{proposition}

\begin{proof}
Consider an action of a finite group \(G\) on \(B\in\BBB\) for which the coinvariant \(B_G\) exists, and write \(q\colon B\to B_G\) for the quotient map.
The averaging idempotent \(e=\frac{1}{|G|}\sum_{g\in G}g\) factors uniquely as \(s q\) for \(s\colon B_G\to B\).
Since \(q e=q\) and \(q\) is an epimorphism, \(q s=\mathrm{id}_{B_G}\).
Thus composition with \(q\) induces a surjection \(\Hom_\BBB(T,B)_G\to\Hom_\BBB(T,B_G)\) for every \(T\in\BBB\).
If \(q f=0\), then \(e f=s q f=0\) and
\[
f=(1-e)f=\frac{1}{|G|}\sum_{g\in G}(f-gf).
\]
Hence the class of \(f\) in \(\Hom_\BBB(T,B)_G\) is zero, proving injectivity.
Apply this to \(B=X^{\otimes n}\) and \(G=\Sigma_n\).
\end{proof}

\begin{proposition}
\label{Prop:DAC_envelope}
    Let \(\BBB\) be a projective algebraic core.
    The {\(\infty\)-category} \(\CCC_{\BBB}\) of Construction~\ref{Cons:DAC_envelope}, together with the subcategory \(\BBB\subseteq \CCC_{\BBB}^{\heartsuit}\), is a derived algebraic context.
\end{proposition}

\begin{proof}
The representables are compact projective generators of \(\PPP_\Sigma(\BBB)\), closed under finite coproducts.
Since the tensor product on \(\BBB\) is biadditive, Day convolution equips \(\PPP_\Sigma(\BBB)\) with a symmetric monoidal structure whose tensor product preserves colimits in each variable separately and for which Yoneda is symmetric monoidal \cite[Prop.~4.8.1.10]{LurieHA}.
Its stabilization \(\CCC_\BBB\) is presentably symmetric monoidal, and the functor \(\Sigma^\infty\colon\PPP_\Sigma(\BBB)\to\CCC_\BBB\) is symmetric monoidal \cite[Thm.~5.1]{GepnerUniversality}.
By Construction~\ref{Cons:DAC_envelope}, the functor \(\Sigma^\infty\) identifies \(\PPP_\Sigma(\BBB)\) with the connective part of \(\CCC_\BBB\).
Thus the unit is connective and the connective part is closed under tensor products.
By \cite[Prop.~C.1.4.1]{LurieSpectral}, the coconnective part is closed under filtered colimits.
The \(t\)-structure is therefore compatible in the sense of Definition~\ref{Def:compatible_t_structure}.

By Construction~\ref{Cons:DAC_envelope}, the heart is the category of additive presheaves \(\Fun^\oplus(\BBB^{\mathrm{op}},\Ab)\), with colimits computed objectwise.
For \(X,T\in\BBB\) and \(n\geq0\), symmetric monoidality of Yoneda and the projectivity condition give
\[
\Sym^n_{\CCC_\BBB^\heartsuit}(yX)(T)
\cong\Hom_\BBB(T,X^{\otimes n})_{\Sigma_n}
\cong\Hom_\BBB(T,\Sym^n_\BBB(X)).
\]
Hence \(\Sym^n_{\CCC_\BBB^\heartsuit}(yX)\cong y\Sym^n_\BBB(X)\), so the representables are closed under symmetric powers in the heart.
Together with right completeness from Construction~\ref{Cons:DAC_envelope}, these are the conditions of Definition~\ref{dc--df--context}.
\end{proof}

\begin{proposition}\label{Prop:core_retract_invariance}
    Let \(\overline{\BBB}\) be a projective algebraic core, and let \(\BBB\subseteq\overline{\BBB}\) be a full symmetric monoidal additive subcategory.
    In particular, \(\BBB\) is a pre-core.
    Suppose that any \(\overline{B}\in\overline{\BBB}\) is a retract of an object \(B\) of \(\BBB\).
The inclusion \(\BBB\subseteq\overline{\BBB}\) induces a \(t\)-exact symmetric monoidal equivalence \(\CCC_{\BBB}\mathrel{{\cong}}\CCC_{\overline{\BBB}}\).
\end{proposition}
\begin{proof}
    It suffices to prove the equivalence of connective parts.
The inclusion \(\BBB\rightarrow\overline{\BBB}\) induces a fully faithful functor
\[
i:\mathscr{C}_{\BBB,\ge0}\rightarrow\mathscr{C}_{\overline{\BBB},\ge0}
\]
by extending by sifted colimits.
The functor \(i\) is symmetric monoidal by the universal property of Day convolution \cite[Prop.~4.8.1.10(4)]{LurieHA}.
This functor admits a right adjoint \(R\), that is just given by restriction.
We need to show that \(R\) is conservative.
Let \(\eta:F\rightarrow G\) be a natural transformation in \(\Fun^\pi(\overline{\BBB}^\op,\mathscr{S}\mathrm{p}_{\ge0})\) such that \(\eta|_{\BBB}\) is an equivalence.
Let \(\overline{B}\) be an object of \(\overline{\BBB}\).
There is \(B\in\BBB\) such that \(\overline{B}\) is a retract of \(B\).
Then \(\eta_{\overline{B}}\) is a retract of \(\eta_{B}\), and hence is an equivalence.
Hence, \(\eta\) is an equivalence.
Stabilizing \(i\) gives a symmetric monoidal equivalence \(\CCC_{\BBB}\mathrel{{\cong}}\CCC_{\overline{\BBB}}\) which identifies the connective parts and is therefore \(t\)-exact.
\end{proof}

{
\begin{example}\label{Ex:discrete_module_context_failure}
The hypothesis of Example~\ref{Ex:localized_context_modules} cannot be omitted.
Let \(\BBB\) be the full additive category of \(\mathbb Q[t]\)-modules of the form \(\mathbb Q[t]^r\oplus\mathbb Q^s\), where \(\mathbb Q\) is a \(\mathbb Q[t]\)-module via \(t\mapsto0\), with its ordinary tensor product over \(\mathbb Q[t]\).
It is closed under ordinary symmetric powers, so Propositions~\ref{prop:projcoreQ} and~\ref{Prop:DAC_envelope} give the derived algebraic context \(\CCC_\BBB\).
The derived quotient \(A\coloneqq\un_{\CCC_\BBB}//(t)\) is discrete, since multiplication by \(t\) on the tensor unit \(\mathbb Q[t]\) is injective in \(\CCC_\BBB^\heartsuit\).
Since \(t\) acts as zero on \(\mathbb Q\), we have
\[
    A\otimes\mathbb Q\mathrel{{\cong}}\mathbb Q\oplus\mathbb Q[1].
\]
This free \(A\)-module is compact projective in \(\Mod_A(\CCC_\BBB)_{\geq0}\),
hence \(\Mod_A(\CCC_\BBB)\) is not a derived algebraic context.
\end{example}
}

\subsection{Some localization results}

Recall that a small family \(\{G_\alpha\}\) in a Grothendieck abelian category \({\mathscr{A}}\) is a family of \emph{generators} if every object of \({\mathscr{A}}\) admits an epimorphism from a small coproduct of objects in this family.

\begin{lemma}[{\cite[Thm.~C.2.2.1]{LurieSpectral}}]\label{Lem:heart_Gabriel_Popescu}
    Let \({\mathscr{A}}\) be a Grothendieck abelian category, and let \(\BBB\subseteq {\mathscr{A}}\) be a small full additive subcategory whose objects form generators.
Then the restricted Yoneda functor
    \[
        R\colon
        {\mathscr{A}}
        \to
        \Fun^\oplus(\BBB^\op,\Ab),
        \qquad
        M\mapsto {\mathscr{A}}(-,M)|_{\BBB}
    \]
    is fully faithful and admits an exact left adjoint
    \[
        L\colon
        \Fun^\oplus(\BBB^\op,\Ab)
        \to
        {\mathscr{A}}
    \]
    which sends the representable \(\BBB(-,B)\) to \(B\in{\mathscr{A}}\).
In particular, \(L\) exhibits \({\mathscr{A}}\) as an exact localization of \(\Fun^\oplus(\BBB^\op,\Ab)\).
\end{lemma}

\begin{lemma}\label{Lem:char_zero_LSym_condition}
    Let \(\CCC\) be a \(\mathbb Q\)-linear derived algebraic context and let
    \[
        L\colon \CCC\to\EEE
    \]
    be a symmetric monoidal localization.
Then \(L\) satisfies the \(\LSym\)-condition of Definition~\ref{Def:LocCont}.
\end{lemma}

\begin{proof}
    By the same argument as in Proposition~\ref{Prop:LSym_condition_trick}, it suffices to show that \(\LSym^n_\CCC(X)\) lies in \(\ker(L)\) for every \(X\in\ker(L)\) and every \(n>0\).

    We first identify \(\LSym^n_\CCC\) with the symmetric power functor \(X\mapsto X^{\otimes n}_{h\Sigma_n}\).
Both functors preserve sifted colimits and are excisively polynomial, so by \cite[Prop.~4.2.15]{RaksitHH} it is enough to compare them on the compact projective generators \(\CCC^0\).
If \(P\in\CCC^0\), then \(P^{\otimes n}\) lies in the heart.
Since \(\CCC\) is \(\mathbb Q\)-linear, coinvariants for the finite group \(\Sigma_n\) are exact on the heart.
Hence \(P^{\otimes n}_{h\Sigma_n}\) is discrete and identifies with \(\Sym^n_{\CCC^\heartsuit}(P)\).
This is precisely the defining agreement of \(\LSym^n_\CCC\) with symmetric powers on the generators.

    For \(X\in\ker(L)\), symmetric monoidality and preservation of colimits give
    \[
        L\LSym^n_\CCC(X)
        \mathrel{{\cong}}
        L(X)^{\otimes n}_{h\Sigma_n}
        \mathrel{{\cong}} 0.
    \]
    Thus \(\LSym^n_\CCC(X)\in\ker(L)\), as required.
\end{proof}

\begin{proposition}\label{prop:Qlinearloc}
    Let \(\CCC\) be a \(\mathbb Q\)-linear derived algebraic context, and let
    \[
        \adjunction{\CCC}{\EEE}{L}{i}
    \]
    be a localization onto a presentable stable {\(\infty\)-category} \(\EEE\) endowed with a right-complete \(t\)-structure.
Suppose that \(L\) is \(t\)-exact and that \(\ker(L)\) is a tensor ideal.
Then \(L\) exhibits \(\EEE\) as a localized context over \(\CCC\).
\end{proposition}

\begin{proof}
    By Remark~\ref{Rem:monoidal_mapping}, the tensor-ideal condition gives \(\EEE\) a unique presentably symmetric monoidal structure for which \(L\) is symmetric monoidal.

    The result follows from Lemma~\ref{Lem:char_zero_LSym_condition}.
\end{proof}

\subsection{Quasi-elementary exact categories}\label{subsec:quasi-elementary-dac}

In \S\ref{subsec:quasi-elementary-dac}--\ref{subsec:exact_localizations}, we construct derived algebraic contexts and localized contexts from exact 1-categories.
In this subsection, we first study the associated derived {\(\infty\)-categories} of quasi-elementary exact 1-categories.

 \begin{remark}[Conventions for this section]\label{Rem:exact_category_conventions}
{For exact and model categories, constructions are \(1\)-categorical unless stated otherwise.}
We write an exact category simply as \(\mathpzc{E}\), suppressing the class \({\mathsf{Q}}\) of exact sequences from the notation.
 \end{remark}

\begin{definition}\label{Def:quasi_elementary_exact}
\begin{enumerate}
    \item
    An exact category \(\mathpzc{E}\) is said to have \textit{enough projectives} if every object \(X \in \mathpzc{E}\) admits an admissible epimorphism \(P \to X\) with \(P\) projective \cite[Def.~2.57]{kellyexact}.
    \item
    A set \({\mathsf{P}}\) of objects of an exact category \(\mathpzc{E}\) is called a \textit{projective generating set} if each \(P \in {\mathsf{P}}\) is projective and every object \(X \in \mathpzc{E}\) admits an admissible epimorphism
    \[
        \bigoplus_{i \in I} P_i \to X
    \]
    with \(I\) small and \(P_i \in {\mathsf{P}}\) for all \(i \in I\) \cite[Def.~2.92]{kellyexact}.
    \item
    A complete and cocomplete exact category \(\mathpzc{E}\) is said to be \textit{quasi-elementary} if it admits a projective generating set \({\mathsf{P}}\) such that, for every \(P\in{\mathsf{P}}\), the functor
    \[
        \mathpzc{E}(P,-)\colon\mathpzc{E}\to\Ab
    \]
    commutes with arbitrary direct sums \cite[Def.~2.97(8)]{kellyexact}.
    We call a projective object with this property \emph{small projective}.
    \item
    A complete and cocomplete exact category \(\mathpzc{E}\) is \textit{elementary} if it has a compact projective generating set \cite[Def.~2.97(7)]{kellyexact}.
Recall that \(P\) is compact if \(\mathpzc{E}(P,-)\) commutes with filtered colimits; such objects are called \emph{tiny} in \cite[Def.~2.96(5), (7), and (8)]{kellyexact}.
\end{enumerate}

\end{definition}

\begin{remark}
    A projective generating set implies enough projectives, since small coproducts of projective objects are projective.
The converse might fail for set-theoretic reasons.
\end{remark}

Note that an abelian category is elementary (with respect to its standard exact structure) if and only if it is quasi-elementary.

\begin{notation}\label{not:small_projective_generators}
{For the remainder of this subsection, let \(\mathpzc E\) be a quasi-elementary exact category and fix a small full subcategory \(\mathscr P\subseteq\mathpzc E\) whose objects form a set of small projective generators, closed under finite direct sums (which we can always arrange by adjoining these sums).}
\end{notation}

\begin{proposition}\label{prop:exactsums}
    Arbitrary direct sums in \(\mathpzc E\) are exact.
\end{proposition}
\begin{proof}
The projective generators detect admissible short exact sequences and commute with direct sums, so the assertion follows from exactness of direct sums in \(\Ab\); see \cite[Cor.~2.95]{kellyexact}.
\end{proof}

By \cite[Thm.~4.59, Prop.~4.60, Thms.~4.65 and~4.76]{kellyexact}, the projective model structure exists on the categories of non-negatively graded complexes \(\mathrm{Ch}_{\ge0}(\mathpzc{E})\), of unbounded complexes \(\mathrm{Ch}(\mathpzc{E})\), and of simplicial objects \(\mathrm{s}\mathpzc{E}\).
Throughout this section, we equip these categories with their projective model structures unless otherwise specified.
We write
\[
    \mathscr{E}_{\ge0}\coloneqq (\mathrm{s}\mathpzc{E})_{\infty},\qquad
    \sCh_{\ge0}(\mathpzc{E})\coloneqq \mathrm{Ch}_{\ge0}(\mathpzc{E})_{\infty},\qquad
    \sCh(\mathpzc{E})\coloneqq \mathrm{Ch}(\mathpzc{E})_{\infty}
\]
for the {\(\infty\)-categories} presented by these projective model structures.
The Dold--Kan equivalence of Remark~\ref{rem:modelprops}(ii) identifies \(\mathscr{E}_{\ge0}\) with \(\sCh_{\ge0}(\mathpzc{E})\).

\begin{remark}\label{rem:modelprops}
We record the properties of the projective model structures that we use.
\begin{enumerate}
\item
They admit homotopy limits and colimits, and \(\sCh(\mathpzc E)\) is stable, with suspension \([1]\) \cite[Prop.~4.48]{kellyexact}.
Presentability will follow from Lemmas~\ref{lem:equivsiftedinfty} and~\ref{lem:replacebyabelian}.
\item
The Dold--Kan equivalence
\[
\adjunction{\mathrm{Ch}_{\geq0}(\mathpzc E)}{\mathrm{s}\mathpzc E}{\Gamma}{N}
\]
interchanges the projective model structures \cite[Rem.~4.74 and Thm.~4.77]{kellyexact}.
\item
The functors \(\Gamma,N\) are exact for the degreewise and levelwise exact structures \cite[Prop.~4.83]{kellyexact}.
They interchange degreewise and levelwise projective objects: \(\Gamma\) uses finite direct sums, while \(N\) is a retract of the unnormalized chain complex functor.
\item
Pushouts along levelwise admissible monomorphisms in \(\mathrm{s}\mathpzc E\) compute homotopy pushouts \cite[Cor.~4.85]{kellyexact}.
\item
In \(\mathrm{Ch}_{\geq0}(\mathpzc E)\), cofibrations are degreewise admissible monomorphisms with projective cokernel in every degree \cite[Thm.~4.65]{kellyexact}.
By (ii) and (iii), cofibrations in \(\mathrm{s}\mathpzc E\) are precisely the levelwise admissible monomorphisms with levelwise projective cokernel.
These maps are levelwise split monomorphisms.
\item
A morphism \(f\) in \(\mathrm{s}\mathpzc E\) is a fibration (resp.\ weak equivalence) precisely when \(\underline{\Hom}(P,f)\) is so in simplicial abelian groups for every projective generator \(P\) \cite[Thm.~4.76]{kellyexact}.
Here \(\underline{\Hom}(P,X)_n=\Hom_{\mathpzc E}(P,X_n)\).
In particular, every object of \(\mathrm{s}\mathpzc E\) is fibrant.
\item
The model structure is simplicial \cite[Thm.~6.3]{christensen2002quillen}.
For a simplicial set \(S\) and \(X\in \mathrm{s}\mathpzc E\), its tensor is given by \((S\otimes X)_n=\bigoplus_{s\in S_n}X_n\).
The simplicial mapping object is \(\underline{\Hom}(X,Y)_n=\Hom_{\mathrm{s}\mathpzc E}(\Delta[n]\otimes X,Y)\).
\item
For cofibrant \(X\) and arbitrary \(Y\), the mapping space \(\mathscr E_{\geq0}(X,Y)\) is represented by \(\underline{\Hom}(X,Y)\).
For a projective \(P\) viewed as a constant simplicial object, this agrees with \(\underline{\Hom}(P,Y)\) in (vi).
\item
A complex \(P\in\mathrm{Ch}(\mathpzc E)\) is \emph{dg-projective} if each \(P_n\) is projective and every chain map from \(P\) to an acyclic complex is null-homotopic \cite[Def.~4.19(3),(5)]{kellyexact}.
These are precisely the cofibrant objects of \(\mathrm{Ch}(\mathpzc E)\) \cite[Thm.~4.11(1) and proof of Thm.~4.59]{kellyexact}.
\end{enumerate}
\end{remark}

 \begin{lemma}\label{lem:equivsiftedinfty}
There is a canonical equivalence
\[
\PPP_{\Sigma}({\mathscr{P}})\mathrel{{\cong}}\mathscr{E}_{\ge0}.
\]
\end{lemma}

\begin{proof}
This follows from \cite[Prop.~4.26]{kelly2022AnalyticHochschildKostantRosenbergTheorema} and \cite[Prop.~5.5.8.22]{LurieHTT}.
\end{proof}

\begin{remark}\label{Rem:projectivity_conventions}
Unlike compactness, projectivity need not agree between an ordinary category and its nerve \cite[Ex.~5.5.8.21]{LurieHTT}.
By Lemma~\ref{lem:equivsiftedinfty} and \cite[Prop.~5.5.8.25]{LurieHTT}, the small projectives of \(\mathpzc E\) identify with the compact projectives of \(\mathscr E_{\geq0}\); if \(\mathpzc E\) is elementary, these are also precisely the compact projectives of \(\mathpzc E\).
\end{remark}

Write \(\mathrm D(\mathpzc E)\) for the classical derived category of \(\mathpzc E\), obtained by {\(1\)-categorically} inverting quasi-isomorphisms in \(\mathrm{Ch}(\mathpzc E)\).
The projective model structure has quasi-isomorphisms as weak equivalences \cite[Def.~4.57]{kellyexact}, so \(\Ho(\sCh(\mathpzc E))\mathrel{{\cong}}\mathrm D(\mathpzc E)\).
The left \(t\)-structure of \cite[Prop.~3.5]{henrardLeftHeartExact2022} therefore defines a \(t\)-structure on \(\sCh(\mathpzc E)\).
We write \(\sCh^L_{\geq0}(\mathpzc E)\) for its connective part and \(\tau^L_{\geq0}\) for its connective truncation.
By \cite[Def.~3.1]{henrardLeftHeartExact2022}, this truncation is induced by the following functor on complexes, which we also denote by \(\tau^L_{\geq0}\):

      \begin{equation}\label{eq:left_t_truncation}
        \xymatrix{
       \tau^{L}_{\ge0}X\ar[d] & \cdots \ar[r] &  X_{2}\ar[d]\ar[r] & X_{1}\ar[d]\ar[r] & \ker(d_0^X)\ar[d]\ar[r] & 0\ar[d]\ar[r] & \cdots\\
       X & \cdots \ar[r] &  X_{2}\ar[r] & X_{1}\ar[r] & X_{0}\ar[r] & X_{-1}\ar[r] & \cdots .
        }
    \end{equation}

The objects of \(\sCh^L_{\geq0}(\mathpzc E)\) are precisely those \(X\in\sCh(\mathpzc E)\) for which the natural map \(\tau^L_{\geq0}X\to X\) is an equivalence.

    \begin{proposition}\label{prop:left_t_connective_part}
        We obtain a Quillen adjunction
        \[
        \adjunction{\mathrm{Ch}_{\ge0}(\mathpzc{E})}{\mathrm{Ch}(\mathpzc{E})}{i}{\tau^{L}_{\ge0}}.
        \]
Writing \(\mathbf{i}\) for the induced left derived functor, in the adjunction of {\(\infty\)-categories}
           \[
           \adjunction{\sCh_{\ge0}(\mathpzc{E})}{\sCh(\mathpzc{E})}{\mathbf{i}}{\tau^{L}_{\ge0}}
           \]
the left adjoint is fully faithful, and its essential image is \(\sCh_{\ge0}^{L}(\mathpzc{E})\).
    \end{proposition}

    \begin{proof}
The inclusion \(i\) and \(\tau_{\geq 0}^L\) form the Quillen adjunction of \cite[Prop.~4.25]{kelly2022AnalyticHochschildKostantRosenbergTheorema}.
Its derived left adjoint is fully faithful with essential image \(\sCh^L_{\geq0}(\mathpzc E)\), since \cite[Cor.~4.23]{kelly2022AnalyticHochschildKostantRosenbergTheorema} identifies the projective \(t\)-structure with the left \(t\)-structure.
\end{proof}

The \(1\)-categorical free sifted cocompletion \(\mathrm P_\Sigma({\mathscr{P}})\coloneqq\Fun^\oplus({\mathscr{P}}^{\mathrm{op}},\Ab)\) has the analogous adjunction
\begin{equation}\label{eq:psigma-exact-adjunction}
\adjunction{\mathrm P_\Sigma({\mathscr{P}})}{\mathpzc E}{L}{R},
\qquad R(M)=\Hom_{\mathpzc E}(-,M)|_{{\mathscr{P}}}.
\end{equation}
Here \(L\) extends the inclusion of \({\mathscr{P}}\) and preserves colimits.
Applying \(L,R\) degreewise gives adjunctions on nonnegative and unbounded complexes.
The category \(\mathrm P_\Sigma({\mathscr{P}})\) is abelian, with limits and colimits computed objectwise.
Evaluation therefore preserves epimorphisms and filtered colimits, so by Yoneda the representables are compact projective.
Every additive presheaf is a quotient of a coproduct of representables, so they form a projective generating set.
We thus conclude:

\begin{proposition}
The category \(\mathrm P_\Sigma({\mathscr{P}})\) is an elementary abelian category.
\end{proposition}

\begin{lemma}\label{lem:replacebyabelian}
The adjunctions
    \[
  \adjunction{\mathrm{Ch}(\mathrm{P}_{\Sigma}({\mathscr{P}}))}{\mathrm{Ch}(\mathpzc{E})}{L}{R}
  \]
    and
      \[
      \adjunction{\mathrm{Ch}_{\ge0}(\mathrm{P}_{\Sigma}({\mathscr{P}}))}{\mathrm{Ch}_{\ge0}(\mathpzc{E})}{L}{R}
    \]
    are Quillen equivalences.
Writing \(\mathbf{L}\) and \(\mathbf{R}\) for the induced derived functors, the induced equivalence of {\(\infty\)-categories}
    \[
    \adjunction{\sCh(\mathrm{P}_{\Sigma}({\mathscr{P}}))}{\sCh(\mathpzc{E})}{\mathbf{L}}{\mathbf{R}}
    \]
    interchanges the usual abelian \(t\)-structure on the left-hand side with the left \(t\)-structure.
\end{lemma}

\begin{proof}
The functor \(R\) is right Quillen: the projective generators detect fibrations and weak equivalences on both sides, and \(\Hom_{\mathrm P_\Sigma({\mathscr{P}})}(P,R(-))=\Hom_{\mathpzc E}(P,-)\).
It also preserves all weak equivalences, by \cite[Cor.~2.95]{kellyexact}.
Let \(X\in\mathrm{Ch}(\mathrm P_\Sigma({\mathscr{P}}))\) be cofibrant, hence dg-projective by Remark~\ref{rem:modelprops}(ix).
Since every complex in \(\mathrm{Ch}(\mathpzc E)\) is fibrant, the derived unit at \(X\) is represented by \(X\to RLX\).
Each \(X_n\) is projective, hence a retract of a sum of representables.
The unit is an isomorphism on representables and on their sums, since \(R\) preserves sums by smallness of the generators.
It is therefore an isomorphism on each \(X_n\), and hence on \(X\).
Since the projective generators detect weak equivalences, \(R\) also reflects weak equivalences.
This proves the unbounded Quillen equivalence; the nonnegative case has the same proof.

Since \(R\) preserves kernels, there is a natural isomorphism \(R\tau_{\geq0}^{L}\cong\tau_{\geq0}R\), compatibly with the canonical truncation maps.
Both functors preserve weak equivalences, so the derived equivalence identifies the connective parts, and therefore the \(t\)-structures.
\end{proof}

\begin{proposition}\label{prop:tcompatibleelementaryabelian}
    {Let \(\mathpzc{A}\) be an elementary abelian category with a small full subcategory \(\mathscr P\subseteq\mathpzc A\) whose objects form a set of compact projective generators.}
Then the standard \(t\)-structure on \(\sCh(\mathpzc{A})\) is both left and right complete, and \(\sCh_{\le0}(\mathpzc{A})\) is closed under filtered colimits in \(\sCh(\mathpzc{A})\).
Finally, the objects of \({\mathscr{P}}\) are compact projectives in \(\sCh_{\ge0}(\mathpzc{A})\).
\end{proposition}

\begin{proof}
    By \cite[Prop.~2.101]{kellyexact}, filtered colimits in \(\mathpzc{A}\) are exact.
Thus \(\mathpzc{A}\) is a Grothendieck abelian category, and \cite[Prop.~1.3.5.21(3)]{LurieHA} implies that the standard \(t\)-structure on \(\sCh(\mathpzc{A})\) is right complete and that \(\sCh_{\le0}(\mathpzc{A})\) is closed under filtered colimits.

    Since homology detects zero objects in \(\sCh(\mathpzc{A})\), left completeness follows from \cite[Prop.~1.2.1.19]{LurieHA} once we know that products are exact.
    Applying \(\Hom(P,-)\), for every \(P\in{\mathscr{P}}\), reduces exactness of products to exactness of products in \(\Ab\), since these functors preserve products and jointly detect exact sequences.

Without loss of generality, assume that \({\mathscr{P}}\) is closed under finite direct sums.
Then Lemma~\ref{lem:equivsiftedinfty} and the Dold--Kan equivalence recalled in Remark~\ref{rem:modelprops} identify \(\sCh_{\ge0}(\mathpzc{A})\) with \(\PPP_{\Sigma}({\mathscr{P}})\).
Under this identification the objects of \({\mathscr{P}}\) are the representables, hence compact projective.
\end{proof}

\subsection{Derived algebraic contexts from exact categories}

We now consider symmetric monoidal structures on exact categories.

\begin{definition}\label{Def:projectively_monoidal}
    A \textit{projectively symmetric monoidal exact category} is an exact category \(\mathpzc{E}\), equipped with a closed symmetric monoidal structure \((\un,\otimes,\Map_{\mathpzc E}(-,-))\) such that \(P\otimes P'\) is small projective whenever \(P\) and \(P'\) are small projective, the unit is a small projective, and projectives are flat.
A projectively symmetric monoidal exact category whose underlying exact category is quasi-elementary will be called a \textit{projectively symmetric monoidal quasi-elementary exact category}.
\end{definition}

\begin{lemma}
    Suppose that \(\mathpzc{E}\) is a projectively symmetric monoidal quasi-elementary exact category.
Then the projective model structures on \(\mathrm{s}\mathpzc{E}\), \(\mathrm{Ch}_{\ge0}(\mathpzc{E})\), and \(\mathrm{Ch}(\mathpzc{E})\) are symmetric monoidal and satisfy the monoid axiom.
\end{lemma}
\begin{proof}
Every projective is a retract of a coproduct of small projectives, so projectives are closed under tensor products.
Since the unit is projective and admissible short exact sequences of projectives split, \cite[Def.~4.53 and Prop.~4.55]{kellyexact} applied to the projective cotorsion pair gives symmetric monoidality for the projective model structures on complexes.
Symmetric monoidality in the simplicial case is \cite[Thm.~3.1.40]{DANG}.

For either category of complexes, let \(f\colon X\to Y\) be an acyclic cofibration, with cokernel \(C\).
Then \(C\) is acyclic and dg-projective, hence contractible.
By \cite[Prop.~2.111]{kellyexact}, \(C\) is projective as a complex, so \(f\) is isomorphic to the inclusion \(X\to X\oplus C\).
The Dold--Kan equivalence of Remark~\ref{rem:modelprops}(ii)--(iii) gives the same description for acyclic cofibrations in \(\mathrm{s}\mathpzc E\), with \(C\) simplicially contractible.

For any object \(Z\), the map \(f\otimes Z\) is therefore a split inclusion with contractible complement \(C\otimes Z\), since tensoring preserves chain homotopies and simplicial homotopies.
Pushouts preserve these split inclusions and their complements, and a transfinite composite is again a split inclusion with complement the coproduct of the successive complements.
Since coproducts of contractible objects are contractible, all these maps are weak equivalences.
This proves the monoid axiom.
\end{proof}

By \cite[Ex.~4.1.7.6]{LurieHA}, we equip the associated {\(\infty\)-categories} \(\mathscr E_{\geq0}\), \(\sCh_{\geq0}(\mathpzc E)\), and \(\sCh(\mathpzc E)\) with the induced closed symmetric monoidal structures.

\begin{remark}
   It is in fact true that the tensor product of any two projectives in a projectively symmetric monoidal quasi-elementary exact category is projective.
For each such exact category, we may choose \(\mathscr P\) as in Notation~\ref{not:small_projective_generators} to contain the tensor unit and be closed under tensor products.
We make this choice throughout this subsection.
\end{remark}

 Day convolution equips the {\(\infty\)-category} \(\PPP_{\Sigma}({\mathscr{P}})\) with a closed symmetric monoidal structure.
\begin{lemma}
    Let \(\mathpzc{E}\) be a projectively symmetric monoidal quasi-elementary exact category.
Then the equivalence of Lemma~\ref{lem:equivsiftedinfty}
    \[
    \PPP_{\Sigma}({\mathscr{P}})\mathrel{{\cong}}\mathscr{E}_{\ge0}
    \]
    is symmetric monoidal.
\end{lemma}

\begin{proof}
The inclusion \({\mathscr{P}}\to\mathscr E_{\geq0}\) is symmetric monoidal and preserves finite coproducts, since it is induced by the inclusion of \({\mathscr{P}}\) as constant cofibrant simplicial objects.
By \cite[Prop.~4.8.1.10]{LurieHA}, it extends to a colimit-preserving symmetric monoidal functor \(\PPP_\Sigma({\mathscr{P}})\to\mathscr E_{\geq0}\).
Its underlying functor is the colimit-preserving extension used in Lemma~\ref{lem:equivsiftedinfty}, hence is an equivalence.
\end{proof}

\begin{proposition}\label{prop:left_t_compatible_exact}
    Let \(\mathpzc E\) be a quasi-elementary exact category which is projectively symmetric monoidal.
The left \(t\)-structure on \(\sCh(\mathpzc E)\) is compatible in the sense of Definition~\ref{Def:compatible_t_structure}.
\end{proposition}

\begin{proof}
The inclusion \(i\colon\mathrm{Ch}_{\geq0}(\mathpzc E)\to\mathrm{Ch}(\mathpzc E)\) is symmetric monoidal and is left Quillen by Proposition~\ref{prop:left_t_connective_part}.
Hence its left derived functor \(\mathbf i\colon\sCh_{\geq0}(\mathpzc E)\to\sCh(\mathpzc E)\) is symmetric monoidal by \cite[Prop.~4.1.7.4]{LurieHA}.
By Proposition~\ref{prop:left_t_connective_part}, this functor is fully faithful with essential image \(\sCh^L_{\geq0}(\mathpzc E)\), so the left connective part contains the unit and is closed under tensor products.
The coconnective part is closed under filtered colimits by Lemma~\ref{lem:replacebyabelian} and Proposition~\ref{prop:tcompatibleelementaryabelian}.
\end{proof}

\begin{remark}\label{rem:psigma-day-L-symmetric}
Since we assumed that \({\mathscr{P}}\) is closed under the tensor product and contains the identity, there is an induced closed symmetric monoidal structure on \(\mathrm{P}_{\Sigma}({\mathscr{P}})\) given by Day convolution.
{With the objects of \(\mathscr P\) as compact projective generators, \(\mathrm{P}_{\Sigma}(\mathscr P)\) is now a symmetric monoidal elementary abelian category.}
Its projective objects are closed under tensor products.
By \cite[Thm.~4.13 and Rem.~4.14]{kelly2022AnalyticHochschildKostantRosenbergTheorema}, the projective model structure on \(\mathrm{Ch}(\mathrm P_\Sigma({\mathscr{P}}))\) is symmetric monoidal.
We equip \(\sCh(\mathrm P_\Sigma({\mathscr{P}}))\) with the induced symmetric monoidal structure.
Recall the adjunction \eqref{eq:psigma-exact-adjunction}
\[
\adjunction{\mathrm{P}_{\Sigma}({\mathscr{P}})}{\mathpzc{E}}{L}{R}
\]
Then \(L\) is symmetric monoidal \cite[Thm.~5.1]{im1986UniversalPropertyConvolution}.
\end{remark}

\begin{lemma}\label{lem:replacebyabelian_symmetric_monoidal}
     Let \(\mathpzc{E}\) be a projectively symmetric monoidal quasi-elementary exact category.
Then the equivalence
    \[
    \sCh(\mathrm{P}_{\Sigma}({\mathscr{P}}))\mathrel{{\cong}}\sCh(\mathpzc{E})
    \]
    of Lemma~\ref{lem:replacebyabelian} is symmetric monoidal.
\end{lemma}

\begin{proof}
By Remark~\ref{rem:psigma-day-L-symmetric}, the induced degreewise functor
\[
L\colon \mathrm{Ch}(\mathrm{P}_{\Sigma}({\mathscr{P}}))\to \mathrm{Ch}(\mathpzc{E})
\]
is symmetric monoidal for the usual tensor products of complexes.
By Lemma~\ref{lem:replacebyabelian}, this degreewise functor is left Quillen and its left derived functor \(\mathbf{L}\) is the displayed equivalence.
Since a symmetric monoidal left Quillen functor between symmetric monoidal model categories has symmetric monoidal left derived functor, \(\mathbf{L}\) is symmetric monoidal.
\end{proof}

Finally, we add symmetric powers.
First, let us discuss some preliminaries concerning group actions in exact categories.
Let \(\mathpzc{E}\) be a finitely complete and cocomplete exact category.
Recall that a morphism \(f\colon X\rightarrow Y\) in an exact category is said to be \textit{admissible} if it can be written as \(i\circ p\) where \(p\) is an admissible epimorphism, and \(i\) is an admissible monomorphism.
The canonical inclusion \(\mathpzc{E}\rightarrow\mathrm{LH}(\mathpzc{E})\) into the left heart (see \cite[\S3.3]{henrardLeftHeartExact2022}) is exact (\cite[Prop.~3.11(a)]{henrardLeftHeartExact2022}) and therefore commutes with cokernels of admissible morphisms.
Let \(M\) be an object of \(\mathpzc{E}\), and let \(G\) be a finite group.
By an action of \(G\) on \(M\), we just mean a morphism of groups \(\phi\colon G\rightarrow\mathrm{Aut}(M)\) to the automorphism group of \(M\).
We then say that \((M,\phi)\) is a \(G\)-\textit{module}.
Write \(G\times M=\bigoplus_{g\in G} M\).
Let \(c\colon G\times M\to M\) be given by \(g-\id_M\) on the \(g\)-summand.
The \textit{coinvariants} are \(M_G\coloneqq\mathrm{coker}(c)\), with quotient map \(q\colon M\to M_G\).

\begin{definition}
    With the above assumptions, we say that a \(G\)-module \((M,\phi)\) \textit{has admissible coinvariants} if the
    map
    \[
    c\colon G\times M\rightarrow M
    \]
    is admissible with projective cokernel.
\end{definition}

In particular, for admissible coinvariants the inclusion \(\mathpzc E\to\mathrm{LH}(\mathpzc E)\) preserves the coinvariant object.

\begin{proposition}\label{prop:retract_admissible}
Let \(\mathpzc E\) be an idempotent complete, exact category.
A retract of an admissible morphism is admissible, and its cokernel is a retract of the original cokernel.
\end{proposition}
\begin{proof}
In an idempotent complete, exact category, a retract of a morphism is a direct summand, so the first assertion follows from \cite[Exercise~8.18]{buhler2010ExactCategories}.
Applying the cokernel functor to the retract diagram proves the second assertion.
\end{proof}

We will use the following elementary observation to check admissibility of the map \(c\) in examples.

\begin{proposition}\label{prop:splitorbit}
     Let \(\mathpzc{E}\) be a weakly idempotent complete, additive category, \(X\) a finite set, and \(G\) a finite group acting on \(X\).
Suppose further that there is \(x_{0}\in X\) such that for all \(x\in X\), there is \(g\in G\) with \(gx_{0}=x\).
Let \(M\) be an object of \(\mathpzc{E}\).
Consider the objects \(M[X]=\bigoplus_{x\in X} M\) and \(M[X/G]=\bigoplus_{[x]\in X/G} M\).
Then the following hold.
     \begin{enumerate}
         \item
         The quotient map \(q\colon M[X]\rightarrow M[X/G]\cong M\), induced by the natural map of sets \(X\rightarrow X/G\), is a split epimorphism.
         \item
         Let \(K\) denote the kernel of \(q\), which exists since \(\mathpzc{E}\) is weakly idempotent complete.
Then the map
         \[
         c\colon\bigoplus_{(g,x) \in G \times X} M \rightarrow \bigoplus_{x\in X} M
         \]
         that on the \((g,x)\) component restricts to the map
         \[
         (\id,-\id)\colon M_{(g,x)}\rightarrow M_{gx}\oplus M_{x}
         \]
         factors through \(K\), and the induced map to \(K\) is a split epimorphism.
     \end{enumerate}
\end{proposition}

\begin{proof}
The inclusion of the \(x_0\)-summand splits the quotient \(M[X]\to M\).
Its kernel identifies with \(\bigoplus_{y\ne x_0}M\), where the inclusion on the \(y\)-summand is the difference of the inclusions at \(y\) and \(x_0\).
The map \(c\) factors through \(K\) by the map whose restriction to the \((g,x)\)-summand is \(\epsilon_{gx}-\epsilon_x\), where \(\epsilon_y:M\to K\) is the \(y\)-summand inclusion for \(y\ne x_0\) and \(\epsilon_{x_0}=0\).
For each \(x\ne x_0\), choose \(g_x\in G\) with \(g_xx_0=x\).
Sending the \(x\)-summand of \(K\) to the \((g_x,x_0)\)-summand of the source of \(c\) gives a section of the induced map to \(K\).
\end{proof}

\begin{definition}\label{Def:symmetric_projectives}
    Let \(\mathpzc{E}\) be a finitely complete and cocomplete exact category, equipped with a closed symmetric monoidal structure.
We say that \(\mathpzc{E}\) \textit{has symmetric projectives}, if for each projective object \(P\) and each \(n\ge 0\), the \(\Sigma_{n}\)-module \((P^{\otimes n},\phi)\), where \(\phi\) is the natural action that permutes factors, has admissible coinvariants.
\end{definition}

\begin{proposition}\label{Prop:symmetric_projectives_criterion}
    Let \(\mathpzc{E}\) be a finitely complete and cocomplete exact category, equipped with a closed symmetric monoidal structure.
Suppose that direct sums are exact, and that there is a generating set \({\mathsf{P}}\) of projectives closed under finite direct sums, such that for any \(P\in{\mathsf{P}}\), and each \(n\ge 0\), the \(\Sigma_{n}\)-module \((P^{\otimes n},\phi)\) has admissible coinvariants.
Then \(\mathpzc{E}\) has symmetric projectives.
\end{proposition}

\begin{proof}
Fix \(n\geq0\) and let \(Q=\bigoplus_{i\in I}P_i\), with \(P_i\in{\mathsf{P}}\).
For each orbit \(O\subseteq I^n\) of the action of \(\Sigma_n\) by permutation of coordinates, put
\[
V_O\coloneqq\bigoplus_{(i_1,\ldots,i_n)\in O}P_{i_1}\otimes\cdots\otimes P_{i_n}.
\]
Since tensoring preserves direct sums, \(Q^{\otimes n}\cong\bigoplus_O V_O\), and permutation of tensor factors preserves each \(V_O\).

For a fixed orbit \(O\), let \(J\subseteq I\) be the finite set of indices occurring in it.
The tensor-power expansion of \(\bigl(\bigoplus_{j\in J}P_j\bigr)^{\otimes n}\) is indexed by \(J^n\), and both \(O\) and \(J^n\setminus O\) are invariant under \(\Sigma_n\).
Thus the summand inclusion and projection exhibit \(V_O\) as a \(\Sigma_n\)-equivariant retract of \(\bigl(\bigoplus_{j\in J}P_j\bigr)^{\otimes n}\).
Consequently, the map \(c\colon\Sigma_n\times V_O\to V_O\) is a retract of the corresponding map for \(\bigl(\bigoplus_{j\in J}P_j\bigr)^{\otimes n}\).
Since \(\bigoplus_{j\in J}P_j\in{\mathsf{P}}\), Proposition~\ref{prop:retract_admissible} shows that \(V_O\) has admissible coinvariants.
Taking the direct sum over the orbits yields the map \(\Sigma_n\times Q^{\otimes n}\to Q^{\otimes n}\), which is admissible with projective cokernel because direct sums are exact and preserve projectives.

Finally, every projective \(P\) is a retract of such a \(Q\).
Tensoring its section and retraction \(n\) times makes \(P^{\otimes n}\) a \(\Sigma_n\)-equivariant retract of \(Q^{\otimes n}\), so a second application of Proposition~\ref{prop:retract_admissible} proves the assertion for \(P\).
\end{proof}

\begin{theorem}\label{thm:abeliandac}
    Let \(\mathpzc{A}\) be a closed symmetric monoidal elementary abelian category with symmetric projectives and with compact projective tensor unit.
    Suppose that the tensor product of two projective (resp.\ compact) objects is projective (resp.\ compact).
    Then  \(\sCh(\mathpzc{A})\) is a derived algebraic context in a natural way.
\end{theorem}

\begin{proof}
Since \(\mathpzc{A}\) is elementary, it has enough projectives, so the first assumption makes it quasi-monoidal elementary in the sense of \cite[Def.~4.10]{kelly2022AnalyticHochschildKostantRosenbergTheorema}.
Start with a set of compact projective generators, together with the unit.
Closing under finite sums, tensor products, and symmetric powers retains compact projective objects, by the argument of \cite[Prop.~4.19]{kelly2022AnalyticHochschildKostantRosenbergTheorema}.
The result now follows from \cite[Thm.~4.30]{kelly2022AnalyticHochschildKostantRosenbergTheorema}.
\end{proof}

\begin{corollary}\label{prop:dalgexact}
    Let \(\mathpzc E\) be a quasi-elementary exact category which is projectively symmetric monoidal and has symmetric projectives.
    Then \(\sCh(\mathpzc{E})\) may be equipped with the structure of a derived algebraic context, such that the \(t\)-structure is the left \(t\)-structure.
\end{corollary}

\begin{proof}
Consider the elementary abelian category \(\mathrm{LH}(\mathpzc{E})\mathrel{{\cong}}\mathrm{P}_{\Sigma}({\mathscr{P}})\) with the Day convolution symmetric monoidal structure.
Its representables form a set of compact projective generators, the unit is representable, and the tensor product of two representables is representable.
Every projective object is a retract of a direct sum of representables, so the tensor product of two projective objects is projective.
Every compact object is a retract of a finite colimit of representables, so the tensor product of two compact objects is compact.

We next verify that \(\mathrm{P}_{\Sigma}({\mathscr{P}})\) has symmetric projectives.
For \(P\in{\mathscr{P}}\) and \(n\geq0\), let \(Q\) be the projective cokernel of the admissible map \(c\colon\Sigma_n\times P^{\otimes n}\to P^{\otimes n}\) in \(\mathpzc{E}\).
The restricted Yoneda functor \(R\colon\mathpzc{E}\to\mathrm{P}_{\Sigma}({\mathscr{P}})\) is exact, and \(R(c)\colon\Sigma_n\times R(P)^{\otimes n}\to R(P)^{\otimes n}\) has components \(\sigma-\id\).
Its cokernel \(R(Q)\) is projective: the defining admissible short exact sequence splits, so \(Q\) is a retract of the small projective object \(P^{\otimes n}\), and hence \(R(Q)\) is a retract of a representable.
Proposition~\ref{Prop:symmetric_projectives_criterion} therefore shows that \(\mathrm{P}_{\Sigma}({\mathscr{P}})\) has symmetric projectives.

Theorem~\ref{thm:abeliandac} makes \(\sCh(\mathrm{P}_{\Sigma}({\mathscr{P}}))\) a derived algebraic context with its usual \(t\)-structure.
The symmetric monoidal equivalence \(\sCh(\mathrm{P}_{\Sigma}({\mathscr{P}}))\mathrel{{\cong}}\sCh(\mathpzc{E})\) of Lemma~\ref{lem:replacebyabelian_symmetric_monoidal} transports this structure {of a derived algebraic context} to \(\sCh(\mathpzc{E})\), and Lemma~\ref{lem:replacebyabelian} identifies the transported \(t\)-structure with the left \(t\)-structure.
\end{proof}
\begin{remark}\label{rem:exact_dac_generators}
In the situation of Corollary~\ref{prop:dalgexact}, we may also choose \({\mathscr{P}}\) to be closed under symmetric powers.
For \(\CCC\coloneqq\sCh(\mathpzc E)\), we then take \(\CCC^0\) to be the full subcategory on the objects of \({\mathscr{P}}\), regarded as complexes concentrated in degree zero.
We make these choices from now on whenever we are in this setting.
\end{remark}

\begin{example}When dealing with smooth (real or complex) functions with compact support on a differential manifold and modules for this algebra and derived differential geometry (see for instance:
\cite{pardon}, \cite{aretz2026functorialitybornologicalgroupoidconvolution}, \cite{carchedi2023derivedmanifoldsdifferentialgraded}, \cite{steffens2023derivedcinftygeometryifoundations}, \cite{borisov2017quasicoherentsheavesdifferentialgeometry} \cite{joyce2019algebraic}, \cite{joyce2012d} \cite{taroyan2023equivalentmodelsderivedstacks}, \cite{savage2026bornologicalperspectiverepresentabilityderived}), and in other cases as well, it is often useful to be able to ignore or at least simplify the homological algebra of the completed projective tensor products and bounded internal morphism spaces over \(\R\) or \(\mathbb{C}\).
For this reason, Meyer introduced \cite{meyer2007local} the locally split exact structure on bornological vector spaces and Ind-Banach vector spaces over a field.
In our main Ind-Banach examples we use a different exact structure as we wanted to incorporate the very interesting homological algebra of Banach spaces over the reals or complexes.
The locally-split exact structure is sometimes called the pure exact structure (\cite{positselski2024locally},  \cite{kelly2024flat}, \cite{estrada2017pure}) and in this exact structure the compact projective objects are all compact objects, meaning there are more projectives than in the quasi-abelian exact structure over Banach rings used in \cite{bambozziDaggerGeometryBanach2016}, \cite{DANG}, \cite{MR4560200}, \cite{ben2017non}, \cite{bambozzi2018stein}.
Corollary \ref{prop:dalgexact} gives a derived algebraic context once its hypotheses are verified for the intended Ind-category.
In the articles \cite{dosi2025homologicalframeworknoncommutativecomplex},
\cite{aristov2021openembeddingspseudoflatepimorphisms}, an exact structure with even fewer epic maps is used than are used in the pure {exact} structure.
\end{example}
\begin{proposition}\label{prop:scomm_transferred_model}
    Let \(\mathpzc{E}\) be a projectively symmetric monoidal quasi-elementary exact category.
Then the transferred model structure along the free-forgetful adjunction
\[
\adjunction{\mathrm{s}\mathpzc E}{\CAlg(\mathrm{s}\mathpzc E)}{\Sym}{U}
\]
exists.
\end{proposition}

\begin{proof}
By an argument similar to the proof of \cite[Thm.~4.65]{kellyexact}, using Dold--Kan (Remark~\ref{rem:modelprops}(ii)), the projective model structure on \(\mathrm{s}\mathpzc E\) is cofibrantly generated by the boundary and horn inclusions tensored with \(P\in\mathscr P\).
The monad \(\Sym(X)=\bigoplus_{n\geq0}X^{\otimes n}_{\Sigma_n}\) preserves filtered colimits, since tensoring preserves colimits separately and finite diagonal functors of filtered categories are final.

The images of these generators under \(\Sym\) have small domains relative to their respective cell constructions.
Indeed, each pushout of such a map is degreewise of the form \(C\to C\otimes\Sym(P)\), hence degreewise a split monomorphism.
Continuous transfinite composites are therefore degreewise sums of their successive complements.
The free-forgetful adjunction, the finite number of nondegenerate simplices in the generating domains, and preservation of direct sums by \(\mathpzc E(P,-)\) give the required smallness.

Every object of \(\mathrm{s}\mathpzc E\) is fibrant by Remark~\ref{rem:modelprops}(vi), so \cite[Lem.~2.1(2)]{white2017model} reduces the assertion to constructing path objects for commutative algebras whose underlying maps are a weak equivalence followed by a fibration.
For \(B\in\CAlg(\mathrm{s}\mathpzc E)\), the diagonal of \(\Delta[1]\) induces a commutative algebra structure on the simplicial cotensor \(B^{\Delta[1]}\), and the constant paths and endpoint evaluations give a factorization
\[
B\longrightarrow B^{\Delta[1]}\longrightarrow B\times B
\]
of the diagonal by algebra morphisms, as in the proof of \cite[Thm.~2.1]{berger2007resolution}.
After forgetting to \(\mathrm{s}\mathpzc E\), the first map is a weak equivalence and the second a fibration by the simplicial model structure of Remark~\ref{rem:modelprops}(vii).
\end{proof}

Since the tensor product on \(\mathrm{s}\mathpzc E\) is degreewise, we identify \(\CAlg(\mathrm{s}\mathpzc E)\) with \(\mathrm{s}\CAlg(\mathpzc E)\) and equip \(\mathrm{s}\CAlg(\mathpzc E)\) with the transferred model structure of Proposition~\ref{prop:scomm_transferred_model}.

Recall \cite[Def.~3.4]{white2017model} that a symmetric monoidal model category satisfies the \emph{strong commutative monoid axiom} if, for every cofibration (resp.\ acyclic cofibration) \(f\) and every \(n>0\), the map \(f^{\Box n}_{\Sigma_n}\) is again a cofibration (resp.\ acyclic cofibration).
Here, for \(f\colon X\to Y\), we write \(f^{\Box n}\) for its \(n\)-fold pushout product.
The group \(\Sigma_n\) permutes the tensor factors in \(Y^{\otimes n}\) and in the diagram defining the source, whose vertices are tensor products of \(X\) and \(Y\) with at least one \(X\)-factor.
These actions make \(f^{\Box n}\) equivariant, and we write \(f^{\Box n}_{\Sigma_n}\) for the map obtained by taking coinvariants on both source and target.

\begin{proposition}\label{prop:commonoid}
    Let \(\mathpzc{E}\) be a projectively symmetric monoidal quasi-elementary exact category with symmetric projectives.
Then \(\mathrm{s}\mathpzc{E}\) satisfies the strong commutative monoid axiom.
\end{proposition}
\begin{proof}
Let \(f\colon X\to Y\) be a cofibration in \(\mathrm{s}\mathpzc E\), with cokernel \(C\).
By Remark~\ref{rem:modelprops}(v), each \(f_r\) is a split monomorphism and \(C_r\) is projective.
Choose a splitting \(Y_r\cong X_r\oplus C_r\).
The source of \(f_r^{\Box n}\) is the direct sum of the terms \(Z_1\otimes\cdots\otimes Z_n\), where each factor is chosen to be \(X_r\) or \(C_r\), with at least one factor \(X_r\).
Under the expansion of \(Y_r^{\otimes n}\cong(X_r\oplus C_r)^{\otimes n}\), the map \(f_r^{\Box n}\) includes this direct sum, and the only remaining term is \(C_r^{\otimes n}\).
Permuting the factors preserves both this direct sum and \(C_r^{\otimes n}\), so the decomposition is \(\Sigma_n\)-equivariant.
Consequently \(f^{\Box n}_{\Sigma_n}\) is levelwise a split monomorphism with cokernel \(\Sym^n(C)\).
Since \(\Sym^n(C_r)\) is projective for every \(r\) by Definition~\ref{Def:symmetric_projectives}, the map \(f^{\Box n}_{\Sigma_n}\) is a cofibration by Remark~\ref{rem:modelprops}(v).

If \(f\) is also a weak equivalence, then \(C\) is acyclic and cofibrant.
All objects of \(\mathrm{s}\mathpzc E\) are fibrant, so \(C\) is simplicially homotopy equivalent to zero.
A functor applied degreewise to simplicial objects preserves simplicial homotopies.
Applying \(\Sym^n\) and using \(\Sym^n(0)=0\) for \(n>0\), we conclude that \(\Sym^n(C)\) is acyclic.
Thus \(f^{\Box n}_{\Sigma_n}\) is also a weak equivalence.
\end{proof}

Let \(\mathscr F\subseteq\CAlg(\mathrm P_\Sigma(\mathscr P))\) be the full subcategory spanned by \(\Sym(P)\) for \(P\in\mathscr P\).
It is closed under finite coproducts.
Since the ordinary symmetric algebra monad preserves sifted colimits, restricted Yoneda identifies \(\CAlg(\mathrm P_\Sigma(\mathscr P))\) with \(\mathrm P_\Sigma(\mathscr F)=\Fun^\pi(\mathscr F^{\mathrm{op}},\mathrm{Set})\).
Taking simplicial objects identifies \(\mathrm{s}\CAlg(\mathrm P_\Sigma(\mathscr P))\) with \(\Fun^\pi(\mathscr F^{\mathrm{op}},\mathrm{sSet})\).
We equip this category with the projective model structure \cite[Thm.~4.7]{bergner2006rigidification}.
By the free-forgetful adjunction, evaluation at \(\Sym(P)\) sends a simplicial algebra \(B\) to the underlying simplicial set of \((UB)(P)\), so the forgetful functor creates fibrations and weak equivalences by Remark~\ref{rem:modelprops}(vi).

\begin{corollary}\label{cor:scomm_quillen_equivalence}
         Let \(\mathpzc E\) be a quasi-elementary exact category which is projectively symmetric monoidal and has symmetric projectives.
    Then the Quillen equivalence
      \[
      \adjunction{\mathrm{s}\mathrm{P}_{\Sigma}({\mathscr{P}})}{\mathrm{s}\mathpzc{E}}{L}{R}
      \]
      induces a Quillen equivalence
            \[
            \adjunction{\mathrm{s}\CAlg(\mathrm{P}_{\Sigma}({\mathscr{P}}))}{\mathrm{s}\CAlg(\mathpzc{E})}{L_{\CAlg}}{R_{\CAlg}}
            \]
\end{corollary}

\begin{proof}
It suffices to verify the hypotheses of \cite[Thm.~4.19]{white2017model} for \(L\dashv R\).
The left adjoint \(L\) is symmetric monoidal by Remark~\ref{rem:psigma-day-L-symmetric}.
The projective model structure on \(\mathrm{s}\mathrm P_\Sigma(\mathscr P)\) is symmetric monoidal: the pushout product of two cofibrations is levelwise split with cokernel the tensor product of their cokernels, which is levelwise projective by Remark~\ref{rem:psigma-day-L-symmetric} and simplicially contractible if either cofibration is acyclic.
The category \(\mathrm P_\Sigma(\mathscr P)\) has symmetric projectives by the proof of Corollary~\ref{prop:dalgexact}, so the argument of Proposition~\ref{prop:commonoid} gives the strong commutative monoid axiom for both \(\mathrm{s}\mathpzc E\) and \(\mathrm{s}\mathrm P_\Sigma(\mathscr P)\).
Their tensor units are cofibrant, so cofibrant commutative algebras have cofibrant underlying objects by \cite[Cor.~3.6]{white2017model}.
\end{proof}

\begin{proposition}\label{prop:scomm_presents_connective_dalg}
Let \(\mathpzc E\) be a quasi-elementary exact category which is projectively symmetric monoidal and has symmetric projectives.
      Then the model categories \(\mathrm{s}\CAlg(\mathrm{P}_{\Sigma}({\mathscr{P}}))\) and \(\mathrm{s}\CAlg(\mathpzc{E})\) present the {\(\infty\)-category} \(\DAlg(\sCh(\mathpzc{E}))_{\ge0}\).
\end{proposition}
\begin{proof}
By \cite[Thm.~5.1]{bergner2006rigidification}, \(\mathrm{s}\CAlg(\mathrm P_\Sigma(\mathscr P))\) is Quillen equivalent to the left Bousfield localization of \(\Fun(\mathscr F^{\mathrm{op}},\mathrm{sSet})\) imposing preservation of finite products up to weak equivalence.
Thus \(\mathrm{s}\CAlg(\mathrm P_\Sigma({\mathscr{P}}))\) presents the {\(\infty\)-category}
\[
\Fun^\pi({\mathscr{F}}^{\mathrm{op}},\SSS)\mathrel{{\cong}}\PPP_\Sigma({\mathscr{F}}).
\]

By Corollary~\ref{prop:dalgexact}, \(\sCh(\mathpzc E)\) is a derived algebraic context.
The objects of \({\mathscr{P}}\) are compact projective generators of the connective part.
The free-forgetful adjunction therefore identifies \(\DAlg(\sCh(\mathpzc E))_{\geq0}\) with the {\(\infty\)-categorical free} sifted cocompletion of the full subcategory spanned by \(\LSym(P)\) for \(P\in\mathscr P\) \cite[Rem.~4.2.24]{RaksitHH}.
Under Raksit's identification of discrete derived algebras with \(\CAlg(\mathrm P_\Sigma(\mathscr P))\), these free algebras correspond to the ordinary free algebras \(\Sym(P)\), since \(\LSym\) agrees with \(\Sym\) on \(\mathscr P\).
Thus this full subcategory identifies with \(\mathscr F\), and \(\DAlg(\sCh(\mathpzc E))_{\geq0}\cong\PPP_\Sigma(\mathscr F)\).
The assertion for \(\mathrm{s}\CAlg(\mathpzc E)\) now follows from Corollary~\ref{cor:scomm_quillen_equivalence}.
\end{proof}

\begin{remark}\label{rem:scomm_free_forgetful}
For the projective model structure on \(\mathrm{s}\mathpzc E\) and the transferred model structure of Proposition~\ref{prop:scomm_transferred_model}, the degreewise free and forgetful functors form a Quillen adjunction
\[
\adjunction{\mathrm{s}\mathpzc E}{\mathrm{s}\CAlg(\mathpzc E)}{\Sym}{U}.
\]
Under the equivalence \((\mathrm{s}\mathpzc E)_\infty\mathrel{{\cong}}\sCh^L_{\geq0}(\mathpzc E)\) of Remark~\ref{rem:modelprops}(ii) and Proposition~\ref{prop:left_t_connective_part}, and the equivalence of Proposition~\ref{prop:scomm_presents_connective_dalg}, the induced adjunction of {\(\infty\)-categories} identifies with the free-forgetful adjunction
\[
\adjunction{\sCh^L_{\geq0}(\mathpzc E)}{\DAlg(\sCh(\mathpzc E))_{\geq0}}{\LSym}{U}.
\]
Indeed, in the descriptions of Lemma~\ref{lem:equivsiftedinfty} and Proposition~\ref{prop:scomm_presents_connective_dalg}, both forgetful functors are restriction along \(\mathscr P\to\mathscr F,\ P\mapsto\Sym(P)\).
In particular, the left derived functor of \(\Sym\) identifies with \(\LSym\) on connective objects.
\end{remark}

\subsection{Localized contexts from exact categories}\label{subsec:exact_localizations}
We now construct localized contexts without requiring projectives to be flat or tensor products of projectives to remain projective.
Theorem~\ref{thm:monoidallocalization} constructs a symmetric monoidal localization onto \(\sCh(\mathpzc E)\) from the derived {\(\infty\)-category} of additive presheaves on a suitable small category.
When \(\mathpzc E\) is \(\mathbb Q\)-linear, the presheaf construction gives an ambient derived algebraic context.

Throughout this subsection, let \(\mathpzc E\) be a quasi-elementary exact category with a symmetric monoidal structure.
Assume that the tensor product preserves colimits separately and that the unit is small projective.
{Fix a small full subcategory \(\mathscr P\subseteq\mathpzc E\) whose objects form a set of small projective generators, containing the unit and closed under finite direct sums.}
Write \(T({\mathscr{P}})\) for the finite tensor products of objects of \({\mathscr{P}}\).
Let \(\overline{{\mathscr{P}}}\) be the smallest full subcategory of \(\mathpzc E\) containing \(T({\mathscr{P}})\) and closed under retracts (which we assume is small without loss of generality).

We also assume throughout this subsection that the canonical comparison
\[
M\otimes^{\mathbb L}N\longrightarrow M\otimes N
\]
is a quasi-isomorphism for all \(M,N\in T({\mathscr{P}})\), regarded as complexes concentrated in degree zero, where \(\otimes^{\mathbb L}\) denotes the total left derived bifunctor constructed below.
The comparison is then a quasi-isomorphism for all \(M,N\in\overline{{\mathscr{P}}}\), by passage to retracts.

Fix a functorial dg-projective replacement \(QX\to X\) in \(\mathrm{Ch}(\mathpzc E)\).
For complexes \(X,Y\), put \(X\otimes^{\mathbb L}Y\coloneqq QX\otimes QY\), with the natural comparison to \(X\otimes Y\) induced by the resolution maps.
Quasi-isomorphisms between dg-projective complexes are chain homotopy equivalences, and tensoring preserves chain homotopies.
Thus \(\otimes^{\mathbb L}\) preserves quasi-isomorphisms in each variable.
Sums and mapping cones of dg-projective complexes are dg-projective, and tensoring commutes with those operations.
Since sums in \(\mathpzc E\) are exact by Proposition~\ref{prop:exactsums}, ordinary sums and mapping cones compute homotopy coproducts and homotopy cofibers.
Hence \(\otimes^{\mathbb L}\) preserves homotopy coproducts, homotopy cofibers, and therefore sequential homotopy colimits in each variable separately.
Theorem~\ref{thm:monoidallocalization} will identify the induced bifunctor on \(\sCh(\mathpzc E)\) with the tensor product of a symmetric monoidal structure.

\begin{proposition}\label{prop:almostdgprojacyclic}
Let \(X=\colim_m X_m\) and \(Y=\colim_n Y_n\) be sequential colimits of complexes with degreewise split monomorphisms as transition maps.
Suppose that each \(X_m,Y_n\) is bounded below and its terms are sums of objects of \(\overline{{\mathscr{P}}}\).
Then \(X\otimes^{\mathbb L}Y\to X\otimes Y\) is a quasi-isomorphism.
\end{proposition}
\begin{proof}
Write \(\delta_m\colon X_m\to X_{m+1}\) for the transition maps.
The ordinary colimit is the cokernel of \(1-\delta\) in the sequence
\[
0\longrightarrow\bigoplus_m X_m\xrightarrow{\,1-\delta\,}\bigoplus_m X_m
\longrightarrow\colim_m X_m\longrightarrow0
\]
where the restriction of \(1-\delta\) to \(X_m\) is \((\mathrm{id},-\delta_m)\colon X_m\to X_m\oplus X_{m+1}\).
Since the transition maps are degreewise split monomorphisms, this sequence is split exact in each homological degree and hence the cofiber is the homotopy colimit.
The same applies to \(Y\).
Tensoring preserves degreewise split monomorphisms, so it also applies to the sequential systems \((X_m\otimes Y_n)_m\) for fixed \(n\), and then to \((X\otimes Y_n)_n\).
Since \(\otimes\) preserves ordinary colimits and \(\otimes^{\mathbb L}\) preserves sequential homotopy colimits in each variable separately, the comparison for \(X,Y\) is the iterated homotopy colimit of the comparisons for \(X_m,Y_n\).
We therefore reduce to the case \(X = X_m\) and \(Y=Y_n\).

The filtrations of the bounded below complexes \(X,Y\) by brutal truncations from above start at zero, have successive quotients \(X_r[r]\), respectively \(Y_s[s]\), and recover \(X,Y\) as homotopy colimits.
Their successive short exact sequences are degreewise split, so both tensor constructions preserve the associated cofiber sequences.
Induction therefore reduces the assertion to complexes concentrated in a single degree.
Preservation of sums in both variables and passage to retracts then reduce it to the assumed comparison for \(M,N\in T({\mathscr{P}})\).
\end{proof}

\begin{proposition}\label{prop:coreoverlinep}
The category \(\overline{{\mathscr{P}}}\) is a pre-core.
If \(\mathpzc E\) is \(\mathbb Q\)-linear, it is a projective algebraic core.
\end{proposition}
\begin{proof}
Let \(M,N\in\overline{{\mathscr{P}}}\).
We claim that \(M\oplus N\in\overline{{\mathscr{P}}}\).
First suppose that \(M,N\in T({\mathscr{P}})\).
After inserting copies of the unit, we may write \(M\mathrel{{\cong}} P_1\otimes\cdots\otimes P_r\) and \(N\mathrel{{\cong}} Q_1\otimes\cdots\otimes Q_r\), with \(P_i,Q_i\in{\mathscr{P}}\) and \(r\geq1\).
Then \(M,N\) occur as two distinct summands in the expansion of \(\bigotimes_{i=1}^r(P_i\oplus Q_i)\in T({\mathscr{P}})\), so their direct sum is a retract of this object and hence belongs to \(\overline{{\mathscr{P}}}\).
For general \(M,N\), the claim follows because direct sums preserve retract diagrams.
Since \(0\in{\mathscr{P}}\), this proves that \(\overline{{\mathscr{P}}}\) is additive.
The unit belongs to \({\mathscr{P}}\), and tensoring retract diagrams shows that \(\overline{{\mathscr{P}}}\) is closed under tensor products.
Its tensor product is biadditive because it preserves finite sums.
If \(\mathpzc E\) is \(\mathbb Q\)-linear, averaging splits the quotient map \(M\to M_G\) for every finite group action, as in the proof of Proposition~\ref{prop:projcoreQ}.
Thus the symmetric powers of objects of \(\overline{{\mathscr{P}}}\) belong to \(\overline{{\mathscr{P}}}\), and Proposition~\ref{prop:projcoreQ} applies.
\end{proof}

Recall from Lemma~\ref{lem:replacebyabelian} that \(\mathrm{LH}(\mathpzc E)\mathrel{{\cong}}\mathrm P_\Sigma({\mathscr{P}})\) and \(\sCh(\mathrm{LH}(\mathpzc E))\mathrel{{\cong}}\sCh(\mathpzc E)\).
The objects of \(\overline{{\mathscr{P}}}\) form a generating family in this heart because they contain \({\mathscr{P}}\).
Lemma~\ref{Lem:heart_Gabriel_Popescu} therefore gives an exact localization \(L\colon\mathrm P_\Sigma(\overline{{\mathscr{P}}})\to\mathrm{LH}(\mathpzc E)\), with right adjoint \(i\). We write \(\mathrm{Ch}(L)\dashv\mathrm{Ch}(i)\) for the adjunction induced on chain complexes.

\begin{theorem}\label{thm:monoidallocalization}
The functor \(\mathrm{Ch}(L)\) induces a \(t\)-exact localization
\[
\mathbf L\colon\sCh(\mathrm P_\Sigma(\overline{{\mathscr{P}}}))
\longrightarrow\sCh(\mathrm{LH}(\mathpzc E))\mathrel{{\cong}}\sCh(\mathpzc E).
\]
Its kernel is a tensor ideal for the symmetric monoidal structure induced by Day convolution.
Consequently it induces a presentably symmetric monoidal structure on \(\sCh(\mathpzc E)\) whose underlying tensor product can be computed via \(\otimes^{\mathbb L}\).
\end{theorem}
\begin{proof}
Endow \(\mathrm{Ch}(\mathrm P_\Sigma(\overline{{\mathscr{P}}}))\) with the projective model structure and  \(\mathrm{Ch}(\mathrm{LH}(\mathpzc E))\) with the injective model structure.
The latter exists by \cite[Prop.~1.3.5.3]{LurieHA} since \(\mathrm{LH}(\mathpzc E)\mathrel{{\cong}}\mathrm P_\Sigma({\mathscr{P}})\) is Grothendieck abelian.
Then \(\mathrm{Ch}(L)\dashv\mathrm{Ch}(i)\) is Quillen, since exactness of \(L\) implies that \(\mathrm{Ch}(L)\) preserves monomorphisms and quasi-isomorphisms.
For an injectively fibrant complex \(I\), choose a cofibrant replacement \(P\to\mathrm{Ch}(i)I\).
The derived counit is represented by \(\mathrm{Ch}(L)P\to\mathrm{Ch}(L)\mathrm{Ch}(i)I\cong I\), which is a quasi-isomorphism because \(L\) is exact.

Tensor products of projectives in \(\mathrm P_\Sigma(\overline{{\mathscr{P}}})\) are projective, since \(\overline{{\mathscr{P}}}\) is closed under tensor products, and since projectives are retracts of sums of objects from \(\overline{{\mathscr{P}}}\).
The projective model structure on \(\mathrm{Ch}(\mathrm P_\Sigma(\overline{{\mathscr{P}}}))\) is therefore combinatorial and symmetric monoidal by \cite[Thm.~4.13 and Rem.~4.14]{kelly2022AnalyticHochschildKostantRosenbergTheorema}.
Write \(\otimes\) for its tensor product.

Let \(L_0\colon\mathrm P_\Sigma(\overline{{\mathscr{P}}})\to\mathpzc E\) be the colimit-preserving extension of the inclusion \(\overline{{\mathscr{P}}}\to\mathpzc E\).
This functor is symmetric monoidal by Day convolution \cite[Thm.~5.1]{im1986UniversalPropertyConvolution}.
The functor \(L\) and the composite of \(L_0\) with \(\mathpzc E\hookrightarrow\mathrm{LH}(\mathpzc E)\) agree naturally on \(\overline{{\mathscr{P}}}\).
Both preserve sums, since the inclusion \(\mathpzc E\hookrightarrow\mathrm{LH}(\mathpzc E)\) preserves sums by smallness of the projective generators \({\mathscr{P}}\).
They therefore agree naturally on projective objects, which are retracts of sums of objects of \(\overline{{\mathscr{P}}}\).
Thus, for cofibrant \(P\in\mathrm{Ch}(\mathrm P_\Sigma(\overline{{\mathscr{P}}}))\), the complex \(\mathrm{Ch}(L)P\) is naturally the image of \(\mathrm{Ch}(L_0)P\) in \(\mathrm{Ch}(\mathrm{LH}(\mathpzc E))\).

The proof of \cite[Cor.~2.67]{kellyexact}, applied in \(\mathrm P_\Sigma(\overline{{\mathscr{P}}})\) to sums of representables, gives for every complex \(X\) a degreewise epic quasi-isomorphism \(P\to X\), where \(P=\colim_m P_m\).
Each \(P_m\) is bounded below with terms sums of objects of \(\overline{{\mathscr{P}}}\), and each \(P_m\to P_{m+1}\) is a degreewise split monomorphism whose cokernel is a bounded below complex of sums of objects of \(\overline{{\mathscr{P}}}\).
These resolutions are dg-projective by \cite[Prop.~2.68]{kellyexact}, hence cofibrant by Remark~\ref{rem:modelprops}(ix).
Choose two such resolutions \(P,P'\).
Since \(L_0\) preserves colimits, \(\mathrm{Ch}(L_0)P\) and \(\mathrm{Ch}(L_0)P'\) satisfy the hypotheses of Proposition~\ref{prop:almostdgprojacyclic}.
It follows that the natural morphism of complexes in \(\mathpzc E\)
\begin{equation}\label{eq:exact-localization-tensor-comparison}
\begin{aligned}
Q(\mathrm{Ch}(L_0)P)\otimes Q(\mathrm{Ch}(L_0)P')
&\longrightarrow \mathrm{Ch}(L_0)P\otimes\mathrm{Ch}(L_0)P'\\
&\cong \mathrm{Ch}(L_0)(P\otimes P')
\end{aligned}
\end{equation}
is a quasi-isomorphism, where \(Q\) is the dg-projective replacement.
For arbitrary cofibrant \(P,P'\), choose resolutions of this form mapping to them.
These maps are chain homotopy equivalences because both complexes are dg-projective.
The functor \(\mathrm{Ch}(L_0)\) and tensoring preserve chain homotopy equivalences.
Naturality and two-out-of-three therefore show that \eqref{eq:exact-localization-tensor-comparison} is a quasi-isomorphism for all cofibrant \(P,P'\).

Let \(P,P'\) be cofibrant complexes with \(\mathrm{Ch}(L)P\) acyclic.
By Lemma~\ref{lem:replacebyabelian}, \(\mathrm{Ch}(L_0)P\) is acyclic, so its dg-projective replacement \(Q(\mathrm{Ch}(L_0)P)\) is contractible.
Hence the source of \eqref{eq:exact-localization-tensor-comparison} is contractible, and \(\mathrm{Ch}(L_0)(P\otimes P')\) is acyclic.
Since \(P\otimes P'\) is cofibrant, its image \(\mathrm{Ch}(L)(P\otimes P')\) is therefore acyclic as well.

By \cite[Thm.~4.13 and Rem.~4.14]{kelly2022AnalyticHochschildKostantRosenbergTheorema}, \(\sCh(\mathrm P_\Sigma(\overline{{\mathscr{P}}}))\) is a presentably symmetric monoidal {\(\infty\)-category}.
The Quillen adjunction \(\mathrm{Ch}(L)\dashv\mathrm{Ch}(i)\) induces the functor \(\mathbf L\).
The preceding counit and acyclicity calculations show that \(\mathbf L\) is a localization whose kernel is an \(\otimes\)-ideal.
It is \(t\)-exact because \(L\) is exact.

Finally, both sides of \eqref{eq:exact-localization-tensor-comparison} preserve quasi-isomorphisms between cofibrant complexes.
After localizing, its right-hand side is \((X,Y)\mapsto\mathbf L(X\otimes Y)\), the composite of \(\mathbf L\times\mathbf L\) with the induced tensor product.
Its left-hand side is the composite of \(\mathbf L\times\mathbf L\) with the bifunctor on \(\sCh(\mathpzc E)\) induced by \((X,Y)\mapsto QX\otimes QY\).
Precomposition with the localization \(\mathbf L\times\mathbf L\) is fully faithful on functor {\(\infty\)-categories}, so the natural equivalence obtained from \eqref{eq:exact-localization-tensor-comparison} identifies these two bifunctors on \(\sCh(\mathpzc E)\).
\end{proof}

\begin{corollary}\label{Cor:exact_localized_context}
Under the standing hypotheses, suppose that \(\mathpzc E\) is \(\mathbb Q\)-linear.
Then \(\sCh(\mathrm P_\Sigma(\overline{{\mathscr{P}}}))\) is a derived algebraic context, and the localization of Theorem~\ref{thm:monoidallocalization} exhibits \(\sCh(\mathpzc E)\) as a localized context.
\end{corollary}
\begin{proof}
Propositions~\ref{prop:coreoverlinep} and~\ref{Prop:DAC_envelope} give the derived algebraic context.
Theorem~\ref{thm:monoidallocalization} gives a \(t\)-exact, symmetric monoidal localization, and the target has a right-complete \(t\)-structure by Lemma~\ref{lem:replacebyabelian} and Proposition~\ref{prop:tcompatibleelementaryabelian}.
Proposition~\ref{prop:Qlinearloc} applies.
\end{proof}

\begin{remark}\label{Rem:exact_localization_larger_core}
Theorem~\ref{thm:monoidallocalization} and Corollary~\ref{Cor:exact_localized_context} remain valid with \(\overline{{\mathscr{P}}}\) replaced by any small full additive subcategory \(\BBB\subseteq\mathpzc E\) containing \({\mathscr{P}}\), closed under tensor products and retracts, and such that \(M\otimes^{\mathbb L}N\to M\otimes N\) is a quasi-isomorphism for all \(M,N\in\BBB\).
\end{remark}

\subsection{Left and right hearts of exact categories}
Let \(\mathpzc E\) be an exact category with kernels and cokernels.
Recall that \(\mathrm D(\mathpzc E)\) is the ordinary derived category, obtained by inverting quasi-isomorphisms in \(\mathrm{Ch}(\mathpzc E)\).
By \cite[Prop.~3.5]{henrardLeftHeartExact2022} and its dual, \(\mathrm D(\mathpzc E)\) carries the left and right \(t\)-structures, with hearts \(\mathrm{LH}(\mathpzc E)\) and \(\mathrm{RH}(\mathpzc E)\).
In the quasi-elementary case, \(\Ho(\sCh(\mathpzc E))\mathrel{{\cong}}\mathrm D(\mathpzc E)\), so these also define \(t\)-structures on \(\sCh(\mathpzc E)\).
The two \(t\)-structures generally differ; if \(\mathpzc E\) is abelian with its standard exact structure, both are the standard \(t\)-structure.

For a complex \(X\), write \(d_n\colon X_n\to X_{n-1}\) for its differential.
The left connective truncation \(\tau_{\geq n}^{L}X\) retains \(X_k\) for \(k>n\), places \(\ker(d_n)\) in degree \(n\), and is zero in degrees \(k<n\), as in \eqref{eq:left_t_truncation}.
The left coconnective truncation is not, in general, obtained by taking a cokernel: the morphism \(X\to\tau_{\leq n}^{L}X\) is represented by
\begin{equation}\label{eq:left-coconnective-truncation}
\xymatrix@C=1.4em{
X\ar[d] & \cdots\ar[r] & X_{n+2}\ar[d]\ar[r] & X_{n+1}\ar@{=}[d]\ar[r] & X_n\ar@{=}[d]\ar[r] & X_{n-1}\ar@{=}[d]\ar[r] & \cdots\\
\tau_{\leq n}^{L}X & 0\ar[r] & \ker(d_{n+1})\ar[r] & X_{n+1}\ar[r] & X_n\ar[r] & X_{n-1}\ar[r] & \cdots.
}
\end{equation}
Here \(X_{n+2}\to\ker(d_{n+1})\) is the factorization of \(d_{n+2}\) through the kernel, and \(\ker(d_{n+1})\) is in degree \(n+2\).
Dually, the right coconnective truncation is given by the cokernel: the morphism \(X\to\tau_{\leq n}^{R}X\) is represented by
\begin{equation}\label{eq:right-coconnective-truncation}
\xymatrix@C=1.4em{
X\ar[d] & \cdots\ar[r] & X_{n+1}\ar[d]\ar[r] & X_n\ar[d]\ar[r] & X_{n-1}\ar@{=}[d]\ar[r] & \cdots\\
\tau_{\leq n}^{R}X & \cdots\ar[r] & 0\ar[r] & \coker(d_{n+1})\ar[r] & X_{n-1}\ar[r] & \cdots,
}
\end{equation}
where \(\coker(d_{n+1})\) is in degree \(n\) and all terms in degrees greater than \(n\) are zero.
The left and right truncation formulas are those of \cite[Def.~3.1]{henrardLeftHeartExact2022} and its dual, written in homological degrees.

\begin{samepage}
Every object of \(\mathrm{LH}(\mathpzc E)\) can be represented by a complex of the following form, with \(Y\) in degree zero and all unshown terms zero \cite[Cor.~3.10]{henrardLeftHeartExact2022}:
\[
\xymatrix{
\ker(f)\ar[r] & X\ar[r]^f & Y.
}
\]
\end{samepage}
The inclusion \(i_{\mathpzc E}\colon\mathpzc E\hookrightarrow\mathrm D(\mathpzc E)\) sends an object to the complex concentrated in degree zero.
It factors through both hearts, and we use the same notation for the inclusions \(i_{\mathpzc E}\colon\mathpzc E\hookrightarrow\mathrm{LH}(\mathpzc E)\) and \(i_{\mathpzc E}\colon\mathpzc E\hookrightarrow\mathrm{RH}(\mathpzc E)\).
These two functors are exact, fully faithful, and reflect admissible short exact sequences \cite[Prop.~3.11]{henrardLeftHeartExact2022} and its dual.

The homology functors are \(\mathrm{LH}_n\coloneqq\tau_{\leq0}^{L}\tau_{\geq0}^{L}(-[-n])\colon\mathrm D(\mathpzc E)\to\mathrm{LH}(\mathpzc E)\) and \(\mathrm{RH}_n\coloneqq\tau_{\leq0}^{R}\tau_{\geq0}^{R}(-[-n])\colon\mathrm D(\mathpzc E)\to\mathrm{RH}(\mathpzc E)\).

\begin{proposition}\label{prop:LRHintersect}
\begin{enumerate}
\item Every \(X\in\mathrm D^L_{\geq0}(\mathpzc E)\) is right connective, and \(\tau^R_{\leq0}X\) belongs to the image of \(i_{\mathpzc E}\).
\item The inclusion \(i_{\mathpzc E}\) identifies \(\mathpzc E\) with \(\mathrm D^L_{\geq0}(\mathpzc E)\cap\mathrm D^R_{\leq0}(\mathpzc E)\), and hence with \(\mathrm{LH}(\mathpzc E)\cap\mathrm{RH}(\mathpzc E)\), where the intersections are taken in \(\mathrm D(\mathpzc E)\).
\item Under the identification in (ii), the restrictions \(\tau^R_{\leq0}\colon\mathrm D^L_{\geq0}(\mathpzc E)\to\mathpzc E\) and \(\tau^R_{\leq0}\colon\mathrm{LH}(\mathpzc E)\to\mathpzc E\) are left adjoint to the respective inclusions \(i_{\mathpzc E}\).
\end{enumerate}
\end{proposition}
\begin{proof}
Represent \(X\in\mathrm D^L_{\geq0}(\mathpzc E)\) by a complex concentrated in nonnegative degrees.
The right truncation formula \eqref{eq:right-coconnective-truncation} gives
\[
\tau^R_{\leq-1}X=0,
\qquad
\tau^R_{\leq0}X\cong i_{\mathpzc E}\coker(X_1\to X_0).
\]
This proves (i).
If \(X\) is also right coconnective, then \(X\cong\tau^R_{\leq0}X\), so \(X\) belongs to the image of \(i_{\mathpzc E}\).
Conversely, this image lies in both hearts.
Together with the full faithfulness of \(i_{\mathpzc E}\), this proves (ii).

For \(Y\in\mathpzc E\), the right truncation adjunction gives
\[
\mathrm D(\mathpzc E)(X,i_{\mathpzc E}Y)
\cong
\mathrm D(\mathpzc E)(\tau^R_{\leq0}X,i_{\mathpzc E}Y).
\]
By (i), \(\tau^R_{\leq0}X\) lies in the image of \(i_{\mathpzc E}\), so full faithfulness of \(i_{\mathpzc E}\) gives the left adjoint to \(i_{\mathpzc E}\colon\mathpzc E\hookrightarrow\mathrm D^L_{\geq0}(\mathpzc E)\).
Taking \(X\in\mathrm{LH}(\mathpzc E)\) gives the left adjoint to \(i_{\mathpzc E}\colon\mathpzc E\hookrightarrow\mathrm{LH}(\mathpzc E)\).
\end{proof}

We henceforth identify \(\mathpzc E\) with its images in both hearts via \(i_{\mathpzc E}\).
We denote the adjunctions of Proposition~\ref{prop:LRHintersect}(iii) by
\[
\adjunction{\mathrm D^L_{\geq0}(\mathpzc E)}{\mathpzc E}{\mathrm{RLH}_0}{i_{\mathpzc E}},
\qquad
\adjunction{\mathrm{LH}(\mathpzc E)}{\mathpzc E}{\mathrm{Cl}_{\mathpzc E}}{i_{\mathpzc E}}.
\]
We call \(\mathrm{Cl}_{\mathpzc E}=\mathrm{RLH}_0|_{\mathrm{LH}(\mathpzc E)}\) the \emph{classical part functor}.
By Proposition~\ref{prop:LRHintersect}(i), left-heart objects are right connective, so \(i_{\mathpzc E}\mathrm{Cl}_{\mathpzc E}\cong\mathrm{RH}_0|_{\mathrm{LH}(\mathpzc E)}\).
In the quasi-elementary case, we likewise obtain the adjunction of {\(\infty\)-categories}
\[
\adjunction{\sCh^L_{\geq0}(\mathpzc E)}{\mathpzc E}{\mathrm{RLH}_0}{i_{\mathpzc E}}.
\]
For arbitrary \(X\in\mathrm D(\mathpzc E)\) and \(n\in\mathbb Z\), put \(\mathrm{RLH}_n(X)\coloneqq\mathrm{RLH}_0(\tau^L_{\geq0}(X[-n]))\), extending \(\mathrm{RLH}_0\) to a functor \(\mathrm D(\mathpzc E)\to\mathpzc E\).

\begin{remark}\label{rem:classical_part_homology}
There is a natural isomorphism \(\mathrm{Cl}_{\mathpzc E}\mathrm{LH}_n\cong\mathrm{RLH}_n\): both functors send a complex \(X\) to \(\coker(X_{n+1}\to\ker(d_n))\).
\end{remark}

\begin{lemma}\label{lem:classical_part_exactness}
If \(0\to A\to B\to C\to0\) is exact in \(\mathrm{LH}(\mathpzc E)\) and \(C\in\mathpzc E\), then \(0\to\mathrm{Cl}_{\mathpzc E}(A)\to\mathrm{Cl}_{\mathpzc E}(B)\to C\to0\) is an admissible short exact sequence in \(\mathpzc E\).
\end{lemma}
\begin{proof}
The short exact sequence \(0\to A\to B\to C\to0\) in \(\mathrm{LH}(\mathpzc E)\) gives a triangle \(A\to B\to C\) in \(\mathrm D(\mathpzc E)\).
Apply the homology functors \(\mathrm{RH}_n\) to this triangle.
Since \(C\in\mathpzc E\), we have \(\mathrm{RH}_1(C)=0\) and \(\mathrm{RH}_0(C)\cong C\).
The object \(A\in\mathrm{LH}(\mathpzc E)\) is right connective by Proposition~\ref{prop:LRHintersect}(i), so \(\mathrm{RH}_{-1}(A)=0\).
The long exact sequence in homology therefore gives the short exact sequence
\[
0\longrightarrow\mathrm{RH}_0(A)\longrightarrow\mathrm{RH}_0(B)\longrightarrow C\longrightarrow0
\]
in \(\mathrm{RH}(\mathpzc E)\).
Here \(\mathrm{RH}_0(A)\cong\mathrm{Cl}_{\mathpzc E}(A)\) and \(\mathrm{RH}_0(B)\cong\mathrm{Cl}_{\mathpzc E}(B)\), regarded as objects of \(\mathrm{RH}(\mathpzc E)\).
The inclusion \(i_{\mathpzc E}\colon\mathpzc E\hookrightarrow\mathrm{RH}(\mathpzc E)\) reflects admissible short exact sequences, giving the asserted sequence in \(\mathpzc E\).
\end{proof}

\subsection{K\"ahler differentials and derivations}\label{subsec:exact_differentials}
Let \(\mathpzc E\) be a closed symmetric monoidal quasi-elementary exact category with unit \(A\), and suppose that \(\sCh(\mathpzc E)\), with its derived tensor product and left \(t\)-structure, is a derived algebraic context.

Let \(\mathpzc F\) be a presentable, closed symmetric monoidal exact category such that the projective model structure on \(\mathrm{Ch}(\mathpzc F)\) exists, projectives in \(\mathpzc F\) are flat, and their tensor products are projective.
Suppose that we have a reflective adjunction
\[
\adjunction{\mathpzc E}{\mathpzc F}{L}{R}
\]
with \(R\) exact and \(L\) symmetric monoidal.

By Lemma~\ref{lem:equivsiftedinfty} and Definition~\ref{dc--df--context}, the projective objects of \(\mathpzc E\) are the retracts of coproducts of objects of \(\sCh(\mathpzc E)^0\).
Consequently \(A\) is projective and, since tensoring preserves coproducts, projectives in \(\mathpzc E\) are closed under tensor products.
Since \(R\) is exact, \(L\) preserves projectives, so the unit \(L(A)\) of \(\mathpzc F\) is projective as well.
The assumed projective model structure supplies dg-projective resolutions in \(\mathpzc F\), hence enough projectives, and \cite[Thm.~4.65]{kellyexact} gives the projective model structure on \(\mathrm{Ch}_{\geq0}(\mathpzc F)\).
The projective model structures on nonnegative and unbounded complexes in both categories are symmetric monoidal by \cite[Def.~4.53 and Prop.~4.55]{kellyexact}, applied to the projective cotorsion pairs: the units are projective, projectives are closed under tensor products, and admissible short exact sequences of projectives split.

Exactness of \(R\) implies that \(\mathrm{Ch}(R)\) preserves degreewise admissible epimorphisms and quasi-isomorphisms, hence fibrations and trivial fibrations.
Since \(L\) is symmetric monoidal and preserves coproducts, \(\mathrm{Ch}(L)\) is symmetric monoidal.
Thus we obtain the monoidal Quillen adjunction
\[
\adjunction{\mathrm{Ch}(\mathpzc E)}{\mathrm{Ch}(\mathpzc F)}{\mathrm{Ch}(L)}{\mathrm{Ch}(R)}.
\]
It induces the adjunction of {\(\infty\)-categories}
\[
\adjunction{\sCh(\mathpzc E)}{\sCh(\mathpzc F)}{\mathbf L}{\mathbf R},
\]
where \(\mathbf L\) is symmetric monoidal by \cite[Prop.~4.1.7.4]{LurieHA}.
Assume that \(A\) belongs to the essential image of \(R\) and that this derived adjunction realizes \(\AA\coloneqq(A,\sCh(\mathpzc F))\) as a connective analytic ring over \(\sCh(\mathpzc E)\).

Since \(R\) preserves kernels, formula~\eqref{eq:left_t_truncation} gives \(\mathbf R\tau^L_{\geq0}\mathrel{{\cong}}\tau^L_{\geq0}\mathbf R\).
The fully faithful functor \(\mathbf R\) therefore identifies the left \(t\)-structure on \(\sCh(\mathpzc F)\) with the induced \(t\)-structure on \(\Mod_\AA^\wedge(\sCh(\mathpzc E))\).
The argument of Proposition~\ref{prop:left_t_connective_part} also identifies \(\sCh_{\geq0}(\mathpzc F)\) with \(\sCh^L_{\geq0}(\mathpzc F)\).
By Lemma~\ref{Lem:localized_heart_adjunction}(iii), the functor \(\mathrm{LH}_0\colon\sCh^L_{\geq0}(\mathpzc F)\to\mathrm{LH}(\mathpzc F)\) is symmetric monoidal, with \(X\otimes^\heartsuit Y\coloneqq\mathrm{LH}_0(X\otimes Y)\).

\begin{proposition}\label{prop:classical_part_monoidal}
The functors \(\mathrm{RLH}_0\colon\sCh^L_{\geq0}(\mathpzc F)\to\mathpzc F\) and \(\mathrm{Cl}_{\mathpzc F}\colon\mathrm{LH}(\mathpzc F)\to\mathpzc F\) are symmetric monoidal.
\end{proposition}
\begin{proof}
On nonnegative complexes the functor \(X\mapsto\coker(d_1^X)\) is symmetric monoidal.
Indeed, since tensoring preserves cokernels, its tensor comparison is the natural isomorphism
\[
\coker\bigl((X_1\otimes Y_0)\oplus(X_0\otimes Y_1)\to X_0\otimes Y_0\bigr)
\cong
\coker(d_1^X)\otimes\coker(d_1^Y).
\]
The unit and associativity compatibilities are induced by those of the tensor product.
By Proposition~\ref{prop:LRHintersect}(iii), it induces \(\mathrm{RLH}_0\) and sends quasi-isomorphisms to isomorphisms.
Restricting to cofibrant complexes and passing to the symmetric monoidal localization therefore proves that \(\mathrm{RLH}_0\) is symmetric monoidal.
Finally, \(\mathrm{RLH}_0=\mathrm{Cl}_{\mathpzc F}\mathrm{LH}_0\) by Remark~\ref{rem:classical_part_homology}.
The functor \(\mathrm{LH}_0\) is a symmetric monoidal localization, so \(\mathrm{Cl}_{\mathpzc F}\) is symmetric monoidal as well.
\end{proof}

The adjunction \(\mathrm{Cl}_{\mathpzc F}\dashv i_{\mathpzc F}\) induces an adjunction on commutative algebras, with fully faithful right adjoint induced by the lax symmetric monoidal inclusion \(i_{\mathpzc F}\).
For a morphism \(B\to C\) in \(\CAlg(\mathpzc F)\) and a \(C\)-module \(M\), define \(\mathrm{Der}_B(C,M)\) to be the set of maps \(C\to C\oplus M\) over \(C\) and under \(B\).
Here \(C\oplus M\) is the square-zero extension, whose multiplication on
\[
(C\oplus M)\otimes(C\oplus M)
\cong(C\otimes C)\oplus(C\otimes M)\oplus(M\otimes C)\oplus(M\otimes M)
\]
is given by multiplication on \(C\) in the first summand, the action of \(C\) on \(M\) in the second and third summands, and zero in the last summand.
The additive lax symmetric monoidal functor \(i_{\mathpzc F}\) preserves this square-zero extension.
Consequently these derivations agree with the derivations from \(i_{\mathpzc F}C\) to \(i_{\mathpzc F}M\) over \(i_{\mathpzc F}B\) in \(\mathrm{LH}(\mathpzc F)\).

Let \(\AA_B\to\AA_C\) be the analytic algebras corresponding to \(i_{\mathpzc F}B\to i_{\mathpzc F}C\) by Proposition~\ref{Prop:connective_preanalytic_heart} and the induced {analytic} structures of Corollary~\ref{Cor:induced_analytic}.
The cotangent complex \(\LL_{\AA_C/\AA_B}\), regarded as an object of \(\sCh(\mathpzc F)\) with its \(C\)-action, is connective by Proposition~\ref{Prop:analytic_cotangent_connective}.
Corollary~\ref{Cor:analytic_Kahler_universal_property} then identifies \(\mathrm{LH}_0(\LL_{\AA_C/\AA_B})\) with the ordinary module of K\"ahler differentials of \(i_{\mathpzc F}C\) over \(i_{\mathpzc F}B\) in \(\mathrm{LH}(\mathpzc F)\).

\begin{definition}
For \(B\to C\) in \(\CAlg(\mathpzc F)\), define \(\Omega^{\mathpzc F}_{C/B}\coloneqq\mathrm{RLH}_0(\LL_{\AA_C/\AA_B})\), with the \(C\)-module structure induced by Proposition~\ref{prop:classical_part_monoidal}.
Thus \(\Omega^{\mathpzc F}_{C/B}\cong\mathrm{Cl}_{\mathpzc F}(\mathrm{LH}_0(\LL_{\AA_C/\AA_B}))\).
\end{definition}

\begin{corollary}\label{cor:repderiv}
For every \(C\)-module \(M\) in \(\mathpzc F\), there is a natural isomorphism
\[
\mathrm{Mod}_C(\mathpzc F)(\Omega^{\mathpzc F}_{C/B},M)\cong\mathrm{Der}_B(C,M).
\]
\end{corollary}
\begin{proof}
The symmetric monoidal adjunction \(\mathrm{Cl}_{\mathpzc F}\dashv i_{\mathpzc F}\) induces the corresponding adjunction on modules over \(i_{\mathpzc F}C\) and \(C\).
It identifies the left-hand side with
\(\mathrm{Mod}_{i_{\mathpzc F}C}(\mathrm{LH}(\mathpzc F))(\mathrm{LH}_0(\LL_{\AA_C/\AA_B}),i_{\mathpzc F}M)\).
By Corollary~\ref{Cor:analytic_Kahler_universal_property}, this is the set of derivations in the left heart.
The square-zero comparison \(i_{\mathpzc F}(C\oplus M)\cong i_{\mathpzc F}C\oplus i_{\mathpzc F}M\) identifies it with \(\mathrm{Der}_B(C,M)\).
\end{proof}

\section{Examples}
\label{sec:examples}

We apply the constructions of \S\ref{sec:constructions} to condensed modules, normed modules, sheaves, and adic completion.

\subsection{Light condensed abelian groups}\label{subsec:light-condensed-abelian-groups}

\begin{notation}\label{Not:light_condensed_categories}
    Following the written accounts \cite[\S2.1--2.3]{camargo2026notessolidgeometry} and \cite[2.1.1.1--2.1.1.5]{kippSyntomic2025}, let \(\ProFin^{\mathrm{lgt}}\) denote the site of light profinite sets, i.e., profinite sets which are countable cofiltered limits of finite sets, with finite jointly surjective families as covers.

    We write
    \[
        \mathrm{Cond}^{\mathrm{lgt},\heartsuit}(\Mod_{\Z})
        \coloneqq \Sh(\ProFin^{\mathrm{lgt}};\Mod_{\Z}^{\heartsuit})
    \]
    for the Grothendieck abelian category of light condensed abelian groups.
    We also write
    \[
        \mathrm{Cond}^{\mathrm{lgt}}(\Mod_{\Z})
        \coloneqq \Sh^{\wedge}(\ProFin^{\mathrm{lgt}};\Mod_{\Z})
    \]
    for the stable {\(\infty\)-category} of \(\Mod_{\Z}\)-valued hypersheaves on \(\ProFin^{\mathrm{lgt}}\).
    By \cite[Cor.~2.6.9]{brinkCondensedGroupCohomology}, this agrees with the unbounded derived {\(\infty\)-category} of \(\mathrm{Cond}^{\mathrm{lgt},\heartsuit}(\Mod_{\Z})\).
    It is a presentably symmetric monoidal stable {\(\infty\)-category}, with symmetric monoidal structure induced from the tensor product on \(\Mod_{\Z}\).
    It carries the usual \(t\)-structure described by homotopy sheaves, with heart \(\mathrm{Cond}^{\mathrm{lgt},\heartsuit}(\Mod_{\Z})\).
    By \cite[Prop.~1.3.5.21]{LurieHA}, this \(t\)-structure is right complete and the coconnective objects are closed under filtered colimits.
    It is also left-separated by hypercompleteness.
\end{notation}

\begin{remark}\label{Rem:light_cantor_generator}
    Let \(C=\{0,1\}^{\N}\) be the Cantor set.
    By \cite[Prop.~2.1.9]{camargo2026notessolidgeometry}, every nonempty light profinite set is a quotient of \(C\).
    It follows that \(\Z[C]\) is a generator of \(\mathrm{Cond}^{\mathrm{lgt},\heartsuit}(\Mod_{\Z})\).
    Moreover, since the light profinite topology is finitary, filtered colimits of sheaves are computed objectwise; hence \(\Z[C]\) is compact.
    Thus \(\Z[C]\) is a compact generator of \(\mathrm{Cond}^{\mathrm{lgt},\heartsuit}(\Mod_{\Z})\).

    However, \(\Z[C]\) is not projective.
    Indeed, \cite[Prop.~3.17 and Thm.~3.18]{clausen2026CondensedMathematicsComplex} imply that \(\mathrm{Ext}^i(\Z[C],M)\ne0\) for some light condensed abelian group \(M\) and some \(i>0\).
\end{remark}

We identify profinite sets with the \(1\)-category of compact Hausdorff totally disconnected topological spaces.

\begin{lemma}[{cf.\ \cite[Prop.~2.1.2]{camargo2026notessolidgeometry}}]\label{Lem:light_surjective_presentation}
    Let \(S\) be a light profinite set.
    Then \(S\) admits a presentation
    \[
        S\mathrel{{\cong}}\lim_m S_m
    \]
    by finite discrete sets with surjective transition maps.
\end{lemma}

\begin{proof}
    The case \(S=\emptyset\) is clear.
    Otherwise, since \(S\) is light profinite, it is compact, Hausdorff, totally disconnected, and metrizable \cite[Props.~2.1.1--2.1.2]{camargo2026notessolidgeometry}.
    Choose a countable clopen basis \(B_0,B_1,B_2,\ldots\).
    Define finite clopen partitions \({\mathsf{P}}_m\) recursively as follows.
    Put \({\mathsf{P}}_0=\{S\}\), and let \({\mathsf{P}}_{m+1}\) be the collection of nonempty clopen sets of the form
    \[
        P\cap B_m,
        \qquad
        P\cap (S\setminus B_m),
        \qquad P\in{\mathsf{P}}_m.
    \]
    Then \({\mathsf{P}}_{m+1}\) refines \({\mathsf{P}}_m\), and the union of the partitions \({\mathsf{P}}_m\) generates the topology of \(S\).
    Let \(S_m\) be the finite discrete quotient of \(S\) whose underlying set is \({\mathsf{P}}_m\); the quotient map sends a point of \(S\) to the unique part of \({\mathsf{P}}_m\) containing it.
    The refinement gives a surjective map \(S_{m+1}\to S_m\).

    The canonical map \(S\to\lim_m S_m\) is surjective because a compatible sequence of partition elements gives a nested sequence of nonempty closed subsets of the compact space \(S\).
    It is injective because the partitions generate the topology: if \(s\neq t\), choose a basis element \(B_m\) containing one of them but not the other; after passing to \({\mathsf{P}}_{m+1}\), the two points lie in distinct parts of the partition.
    Hence it is a homeomorphism.
\end{proof}

\begin{remark}
    Let \(A\) be a finite totally ordered set.
    Each equivalence class in \(A^n/\Sigma_n\) has a unique representative which is a nondecreasing sequence.
    This induces a section
    \[
        s_A\colon A^n/\Sigma_n\to A^n,
    \]
    which we call the \emph{sorted section}.
\end{remark}

\begin{lemma}\label{Lem:light_ordered_approximation}
    Every light profinite set \(S\) admits a presentation \(S\mathrel{{\cong}}\lim_m S_m\) by finite totally ordered sets with surjective monotone transition maps.
    For every \(n\geq0\), the following hold.
    \begin{enumerate}
        \item The sorted sections \(s_{S_m}\) induce a section of \(S^n\to\lim_m(S_m^n/\Sigma_n)\).
        \item The canonical map \(S^n/\Sigma_n\to\lim_m(S_m^n/\Sigma_n)\) is a homeomorphism.
    \end{enumerate}
\end{lemma}

\begin{proof}
    Choose a presentation \(S\mathrel{{\cong}}\lim_m S_m\) with finite discrete \(S_m\) and surjective transition maps \(\rho_{m+1,m}\colon S_{m+1}\to S_m\) as in Lemma~\ref{Lem:light_surjective_presentation}.
    Choose a total order on \(S_0\).
    Having ordered \(S_m\), order \(S_{m+1}\) by arranging the fibers \(\rho_{m+1,m}^{-1}(Q)\), for \(Q\in S_m\), in the order of the corresponding elements \(Q\) of \(S_m\), and by choosing any total order inside each fiber.
    Then \(\rho_{m+1,m}\) is monotone.

    For \(n\geq0\), the sections \(s_{S_m}\) form a natural transformation \(S_m^n/\Sigma_n\to S_m^n\).
    Taking limits gives a section of \(S^n\to\lim_m(S_m^n/\Sigma_n)\).
    This proves (i), and that the natural map
    \[
        S^n/\Sigma_n\to\lim_m(S_m^n/\Sigma_n)
    \]
    is surjective.
    For injectivity, suppose \(x,y\in S^n\) have the same image in every \(S_m^n/\Sigma_n\).
    Writing \(x_m,y_m\) for their images in \(S_m^n\), the sets \(E_m\coloneqq\{\sigma\in\Sigma_n\mid y_m=\sigma x_m\}\) are nonempty and satisfy \(E_{m+1}\subseteq E_m\).
    Finiteness of \(\Sigma_n\) gives \(\sigma\in\bigcap_m E_m\), so \(y=\sigma x\).
    This proves (ii).
\end{proof}

\begin{lemma}\label{Lem:finite_sorting_splitting}
    Fix \(n\geq0\).
    For a finite totally ordered set \(A\), let \(q_A\colon A^n\to A^n/\Sigma_n\) be the quotient map, \(s_A\) its sorted section, and \(d_A\colon\bigoplus_{\sigma\in\Sigma_n}\Z[A^n]\to\Z[A^n]\) the map given by \(\Z[\sigma]-\id_{\Z[A^n]}\) on the \(\sigma\)-summand.
    There are morphisms \(R_A\colon\Z[A^n]\to\bigoplus_{\sigma\in\Sigma_n}\Z[A^n]\), natural for monotone maps, and a constant \(C_n\) independent of \(A\), such that
    \[
        d_AR_A=\id-s_{A,*}q_{A,*},
        \qquad
        \|R_A(a)\|_1\leq C_n\|a\|_1
    \]
    for every \(a\in\Z[A^n](*)\), with the coefficient \(\ell^1\)-norms on the free abelian groups of global sections.
\end{lemma}

\begin{proof}
    Since \(A^n\) is finite, the sheaf condition and the universal property of the free condensed abelian group give
    \[
        \Z[A^n]\mathrel{{\cong}}\bigoplus_{x\in A^n}\Z[\{x\}].
    \]
    Thus a morphism out of \(\Z[A^n]\) is determined by its composites with the summand inclusions \([x]\colon\Z[\{x\}]\to\Z[A^n]\), and identities between such morphisms may be checked after precomposing with these maps.
    We also use the resulting identification of global sections
    \[
        \Z[A^n](*)\mathrel{{\cong}}\bigoplus_{x\in A^n}\Z
    \]
    to write them as finite sums \(\sum_{x \in A^n} n_x[x]\).

    For \(1\leq r\leq n-1\), let \(\tau_r\in\Sigma_n\) be the adjacent transposition which swaps the entries in positions \(r\) and \(r+1\).
    Fix the bubble-sort sequence
    \[
        p_1,p_2,\ldots,p_N
        =
        1,2,\ldots,n-1,
        1,2,\ldots,n-2,
        \ldots,
        1,2,3,1,2,1.
    \]
    For \(x\in A^n\), define a sequence
    \[
        u_0=x,\quad u_1,\quad \ldots,\quad u_N=x^\uparrow
    \]
    as follows.
    At step \(j\), compare the entries of \(u_{j-1}\) in positions \(p_j\) and \(p_j+1\).
    If they are already ordered, set \(u_j=u_{j-1}\).
    If they are out of order, set \(u_j=\tau_{p_j}u_{j-1}\).
    We call \(j\) an actual swap if the latter case occurs.
    The terminal tuple \(x^\uparrow\) is the nondecreasing rearrangement of \(x\).

    At an actual swap \(j\), suppose the two entries being swapped are \((a,b)\) with \(a>b\).
    Let the correction tuple \(c_j\in A^n\) be obtained from \(u_{j-1}\) by replacing these two entries by \((b,b)\) and leaving all other entries unchanged.
    Then \(\tau_{p_j}c_j=c_j\).
    Define
    \begin{equation}\label{Eq:finite_sorting_RA}
        R_A([x])\coloneqq
        \sum_{\substack{1\leq j\leq N\\ j\text{ an actual swap}}}
        \bigl([c_j]-[u_{j-1}]\bigr)_{\tau_{p_j}}
        \in
        \bigoplus_{\sigma\in\Sigma_n}\Z[A^n](*),
    \end{equation}
    where \((-)_{\tau_{p_j}}\) means that the element is placed in the \(\tau_{p_j}\)-summand.
    Extending linearly gives \(R_A\), using
    \[
        \begin{aligned}
            \Hom\biggl(\Z[A^n],\bigoplus_{\sigma\in\Sigma_n}\Z[A^n]\biggr)
            \cong\prod_{x\in A^n}\bigoplus_{\sigma\in\Sigma_n}\Z[A^n](*).
        \end{aligned}
    \]
    For an actual swap \(j\), the definition of \(d_A\) gives
    \begin{align*}
        d_A\Bigl(\bigl([c_j]-[u_{j-1}]\bigr)_{\tau_{p_j}}\Bigr)
        &=(\tau_{p_j}-\id)\bigl([c_j]-[u_{j-1}]\bigr) \\
        &=[\tau_{p_j}c_j]-[\tau_{p_j}u_{j-1}]-[c_j]+[u_{j-1}] \\
        &=[c_j]-[u_j]-[c_j]+[u_{j-1}] \\
        &=[u_{j-1}]-[u_j].
    \end{align*}
    Summing over the actual swaps, and inserting the zero contributions from the non-swap steps, gives
    \[
        d_AR_A([x])
        =
        \sum_{j=1}^N([u_{j-1}]-[u_j])
        =
        [x]-[x^\uparrow].
    \]
    Since \(x^\uparrow=s_Aq_A(x)\), this proves \(d_AR_A=\id-s_{A,*}q_{A,*}\).
    Hence, if \(y\in\ker(q_{A,*})\), then \(d_AR_A(y)=y\), so \(d_A\) is split surjective onto \(\ker(q_{A,*})\).

    We next check naturality for monotone maps.
    Let \(f\colon A\to B\) be monotone, and write again \(f\) for the induced maps \(A^n\to B^n\) and \(\Z[A^n]\to\Z[B^n]\).
    If \(u_0,\ldots,u_N\) is the bubble-sort sequence for \(x\in A^n\), then \(f(u_0),\ldots,f(u_N)\) is obtained from the bubble-sort sequence for \(f(x)\) by allowing some actual swaps to become non-swap steps.
    Indeed, if the compared entries of \(u_{j-1}\) are ordered, their images are ordered.
    If they are \((a,b)\) with \(a>b\), then the images satisfy \(f(a)\geq f(b)\); if \(f(a)>f(b)\), the same adjacent swap occurs after applying \(f\), while if \(f(a)=f(b)\), the step becomes a non-swap step.

    More explicitly, suppose \(j\) is an actual swap for \(x\).
    If \(f(a)>f(b)\), then the correction tuple \(c'_j\) for \(f(x)\) at step \(j\) satisfies \(c'_j=f(c_j)\), so
    \[
        f\Bigl(\bigl([c_j]-[u_{j-1}]\bigr)_{\tau_{p_j}}\Bigr)
        =
        \bigl([c'_j]-[f(u_{j-1})]\bigr)_{\tau_{p_j}}.
    \]
    If \(f(a)=f(b)\), then \(f(c_j)=f(u_{j-1})\), so the image of the same correction summand is zero.
    These two cases account for all actual swaps in the bubble-sort sequence for \(f(x)\), and hence
    \[
        \bigoplus_{\sigma\in\Sigma_n}f R_A=R_B f
    \]
    by linearity.

    Finally, formula~\eqref{Eq:finite_sorting_RA} gives a uniform \(\ell^1\)-bound.
    For a basis element \([x]\) there are at most \(N\) actual swaps, and each correction summand \(([c_j]-[u_{j-1}])_{\tau_{p_j}}\) has \(\ell^1\)-norm at most \(2\).
    Hence \(\|R_A([x])\|_1\leq 2N\).

    If \(a=\sum_{x\in A^n} a_x[x]\), then by linearity and the triangle inequality,
    \[
        \|R_A(a)\|_1
        \leq
        \sum_{x \in A^n} |a_x|\,\|R_A([x])\|_1
        \leq
        2N\sum_{x \in A^n} |a_x|
        =
        2N\|a\|_1.
    \]
    Thus we may take \(C_n=2N\).
\end{proof}

\begin{lemma}\label{Lem:light_quotient_relation}
    Let \(S\) be a light profinite set and let \(n\geq0\).
    Write \(q\colon S^n\to S^n/\Sigma_n\) for the quotient map, and let \(d\colon \bigoplus_{\sigma\in\Sigma_n}\Z[S^n]\to \Z[S^n]\) be the map whose restriction to the \(\sigma\)-summand is \(\Z[\sigma]-\id_{\Z[S^n]}\).
    Then
    \[
        \bigoplus_{\sigma\in\Sigma_n}\Z[S^n]
        \xrightarrow{d}
        \Z[S^n]
        \xrightarrow{q_*}
        \Z[S^n/\Sigma_n]
        \to 0
    \]
    is exact in \(\mathrm{Cond}^{\mathrm{lgt},\heartsuit}(\Mod_{\Z})\), is split exact on the right, and \(d\) is split surjective onto \(\ker(q_*)\).
\end{lemma}

\begin{proof}
    Choose a presentation \(S\mathrel{{\cong}}\lim_m S_m\) by finite totally ordered sets with surjective monotone transition maps as in Lemma~\ref{Lem:light_ordered_approximation}.
    The compatible sorted sections induce a section \(s\colon S^n/\Sigma_n\to S^n\) of \(q\).
    Hence \(q_*\) is split surjective.

    To split \(d\) onto \(\ker(q_*)\), apply Lemma~\ref{Lem:finite_sorting_splitting} at each finite level.
    It gives morphisms
    \[
        R_{S_m}\colon \Z[S_m^n]\to\bigoplus_{\sigma\in\Sigma_n}\Z[S_m^n]
    \]
    satisfying \(d_{S_m}R_{S_m}=\id-s_{S_m,*}q_{m,*}\), where \(q_m\colon S_m^n\to S_m^n/\Sigma_n\) is the quotient map.
    Naturality of \(R_{S_m}\) in Lemma~\ref{Lem:finite_sorting_splitting} makes these maps compatible with the monotone transition maps \(S_{m+1}\to S_m\).
    Let \(C_n\) be the uniform \(\ell^1\) bound from the same lemma.

    We now recall the bounded finite-level description from \cite[Prop.~3.3]{clausen2026CondensedMathematicsComplex}.
    Applied to the presentation \(S^n\mathrel{{\cong}}\lim_m S_m^n\), it gives an equality of sheaves
    \[
        \Z[S^n]
        =
        \bigcup_{M>0}\lim_m \Z[S_m^n]_{\ell^1\leq M}.
    \]
    Here \(\Z[S_m^n]_{\ell^1\leq M}\) denotes the finite subsheaf of \(\Z[S_m^n]\) consisting of integral linear combinations \(\sum_{x\in S_m^n} a_x[x]\) with \(\sum_{x\in S_m^n} |a_x|\leq M\).
    Thus, on a test object, sections of \(\Z[S^n]\) are locally represented by compatible finite-level sections whose \(\ell^1\)-norms are bounded by one constant.
    The same description applies to the finite direct sum \(\bigoplus_{\sigma\in\Sigma_n}\Z[S^n]\).

    For every \(M\), the maps \(R_{S_m}\) restrict to compatible maps of finite subsheaves
    \[
        \lim_m \Z[S_m^n]_{\ell^1\leq M}
        \to
        \lim_m\biggl(\bigoplus_{\sigma\in\Sigma_n}\Z[S_m^n]\biggr)_{\ell^1\leq C_nM},
    \]
    where the \(\ell^1\)-norm on the right is induced from identifying \(\bigoplus_{\sigma\in\Sigma_n}\Z[S_m^n]\) with \(\Z[\coprod_{\sigma\in\Sigma_n}S_m^n]\).
    Passing to the union over \(M\) gives a morphism of sheaves \(R\colon \Z[S^n]\to\bigoplus_{\sigma\in\Sigma_n}\Z[S^n]\).
    The identity \(d_{S_m}R_{S_m}=\id-s_{S_m,*}q_{m,*}\) on each finite level is compatible with the transition maps and hence passes to each limit and then to the union.
    Therefore \(dR=\id-s_*q_*\).
    Hence, for every \(z\in\ker(q_*)\), we have \(dR(z)=z\).
    Thus the restriction of \(R\) to \(\ker(q_*)\) is the desired splitting of \(d\) onto \(\ker(q_*)\).
    Since \(q_*d=0\), this also proves exactness.
\end{proof}

\begin{corollary}\label{Cor:light_key_quotient}
    Let \(S,T\) be light profinite sets and let \(n\geq0\).
    Then the canonical map
    \[
        \Hom(\Z[T],\Z[S^n])_{\Sigma_n}
        \to
        \Hom(\Z[T],\Z[S^n/\Sigma_n])
    \]
    is an isomorphism.
\end{corollary}

\begin{proof}
    Apply \(\Hom(\Z[T],-)\) to the sequence in Lemma~\ref{Lem:light_quotient_relation}.
    Since \(q_*\) is split surjective and \(d\) is split surjective onto \(\ker(q_*)\), the relevant exactness and surjectivity are preserved.
    Hence we obtain an exact sequence
    \[
        \Hom\Bigl(\Z[T],\bigoplus_{\sigma\in\Sigma_n}\Z[S^n]\Bigr)
        \!\xrightarrow{d_*}\!
        \Hom(\Z[T],\Z[S^n])
        \!\xrightarrow{q_*}\!
        \Hom(\Z[T],\Z[S^n/\Sigma_n])
        \!\to 0.
    \]
    Since \(\Sigma_n\) is finite, the source identifies with \(\bigoplus_{\sigma\in\Sigma_n}\Hom(\Z[T],\Z[S^n])\).
    Under this identification, the restriction of \(d_*\) to the \(\sigma\)-summand sends
    \[
        f\mapsto \sigma f-f.
    \]
    Thus the cokernel of \(d_*\) is precisely \(\Hom(\Z[T],\Z[S^n])_{\Sigma_n}\), which is the source of the corollary.
    The displayed exact sequence identifies this cokernel with \(\Hom(\Z[T],\Z[S^n/\Sigma_n])\), which is the target.
\end{proof}

\begin{notation}
    Choose a set \({\mathsf{S}}\) of light profinite sets which contains the Cantor set \(C\) and the point, and is closed under finite disjoint unions, finite products, and \(S\mapsto S^n/\Sigma_n\) for \(n\geq0\).
\end{notation}

\begin{definition}\label{Def:light_core}
    Let \(\BBB^{\mathrm{lgt}}\subseteq\mathrm{Cond}^{\mathrm{lgt},\heartsuit}(\Mod_{\Z})\) be the full subcategory spanned by \(\Z[S]\), for \(S\in{\mathsf{S}}\).
    It is additive since \({\mathsf{S}}\) is closed under finite disjoint unions.
\end{definition}

\begin{proposition}\label{Prop:light_core}
    The category \(\BBB^{\mathrm{lgt}}\) is a projective algebraic core.
\end{proposition}

\begin{proof}
    The additive category \(\BBB^{\mathrm{lgt}}\) contains the unit \(\Z[*]\) and is closed under tensor products, since   \({\mathsf{S}}\) is closed under finite products and \(\Z[S]\otimes\Z[T]\mathrel{{\cong}}\Z[S\times T]\)  \cite[\S2]{scholze2026lecturescondensedmathematics}.
    Thus \(\BBB^{\mathrm{lgt}}\) is a pre-core.

    For \(S\in{\mathsf{S}}\) and \(n\geq0\), Lemma~\ref{Lem:light_quotient_relation} identifies the coinvariant of \(\Z[S]^{\otimes n}\) with \(\Z[S^n/\Sigma_n]\).
    Since \(S^n/\Sigma_n\in{\mathsf{S}}\) and \(\BBB^{\mathrm{lgt}}\) is a full subcategory, this is also the coinvariant in \(\BBB^{\mathrm{lgt}}\).

    Finally, the projectivity condition in Definition~\ref{Def:projective_algebraic_core} is exactly the conclusion of Corollary~\ref{Cor:light_key_quotient} for the action of \(\Sigma_n\) on \(S^n\).
    Hence \(\BBB^{\mathrm{lgt}}\) is a projective algebraic core.

\end{proof}

\begin{remark}\label{Rem:light_core_independence}
    The {\(\infty\)-category} \(\CCC_{\BBB^{\mathrm{lgt}}}\) is independent of the choice of \({\mathsf{S}}\) up to \(t\)-exact symmetric monoidal equivalence.
    Indeed, every nonempty light profinite set is a retract of \(C\) by \cite[Thm.~7.8 and Prop.~2.8]{kechris1995ClassicalDescriptiveSetTheory}.
    Then the claim follows from Proposition~\ref{Prop:core_retract_invariance}.
\end{remark}

\begin{theorem}\label{Thm:light_localized_context}
    The realization functor
    \[
        L_{\mathrm{lgt}}\colon
        \CCC_{\BBB^{\mathrm{lgt}}}
        \to
        \mathrm{Cond}^{\mathrm{lgt}}(\Mod_{\Z})
    \]
    induced by the inclusion
    \[
        \BBB^{\mathrm{lgt}}
        \subseteq
        \mathrm{Cond}^{\mathrm{lgt},\heartsuit}(\Mod_{\Z})
    \]
    exhibits \(\mathrm{Cond}^{\mathrm{lgt}}(\Mod_{\Z})\) as a localized context over \(\CCC_{\BBB^{\mathrm{lgt}}}\).
\end{theorem}

\begin{proof}
    By Proposition~\ref{Prop:light_core}, \(\BBB^{\mathrm{lgt}}\) is a projective algebraic core, and therefore \(\CCC_{\BBB^{\mathrm{lgt}}}\) is a derived algebraic context by Proposition~\ref{Prop:DAC_envelope}.

    The objects \(\Z[S]\) are flat by \cite[Prop.~3.4]{clausen2026CondensedMathematicsComplex}, and consequently, \(\Z[S]\otimes\Z[T]\mathrel{{\cong}}\Z[S\times T]\) also holds in \(\mathrm{Cond}^{\mathrm{lgt}}(\Mod_{\Z})\).
    Thus the inclusion \(\BBB^{\mathrm{lgt}}\to\mathrm{Cond}^{\mathrm{lgt}}(\Mod_{\Z})_{\geq0}\) is additive and symmetric monoidal.
    The universal property of \(\PPP_\Sigma(\BBB^{\mathrm{lgt}})\) therefore gives a colimit-preserving symmetric monoidal functor
    \[
        L_{\mathrm{lgt},\geq0}\colon
        \PPP_\Sigma(\BBB^{\mathrm{lgt}})
        \to
        \mathrm{Cond}^{\mathrm{lgt}}(\Mod_{\Z})_{\geq0}
    \]
    sending the representable associated to \(\Z[S]\) to the light condensed abelian group \(\Z[S]\).
    Using the identifications
    \[
        \CCC_{\BBB^{\mathrm{lgt}}}
        \mathrel{{\cong}}
        \PPP_\Sigma(\BBB^{\mathrm{lgt}})\otimes\Sp,
        \qquad
        \mathrm{Cond}^{\mathrm{lgt}}(\Mod_{\Z})
        \mathrel{{\cong}}
        \mathrm{Cond}^{\mathrm{lgt}}(\Mod_{\Z})_{\geq0}\otimes\Sp,
    \]
    tensoring \(L_{\mathrm{lgt},\geq0}\) with \(\Sp\) in \(\CAlg(\PrL)\) gives the displayed colimit-preserving symmetric monoidal functor
    \[
        L_{\mathrm{lgt}}\colon
        \CCC_{\BBB^{\mathrm{lgt}}}
        =
        \Sp(\PPP_\Sigma(\BBB^{\mathrm{lgt}}))
        \to
        \mathrm{Cond}^{\mathrm{lgt}}(\Mod_{\Z}).
    \]

    By Notation~\ref{Not:light_condensed_categories}, \(\mathrm{Cond}^{\mathrm{lgt}}(\Mod_{\Z})\) is presentable and stable, and its \(t\)-structure is left separated, right complete, and compatible with filtered colimits.
    By Remark~\ref{Rem:light_cantor_generator}, the objects of \(\BBB^{\mathrm{lgt}}\) generate \(\mathrm{Cond}^{\mathrm{lgt},\heartsuit}(\Mod_{\Z})\), hence also generate \(\mathrm{Cond}^{\mathrm{lgt}}(\Mod_{\Z})_{\geq0}\) in the sense of \cite[Def.~C.2.1.1]{LurieSpectral}; see the proof of \cite[Thm.~C.2.2.1]{LurieSpectral}.
    Since \(\BBB^{\mathrm{lgt}}\) is closed under finite direct sums, \cite[Cor.~C.2.1.10]{LurieSpectral}, together with Construction~\ref{Cons:DAC_envelope}, shows that \(L_{\mathrm{lgt}}\) is a \(t\)-exact localization.

    It remains to check that \(L_{\mathrm{lgt}}\) satisfies the \(\LSym\)-condition of Definition~\ref{Def:LocCont}.
    Let \(\KKK\coloneqq\ker(L_{\mathrm{lgt}})\).
    By Proposition~\ref{Prop:LSym_condition_trick}, it suffices to show \(\LSym^n_{\CCC_{\BBB^{\mathrm{lgt}}}}(X)\in\KKK\) for every \(X\in\KKK\) and every \(n>0\).

    Let \(\HHH\subseteq\CCC_{\BBB^{\mathrm{lgt}}}\) be the full subcategory spanned by the objects \(X\) such that
    \[
        \LSym^n_{\CCC_{\BBB^{\mathrm{lgt}}}}(X)\in\KKK
    \]
    for all \(n>0\).
    By Example~\ref{Ex:LSym_filtration_stability}, the subcategory \(\HHH\) is stable and closed under all colimits.

    We next prove that every connective object of \(\KKK\) belongs to \(\HHH\).
    By \cite[Rem.~4.2.5]{camargo2026notessolidgeometry}, \(\mathrm{Cond}^{\mathrm{lgt}}(\Mod_{\Z})_{\geq0}\) carries sifted colimit-preserving derived symmetric power functors
    \[
        \Sym^n_{\mathrm{lgt}}\colon
        \mathrm{Cond}^{\mathrm{lgt}}(\Mod_{\Z})_{\geq0}
        \to
        \mathrm{Cond}^{\mathrm{lgt}}(\Mod_{\Z})_{\geq0}.
    \]
    We compare the two sifted colimit-preserving functors
    \[
        L_{\mathrm{lgt}}\circ\LSym^n_{\CCC_{\BBB^{\mathrm{lgt}}}},
        \qquad
        \Sym^n_{\mathrm{lgt}}\circ L_{\mathrm{lgt}}
        \colon
        \PPP_\Sigma(\BBB^{\mathrm{lgt}})
        \to
        \mathrm{Cond}^{\mathrm{lgt}}(\Mod_{\Z})_{\geq0}.
    \]
    Since \(\PPP_\Sigma(\BBB^{\mathrm{lgt}})\) is freely generated under sifted colimits by \(\BBB^{\mathrm{lgt}}\), it is enough to compare them on \(\BBB^{\mathrm{lgt}}\).
    For \(S\in{\mathsf{S}}\), the functor \(L_{\mathrm{lgt}}\circ\LSym^n_{\CCC_{\BBB^{\mathrm{lgt}}}}\) sends \(\Z[S]\) to \(\Z[S^n/\Sigma_n]\), by the definition of \(\CCC_{\BBB^{\mathrm{lgt}}}\) and the proof of Proposition~\ref{Prop:light_core}.
    By construction, \(\Sym^n_{\mathrm{lgt}}(\Z[S])\) is the hypersheafification of
        \[
            T\longmapsto\Z[\Cont(T,S)^n/\Sigma_n] \mathrel{{\cong}} \Z[\Cont(T,S^n)]_{\Sigma_n}.
        \]
    Since this is discrete, it can be computed as the ordinary sheafification of abelian presheaves.
    The latter commutes with taking coinvariants, so that
    \[ \Sym^n_{\mathrm{lgt}}(\Z[S]) \mathrel{{\cong}} \Z[S^n]_{\Sigma_n}\mathrel{{\cong}}\Z[S^n/\Sigma_n]\]
    by Lemma~\ref{Lem:light_quotient_relation}, and these identifications are functorial on all of \(\BBB^{\mathrm{lgt}}\).
    In particular, if \(X\in\KKK\cap(\CCC_{\BBB^{\mathrm{lgt}}})_{\geq0}\), then \(L_{\mathrm{lgt}}\LSym^n_{\CCC_{\BBB^{\mathrm{lgt}}}}(X)\mathrel{{\cong}}\Sym^n_{\mathrm{lgt}}(0)\mathrel{{\cong}}0\), so \(X\in\HHH\).

    Since \(L_{\mathrm{lgt}}\) is \(t\)-exact, \(\KKK\) is closed under connective covers.
    Remark~\ref{Rem:connective_kernel_generation} therefore shows that \(\KKK\) is generated as a localizing subcategory by its connective objects, so \(\KKK\subseteq\HHH\).
    This proves the \(\LSym\)-condition.
\end{proof}

\begin{remark}\label{Rem:classical_condensed_analytic}
    A light analytic ring in the sense of Clausen and Scholze (see \cite[Def.~4.1.1]{camargo2026notessolidgeometry}) gives an analytic ring over \(\mathrm{Cond}^{\mathrm{lgt}}(\Mod_\Z)\) in our sense.
    To see this, let \(A\) be its underlying derived algebra and let
    \[
        \adjunction{\Mod_A(\mathrm{Cond}^{\mathrm{lgt}}(\Mod_\Z))}{\DDD}{\lambda}{\iota}
    \]
    be its localization.
    We check the hypotheses of Proposition~\ref{prop:testconnective}.
    By \cite[Rem.~4.1.3 and Prop.~4.1.8]{camargo2026notessolidgeometry}, \(\DDD\) is presentable and stable, and \(\iota\) preserves colimits and is \(t\)-exact for the induced \(t\)-structure.
    By \cite[Prop.~4.1.6]{camargo2026notessolidgeometry}, \(\lambda\) is symmetric monoidal, giving (i),
    and (ii) holds by assumption.

    For each light profinite \(S\), put
    \[
        C_S\coloneqq\cofib\bigl(A[S]\longrightarrow\iota\lambda A[S]\bigr).
    \]
    Both terms are connective, so \(C_S\) is a connective object of \(\ker(\lambda)\).
    Since the modules \(A[S]\) generate the ambient module {\(\infty\)-category} under colimits and shifts, the \(C_S\) generate \(\ker(\lambda)\) as a localizing subcategory, proving (iii).

    Finally, \cite[Prop.~4.2.6]{camargo2026notessolidgeometry}  gives (iv).
    Proposition~\ref{prop:testconnective} therefore supplies the asserted analytic structure.
    In particular, this applies to the solid and liquid analytic rings \cite[Ex.~4.1.4(2)--(3)]{camargo2026notessolidgeometry}.
\end{remark}

\subsection{Condensed \texorpdfstring{\(\mathbb Q_{\disc}\)}{Qdisc}-modules}
\label{subsec:condensed-rational}

\begin{notation}
    Fix an uncountable strong limit cardinal \(\kappa\), and let \(\ProFin\) denote the category of profinite sets of cardinality less than \(\kappa\), with finite jointly surjective families as covers.
    In this and the next subsection, all condensed objects are \(\kappa\)-condensed, and we suppress \(\kappa\) from the notation.
    In particular, the free modules indexed by the extremally disconnected objects of \(\ProFin\) form a set of compact projective generators; see \cite[Thm.~2.2]{scholze2026lecturescondensedmathematics}.
    We write
    \[
        \mathrm{Cond}^{\heartsuit}(\Mod_{\mathbb Q_{\disc}})
        \coloneqq
        \Sh(\ProFin;\Mod_{\mathbb Q}^{\heartsuit})
    \]
    for the Grothendieck abelian category of condensed \(\mathbb Q_{\disc}\)-modules, and
    \[
        \mathrm{Cond}(\Mod_{\mathbb Q_{\disc}})
        \coloneqq
        \sCh\bigl(\mathrm{Cond}^{\heartsuit}(\Mod_{\mathbb Q_{\disc}})\bigr)
    \]
    for its unbounded derived {\(\infty\)-category}.
    This is a presentably symmetric monoidal stable {\(\infty\)-category} with its usual \(t\)-structure.
    By \cite[Prop.~1.3.5.21]{LurieHA}, this \(t\)-structure is left separated and right complete, and its coconnective objects are closed under filtered colimits.
    It is compatible in the sense of Definition~\ref{Def:compatible_t_structure}: the unit \(\mathbb Q[*]\) is connective and tensor products of connective objects are connective.
\end{notation}

\begin{definition}\label{Def:cond_Q_core}
    Let \(\BBB_{\mathbb Q}^{\mathrm{cond}}\subseteq\mathrm{Cond}^{\heartsuit}(\Mod_{\mathbb Q_{\disc}})\) be the full subcategory spanned by the free modules \(\mathbb Q[S]\), for \(S\in\ProFin\).
\end{definition}

\begin{lemma}\label{Lem:cond_Q_core}
    The category \(\BBB_{\mathbb Q}^{\mathrm{cond}}\) is a projective algebraic core.
\end{lemma}

\begin{proof}
    By the same argument as in Proposition~\ref{Prop:light_core}, \(\BBB_{\mathbb Q}^{\mathrm{cond}}\) is a pre-core.

    Let a finite group \(G\) act on \(S\in\ProFin\), and write \(q\colon S\to S/G\) for the quotient map.
    For every \(F\in\mathrm{Cond}^{\heartsuit}(\Mod_{\mathbb Q_{\disc}})\), the sheaf condition gives
    \[
        q^*\colon F(S/G)\xrightarrow{\cong}F(S)^G,
    \]
    since \(q\) and the family \(\{(\id,g)\colon S\to S\times_{S/G}S\}_{g\in G}\) are covers.

    Consider the sequence
    \[
        \bigoplus_{g\in G}\mathbb Q[S]
        \xrightarrow{d}
        \mathbb Q[S]
        \xrightarrow{q_*}
        \mathbb Q[S/G]
        \to 0,
    \]
    where the restriction of \(d\) to the \(g\)-summand is \(g-\id\).
    The averaging idempotent \(e\coloneqq |G|^{-1}\sum_{g\in G}g\) satisfies \(eg=e\) for every \(g\in G\).
    Under \(\Hom(\mathbb Q[S],\mathbb Q[S])\cong\mathbb Q[S](S)\), it therefore defines an element of \(\mathbb Q[S](S)^G\mathrel{{\cong}}\mathbb Q[S](S/G)\), hence a morphism \(s\colon\mathbb Q[S/G]\to\mathbb Q[S]\) with \(sq_*=e\).
    Since \(q_*\) is an epimorphism and \(q_*e=q_*\), the identity \(sq_*=e\) implies \(q_*s=\id\).

    Define \(R\colon\mathbb Q[S]\to\bigoplus_{g\in G}\mathbb Q[S]\) by taking each component to be \(-|G|^{-1}\id\).
    Then \(dR=\id-e=\id-sq_*\).
    As in the proof of Lemma~\ref{Lem:light_quotient_relation}, these identities and \(q_*d=0\) show that the displayed sequence is exact, that \(q_*\) is split surjective, and that \(d\) is split surjective onto \(\ker(q_*)\).

    Taking \(G=\Sigma_n\) acting on \(S^n\) gives \(\Sym^n_{\BBB_{\mathbb Q}^{\mathrm{cond}}}(\mathbb Q[S])\cong\mathbb Q[S^n/\Sigma_n]\).
    The projectivity condition follows from the split exactness as in Corollary~\ref{Cor:light_key_quotient}.
\end{proof}

\begin{theorem}\label{Thm:cond_Q_localized_context}
    The realization functor
    \[
        L_{\mathrm{cond},\mathbb Q}\colon
        \CCC_{\BBB_{\mathbb Q}^{\mathrm{cond}}}
        \to
        \mathrm{Cond}(\Mod_{\mathbb Q_{\disc}})
    \]
    induced by the inclusion
    \[
        \BBB_{\mathbb Q}^{\mathrm{cond}}
        \subseteq
        \mathrm{Cond}^{\heartsuit}(\Mod_{\mathbb Q_{\disc}})
    \]
    exhibits \(\mathrm{Cond}(\Mod_{\mathbb Q_{\disc}})\) as a localized context over \(\CCC_{\BBB_{\mathbb Q}^{\mathrm{cond}}}\).
\end{theorem}

\begin{proof}
    By Lemma~\ref{Lem:cond_Q_core}, \(\BBB_{\mathbb Q}^{\mathrm{cond}}\) is a projective algebraic core, and therefore \(\CCC_{\BBB_{\mathbb Q}^{\mathrm{cond}}}\) is a derived algebraic context by Proposition~\ref{Prop:DAC_envelope}.

    Flatness of \(\Z[S]\) \cite[Prop.~3.4]{clausen2026CondensedMathematicsComplex} implies flatness of \(\mathbb Q[S]\) by extension of scalars.
    The objects of \(\BBB_{\mathbb Q}^{\mathrm{cond}}\) generate \(\mathrm{Cond}^{\heartsuit}(\Mod_{\mathbb Q_{\disc}})\).
    As in the proof of Theorem~\ref{Thm:light_localized_context}, the inclusion \(\BBB_{\mathbb Q}^{\mathrm{cond}}\to\mathrm{Cond}(\Mod_{\mathbb Q_{\disc}})_{\geq0}\) induces a colimit-preserving symmetric monoidal functor \(L_{\mathrm{cond},\mathbb Q}\), which is a \(t\)-exact localization by the same application of \cite[Cor.~C.2.1.10]{LurieSpectral}.

    Finally, the \(\LSym\)-condition follows from Lemma~\ref{Lem:char_zero_LSym_condition}, since \(\CCC_{\BBB_{\mathbb Q}^{\mathrm{cond}}}\) is \(\mathbb Q\)-linear.
\end{proof}

\begin{example}\label{Ex:condensed_R_context}
Let \(R\in\CAlg(\mathrm{Cond}^{\heartsuit}(\Mod_{\mathbb Q_{\disc}}))\).
Let \(\overline{{\mathscr{P}}}\) be the smallest full subcategory of \(\Mod_R(\mathrm{Cond}(\Mod_{\mathbb Q_{\disc}}))\) which contains the free modules \(R[S]\) for extremally disconnected \(S\in\ProFin\) and which is closed under finite sums, finite tensor products, and retracts.
Flatness of the \(R[S]\) ensures that \(\overline{{\mathscr{P}}}\) lies in the heart, and averaging makes it a projective algebraic core as in Proposition~\ref{prop:coreoverlinep}.

Since the \(R[S]\) generate the connective part, the proof of Theorem~\ref{Thm:cond_Q_localized_context} gives the localized context
\[
    \CCC_{\overline{{\mathscr{P}}}}
    \longrightarrow
    \Mod_R(\mathrm{Cond}(\Mod_{\mathbb Q_{\disc}})).
\]

In particular, this applies to the condensed ring \(\R\colon S\mapsto\Cont(S,\R)\).
We denote the resulting localized context by \(\mathrm{Cond}_{\R}\), with ambient derived algebraic context \(\CCC_{\mathrm{cond},\R}\).
Objects of \(\mathrm{Cond}_{\R}\) are called \emph{condensed \(\R\)-modules}.
Such an object \(V\) is called \emph{static} if \(V\in\mathrm{Cond}_{\R}^{\heartsuit}\).
{By Proposition~\ref{prop:symonheartA}(iii), the heart \(\mathrm{Cond}_{\R}^{\heartsuit}\) identifies with the ordinary category of condensed real vector spaces of \cite[Lecture~III]{scholze2026lecturesanalyticgeometry}.}
\end{example}

\begin{remark}\label{Rem:rational_condensed_analytic}
Let \(A\) be a condensed animated \(\mathbb Q_{\disc}\)-algebra with an analytic ring structure in the sense of Clausen and Scholze, and suppose that \(A\) itself is complete.
This gives an analytic ring over \(\mathrm{Cond}(\Mod_{\mathbb Q_{\disc}})\) in our sense: completion of \(A\)-modules is a symmetric monoidal localization \cite[Prop.~12.4 and Rem.~12.5]{scholze2026lecturesanalyticgeometry}, and it satisfies the \(\LSym_A\)-condition since \(\LSym_A^n(M)\cong M^{\otimes_A n}_{h\Sigma_n}\) in this \(\mathbb Q\)-linear setting.
\end{remark}

\subsection{\texorpdfstring{\(\mathcal M\)}{M}-complete condensed \texorpdfstring{\(\R\)}{R}-modules}\label{subsec:M-complete-condensed-R-modules}

\begin{notation}[{\cite[Lecture~III and Def.~4.1]{scholze2026lecturesanalyticgeometry}}]\label{Not:M_of_S}
Let \(S=\lim_i S_i\) be a profinite set written as a limit of finite sets.
For \(c>0\), let \(\mathcal M(S_i,\R)_{\le c}\subseteq\R[S_i]\) be the subspace of \(\ell^1\)-norm at most \(c\).
Define
\[
\mathcal M(S,\R)_{\le c}\coloneqq\lim_i\mathcal M(S_i,\R)_{\le c},
\qquad
\mathcal M(S,\R)\coloneqq\bigcup_{c>0}\mathcal M(S,\R)_{\le c},
\]
where the limit and union are formed in condensed sets.
Addition and scalar multiplication make this a static condensed \(\R\)-module.
We abbreviate it to \(\mathcal M(S)\).
The compatible maps \(S_i\to\mathcal M(S_i)_{\le1}\), \(s\mapsto[s]\), induce the \emph{Dirac map} \(S\to\mathcal M(S)\).
\end{notation}

We retain the bound \(\kappa\) of \S\ref{subsec:condensed-rational}.
A condensed set is quasicompact if it admits a surjection from an object of \(\ProFin\), and quasiseparated if the fiber product of any two such objects over it is quasicompact.

\begin{definition}[{\cite[Def.~4.1]{scholze2026lecturesanalyticgeometry}}]
A static condensed \(\R\)-module \(V\) is \emph{\(\mathcal M\)-complete} if its underlying condensed set is quasiseparated and every map \(S\to V\), with \(S\in\ProFin\), extends along the Dirac map to a morphism \(\mathcal M(S)\to V\).
We write \(\mathcal M\mathrm{Cpl}_{\R}\) for the full subcategory of \(\mathrm{Cond}_{\R}^{\heartsuit}\) spanned by these objects.
\end{definition}
The extension is unique by \cite[Prop.~4.4]{scholze2026lecturesanalyticgeometry}.

\begin{definition}[{\cite[Def.~4.2]{scholze2026lecturesanalyticgeometry}}]\label{Def:Smith_spaces}
A static \(\mathcal M\)-complete condensed \(\R\)-module \(V\) is a \emph{Smith space} if there is a compact Hausdorff subset \(K\subseteq V\) such that \(V=\bigcup_{c>0}cK\) as condensed sets.
We write \(\mathrm{Smith}_{\R}\) for the full subcategory spanned by the Smith spaces with such a generating compact set \(K\) of cardinality less than \(\kappa\).
\end{definition}

\begin{example}\label{Ex:M_S_Smith}
For every \(S\in\ProFin\), the module \(\mathcal M(S)\) is a Smith space, with compact generating subset \(\mathcal M(S)_{\le1}\); see \cite[Lecture~IV]{scholze2026lecturesanalyticgeometry}.
\end{example}

\begin{lemma}\label{Lem:M_complete_exact_category}
The category \(\mathcal M\mathrm{Cpl}_{\R}\) is quasi-elementary and quasi-abelian.
Its admissible short exact sequences are precisely the short exact sequences in \(\mathrm{Cond}_{\R}^{\heartsuit}\) all of whose terms are \(\mathcal M\)-complete.
A set of small projective generators is given by \(\mathcal M(S)\) for extremally disconnected \(S\in\ProFin\).
\end{lemma}
\begin{proof}
By \cite[Thm.~8.3.6 and Cor.~8.3.7]{stempfhuberBornologicalAlgebrasExotic}, the category is quasi-abelian and equivalent to the full subcategory of \(\Ind(\mathrm{Smith}_{\R})\) spanned by objects admitting a filtered presentation with monomorphic transition maps (no regularity of \(\kappa\) is needed for this).
Completeness and cocompleteness follow from \cite[Cor.~4.15]{scholze2026lecturesanalyticgeometry}, and the stated exact structure follows from \cite[Prop.~4.6]{scholze2026lecturesanalyticgeometry}.
By \cite[before Prop.~4.8]{scholze2026lecturesanalyticgeometry}, every \(\mathcal M(S)\), for extremally disconnected \(S\in\ProFin\), is projective in both \(\mathrm{Smith}_{\R}\) and \(\mathcal M\mathrm{Cpl}_{\R}\).
Since every Banach space embeds into an injective Banach space of the form \(C(S,\R)\), with \(S\) extremally disconnected, Banach--Smith duality \cite[Thm.~4.7]{scholze2026lecturesanalyticgeometry} gives every Smith space \(X\) a strict epimorphism \(\mathcal M(S)\to X\), for extremally disconnected \(S\in\ProFin\).
This is also an epimorphism in \(\mathrm{Cond}_{\R}^{\heartsuit}\), and hence in \(\mathcal M\mathrm{Cpl}_{\R}\).
Therefore the \(\mathcal M(S)\), for extremally disconnected \(S\in\ProFin\), form a set of small projective generators.
\end{proof}

On \(\mathcal M\mathrm{Cpl}_{\R}\) we use the projective tensor product \(\otimes_{\pi}\) of \cite[Prop.~4.9]{scholze2026lecturesanalyticgeometry}.
It preserves colimits in each variable separately, and \(\mathcal M(S)\otimes_{\pi}\mathcal M(T)\mathrel{{\cong}}\mathcal M(S\times T)\).

\begin{proposition}\label{Prop:M_measure_flatness}
For \(S,T\in\ProFin\), the canonical comparison
\[
\mathcal M(S)\otimes^{\mathbb L}_{\pi}\mathcal M(T)
\longrightarrow\mathcal M(S\times T)
\]
is a quasi-isomorphism.
\end{proposition}
\begin{proof}
Let \(Y\) be a Smith space.
By the proof of \cite[Thm.~4.7, p.~22]{scholze2026lecturesanalyticgeometry}, there is a resolution \(\mathcal M(T_{\bullet})\to Y\), where each \(T_n\in\ProFin\) is extremally disconnected and the kernels of the differentials are Smith spaces.
Its terms are projective by Lemma~\ref{Lem:M_complete_exact_category}.
For \(S\in\ProFin\), tensoring with \(\mathcal M(S)\) preserves admissible short exact sequences of Smith spaces, by the proof of \cite[Prop.~4.12]{scholze2026lecturesanalyticgeometry}, using the approximation property of its Banach dual \(C(S,\R)\).
Applying this exactness to the resolution for \(Y=\mathcal M(T)\), and likewise to the resolution for \(Y=\mathcal M(S)\), gives the claimed quasi-isomorphism.
\end{proof}

\begin{notation}\label{Def:cond_M_core}
Let \(\BBB_{\mathrm{cond}}^{\mathcal M}\) be the full subcategory of \(\mathcal M\mathrm{Cpl}_{\R}\) spanned by retracts of \(\mathcal M(S)\), for \(S\in\ProFin\).
Put \(\mathrm{Cond}^{\mathcal M}_{\R}\coloneqq\sCh(\mathcal M\mathrm{Cpl}_{\R})\), with the left \(t\)-structure.
\end{notation}

\begin{proposition}\label{Prop:cond_M_localized_context}
The category \(\BBB_{\mathrm{cond}}^{\mathcal M}\) is a projective algebraic core, and the localization
\[
\CCC_{\BBB_{\mathrm{cond}}^{\mathcal M}}\longrightarrow\mathrm{Cond}^{\mathcal M}_{\R}
\]
induced by realization exhibits \(\mathrm{Cond}^{\mathcal M}_{\R}\) as a localized context.
Its tensor product is induced by \(\otimes^{\mathbb L}_{\pi}\).
\end{proposition}
\begin{proof}
We apply Theorem~\ref{thm:monoidallocalization} and Corollary~\ref{Cor:exact_localized_context}, as in Remark~\ref{Rem:exact_localization_larger_core}, with \(\mathpzc E=\mathcal M\mathrm{Cpl}_{\R}\) and \(\BBB=\BBB_{\mathrm{cond}}^{\mathcal M}\).
The formulas for sums and tensor products of the objects \(\mathcal M(S)\), for \(S\in\ProFin\), show that \(\BBB_{\mathrm{cond}}^{\mathcal M}\) is additive and symmetric monoidal, and it contains the small projective generators of Lemma~\ref{Lem:M_complete_exact_category}.
Since it is \(\mathbb Q\)-linear and closed under retracts, Proposition~\ref{prop:projcoreQ} makes it a projective algebraic core.
For \(M,N\in\BBB_{\mathrm{cond}}^{\mathcal M}\), the comparison \(M\otimes^{\mathbb L}_{\pi}N\to M\otimes_{\pi}N\) is a quasi-isomorphism by Proposition~\ref{Prop:M_measure_flatness} and passage to retracts.
\end{proof}

\subsection{The non-expanding category}\label{subsec:contracting}

The conventions of Remark~\ref{Rem:exact_category_conventions} remain in force throughout this subsection.

\begin{definition}\label{Def:seminormed_modules}
A \emph{semi-normed ring} is a commutative unital ring \(R\) equipped with a function \(|-|\colon R\to\mathbb R_{\ge0}\) such that \(|0|=0\), \(|-1|\leq 1\) and, for all \(x,y\in R\), we have
\begin{enumerate}
    \item
    \(|x+y|\le |x|+|y|\),
    \item
    \(|xy|\le |x| |y|\).
\end{enumerate}

A \textit{semi-normed} \(R\)-\textit{module} is a pair \((M,\rho)\) where \(M\) is an \(R\)-module, and \(\rho\colon M\rightarrow\mathbb{R}_{\ge0}\) is a function such that for all \(m,n\in M\) and all \(r\in R\),
\begin{enumerate}
    \item
    \(\rho(m+n)\le\rho(m)+\rho(n)\);
    \item
    \(\rho(rm)\le |r|\rho(m).\)
\end{enumerate}
We say that a semi-normed \(R\)-module \(M\) is \textit{normed} if \(\rho(m)=0\Leftrightarrow m=0\), and \textit{Banach} if it is normed, and complete with respect to the obvious induced metric.
Finally, we say that \(M\) is \textit{non-Archimedean} if
\[\rho(m+n)\le\max\{\rho(m),\rho(n)\}\]
for all \(m,n\in M\).

By a bounded morphism \(f\colon (M,\rho)\rightarrow (N,\rho')\) of semi-normed \(R\)-modules, we mean a map of \(R\)-modules \(f\colon M\rightarrow N\) such that there exists \(C>0\) with \(\rho'(f(m))\le C\rho(m)\) for all \(m\in M\).
We say that \(f\) is \textit{non-expanding} if \(C\) can be taken to be \(1\).
\end{definition}

Fix a semi-normed ring \(R\) for the remainder of this subsection.
For the non-Archimedean categories considered below, we assume that \(R\) is non-Archimedean.

\begin{notation}\label{Not:contracting_categories}
We write \(\mathrm{SNrm}_{R}\) for the category of semi-normed \(R\)-modules with bounded maps, and \(\mathrm{SNrm}^{\le1}_{R}\) for its wide subcategory of non-expanding maps.
There are full subcategories
\[\mathrm{Nrm}_{R},\mathrm{Ban}_{R},\mathrm{SNrm}_{R}^{nA},\mathrm{Nrm}_{R}^{nA},\mathrm{Ban}_{R}^{nA}\]
of \(\mathrm{SNrm}_{R}\) consisting of normed modules, Banach modules, and the non-Archimedean counterparts, respectively.

Restricting to non-expanding maps, we further get full subcategories
\[\mathrm{Nrm}^{\le1}_{R},\mathrm{Ban}^{\le1}_{R},\mathrm{SNrm}_{R}^{nA,\leq 1},\mathrm{Nrm}_{R}^{nA,\leq 1},\mathrm{Ban}_{R}^{nA,\leq 1}\]
of \(\mathrm{SNrm}_{R}^{\le1}\).

When \(R\) is non-Archimedean, the non-Archimedean contracting categories are related by the separation and completion adjunctions
\begin{equation}\label{eq:contracting_sep_adjunction}
    \adjunction{\mathrm{SNrm}_{R}^{nA,\leq 1}}{\mathrm{Nrm}_{R}^{nA,\leq 1}}{\mathrm{Sep}}{j}
\end{equation}
\begin{equation}\label{eq:contracting_cpl_adjunction}
    \adjunction{\mathrm{Nrm}_{R}^{nA,\leq 1}}{\mathrm{Ban}_{R}^{nA,\leq 1}}{\mathrm{Cpl}}{i}
\end{equation}
Here \(j\) and \(i\) denote the evident fully faithful inclusions, \(\mathrm{Sep}\) sends a semi-normed module to its separated quotient, and \(\mathrm{Cpl}\) sends a normed module to its completion.
\end{notation}

\begin{remark}
To apply Corollary~\ref{prop:dalgexact} to \(\mathrm{SNrm}_{R}^{nA,\leq1}\) and, when \(R\) is normed, to \(\mathrm{Nrm}_{R}^{nA,\leq1}\), it suffices to verify quasi-elementarity, projective symmetric monoidality, and symmetric projectives.
Theorem~\ref{Thm:NrmBan} gives the resulting derived algebraic contexts and, when \(R\) is Banach, the connective analytic ring determined by completion of normed modules.
\end{remark}

\begin{remark}\label{Rem:contracting_limits}
\(\mathrm{SNrm}_{R},\mathrm{Nrm}_{R}\), and \(\mathrm{Ban}_{R}\) are quasi-abelian and have enough projectives \cite[Props.~5.1.5 and 5.1.10]{DANG}.
In particular, they are additive and \textit{finitely complete and cocomplete}.

The categories \(\mathrm{SNrm}_{R}^{\le1},\mathrm{Nrm}^{\le1}_{R},\mathrm{Ban}^{\le1}_{R}\) are \textit{not additive}, as the sum of two maps of norm \(1\) may not be of norm \(1\) (think, over the reals, of twice the identity map \(\times 2\colon\mathbb{R}\rightarrow\mathbb{R}\)).
These are complete and cocomplete categories.

The categories \(\mathrm{SNrm}_{R}^{nA,\leq 1}\), \(\mathrm{Nrm}_{R}^{nA,\leq 1}\) and \(\mathrm{Ban}_{R}^{nA,\leq 1}\) \textit{are additive}.
These categories are complete and cocomplete.
\end{remark}

\begin{notation}\label{Not:contracting_coproducts}
For a family \(\{(M_i,\rho_i)\}_{i\in{I}}\) in \(\mathrm{SNrm}_{R}^{\le1}\) or \(\mathrm{Nrm}_{R}^{\le1}\), the coproduct \(\bigoplusle_{i\in{I}} M_{i}\) is given by the usual coproduct of the underlying \(R\)-modules, with (semi-)norm
\[\rho_{\coprod}((m_{i})_{i\in{I}})=\sum_{i\in{I}} \rho_{i}(m_{i}).\]
The coproduct in \(\mathrm{Ban}_{R}^{\le1}\) is obtained by taking the completion of the coproduct in \(\mathrm{Nrm}_{R}^{\le1}\).

In \(\mathrm{SNrm}_{R}^{nA,\leq1}\) and \(\mathrm{Nrm}_{R}^{nA,\leq1}\), the coproduct \(\bigoplusle_{i\in{I}}M_i\) has the same underlying \(R\)-module, with (semi-)norm
\[\rho_{\coprod}((m_{i})_{i\in{I}})=  \max_{i\in{I}} \rho_{i}(m_{i}).\]
The coproduct in \(\mathrm{Ban}_{R}^{nA,\leq 1}\) is obtained by taking the completion of the coproduct in \(\mathrm{Nrm}_{R}^{nA,\leq 1}\).
\end{notation}

\begin{notation}\label{Not:contracting_products_quotients}
The product of \(\{(M_i,\rho_i)\}_{i\in{I}}\) is computed in \(\mathrm{SNrm}_{R}^{nA,\leq1}\), \(\mathrm{Nrm}_{R}^{nA,\leq1}\), and \(\mathrm{Ban}_{R}^{nA,\leq1}\) as
\[\prodle_{i\in{I}} M_{i}=\Bigl\{(m_{i})_{i\in{I}} \mid m_i \in M_i,\ \sup\bigl\{\rho_{i}(m_{i}) \mid i\in{I}\bigr\}<\infty\Bigr\}\]
with (semi-)norm given by
\[
\bigl\lvert(m_{i})_{i\in{I}}\bigr\rvert=\sup\bigl\{\rho_{i}(m_{i}) \mid i\in{I}\bigr\}.
\]
\end{notation}

If \(f\colon (M,\rho_{M})\rightarrow (N,\rho_{N})\) is a morphism in any of the three categories, then \(\ker(f)\) is given by \((f^{-1}(0),\rho_{M}|_{f^{-1}(0)})\).
The cokernel in \(\mathrm{SNrm}_{R}^{nA,\leq 1}\) is computed as the quotient of the underlying modules with the quotient semi-norm
\[\rho_{\coker(f)}([n])=\inf_{m \in M} \rho_{N}(n+f(m)).\]
In \(\mathrm{Nrm}_{R}^{nA,\leq 1}\) the cokernel is computed as the separation of the cokernel in \(\mathrm{SNrm}_{R}^{nA,\leq 1}\).
This is also the case for \(\mathrm{Ban}_{R}^{nA,\leq 1}\).

The coequalizer of maps \(f,g\colon M\rightarrow N\) in \(\mathrm{SNrm}_{R}^{\le1}\) is given by the algebraic coequalizer \(N/\im(f-g)\) equipped with the quotient seminorm.
The coequalizer in \(\mathrm{Nrm}_{R}^{\leq1}\) is obtained by taking the separation of the coequalizer in \(\mathrm{SNrm}_{R}^{\le1}\), and in \(\mathrm{Ban}_{R}^{\le1}\) is given by taking the completion of the coequalizer in \(\mathrm{Nrm}_{R}^{\le1}\).

\begin{remark}\label{Not:contracting_strong_exact}
On \(\mathrm{SNrm}_{R}^{nA,\leq1}\), \(\mathrm{Nrm}_{R}^{nA,\leq1}\), and \(\mathrm{Ban}_{R}^{nA,\leq1}\), we consider the \emph{strong exact structure} from \cite[\S3.1.3.3]{kellyexact}.
The proofs of \cite[Props.~3.11--3.14]{kellyexact} apply to semi-normed modules as well: the arguments use only the ultrametric inequality and norm-preserving lifts.
In this exact structure, a morphism \(f\colon (M,\rho_{M})\rightarrow (N,\rho_{N})\) of semi-normed, normed, or Banach modules is an admissible epimorphism precisely if for all \(n\in N\) there is \(m\in M\) such that
\begin{enumerate}
    \item
    \(f(m)=n\), and
    \item
    \(\rho_{M}(m)=\rho_{N}(n)\).
\end{enumerate}
\end{remark}

\begin{notation}\label{Not:contracting_rescaling}
Let \(M\) be a semi-normed \(R\)-module, and let \(\epsilon\ge0\).
We denote by \(M_{\epsilon}\) the semi-normed \(R\)-module with the same underlying \(R\)-module as that of \(M\), but with norm \(\rho_{M_{\epsilon}}=\epsilon\rho_{M}\).
Note that if \(\epsilon>0\) and \(M\) is normed/Banach, then \(M_{\epsilon}\) is also normed/Banach.
For \(\epsilon>0\) we have
\[\mathrm{Hom}_{\mathrm{SNrm}_{R}^{nA,\leq 1}}(M_{\epsilon},N)\cong\mathrm{Hom}_{\mathrm{SNrm}_{R}^{nA,\leq 1}}(M,N_{\frac{1}{\epsilon}}),\]
and we have
\[\mathrm{Hom}_{{\mathrm{SNrm}_{R}^{nA,\leq 1}}}(M_{0},N)\cong\mathrm{Hom}_{{\mathrm{SNrm}_{R}^{nA,\leq 1}}}(M,\mathrm{ZCl}(N)),\]
where \(\mathrm{ZCl}(N)\) is the subspace of \(N\) consisting of those elements \(n\) with \(\rho_{N}(n)=0\).
Note that these rescaling constructions are functorial, and they are even auto-equivalences when \(\epsilon>0\).

For \(N\in\mathrm{SNrm}_{R}^{nA,\leq1}\), we have
\[\mathrm{Hom}_{\mathrm{SNrm}_{R}^{nA,\leq 1}}(R,N)\cong\overline{B}_{N}(0,1),\]
where \(\overline{B}_{N}(0,1)\) is the closed ball of radius \(1\) in \(N\), and for \(\epsilon\in\mathbb{R}_{\ge0}\), we have
\[\mathrm{Hom}_{\mathrm{SNrm}_{R}^{nA,\leq 1}}(R_{\epsilon},N)\cong\overline{B}_{N}(0,\epsilon),\]
where \(\overline{B}_{N}(0,\epsilon)\) is the closed ball of radius \(\epsilon\) in \(N\).
\end{notation}

By Notations~\ref{Not:contracting_strong_exact} and~\ref{Not:contracting_rescaling}, a morphism \(f\colon M\rightarrow N\) is a strong epimorphism in \(\mathrm{SNrm}_{R}^{nA,\leq 1}\) (resp.\ in \(\mathrm{Nrm}_{R}^{nA,\leq 1}\) or in \(\mathrm{Ban}_{R}^{nA,\leq 1}\)) precisely if for all \(\epsilon\in\mathbb{R}_{\ge0}\) (resp.\ for all \(\epsilon\in\mathbb{R}_{>0}\)), the map
\[\mathrm{Hom}_{\mathrm{SNrm}_{R}^{nA,\leq 1}}(R_{\epsilon},M)\rightarrow \mathrm{Hom}_{\mathrm{SNrm}_{R}^{nA,\leq 1}}(R_{\epsilon},N)\]
is surjective.
Here, projectivity is always understood with respect to the admissible epimorphisms, and a family of projective generators is a family of projective objects such that every object is an admissible quotient of a coproduct of objects from the family.
In other words, the objects \(R_{\epsilon}\) are projective generators.
Indeed, let \(M\) be a semi-normed \(R\)-module.
Consider \(R_{M}= \bigoplusle_{m\in M\setminus\{0\}} R_{\rho_{M}(m)}\).
Define a map
\[
\begin{aligned}
\phi_{M}\colon R_{M} &\to M,\\
(r_{m})_{m\in M\setminus\{0\}} &\mapsto \sum_{m\in M\setminus\{0\}} r_{m}m.
\end{aligned}
\]
Let \(m\in M\).
If \(m=0\) then \(\phi_{M}(0_{R_{M}})=0\), and both elements have semi-norm \(0\).
If \(m\neq 0\), then the unit vector \(\delta_{m}\) satisfies \(\phi_{M}(\delta_{m})=m\), and both \(\delta_{m}\) and \(m\) have semi-norm \(\rho_{M}(m)\).

Let us specialise to \(\mathrm{SNrm}_{R}^{nA,\leq 1}\) and \(\mathrm{Nrm}_{R}^{nA,\leq 1}\).
Let \((M_{i})_{i\in{I}}\) be a collection of semi-normed/normed \(R\)-modules.
Then the natural map
\[\bigoplus_{i\in{I}} \mathrm{Hom}_{\mathrm{SNrm}_{R}^{nA,\leq 1}}(R_{\epsilon},M_{i})\rightarrow\mathrm{Hom}_{\mathrm{SNrm}_{R}^{nA,\leq 1}}\biggl(R_{\epsilon},\bigoplusle_{i\in{I}} M_{i}\biggr)\]
is an isomorphism of abelian groups.
Indeed, it suffices to observe that the fact that the semi-norm on \(\bigoplusle_{i\in{I}} M_{i}\) is computed as the maximum of the semi-norms of each component, implies that
\[\overline{B}_{\bigoplusle_{i\in{I}} M_{i}}(0,\epsilon)=\bigoplus_{i\in{I}} \overline{B}_{M_{i}}(0,\epsilon).\]

\begin{lemma}\label{Lem:contracting_quasi_elementary}
    The exact category \(\mathrm{SNrm}_{R}^{nA,\leq 1}\) is quasi-elementary, with projective generators given by the objects \(R_\epsilon\) for \(\epsilon \geq 0\).
    If \(R\) is normed, then \(\mathrm{Nrm}_{R}^{nA,\leq 1}\) is quasi-elementary, with projective generators given by the objects \(R_\epsilon\) for \(\epsilon > 0\).
\end{lemma}

\begin{proof}
    The categories \(\mathrm{SNrm}_{R}^{nA,\leq1}\) and \(\mathrm{Nrm}_{R}^{nA,\leq1}\) are complete and cocomplete by Remark~\ref{Rem:contracting_limits}.
    The projectivity and generation of the objects \(R_\epsilon\) were established above.
    The preceding computation shows that \(\mathrm{Hom}(R_\epsilon,-)\) commutes with arbitrary direct sums in the relevant contracting categories.
    This is precisely the quasi-elementary condition of Definition~\ref{Def:quasi_elementary_exact}.
\end{proof}

In particular projective model structures exist on the categories \(\mathrm{sSNrm}_{R}^{nA,\leq 1}\) and \(\mathrm{sNrm}_{R}^{nA,\leq 1}\) of simplicial objects.
In the remainder of this subsection, whenever we discuss monoidal structures on non-Archimedean module categories, we assume that the base ring \(R\) is non-Archimedean.
Under this convention, there is a closed symmetric monoidal structure on each of \(\mathrm{SNrm}_{R}^{nA,\leq 1}\), \(\mathrm{Nrm}_{R}^{nA,\leq 1}\), and \(\mathrm{Ban}_{R}^{nA,\leq 1}\).
For \(M\) and \(N\) in \(\mathrm{SNrm}_{R}^{nA,\leq 1}\), we use \( M\otimes_{R}N\) to be the semi-normed \(R\)-module whose underlying \(R\)-module is the algebraic tensor product of the underlying modules of \(M\) and \(N\) over \(R\), equipped with the semi-norm
\begin{equation}\label{eq:contracting_tensor_semnorm}
\rho_{M\otimes N}(v)=\inf\biggl\{\max_{1\le i\le n}\bigl\{\rho_{M}(m_{i})\rho_{N}(n_{i})\bigr\} \mid v=\sum_{i=1}^{n}m_{i}\otimes n_{i}\biggr\}.
\end{equation}
The internal hom \(\underline{\Hom}_R(M,N)\) has as underlying \(R\)-module the module of bounded morphisms of \(R\)-modules \(f\colon M\rightarrow N\), with semi-norm
\[\rho_{\underline{\Hom}_R(M,N)}(f)=\inf\bigl\{C \mid \rho_{N}(f(m))\le C\rho_{M}(m)\;\forall m\in M\bigr\}.\]
The monoidal unit is \(R\).

If \(N\) is normed then so is \(\underline{\Hom}_R(M,N)\).
If \(N\) is Banach then so is \(\underline{\Hom}_R(M,N)\).
Thus the closed symmetric monoidal structure restricts to \(\mathrm{Nrm}_{R}^{nA,\leq 1}\) and \(\mathrm{Ban}_{R}^{nA,\leq 1}\), with the same internal Hom \(\underline{\Hom}_R(M,N)\).
These symmetric monoidal structures are uniquely determined by requiring the localization functors \(\mathrm{Sep}\) and \(\mathrm{Cpl}\) in \eqref{eq:contracting_sep_adjunction} and \eqref{eq:contracting_cpl_adjunction} to be symmetric monoidal.
See Remark~\ref{rem:tensorliterature}.

An easy computation gives that, for two semi-normed spaces \(M\) and \(N\), and \(\epsilon,\delta\in\mathbb{R}_{\ge0}\), we have \((M_{\delta}\otimes_{R}N_{\epsilon})\cong(M\otimes_{R}N)_{\delta\epsilon}\).
In particular, the tensor product of two projective generators is projective:
\[R_{\delta}\otimes_{R}R_{\epsilon}\cong R_{\delta\epsilon}.\]
Moreover, we have \(R_{\epsilon}\otimes_{R}M\cong M_{\epsilon}\).

\begin{lemma}\label{Lem:contracting_projectively_monoidal}
    The exact category \(\mathrm{SNrm}_{R}^{nA,\leq 1}\) is a projectively symmetric monoidal exact category in the sense of Definition~\ref{Def:projectively_monoidal}.
    The same holds for \(\mathrm{Nrm}_{R}^{nA,\leq 1}\) if \(R\) is normed.
\end{lemma}

\begin{proof}
    The closed symmetric monoidal structures over the non-Archimedean base \(R\) were described above.
    The monoidal unit is \(R=R_1\), tensor products of projective generators satisfy
    \[R_{\delta}\otimes_{R}R_{\epsilon}\cong R_{\delta\epsilon},\]
    and tensoring with \(R_\epsilon\) is rescaling.
    Since rescaling and direct sums are exact by Proposition~\ref{prop:exactsums}, direct sums of the \(R_\epsilon\) and their retracts are flat.
    Every small projective is a retract of a finite direct sum of the generators \(R_\epsilon\).
    Their tensor products are therefore small projective as well.
    This verifies Definition~\ref{Def:projectively_monoidal}; compare \cite[Cors.~3.37 and~3.38]{kellyexact}.
\end{proof}

    A \emph{semi-normed set} is a pair \((S,\rho)\) consisting of a set \(S\) and a function \(\rho\colon S\to\mathbb R_{\ge0}\); its values \(\rho(s)\) are called \emph{weights}.
    Let \(G\) be a finite group acting on \((S,\rho)\) by isometries, meaning that \(\rho(gs)=\rho(s)\) for all \(g\in G\) and \(s\in S\).
    Then \(G\) acts on \(\bigoplusle_{s\in S} R_{\rho(s)}\) by
    \[g\cdot(r_{s})_{s\in S}=(r_{g^{-1}s})_{s\in S}.\]
    This is still an isometry.

    For a finite set \(T\) and \(\epsilon\ge0\), we write
\[R_{\epsilon}[T]\coloneqq \bigoplusle_{t\in T} R_{\epsilon}.\]
When \(T=G\), we write \(R[G]\) for \(R_{1}[G]\), equipped with the \(G\)-action that permutes the summands by left multiplication.
    \begin{proposition}\label{Prop:contracting_orbit_relations}
        In \(\mathrm{SNrm}_R^{nA,\le1}\), or in \(\mathrm{Nrm}_R^{nA,\le1}\) when \(R\) is normed and all weights are positive, the map
        \[c\colon R[G]\otimes_R \bigoplusle_{s\in S} R_{\rho(s)}\rightarrow \bigoplusle_{s\in S} R_{\rho(s)}\]
        with components \(g-\id\) is admissible.
    \end{proposition}

    \begin{proof}
        We have \(S\cong \coprodle_{[s]\in S/G} \coprodle_{s'\in[s]} \bullet_{\rho(s')}=\coprodle_{[s]\in S/G} \coprodle_{s'\in[s]} \bullet_{\rho(s)}\) where \(\bullet_{\delta}\) is the one element set, with the semi-norm on that element having value \(\delta\).
        Then
        \[\bigoplusle_{s\in S} R_{\rho(s)}\cong\bigoplusle_{[s]\in S/G} (R_{\rho(s)}[\mathrm{Orb}(s)]).\]
        The map
        \[c\colon\bigoplusle_{g\in G}\bigoplusle_{[s]\in S/G} (R_{\rho(s)}[\mathrm{Orb}(s)])\rightarrow \bigoplusle_{[s]\in S/G} (R_{\rho(s)}[\mathrm{Orb}(s)])\]
        is the direct sum of the maps
        \[c_{[s]}\colon\bigoplusle_{g\in G} (R_{\rho(s)}[\mathrm{Orb}(s)])\rightarrow R_{\rho(s)}[\mathrm{Orb}(s)]\]
        with \(g\)-component \(g-\id\) on \(R_{\rho(s)}[\mathrm{Orb}(s)]\).
        The map \(c\) is admissible by Proposition \ref{prop:exactsums} and Proposition \ref{prop:splitorbit}.
    \end{proof}

\begin{lemma}\label{Lem:contracting_symmetric_projectives}
    The exact category \(\mathrm{SNrm}_{R}^{nA,\leq 1}\) has symmetric projectives.
    If \(R\) is normed, the same holds for \(\mathrm{Nrm}_{R}^{nA,\leq 1}\).
\end{lemma}

\begin{proof}
    We use Proposition~\ref{Prop:symmetric_projectives_criterion} to verify Definition~\ref{Def:symmetric_projectives}.
    Let
    \[F(S,\rho)=\bigoplusle_{s\in S} R_{\rho(s)}\]
    be a free semi-normed module on a semi-normed set, with all weights positive in the normed case.
    The objects of this form are projective, are closed under non-expanding direct sums, and every projective object is a retract of such an object.

    For such an object there is a natural isomorphism
    \[F(S,\rho)^{\otimes_{R}n}\cong F(S^{n},\rho^{(n)}),\]
    where \(\rho^{(n)}(s_{1},\ldots,s_{n})=\rho(s_{1})\cdots\rho(s_{n})\).
    The natural action of \(\Sigma_{n}\) on \(S^{n}\) is by isometries.
    Hence Proposition~\ref{Prop:contracting_orbit_relations}, applied to \(G=\Sigma_{n}\) and \((S^{n},\rho^{(n)})\), shows that the map
    \[c\colon R[\Sigma_{n}]\otimes_{R}F(S,\rho)^{\otimes_{R}n}\rightarrow F(S,\rho)^{\otimes_{R}n}\]
    is admissible.
    Its cokernel is the free object on the orbit semi-normed set \(S^{n}/\Sigma_{n}\), and is therefore projective.
    Thus the free projectives have admissible coinvariants, and Proposition~\ref{Prop:symmetric_projectives_criterion} implies the claim.
\end{proof}

\begin{lemma}\label{Lem:contracting_completion_models}
\begin{enumerate}
    \item Each of \(\mathrm{SNrm}_R^{nA,\le1}\), \(\mathrm{Nrm}_R^{nA,\le1}\), and \(\mathrm{Ban}_R^{nA,\le1}\) is presentable.
    \item The functors \(\mathrm{Sep}\) and \(\mathrm{Cpl}\) are exact.
    \item For Banach \(R\), the projective model structure on \(\Ch(\mathrm{Ban}_R^{nA,\le1})\) is combinatorial and symmetric monoidal.
\end{enumerate}
\end{lemma}

\begin{proof}
{Part (i) follows by the same arguments as \cite[Prop.~4.17]{kelly2026proto}, with semi-normed modules understood as in Definition~\ref{Def:seminormed_modules}.}
Part (ii) is \cite[Lem.~5.1]{kelly2025localising}.

For (iii), the projective model structure exists and is symmetric monoidal by \cite[\S4.6.2]{kellyexact}.
It is combinatorial by (i) and \cite[Thm.~4.59]{kellyexact}.
\end{proof}

\begin{construction}\label{Cons:contracting_derived_categories}
We write
\[
    \mathscr{S}\mathscr{N}\mathrm{rm}_{R}^{nA,\leq 1}
    \coloneqq \sCh(\mathrm{SNrm}_{R}^{nA,\leq 1})
\]
for the stable {\(\infty\)-category} presented by the projective model structure on unbounded chain complexes. If \(R\) is normed, we similarly write \[\mathscr{N}\mathrm{rm}_{R}^{nA,\leq 1}\coloneqq \sCh(\mathrm{Nrm}_{R}^{nA,\leq 1}),\] and if \(R\) is Banach, we write \[\mathscr{B}\mathrm{an}_{R}^{nA,\leq 1}\coloneqq \sCh(\mathrm{Ban}_{R}^{nA,\leq 1}).\]

The scalar action on a normed \(R\)-module factors uniquely through the separated quotient \(R'\) of \(R\), since scalars of semi-norm zero act by zero.
The separation and completion adjunctions from \eqref{eq:contracting_sep_adjunction} and \eqref{eq:contracting_cpl_adjunction} extend degreewise to Quillen adjunctions on the projective model structures on unbounded chain complexes.
Passing to the associated derived {\(\infty\)-categories} gives the adjunction
\[
    \adjunction{\mathscr{S}\mathscr{N}\mathrm{rm}_{R}^{nA,\leq 1}}{\mathscr{N}\mathrm{rm}_{R'}^{nA,\leq 1}}{\mathbf{Sep}}{\mathbf{j}}
\]
and, when \(R\) is Banach, the adjunction
\[
    \adjunction{\mathscr{N}\mathrm{rm}_{R}^{nA,\leq 1}}{\mathscr{B}\mathrm{an}_{R}^{nA,\leq 1}}{\mathbf{Cpl}}{\mathbf{i}},
\]
where \(\mathbf{j}\) and \(\mathbf{i}\) are induced by the fully faithful inclusions.

These are presentably symmetric monoidal stable {\(\infty\)-categories} by Corollary~\ref{prop:dalgexact} and Lemma~\ref{Lem:contracting_completion_models}.
The functors \(\mathbf{Sep}\) and \(\mathbf{Cpl}\) are symmetric monoidal localizations.
All four derived functors are computed degreewise by exactness.

We equip \(\mathscr{S}\mathscr{N}\mathrm{rm}_{R}^{nA,\leq 1}\) and \(\mathscr{N}\mathrm{rm}_{R'}^{nA,\leq 1}\) with the left \(t\)-structures of Proposition~\ref{prop:left_t_connective_part}.
For Banach \(R\), we equip \(\mathscr{B}\mathrm{an}_{R}^{nA,\leq 1}\) with the \(t\)-structure induced by \(\mathbf i\).
The right adjoints \(\mathbf j\) and \(\mathbf i\) are thus \(t\)-exact.
\end{construction}

\begin{theorem}\label{Thm:NrmBan}
    Let \(R\) be a semi-normed non-Archimedean ring.
    Then it holds:
    \begin{enumerate}
        \item The {\(\infty\)-category} \(\mathscr{S}\mathscr{N}\mathrm{rm}_{R}^{nA,\leq 1}\) is a derived algebraic context.
        \item Let \(R'\) be the separated quotient of \(R\).
        The adjunction
        \[
        \adjunction{\mathscr{S}\mathscr{N}\mathrm{rm}_{R}^{nA,\leq 1}}{\mathscr{N}\mathrm{rm}_{R'}^{nA,\leq 1}}{\mathbf{Sep}}{\mathbf{j}}
        \]
        is a localization of derived algebraic contexts (as recalled in Construction~\ref{dc--eg--localization}).
        Consequently, \(\mathscr{N}\mathrm{rm}_{R'}^{nA,\leq 1}\) is a derived algebraic context.
        \item Suppose that \(R\) is Banach. Then the adjunction
        \[
        \adjunction{\mathscr{N}\mathrm{rm}_{R}^{nA,\leq 1}}{\mathscr{B}\mathrm{an}_{R}^{nA,\leq 1}}{\mathbf{Cpl}}{\mathbf{i}}
        \]
        realizes \(\mathscr{B}\mathrm{an}_{R}^{nA,\leq 1}\) as a connective analytic ring structure on \(R\), over the derived algebraic context \(\mathscr{N}\mathrm{rm}_{R}^{nA,\leq 1}\).
        \item If \(R\) is Banach, then the composite adjunction
        \[
        \adjunction{\mathscr{S}\mathscr{N}\mathrm{rm}_{R}^{nA,\leq 1}}{\mathscr{B}\mathrm{an}_{R}^{nA,\leq 1}}{\mathbf{Cpl}\circ\mathbf{Sep}}{\mathbf{j}\circ \mathbf{i}}
        \]
        realizes \(\mathscr{B}\mathrm{an}_{R}^{nA,\leq 1}\) as a connective analytic ring structure on \(R\) over \(\mathscr{S}\mathscr{N}\mathrm{rm}_{R}^{nA,\leq 1}\).
        Moreover, \(\mathbf{Cpl}\) exhibits a morphism of analytic rings over \(\mathscr{S}\mathscr{N}\mathrm{rm}_{R}^{nA,\leq 1}\) from \(\mathscr{N}\mathrm{rm}_{R}^{nA,\leq 1}\) to \(\mathscr{B}\mathrm{an}_{R}^{nA,\leq 1}\).
     \end{enumerate}
\end{theorem}

\begin{proof}
Part (i) follows from Corollary~\ref{prop:dalgexact}.
For (ii), separation sends \(R_0\) to zero and \(R_\epsilon\) to \(R'_\epsilon\) for \(\epsilon>0\), so it preserves the chosen compact projective generators and their symmetric powers, and their images lie in the heart.
Together with Construction~\ref{Cons:contracting_derived_categories}, this allows us to apply Construction~\ref{dc--eg--localization}.

For (iii), we verify the conditions of Proposition~\ref{prop:testconnective}.
Construction~\ref{Cons:contracting_derived_categories} supplies the symmetric monoidal localization with \(t\)-exact right adjoint, and the unit \(R\) is complete because it is Banach.
It remains to verify conditions (iii) and (iv) of that proposition.

Let \(X_\bullet\) be a complex of normed \(R\)-modules whose degreewise completion is acyclic, with differentials \(d_n\colon X_n\to X_{n-1}\).
The admissible epimorphism \(\mathrm{Cpl}(X_{n+1})\to\ker(\mathrm{Cpl}(d_n))\) factors through
\[
\mathrm{Cpl}(X_{n+1})\longrightarrow\mathrm{Cpl}(\ker(d_n))\longrightarrow\ker(\mathrm{Cpl}(d_n)).
\]
The second arrow is an isometric embedding and is surjective because the composite is an admissible epimorphism, hence it is an isomorphism.
Consequently \(\mathrm{Cpl}(\tau^L_{\ge n}X_\bullet)\cong\tau^L_{\ge n}\mathrm{Cpl}(X_\bullet)\) is acyclic for every \(n\).
Remark~\ref{Rem:connective_kernel_generation} therefore gives condition (iii).

We endow the categories of simplicial objects with the projective model structure.
For condition (iv), let \(f\colon P\to Q\) be a map between cofibrant simplicial normed \(R\)-modules whose completion is a weak equivalence.
Since \( \mathrm{Cpl} \) is left Quillen and since all simplicial Banach modules are fibrant, \(\mathrm{Cpl}(f)\) is a weak equivalence between fibrant-cofibrant objects, hence a simplicial homotopy equivalence.
Applying the degreewise symmetric algebra functor \(\Sym_{\mathrm{s}\mathrm{Ban}_R^{nA,\leq1}}\) preserves this homotopy equivalence.
Since completion is symmetric monoidal and preserves colimits, the natural isomorphism
\[
\mathrm{Cpl}\bigl(\Sym_{\mathrm{s}\mathrm{Nrm}_R^{nA,\leq1}}(P)\bigr)\cong\Sym_{\mathrm{s}\mathrm{Ban}_R^{nA,\leq1}}\bigl(\mathrm{Cpl}(P)\bigr)
\]
shows that \(\mathrm{Cpl}(\Sym_{\mathrm{s}\mathrm{Nrm}_R^{nA,\leq1}}(f))\) is a weak equivalence.

On cofibrant representatives, \(\Sym_{\mathrm{s}\mathrm{Nrm}_R^{nA,\leq1}}\) computes \(\LSym\) by Proposition~\ref{prop:scomm_presents_connective_dalg} and Remark~\ref{rem:scomm_free_forgetful}.
The functor \(\mathbf{Cpl}\) is computed degreewise by exactness.
Hence \(\mathbf{Cpl}\LSym\) sends connective \(\mathbf{Cpl}\)-equivalences to equivalences, proving condition (iv).
Proposition~\ref{prop:testconnective} now proves (iii).

Finally, (iv) follows by composing (ii) and (iii), since \(\mathbf{Sep}\) commutes with \(\LSym\).
The inclusion of complete-module {\(\infty\)-categories} \(\mathscr B\mathrm{an}_R^{nA,\le1}\subseteq\mathscr N\mathrm{rm}_R^{nA,\le1}\) gives the asserted morphism of analytic rings, with extension of scalars \(\mathbf{Cpl}\).
\end{proof}

\subsection{Temkin's K\"ahler differentials}
Fix a non-Archimedean Banach ring \(R\).
Theorem~\ref{Thm:NrmBan} gives the derived algebraic context \(\mathscr{SN}\mathrm{rm}_{R}^{nA,\le1}\) and the connective analytic ring \((R,\mathscr B\mathrm{an}_{R}^{nA,\le1})\) over it.

Below, we apply \S\ref{subsec:exact_differentials} to the identity on \(\mathrm{SNrm}_{R}^{nA,\le1}\) in (i) and to separated completion \(\mathrm{SNrm}_{R}^{nA,\le1}\to\mathrm{Ban}_{R}^{nA,\le1}\) in (ii).
Both categories are closed symmetric monoidal, with the internal Hom of bounded \(R\)-linear maps described after \eqref{eq:contracting_tensor_semnorm}.
In addition to Lemma~\ref{Lem:contracting_completion_models}, we use that projectives are flat and their tensor products are projective, by Lemmas~\ref{Lem:contracting_quasi_elementary} and~\ref{Lem:contracting_projectively_monoidal} in (i) and \cite[Cors.~3.37 and~3.38]{kellyexact} in (ii).
\begin{proposition}\label{Prop:Temkin_differentials}
\begin{enumerate}
    \item
        Let \(A\rightarrow B\) be a non-expanding map of non-Archimedean semi-normed \(R\)-algebras.
        Then \(\Omega^{\mathrm{SNrm}_{R}^{nA,\le1}}_{B/A}\) is isometrically isomorphic to Temkin's semi-normed module of K\"ahler differentials \cite[\S4.1.1]{Temkin}.
        \item
            Let \(A\rightarrow B\) be a non-expanding map of non-Archimedean Banach \(R\)-algebras.
            Then \(\Omega^{\mathrm{Ban}_{R}^{nA,\le1}}_{B/A}\) is isometrically isomorphic to Temkin's Banach module of K\"ahler differentials \cite[\S4.3.1]{Temkin}.
\end{enumerate}
\end{proposition}
\begin{proof}
The square-zero extension \(B\oplus M\) has the maximum seminorm, so its sections \((\mathrm{id}_B,d)\) are non-expanding precisely when \(d\) is a non-expanding derivation.
Corollary~\ref{cor:repderiv} and \cite[Lem.~4.1.3(ii)]{Temkin} therefore identify the represented functors in (i).
For (ii), use \cite[Lem.~4.3.3]{Temkin} instead.
An isomorphism in either contracting category is an isometry.
\end{proof}

\subsection{Ind-seminormed and Ind-Banach modules}
Let \(R\) be a Banach ring, and assume that the uncountable strong limit cardinal \(\kappa\) of \S\ref{subsec:condensed-rational} satisfies \(\kappa>|R|\).
In this subsection, \(\mathrm{SNrm}_R\) and \(\mathrm{Ban}_R\) denote the full subcategories of seminormed and Banach \(R\)-modules whose underlying sets have cardinality less than \(\kappa\), with bounded maps.

\begin{proposition}\label{prop:symmetricproj}
Let \((S,\rho)\) be a semi-normed set with \(|S|<\kappa\), and let \(G\) be a finite group acting on \((S,\rho)\) by isometries.
In the category \(\mathrm{SNrm}_{R}\), the map
\[
c\colon R[G]\otimes_{R}\bigoplusle_{s\in S}R_{\rho(s)}
\longrightarrow\bigoplusle_{s\in S}R_{\rho(s)}
\]
whose restriction to the \(g\)-summand is \(g-\mathrm{id}\) is an admissible morphism.
For positive weights, the same holds in \(\mathrm{Ban}_R\), using the completed tensor product and completed \(\ell^1\)-sums.
Here \(G\) acts by \(g\cdot(r_s)_{s\in S}=(r_{g^{-1}s})_{s\in S}\).
\end{proposition}
\begin{proof}
Let \(q\colon\bigoplusle_{s\in S}R_{\rho(s)}\to\bigoplusle_{O\in S/G}R_{\rho(O)}\) sum the coordinates in each orbit, where \(\rho(O)\) is their common weight.
Choose \(s_O\in O\) for every orbit.
Insertion in the \(s_O\)-coordinate gives a non-expanding section of \(q\), so its kernel \(K\) is an admissible subobject.

Write \(e_s\) for the vector with coefficient \(1\) in the \(s\)-coordinate and \(0\) elsewhere.
For \(s\in O\setminus\{s_O\}\), choose \(g_s\in G\) with \(g_ss_O=s\).
Define \(r\colon K\to R[G]\otimes_R\bigoplusle_{s\in S}R_{\rho(s)}\) by
\[
r((a_s)_{s\in S})
=\sum_{O\in S/G}\sum_{s\in O\setminus\{s_O\}}
(a_s e_{s_O})_{g_s},
\]
where the subscript denotes the \(g_s\)-summand.
The \(\ell^1\)-norm of \(r(a)\) is at most that of \(a\).
Since \(\sum_{s\in O}a_s=0\), we have \(cr(a)=\sum_O\sum_{s\ne s_O}a_s(e_s-e_{s_O})=a\).
Thus \(c\) factors as a split epimorphism onto \(K\) followed by its admissible inclusion.
\end{proof}

\begin{corollary}\label{Cor:Ind_normed_contexts}
    The categories \(\Ind(\mathrm{SNrm}_R)\) and \(\Ind(\mathrm{Ban}_R)\) are projectively symmetric monoidal elementary quasi-abelian categories with symmetric projectives.
    For \(R\) non-Archimedean, the same holds for \(\Ind(\mathrm{SNrm}^{nA}_R)\) and \(\Ind(\mathrm{Ban}^{nA}_R)\).
    Their unbounded derived {\(\infty\)-categories} are derived algebraic contexts.
\end{corollary}
\begin{proof}
By \cite[Prop.~5.1.10 and Cor.~5.1.18]{DANG}, these Ind-categories are elementary and quasi-abelian.
Proposition~\ref{Prop:seminormed_projectives} gives flatness and closure under tensor products for the projectives of \(\mathrm{SNrm}_R\) and \(\mathrm{Ban}_R\).
These properties pass to their Ind-categories by exactness of filtered colimits, giving projective symmetric monoidality.
Compact projective generators of \(\Ind(\mathrm{SNrm}_R)\) and \(\Ind(\mathrm{Ban}_R)\) are, respectively,
\[
\bigoplusle_{s\in S}R_{\rho(s)}
\qquad\text{and}\qquad
\mathrm{Cpl}\Bigl(\bigoplusle_{s\in S}R_{\rho(s)}\Bigr),
\qquad |S|<\kappa,\quad \rho(s)>0.
\]
Proposition~\ref{prop:symmetricproj}, applied to \(\Sigma_n\) acting on \(S^n\) with weights \(\rho(s_1)\cdots\rho(s_n)\), gives admissible coinvariants
\[
\Bigl(\bigoplusle_{s\in S}R_{\rho(s)}\Bigr)^{\otimes_R n}_{\Sigma_n}
\cong
\bigoplusle_{[s_1,\ldots,s_n]\in S^n/\Sigma_n}R_{\rho(s_1)\cdots\rho(s_n)}.
\]
The same holds after completion.
Proposition~\ref{Prop:symmetric_projectives_criterion} gives symmetric projectives, and Corollary~\ref{prop:dalgexact} gives the derived algebraic contexts, with chosen generators the projective objects of \(\mathrm{SNrm}_R\) and \(\mathrm{Ban}_R\), respectively.
For the non-Archimedean categories, the same proof uses maximum norms in place of \(\ell^1\)-norms.
\end{proof}

\begin{remark}
 Corollary \ref{Cor:Ind_normed_contexts} was claimed previously in \cite{BHBlowups},  \cite{kelly2022AnalyticHochschildKostantRosenbergTheorema} and \cite{DANG}, but in the proofs therein there was a gap: the symmetric power was computed in $\mathrm{Ind(Ban}_{R})$ rather than $\mathrm{LH}(\mathrm{Ind(Ban}_{R}))$. The proof of Proposition \ref{prop:symmetricproj} shows that these two computations agree.
\end{remark}

There is an adjunction
\[\adjunction{\mathrm{SNrm}_{R}}{\mathrm{Ban}_{R}}{\mathrm{Cpl}}{i}\]
where \(i\) is the fully faithful inclusion, and \(\mathrm{Cpl}\) is separated completion.
Passing to Ind-categories gives a reflective adjunction
\[\adjunction{\Ind(\mathrm{SNrm}_{R})}{\Ind(\mathrm{Ban}_{R})}{\mathrm{Cpl}}{i}.\]
The functor \(\mathrm{Cpl}\) is exact but not kernel-preserving.
It is moreover symmetric monoidal, by definition of the completed tensor product of Banach modules.
The functor \(i\) is exact and kernel-preserving.
Since the right adjoint is exact, when equipped with the respective projective model structures,
\[\adjunction{\Ch(\Ind(\mathrm{SNrm}_{R}))}{\Ch(\Ind(\mathrm{Ban}_{R}))}{\Ch(\mathrm{Cpl})}{\Ch(i)}\]
is a Quillen adjunction.
This presents a reflective adjunction of {\(\infty\)-categories}
\begin{equation}\label{eq:Ind_completion_adjunction}
\adjunction{\sCh(\Ind(\mathrm{SNrm}_{R}))}{\sCh(\Ind(\mathrm{Ban}_{R}))}{\mathbf{Cpl}}{\mathbf i},
\end{equation}
since both functors are exact.
 \begin{proposition}\label{Prop:Ind_completion_contexts}
     The adjunction \eqref{eq:Ind_completion_adjunction} of derived algebraic contexts satisfies the requirements of Construction~\ref{dc--eg--localization}.
     The same holds for its non-Archimedean analogue.
 \end{proposition}
\begin{proof}
The adjunction \eqref{eq:Ind_completion_adjunction} is a symmetric monoidal localization with \(t\)-exact right adjoint.
Since \(i\colon\mathrm{Ban}_R\to\mathrm{SNrm}_R\) is exact, \(\mathrm{Cpl}\) sends projective objects of \(\mathrm{SNrm}_R\) to projective objects of \(\mathrm{Ban}_R\).
Moreover, \(\mathbf{Cpl}\) sends \(\bigoplusle_{s\in S}R_{\rho(s)}\) to \(\mathrm{Cpl}\bigl(\bigoplusle_{s\in S}R_{\rho(s)}\bigr)\).
For \(|S|<\kappa\) and \(\rho(s)>0\), these completions lie in the heart and form compact projective generators of \(\sCh(\Ind(\mathrm{Ban}_R))_{\ge0}\) by Corollary~\ref{Cor:Ind_normed_contexts} and its proof.
Thus Construction~\ref{dc--eg--localization} applies.
The same argument applies to the non-Archimedean {case}.
\end{proof}

\subsection{\texorpdfstring{\(\CCC\)}{C}-valued presheaves}
In this subsection and the next, we fix a derived algebraic context \(\CCC\) and a small \(1\)-categorical site \(\TTT\) with terminal object \(\ast\).

Consider the {\(\infty\)-category}
\[ \PPP(\TTT;\CCC) \coloneqq \Fun(\TTT^\op,\CCC) \]
of \(\CCC\)-valued presheaves.
We want to investigate when \(\PPP(\TTT;\CCC)\) is a derived algebraic context.
In the next subsection we will consider when \(\CCC\)-valued sheaves are a localized context.
\begin{notation}
    If \(\TTT'\) has a terminal object \(\ast_{\TTT'}\), write
    \[
        \adjunction{\CCC}{\PPP(\TTT';\CCC)}{\underline{(-)}}{\ev_{\ast_{\TTT'}}}
    \]
    for the adjunction whose right adjoint evaluates at \(\ast_{\TTT'}\).
    For \(M \in \CCC\), we call \(\underline{M}\) the constant presheaf with value \(M\).
    For \(U \in \TTT\) we have the classical site \(\TTT_{U} \coloneqq \TTT_{/U}\).
    Write
    \[ j_{U,!}^{\PPP} \colon \PPP(\TTT_U;\CCC) \to \PPP(\TTT;\CCC) \]
    for the left Kan extension along \(j_U^\op\), where \(j_U \colon \TTT_U \to \TTT\) is the forgetful functor.
    Put
    \[ M_U \coloneqq j_{U,!}^\PPP(\underline{M}). \]
\end{notation}
\begin{remark}
\label{Rem:ext_by_0}
    For \(M \in \CCC\) and \(V \in \TTT\) it holds
    \[
        M_U(V) \mathrel{{\cong}} \coprod_{\alpha \in \TTT(V,U)} M.
    \]
    Indeed, by the pointwise formula for left Kan extensions,
    \[
        M_U(V) \mathrel{{\cong}} \colim_{(V \to W \to U)} M.
    \]
    The indexing category decomposes as the coproduct, over maps \(\alpha \colon V \to U\), of the category of factorizations of \(\alpha\).
    In the component corresponding to \(\alpha\), the factorization
    \[
        V \xrightarrow{\id} V \xrightarrow{\alpha} U
    \]
    is terminal in the indexing category, which gives the claimed formula.
\end{remark}
\begin{definition}
    Write
    \begin{align*}
        \PPP(\TTT;\CCC)_{\geq 0} \coloneqq \Fun(\TTT^\op,\CCC_{\geq 0}), && \PPP(\TTT;\CCC)_{\leq 0} \coloneqq \Fun(\TTT^\op,\CCC_{\leq 0}).
    \end{align*}
    This defines a \(t\)-structure on \(\PPP(\TTT;\CCC)\).
    From here on we endow \(\PPP(\TTT;\CCC)\) with this \(t\)-structure.
    Note that the heart is naturally identified with
    \[ \PPP(\TTT;\CCC)^{\heartsuit} \mathrel{{\cong}} \Fun(\TTT^\op,\CCC^{\heartsuit}). \]
\end{definition}
\begin{lemma}
\label{Lem:PU_compact_projective}
    For each \(P \in \CCC^0\) and \(U \in \TTT\) it holds that \(P_U\) is compact projective in \(\PPP(\TTT;\CCC)_{\geq 0}\).
\end{lemma}
\begin{proof}
    Indeed for all \(\FF \in \PPP(\TTT;\CCC)_{\geq 0}\) it holds
    \begin{align*}
        \PPP(\TTT;\CCC)_{\geq 0}(P_U,\FF)
        &\mathrel{{\cong}} \PPP(\TTT_U;\CCC)_{\geq 0}(\underline{P},j_U^\ast\FF) \\
        &\mathrel{{\cong}} \CCC_{\geq 0}(P,\FF(U)).
    \end{align*}
    Here the first equivalence is the adjunction \(j_{U,!}^{\PPP}\dashv j_U^\ast\), and the second is the adjunction defining the constant presheaf, applied to the terminal object \(\id_U \colon U \to U\) of \(\TTT_U\).
    The claim follows since colimits in \(\PPP(\TTT;\CCC)_{\geq 0}\) are computed pointwise and \(P\) is compact projective in \(\CCC_{\geq 0}\).
\end{proof}
\begin{notation}
    Write \(\PPP(\TTT;\CCC)^0\) for the full subcategory of \(\PPP(\TTT;\CCC)_{\geq 0}\) spanned by finite coproducts of objects of the form \(P_U\) for \(P \in \CCC^0\) and \(U \in \TTT\).
\end{notation}
\begin{lemma}
\label{Lem:PTC0_gen}
    The left derived functor
    \[ H \colon \PPP_\Sigma(\PPP(\TTT;\CCC)^0) \to \PPP(\TTT;\CCC)_{\geq 0}\]
    of the inclusion \(h \colon \PPP(\TTT;\CCC)^0 \to \PPP(\TTT;\CCC)_{\geq 0}\) is invertible.
\end{lemma}
\begin{proof}
    The objects of \(\PPP(\TTT;\CCC)^0\) are compact projective by Lemma~\ref{Lem:PU_compact_projective}, since finite coproducts of compact projective objects are compact projective.
    Hence the functor \(H\) preserves all colimits by \cite[Prop.~5.5.8.15]{LurieHTT} and is fully faithful by \cite[Prop.~5.5.8.22]{LurieHTT}.
    It remains to show that the essential image of \(H\) generates the target under colimits.

    We show that maps out of objects of \(\PPP(\TTT;\CCC)^0\) detect equivalences.
    Let \(f \colon \FF \to \GG\) be a morphism in \(\PPP(\TTT;\CCC)_{\geq 0}\) such that
    \[
        \PPP(\TTT;\CCC)_{\geq 0}(X,\FF) \to \PPP(\TTT;\CCC)_{\geq 0}(X,\GG)
    \]
    is invertible for every \(X \in \PPP(\TTT;\CCC)^0\).
    In particular, this holds for \(X=P_U\) with \(P\in\CCC^0\) and \(U\in\TTT\).
    By Lemma~\ref{Lem:PU_compact_projective}, the map
    \[
        \CCC_{\geq 0}(P,\FF(U)) \to \CCC_{\geq 0}(P,\GG(U))
    \]
    is invertible for every \(P\in\CCC^0\).
    Since \(\CCC^0\) generates \(\CCC_{\geq 0}\) under colimits, it follows that \(\FF(U)\to\GG(U)\) is invertible.
    As this holds for all \(U\in\TTT\), the morphism \(f\) is invertible.
    Thus \(\PPP(\TTT;\CCC)^0\) generates \(\PPP(\TTT;\CCC)_{\geq 0}\) under colimits.
\end{proof}

\begin{notation}
    We endow \(\PPP(\TTT;\CCC)\) with the pointwise tensor product.
    Since colimits are computed pointwise, this makes \(\PPP(\TTT;\CCC)\) presentably symmetric monoidal such that the \(t\)-structure is compatible.
\end{notation}

\begin{lemma}
\label{Lem:PTC0_good}
    Suppose that \(\TTT\) has finite products.
    Then \(\PPP(\TTT;\CCC)^0\) is closed under finite coproducts in \(\PPP(\TTT;\CCC)\) and is a symmetric monoidal subcategory of \(\PPP(\TTT;\CCC)\).
\end{lemma}

\begin{proof}
    The closure under finite coproducts holds by definition.
    The unit is the constant presheaf \(\underline{\mathbb{I}_{\CCC}}\), which agrees with \((\mathbb{I}_{\CCC})_\ast\) since \(\ast\) is terminal in \(\TTT\).

    Let \(P,Q \in \CCC^0\) and \(U,V \in \TTT\) be given.
    By Remark~\ref{Rem:ext_by_0}, for every \(W\in\TTT\) we have
    \begin{align*}
        (P_U \otimes Q_V)(W)
        &\mathrel{{\cong}} \biggl(\coprod_{\alpha\in\TTT(W,U)}P\biggr)\otimes\biggl(\coprod_{\beta\in\TTT(W,V)}Q\biggr) \\
        &\mathrel{{\cong}} \coprod_{(\alpha,\beta)\in\TTT(W,U)\times\TTT(W,V)}(P\otimes Q) \\
        &\mathrel{{\cong}} \coprod_{\gamma\in\TTT(W,U\times V)}(P\otimes Q) \\
        &\mathrel{{\cong}} (P\otimes Q)_{U\times V}(W).
    \end{align*}
    Hence \(P_U\otimes Q_V\mathrel{{\cong}} (P\otimes Q)_{U\times V}\).
    Since \(\CCC^0\) is closed under tensor products, and since tensor products distribute over finite coproducts, this shows that \(\PPP(\TTT;\CCC)^0\) is closed under tensor products.
\end{proof}

\begin{definition}
\label{Def:C_symmetric_site}
    We say that \(\TTT\) is \emph{\(\CCC\)-symmetric} if \(\PPP(\TTT;\CCC)^0\) is closed under \(\PPP(\TTT;\CCC)^{\heartsuit}\)-symmetric powers.
\end{definition}

\begin{remark}
\label{Rem:posetal_C_symmetric}
    If \(\TTT\) is posetal and has finite products, then \(\TTT\) is \(\CCC\)-symmetric.
    Indeed, in this case Remark~\ref{Rem:ext_by_0} says that \(M_U(W)\) is \(M\) if \(W\to U\) exists and is zero otherwise.
    It follows that, for \(m>0\),
    \[
        \Sym^m_{\PPP(\TTT;\CCC)^\heartsuit}(P_U) \mathrel{{\cong}} (\Sym^m_{\CCC^\heartsuit}(P))_U.
    \]
    Now let \(X\in\PPP(\TTT;\CCC)^0\) be written as a finite coproduct \(X\mathrel{{\cong}}\coprod_{i=1}^r(P_i)_{U_i}\).
    The usual formula for symmetric powers of finite coproducts gives
    \[
        \Sym^n_{\PPP(\TTT;\CCC)^\heartsuit}(X)
        \mathrel{{\cong}}
        \coprod_{n_1+\cdots+n_r=n}
        \bigotimes_{i=1}^r\Sym^{n_i}_{\PPP(\TTT;\CCC)^\heartsuit}((P_i)_{U_i}),
    \]
    where the factor with \(n_i=0\) is the unit.
    Each summand belongs to \(\PPP(\TTT;\CCC)^0\) by Lemma~\ref{Lem:PTC0_good} and the closure of \(\CCC^0\) under \(\CCC^\heartsuit\)-symmetric powers.
    Hence \(\Sym^n_{\PPP(\TTT;\CCC)^\heartsuit}(X)\) belongs to \(\PPP(\TTT;\CCC)^0\).
\end{remark}

\begin{proposition}
\label{Prop:PTC_DAC}
    Suppose that \(\TTT\) has finite products and is \(\CCC\)-symmetric.
    Then \(\PPP(\TTT;\CCC)\) is a derived algebraic context.
\end{proposition}

\begin{proof}
    We have seen that the \(t\)-structure on \(\PPP(\TTT;\CCC)\) is compatible.
    Since the \(t\)-structure is pointwise and since colimits are computed pointwise, it holds that the \(t\)-structure on \(\PPP(\TTT;\CCC)\) is also right-complete.
    We conclude by Lemma~\ref{Lem:PTC0_gen}, Lemma~\ref{Lem:PTC0_good}, and Definition~\ref{Def:C_symmetric_site}.
\end{proof}

\begin{example}
\label{Ex:topological_presheaf_DAC}
    Let \(X\) be a topological space and let \(\UUU(X)\) be the site of open subsets of \(X\).
    Then \(\UUU(X)\) is posetal and has finite products given by intersections.
    Hence \(\UUU(X)\) is \(\CCC\)-symmetric by Remark~\ref{Rem:posetal_C_symmetric}, and Proposition~\ref{Prop:PTC_DAC} shows that \(\PPP(\UUU(X);\CCC)\) is a derived algebraic context.
\end{example}

\subsection{\texorpdfstring{\(\CCC\)}{C}-valued sheaves}
We continue with the site \(\TTT\) and the derived algebraic context \(\CCC\).
Let us assume that \(\TTT\) has finite products and is \(\CCC\)-symmetric in the sense of Definition~\ref{Def:C_symmetric_site}.
\begin{notation}
\label{Not:STC}
    Write \(\Sh(\TTT;\CCC_{\geq 0})\) for the {\(\infty\)-category} of \(\CCC_{\geq 0}\)-valued sheaves, and
    \[
    \adjunction{\PPP(\TTT;\CCC)_{\geq 0}}{\Sh(\TTT;\CCC_{\geq 0})}{L_{\geq 0}}{i_{\geq 0}}
\]
    for the associated localization.

    Using \(\CCC_{\ge0}\mathrel{{\cong}}\PPP_\Sigma(\CCC^0)\), we identify \(L_{\ge0}\) with objectwise sheafification on \(\Fun^\pi((\CCC^0)^\op,\PPP(\TTT;\Space))\).
    Sheafification is left exact, so it preserves the condition of commuting with finite products, and makes \(L_{\ge0}\) left exact.
    Thus \(\Sh(\TTT;\CCC_{\geq0})\) is a Grothendieck prestable {\(\infty\)-category}.
    We have an adjunction
    \[
    \adjunction{\Sh(\TTT;\CCC_{\geq 0})}{\Sp(\Sh(\TTT;\CCC_{\geq 0}))}{\Sigma^\infty}{\Omega^\infty}
\]
    such that \(\Sigma^\infty\) is fully faithful, exhibiting \(\Sh(\TTT;\CCC_{\geq 0})\) as the connective part of a right-complete \(t\)-structure on \(\Sp(\Sh(\TTT;\CCC_{\geq 0}))\).
\end{notation}

{
We use the canonical equivalence
\[
    \Sp(\Sh(\TTT;\CCC_{\geq0}))\cong\Sh(\TTT;\CCC).
\]
Under this equivalence, the \(t\)-structure of Notation~\ref{Not:STC} is the standard \(t\)-structure on \(\Sh(\TTT;\CCC)\), with \(\Sh(\TTT;\CCC)_{\geq0}\cong\Sh(\TTT;\CCC_{\geq0})\), by \cite[Prop.~3.8]{HainePortaTeyssierStandard}.
The connective part is not in general the full subcategory of pointwise connective sheaves:
\[
    \Sh(\TTT;\CCC)_{\geq0}
    \not\cong
    \Sh(\TTT;\CCC)\times_{\PPP(\TTT;\CCC)}\PPP(\TTT;\CCC)_{\geq0}.
\]
Indeed, the functor \(\Sh(\TTT;\CCC_{\geq0})\to\Sh(\TTT;\CCC)\) first regards a sheaf as a \(\CCC\)-valued presheaf and then sheafifies it \cite[Rem.~3.9]{HainePortaTeyssierStandard}.
}

\begin{lemma}
\label{Lem:lambda_induced_Sh}
    The adjunction \(L_{\geq 0} \dashv i_{\geq 0}\) induces an adjunction
    \[
    \adjunction{\PPP(\TTT;\CCC)}{{\Sh(\TTT;\CCC)}}{L}{i}
\]
    such that \(i\) is fully faithful and \(L\) is \(t\)-exact.
\end{lemma}
\begin{proof}
    Under the identification \(\PPP(\TTT;\CCC)\mathrel{{\cong}}\Sp(\PPP(\TTT;\CCC)_{\geq 0})\), the asserted adjunction is the stabilization of \(L_{\geq 0}\dashv i_{\geq 0}\).

    The existence of the adjunction \(L \dashv i\) such that \(L\) is right \(t\)-exact is \cite[Prop.~C.3.4.1]{LurieSpectral}.
    Left exactness of \(L_{\ge0}\), established in Notation~\ref{Not:STC}, implies left \(t\)-exactness of \(L\) by \cite[Prop.~C.3.2.1]{LurieSpectral}.

    The functor \(i_{\geq 0}\) commutes with the loop functors \(\Omega\) on both sides.
    The stabilizations in question are obtained as the limits of the iterated loop functors.
    Hence \(i\) is a limit of the fully faithful functor \(i_{\geq 0}\) applied termwise, and thus itself is fully faithful.
\end{proof}

\begin{definition}
    A \emph{\(\CCC\)-algebraic point} of \({\Sh(\TTT;\CCC)}\) is a morphism of derived algebraic contexts
    \[ x^* \colon \PPP(\TTT;\CCC) \to \CCC \]
    such that the right adjoint \(x_* \colon \CCC \to \PPP(\TTT;\CCC)\) lands in \({\Sh(\TTT;\CCC)}\).
\end{definition}

\begin{example}
\label{Ex:points_are_points}
    Let \(X\) be a topological space, and write \(\UUU(X)\) for the site of open subsets of \(X\).
    For \(x \in X\) consider the functor
    \begin{align*}
        x^* \colon \PPP(\UUU(X);\CCC) & \to \CCC \\
        \FF &\mapsto \colim_{x \in U} \FF(U).
    \end{align*}
    Then this is a \(\CCC\)-algebraic point.
    Indeed, since colimits are computed pointwise it holds that \(x^*\) preserves colimits.
    Likewise, for \(\FF,\GG \in \PPP(\UUU(X);\CCC)\) it holds
    \begin{align*}
        x^*(\FF \otimes \GG)
        &\mathrel{{\cong}} \colim_{x\in U}\FF(U)\otimes \GG(U) \\
        &\mathrel{{\cong}} \colim_{(x\in V,\,x\in W)}\FF(V)\otimes \GG(W) \\
        &\mathrel{{\cong}} \bigl(\colim_{x\in V}\FF(V)\bigr)\otimes \bigl(\colim_{x\in W}\GG(W)\bigr) \\
        &\mathrel{{\cong}} x^*(\FF)\otimes x^*(\GG),
    \end{align*}
    where the second equivalence uses that the diagonal from the category of open neighborhoods of \(x\) to its square is cofinal, and the third uses that the tensor product in \(\CCC\) commutes with colimits in each variable.
    It follows that \(x^*\) is symmetric monoidal.
    Since the \(t\)-structure on \(\PPP(\UUU(X);\CCC)\) is pointwise, it is clear that \(x^*\) is right \(t\)-exact.\footnote{It is even \(t\)-exact since the coconnective parts of the \(t\)-structures involved are closed under filtered colimits.}
    Finally, for \(V\in \UUU(X)\) and \(P \in \CCC^0\) it holds
    \begin{align*}
        x^*(P_V) \mathrel{{\cong}} \begin{cases}
            P, & \text{if } x \in V,\\
            0, & \text{else.}
        \end{cases}
    \end{align*}
    Hence \(x^*\) sends \(\PPP(\UUU(X);\CCC)^0\) to \(\CCC^0\), and is thus a morphism of derived algebraic contexts.

    {
    It remains to show that the right adjoint \(x_*\) lands in \(\Sh(\UUU(X);\CCC)\).
    For every \(M\in\CCC\), it is given by
    \[
        (x_*M)(U)\cong\begin{cases}
            M & \text{if } x \in U,\\
            0 & \text{else.}
        \end{cases}
    \]
    This is the \(\CCC\)-valued skyscraper sheaf at \(x\), so the claim follows.
    }
\end{example}
\begin{remark}
\label{Rem:x-star-on-sheaves}
    Let \(x^* \colon \PPP(\TTT;\CCC) \to \CCC\) be a \(\CCC\)-algebraic point of \({\Sh(\TTT;\CCC)}\).
    Then restriction of \(x^*\) to \({\Sh(\TTT;\CCC)}\) induces an adjunction
    \[
    \adjunction{{\Sh(\TTT;\CCC)}}{\CCC}{\tilde{x}^*}{\tilde{x}_*}
\]
    Since \(i\tilde{x}_*\mathrel{{\cong}} x_*\), passing to left adjoints gives \(\tilde{x}^*L\mathrel{{\cong}} x^*\).
\end{remark}
\begin{definition}
    We say that \(\TTT\) \emph{has enough \(\CCC\)-algebraic points} if there is a family of \(\CCC\)-algebraic points \(x_\alpha^* \colon \PPP(\TTT;\CCC) \to \CCC\) such that the corresponding functors
    \[ \tilde{x}^*_\alpha \colon {\Sh(\TTT;\CCC)} \to \CCC \]
    are jointly conservative.
\end{definition}
\begin{example}
\label{Ex:enough_points_hdim}
    Let \(X\) be a topological space such that \(\Sh(\UUU(X);\Space)\) is locally of homotopy dimension \(\leq n\) for some \(n\).
    Then \(\UUU(X)\) has enough \(\CCC\)-algebraic points.

    To see this, let \(\FF \to \GG\) be a morphism {in \(\Sh(\UUU(X);\CCC)\)} such that
    \[ \tilde{x}^*(\FF) \to \tilde{x}^*(\GG) \]
    is invertible, for all \(x \in X\).
    We claim that \(\FF \to \GG\) is invertible.

    The functor \(\tilde{x}^*\) is \(t\)-exact: it is left \(t\)-exact as \(x^*i\), and right \(t\)-exact because every connective sheaf is the image under \(L\) of a connective presheaf and \(\tilde{x}^*L\mathrel{{\cong}} x^*\).
    By right-completeness of the \(t\)-structure on \({\Sh(\UUU(X);\CCC)}\), applied to the cofiber and its shifts, we reduce to the case where \(\FF,\GG\) are connective.
    Let \(P \in \CCC^0\) be given.
    Consider the diagram
    \begin{center}
        \begin{tikzcd}
            \PPP(\UUU(X);\CCC_{\geq 0}) \arrow[rr, "{\CCC_{\geq 0}(P,-)}"] \arrow[d, "x^*"] && \PPP(\UUU(X);\Space) \arrow[d, "x^*"] \\
            \CCC_{\geq 0} \arrow[rr, "{\CCC_{\geq 0}(P,-)}"] && \Space
        \end{tikzcd}
    \end{center}
    where the right-hand vertical arrow is the ordinary topos-theoretic stalk functor, and the top horizontal arrow is given by postcomposing with the bottom horizontal arrow \(M \mapsto \CCC_{\geq 0}(P,M)\).
    Using that \(P\) is compact one shows that this diagram commutes.
    Moreover, by design the top horizontal arrows are jointly conservative as \(P\) ranges over the compact projective generators \(P \in \CCC^0\).
    The \(\CCC_{\geq0}\)-valued sheaf corresponding to \(\FF\) is \(U\mapsto\tau_{\geq0}(\FF(U))\), so the top horizontal arrow gives the space-valued sheaf \(U\mapsto\CCC(P,\FF(U))\), since \(P\) is connective.
    By the diagram its stalk at \(x\) is \(\CCC(P,\tilde{x}^*(\FF))\), since \(\tau_{\geq0}\) commutes with filtered colimits.
    The same holds for \(\GG\), so the induced map of space-valued sheaves is an equivalence on all stalks and hence is invertible \cite[Cor.~7.2.1.17]{LurieHTT}.
    The claim follows.
\end{example}
\begin{example}
\label{Ex:beta_hdim}
    Suppose that \(X\) is the Stone--\v{C}ech compactification of a discrete set \(S\).
    Then \(\Sh(\UUU(X);\Space)\) is locally of homotopy dimension 0.
\end{example}
\begin{lemma}
\label{Lem:C_alg_pt_LSym}
    Suppose that \(\TTT\) has enough \(\CCC\)-algebraic points.
    Then the natural map
    \[ L \LSym_{\PPP(\TTT;\CCC)} \to L \LSym_{\PPP(\TTT;\CCC)} i L \]
    is invertible.
\end{lemma}
\begin{proof}
    Since \(\TTT\) has enough \(\CCC\)-algebraic points, it suffices to show that
    \[ \tilde{x}^*L \LSym_{\PPP(\TTT;\CCC)} \to \tilde{x}^*L \LSym_{\PPP(\TTT;\CCC)} i L \]
    is invertible for any \(\CCC\)-algebraic point \(x^*\) in the chosen conservative family.
    Let such be given.

    By Remark~\ref{Rem:x-star-on-sheaves} we have a commutative diagram
    \begin{center}
        \begin{tikzcd}
            \PPP(\TTT;\CCC) \arrow[r, "L"] \arrow[dr, "x^*", swap] & {\Sh(\TTT;\CCC)} \arrow[d, "\tilde{x}^*"] \\
            & \CCC.
        \end{tikzcd}
    \end{center}
    For the unit \(\eta\colon\mathrm{id}\to iL\), the map \(x^*(\eta)\mathrel{{\cong}}\tilde{x}^*L(\eta)\) is an equivalence.
    Since \(x^*\) is a morphism of derived algebraic contexts, the map under consideration identifies naturally with \(\LSym_\CCC(x^*(\eta))\), and is therefore an equivalence.
\end{proof}

\begin{lemma}
\label{Lem:STC_sym_mon}
    Suppose that \(\TTT\) has enough \(\CCC\)-algebraic points.
    Then the localization functor
    \[ L \colon \PPP(\TTT;\CCC) \to {\Sh(\TTT;\CCC)} \]
    is symmetric monoidal.
\end{lemma}
\begin{proof}
    Let \(\FF \in \PPP(\TTT;\CCC)\) be such that \(L(\FF) \mathrel{{\cong}} 0\).
    By Remark~\ref{Rem:monoidal_mapping} it suffices to show that also \(L(\FF \otimes \GG) \mathrel{{\cong}} 0\) for any \(\GG \in \PPP(\TTT;\CCC)\).
    Since the points are jointly conservative, it suffices to show that
    \[ \tilde{x}^*L(\FF \otimes \GG) \mathrel{{\cong}} 0 \]
    for every \(\CCC\)-algebraic point in the chosen family.
    For such a point, the identity \(\tilde{x}^*L\cong x^*\) of Remark~\ref{Rem:x-star-on-sheaves} and the fact that \(x^*\) is symmetric monoidal give
    \[
        \tilde{x}^*L(\FF \otimes \GG)
        \mathrel{{\cong}} x^*(\FF\otimes\GG)
        \mathrel{{\cong}} x^*(\FF)\otimes x^*(\GG)
        \mathrel{{\cong}} \tilde{x}^*L(\FF)\otimes x^*(\GG)
        \mathrel{{\cong}} 0.
    \]
\end{proof}
We conclude the following result.
Recall that \(\TTT\) is a classical site with finite products and is \(\CCC\)-symmetric.
\begin{theorem}
\label{Thm:sheaf_localized_context}
    Suppose that \(\TTT\) has enough \(\CCC\)-algebraic points.
    Then the localization
    \[
    \adjunction{\PPP(\TTT;\CCC)}{{\Sh(\TTT;\CCC)}}{L}{i}
\]
    exhibits \({\Sh(\TTT;\CCC)}\) as a localized context over \(\PPP(\TTT;\CCC)\).
\end{theorem}
\begin{proof}
    We have seen that \(\PPP(\TTT;\CCC)\) is a derived algebraic context in Proposition~\ref{Prop:PTC_DAC}.
    The target is stable and presentable by construction, and its \(t\)-structure is right-complete by Notation~\ref{Not:STC}.
    By Lemma~\ref{Lem:STC_sym_mon} and Remark~\ref{Rem:monoidal_mapping}, it inherits a presentably symmetric monoidal structure for which \(L\) is symmetric monoidal.
    Moreover, Lemma~\ref{Lem:C_alg_pt_LSym} gives the condition \(L \LSym \mathrel{{\cong}} L\LSym i L\), while Lemma~\ref{Lem:lambda_induced_Sh} shows that \(L\) is \(t\)-exact.
    Thus the conditions of Definition~\ref{Def:LocCont} are satisfied.
\end{proof}

\begin{example}\label{Ex:topological_sheaf_localized_context}
    Let \(X\) be a topological space such that \(\Sh(\UUU(X);\Space)\) is locally of homotopy dimension \(\leq n\) for some \(n\).
    Then Example~\ref{Ex:topological_presheaf_DAC} and Example~\ref{Ex:enough_points_hdim} show that \(\UUU(X)\) is \(\CCC\)-symmetric and has enough \(\CCC\)-algebraic points.
    Hence Theorem~\ref{Thm:sheaf_localized_context} shows that the localization
    \[
        \PPP(\UUU(X);\CCC)\to {\Sh(\UUU(X);\CCC)}
    \]
    exhibits \({\Sh(\UUU(X);\CCC)}\) as a localized context over the derived algebraic context \(\PPP(\UUU(X);\CCC)\).
    For example, one may take \(X=\beta(S)\) for a discrete set \(S\) by Example~\ref{Ex:beta_hdim}.
\end{example}

\subsection{Adically complete notions}
The goal of this subsection is to sketch how to generalize the key concepts surrounding ideal pairs from \cite{gardnerNoteIdealsDerived2025}.
In particular, adically complete modules define a pre-analytic structure.

Let \(\CCC\) be a derived algebraic context, and \(\M\) an ordered monoid (that is, a symmetric monoidal poset).
Then \(\CCC^\M \coloneqq \Fun(\M,\CCC)\) is naturally a derived algebraic context \cite[Cor.~2.2.1]{gardnerNoteIdealsDerived2025}.
We generalize this to:
\begin{lemma}\label{lem:filtered-localized-context}
    Let \(L \colon \CCC \to \EEE\) be a given localized context, with \(L \dashv i\).
    Write
    \[ L^\M \colon \CCC^\M \to \EEE^\M \]
    for the natural functor to \(\EEE^\M \coloneqq \Fun(\M,\EEE)\) induced by composition with \(L\).
    Then \(\EEE^\M\) is a localized context (in a natural way), with right adjoint the pointwise inclusion \(i^\M \colon \EEE^\M \to \CCC^\M\).
\end{lemma}

\begin{proof}
    We endow \(\EEE^\M\) with the Day convolution symmetric monoidal structure.
    Then \(L^\M\) is symmetric monoidal by \cite[Cor.~3.7]{nikolausStable}.
    We also endow \(\EEE^\M\) with the pointwise \(t\)-structure, which is right-complete because truncations and colimits are computed pointwise.
    Then \(L^\M\) is \(t\)-exact by definition.
    It remains to check the \(\LSym\) condition.

    Put \(\KKK\coloneqq\ker(L)\) and \(\KKK^\M\coloneqq\ker(L^\M)\).
    By Proposition~\ref{Prop:LSym_condition_trick}, it suffices to show that \(\LSym_{\CCC^\M}^n(X)\in\KKK^\M\) for every \(X\in\KKK^\M\) and \(n>0\).

    First suppose that \(\M\) is discrete.
    Write \(\ev_d\) for evaluation at \(d\), and \(W(d)\) for the graded object equal to \(W\) in degree \(d\) and zero elsewhere.
    Let \(X\in\KKK^\M\) and \(d\in\M\), so that \(\ev_d(X)\in\KKK\).
    Define a morphism of discrete commutative monoids
    \[
        \mu_d\colon\N_\disc\to\M,
        \qquad
        n\mapsto nd.
    \]
    Write
    \[
        (\mu_d)_{!,\CCC}\colon\CCC^{\N_\disc}\to\CCC^\M,
        \qquad
        (\mu_d)_{!,\EEE}\colon\EEE^{\N_\disc}\to\EEE^\M
    \]
    for the corresponding left Kan extension functors.
    For \(W\in\CCC\), there is a natural equivalence
    \[
        W(d)\mathrel{{\cong}}(\mu_d)_{!,\CCC}(W(1)).
    \]
    By \cite[Cor.~2.2.2]{gardnerNoteIdealsDerived2025}, \((\mu_d)_{!,\CCC}\) is a morphism of derived algebraic contexts.
    Thus \eqref{Eq:relative_LSym_homogeneous_naturality} and the polynomial grading \cite[Rem.~4.3.5]{RaksitHH} give, for every \(n>0\),
    \begin{align*}
        \LSym_{\CCC^\M}^n(\ev_d(X)(d))
        &\mathrel{{\cong}} (\mu_d)_{!,\CCC}\LSym_{\CCC^{\N_\disc}}^n(\ev_d(X)(1))\\
        &\mathrel{{\cong}} (\mu_d)_{!,\CCC}(\LSym_\CCC^n(\ev_d(X))(n)).
    \end{align*}
    Restriction along \(\mu_d\) commutes with the pointwise right adjoints \(i^\M\) and \(i^{\N_\disc}\).
    Passing to left adjoints therefore gives
    \[
        L^\M(\mu_d)_{!,\CCC}
        \mathrel{{\cong}}
        (\mu_d)_{!,\EEE}L^{\N_\disc}.
    \]

    Proposition~\ref{Prop:LSym_condition_trick}, applied to \(L\), gives \(\LSym_\CCC^n(\ev_d(X))\in\KKK\).
    The preceding compatibility therefore shows that \(\LSym_{\CCC^\M}^n(\ev_d(X)(d))\in\KKK^\M\) for every \(n>0\).
    By Example~\ref{Ex:LSym_filtration_stability}, the full subcategory of objects \(W\in\CCC^\M\) such that \(\LSym_{\CCC^\M}^n(W)\in\KKK^\M\) for every \(n>0\) is closed under all colimits.
    Since
    \[
        X\mathrel{{\cong}}\bigoplus_{d\in\M}\ev_d(X)(d),
    \]
    it follows that \(\LSym_{\CCC^\M}^n(X)\in\KKK^\M\) for every \(n>0\).
    This proves the \(\LSym\)-condition when \(\M\) is discrete.

    For general \(\M\), write \(\M_\disc\) for the underlying discrete monoid, and write
    \[ \alpha \colon \M_\disc \to \M \]
    for the functor which is identity on objects.
    By construction, we have a Cartesian diagram
    \begin{center}
        \begin{tikzcd}
            \EEE^\M \arrow[r] \arrow[d, "\alpha^*"] & \CCC^\M \arrow[d, "\alpha^*"] \\
            \EEE^{\M_\disc} \arrow[r] & \CCC^{\M_\disc}
        \end{tikzcd}
    \end{center}
    in \(\PrR\), where the horizontal arrows are the natural inclusions and the vertical arrows are induced by composition with \(\alpha\).
    Passing to left adjoints, we obtain a morphism of derived algebraic contexts \(\alpha_! \colon \CCC^{\M_\disc} \to \CCC^{\M}\) by \cite[Cor.~2.2.2]{gardnerNoteIdealsDerived2025}.

    Let \(X\in\KKK^\M\).
    The functor \(\alpha^*\) is conservative and preserves colimits, so the adjunction \(\alpha_!\dashv\alpha^*\) is monadic.
    In particular, \(X\) admits the simplicial bar resolution with \(q\)-simplices \(\alpha_!X_q\), where
    \[
        X_q\coloneqq\alpha^*(\alpha_!\alpha^*)^q(X).
    \]
    Since the localizations \(L^\M\) and \(L^{\M_\disc}\) are pointwise, we have \(\alpha^*L^\M\mathrel{{\cong}} L^{\M_\disc}\alpha^*\).
    The pointwise right adjoints likewise satisfy \(\alpha^*i^\M\mathrel{{\cong}} i^{\M_\disc}\alpha^*\); passing to their left adjoints gives \(L^\M\alpha_!\mathrel{{\cong}}\alpha_!L^{\M_\disc}\).
    It follows inductively that \(X_q\in\KKK^{\M_\disc}\) for every \(q\).

    By the discrete case, \(\LSym_{\CCC^{\M_\disc}}^n(X_q)\in\KKK^{\M_\disc}\) for every \(n>0\).
    Since \(\alpha_!\) is a morphism of derived algebraic contexts, \eqref{Eq:relative_LSym_homogeneous_naturality} gives
    \[
        \LSym_{\CCC^\M}^n(\alpha_!X_q)
        \mathrel{{\cong}}
        \alpha_!\LSym_{\CCC^{\M_\disc}}^n(X_q)
        \in\KKK^\M.
    \]
    Finally, \(\LSym_{\CCC^\M}^n\) preserves geometric realizations and \(\KKK^\M\) is closed under colimits.
    The bar resolution therefore gives \(\LSym_{\CCC^\M}^n(X)\in\KKK^\M\) for every \(n>0\).
    Proposition~\ref{Prop:LSym_condition_trick} now gives the required \(\LSym\)-condition.
\end{proof}

From here on, fix a localized context \(\EEE\).
Following \cite[\S3.1]{gardnerNoteIdealsDerived2025}, we define the localized context of ideal pairs as
\[ \Pair(\EEE) \coloneqq \EEE^{(\{0,1\},\leq, \max)^\op}, \]
and observe that there is a natural equivalence
\[ \DAlg(\Pair(\EEE)) \to \Arr(\DAlg(\EEE)) \]
induced by sending an ideal pair \((A,I)\) in \(\DAlg(\Pair(\EEE))\) to the cofiber \(A \to A/I\), which naturally lives in \(\DAlg(\EEE)\).

\begin{definition}
    Let \((A,I) \in \DAlg(\Pair(\EEE))\) be an ideal pair over \(\EEE\).
    Let \(S\) be the collection of \(A/I\)-equivalences in \(\Mod_A(\EEE)\): those maps \(N' \to N\) in \(\Mod_A\) such that \(N'/I \to N/I\) is invertible.
    The {\(\infty\)-category} of \emph{\(I\)-complete modules} is the full subcategory \(\Mod_{(A,I)}^\wedge \subseteq \Mod_A\) spanned by \(S\)-local objects.
\end{definition}

\begin{proposition}\label{Prop:adic_analytic_structure}
    For \((A,I) \in \DAlg(\Pair(\EEE))\) it holds that \(\Mod_{(A,I)}^\wedge\) is a pre-analytic \(\EEE\)-algebra structure on \(A\).
\end{proposition}

\begin{proof}
    As in \cite[\S5.1]{gardnerNoteIdealsDerived2025}, the \(A/I\)-equivalences define a symmetric monoidal localization
    \[ \lambda \colon \Mod_A \to \Mod_{(A,I)}^\wedge. \]
    Its kernel consists of the modules \(M\) such that \(M/I\mathrel{{\cong}}0\).
    For such \(M\) and every \(n>0\),
    \[
        \LSym_A^n(M)/I
        \mathrel{{\cong}}
        \LSym_{A/I}^n(M/I)
        \mathrel{{\cong}}0.
    \]
    Proposition~\ref{Prop:LSym_condition_trick} therefore gives the claimed pre-analytic structure.
\end{proof}

For an ideal pair \((A,I) \in \DAlg(\Pair(\EEE))\) we say that \(I\) is \emph{finitely generated} if the corresponding map \(A \to A/I\) is of the form
\[ A \to A \otimes_{\un_\EEE[x_1,\dots,x_n]} \un_\EEE \]
where \(\un_\EEE[x_1,\dots,x_n] \to A\) is arbitrary and \(\un_\EEE[x_1,\dots,x_n] \to \un_\EEE\) sends each \(x_i\) to \(0\).
If the map to \(A\) sends \(x_i\) to \(f_i\), then \(A/I\) is also written \(A//(f_1,\dots,f_n)\).

\begin{corollary}\label{Cor:adic_connective_structure}
    Let \((A,I)\in\DAlg(\Pair(\EEE))\), with \(A\) connective and \(I\) finitely generated.
    Suppose that \(\Mod_A(\EEE)_{\geq0}\) is closed under countable products in \(\Mod_A(\EEE)\).
    Then the pre-analytic structure of Proposition~\ref{Prop:adic_analytic_structure} is connective.
\end{corollary}

\begin{proof}
    We follow the proof of \cite[Prop.~4.2.16]{lurieDerivedAlgebraicGeometry2011d}.
    As in \cite[Cor.~4.2.12]{lurieDerivedAlgebraicGeometry2011d}, \(I\)-completeness is equivalent to completeness for each of the chosen generators, so it suffices to consider a principal ideal \((x)\).
    Its completion functor \(\Lambda_x\) fits into the cofiber sequence
    \[
        \lim\bigl(\cdots\xrightarrow{x}M\xrightarrow{x}M\bigr)
        \longrightarrow M\longrightarrow\Lambda_xM
    \]
    by the argument of \cite[Prop.~4.2.7]{lurieDerivedAlgebraicGeometry2011d}.
    The hypothesis on countable products implies that the limit on the left is \((-1)\)-connective when \(M\) is connective; it is coconnective when \(M\) is coconnective.
    Thus \(\Lambda_x\) preserves connective objects and sends \(\Mod_A(\EEE)_{\leq0}\) into \(\Mod_A(\EEE)_{\leq1}\).

    The remainder of the proof of \cite[Prop.~4.2.16]{lurieDerivedAlgebraicGeometry2011d} now applies verbatim.
\end{proof}

{
\begin{example}\label{Ex:sheaf_countable_products}
The hypothesis on countable products in Corollary~\ref{Cor:adic_connective_structure} is not automatic for localized contexts.
Indeed, \(\EEE\coloneqq{\Sh(\UUU(\R);\Mod_\Z)}\) is a localized context by Example~\ref{Ex:topological_sheaf_localized_context} and \cite[Thm.~7.2.3.6]{LurieHTT}.
Its heart is the category of abelian sheaves on \(\R\), whose countable products are not exact \cite[\href{https://stacks.math.columbia.edu/tag/0AMH}{Tag 0AMH}]{stacks-project}.
\end{example}
}

{
\begin{example}\label{ex:strd}
    For a prime \(p\), the derived \(p\)-complete \(\Z_p\)-modules define a connective pre-analytic \(\Mod_\Z\)-algebra structure on \(\Z_p\) by Proposition~\ref{Prop:adic_analytic_structure} and Corollary~\ref{Cor:adic_connective_structure}.
    It is analytic since \(\Z_p\) itself is derived \(p\)-complete.
\end{example}
}

\section{HKR for analytic rings}
\label{sec:hkr}

\subsection{Filtrations and coactions for derived \texorpdfstring{\(\EEE\)}{E}-algebras}

\begin{construction}
\label{Cons:localized-change-of-context}
Let \(F_\CCC\colon\CCC\to\CCC'\) be a morphism of derived algebraic contexts, with right adjoint \(G_\CCC\).
Suppose that \(\EEE\) and \(\EEE'\) are localized contexts exhibited by adjunctions
\[
    \adjunction{\CCC}{\EEE}{L}{i},
    \qquad
    \adjunction{\CCC'}{\EEE'}{L'}{i'},
\]
and that \(G_\CCC\) carries \(\EEE'\) into \(\EEE\).
Write \(G_\EEE\colon\EEE'\to\EEE\) for the resulting restriction and
\[
    F_\EEE\coloneqq L'F_\CCC i\colon\EEE\to\EEE'
\]
for its left adjoint.
\end{construction}

\begin{proposition}
\label{Prop:localized-change-of-context}
In Construction~\ref{Cons:localized-change-of-context}, the adjunction \(F_\EEE\dashv G_\EEE\) canonically underlies a morphism of \(\Theta\)-categories.
In particular, it induces adjunctions
\[
    \adjunction{\CAlg(\EEE)}{\CAlg(\EEE')}{F_\EEE}{G_\EEE},
    \qquad
    \adjunction{\DAlg(\EEE)}{\DAlg(\EEE')}{F_\EEE}{G_\EEE},
\]
which commute with the forgetful functors, and the corresponding mate
\[
    F_\EEE\Theta_\EEE
    \xrightarrow{\mathrel{{\cong}}}
    \Theta_{\EEE'}F_\EEE
\]
is an equivalence.
\end{proposition}

\begin{proof}
The identity \(iG_\EEE\mathrel{{\cong}} G_\CCC i'\) gives, by passing to left adjoints,
\begin{equation}
\label{Eq:localized-change-of-context-BC}
    F_\EEE L\mathrel{{\cong}} L'F_\CCC.
\end{equation}
Since \(L'F_\CCC\) and \(L\) are symmetric monoidal, this factorization gives \(F_\EEE\) its symmetric monoidal structure.

The descriptions of \(\CAlg(\EEE)\) and \(\DAlg(\EEE)\) as fiber products show that \(G_\CCC\) restricts to the functors \(G_\EEE\colon\CAlg(\EEE')\to\CAlg(\EEE)\) and \(G_\EEE\colon\DAlg(\EEE')\to\DAlg(\EEE)\).
In each case its left adjoint is \(L'F_\CCC i\).
Since \(L'\), \(F_\CCC\), and \(i\) commute with the forgetful functors, so does the resulting adjunction.
Moreover, its mate for \(\Theta \colon \DAlg \to \CAlg \) is the composite equivalence
\[
    F_\EEE\Theta_\EEE
    \mathrel{{\cong}} L'F_\CCC\Theta_\CCC i
    \mathrel{{\cong}} L'\Theta_{\CCC'}F_\CCC i
    \mathrel{{\cong}} \Theta_{\EEE'}F_\EEE.
\]
Here we use Remark~\ref{Rem:connective_DAlg_localized} for the localizations and Example~\ref{Ex:DAC_morphism_Theta} for \(F_\CCC\).
The assertion follows from \cite[Lem.~1.8]{nuiten2025ThetaCategoriesTannakianDuality}.
\end{proof}

{
\begin{lemma}
\label{Lem:analytic-square-zero-change-of-context}
Let \(G_\EEE\colon\AnAlg(\EEE')\to\AnAlg(\EEE)\) be the right adjoint induced by Proposition~\ref{Prop:localized-change-of-context} and Corollary~\ref{Cor:induced_analytic_adjunction}.
Let \(\BB\in\AnAlg(\EEE')\) and \(N\in\Mod_\BB^\wedge(\EEE')\).
Then \(G_\EEE(N)\) is complete over \(G_\EEE(\BB)\), and there is a canonical equivalence
\[
    G_\EEE(\BB\oplus N)\mathrel{{\cong}} G_\EEE(\BB)\oplus G_\EEE(N)
\]
compatible with the canonical section \(s\colon\BB\to\BB\oplus N\) and projection \(p\colon\BB\oplus N\to\BB\).
\end{lemma}

\begin{proof}
For every \(P\in\Mod_{B\oplus N}(\EEE')\), the {pre-analytic} fiber \(\KKK_\BB\) satisfies
\begin{equation}
\label{Eq:square-zero-fiber-reduction}
    P|_{B,s}\in\KKK_\BB
    \quad\Longleftrightarrow\quad
    B\otimes_{B\oplus N} P\in\KKK_\BB.
\end{equation}
The relative bar construction for \(B\otimes_{B\oplus N} P\) gives the forward implication, since \(\KKK_\BB\) is a localizing tensor ideal.
For the converse, applying \((-)\otimes_{B\oplus N}P\) to the fiber sequence \(N\to B\oplus N\to B\) and restricting along \(s\) gives the fiber sequence
\[
    N\otimes_B(B\otimes_{B\oplus N} P)\longrightarrow P|_{B,s}
    \longrightarrow B\otimes_{B\oplus N} P.
\]
Thus the identity on \(B\oplus N\) induces an equivalence \(\BB\oplus N\mathrel{{\cong}} p^!(\BB)\) in \(\AnAlg^\pr(\EEE')\), with \(p^!\) as in Construction~\ref{Cons:preanalytic_fiber_functor}.

The square-zero extension construction of \cite[Constr.~4.4.5]{RaksitHH}, including its canonical sections and projections, is natural under morphisms of derived algebraic contexts by \cite[Rem.~4.2.25]{RaksitHH}.
By adjunction, this gives a map \(G_\CCC(B)\oplus G_\CCC(N)\to G_\CCC(B\oplus N)\), which is an equivalence because \(G_\CCC\) preserves finite sums.
Square-zero extensions in \(\EEE\) resp.\ \(\EEE'\) are the restrictions of those in \(\CCC\) resp.\ \(\CCC'\), so this gives \(G_\EEE(B)\oplus G_\EEE(N)\mathrel{{\cong}} G_\EEE(B\oplus N)\), compatibly with the canonical sections and projections.
For \(M\in\Mod_{G_\EEE(B\oplus N)}(\EEE)\), the functors \(\Phi\) from~\eqref{Eq:comparison_module_functor} satisfy
\[
    B\otimes_{B\oplus N}\Phi_{B\oplus N}(M)
    \mathrel{{\cong}} B\otimes_{F_\EEE G_\EEE(B\oplus N)}F_\EEE(M)
    \mathrel{{\cong}} \Phi_B\bigl(G_\EEE(B)\otimes_{G_\EEE(B\oplus N)}M\bigr).
\]
By~\eqref{Eq:square-zero-fiber-reduction} and Proposition~\ref{Prop:induced_preanalytic_adjunction}\textup{(ii)}, this gives \(G_\EEE(\BB\oplus N)\mathrel{{\cong}} (G_\EEE(p))^!G_\EEE(\BB)\) in \(\AnAlg^\pr(\EEE)\).

Finally, the right adjoint to \(\Phi_B\) sends complete \(B\)-modules to complete \(G_\EEE(B)\)-modules, by the same orthogonality argument as in Corollary~\ref{Cor:induced_analytic_adjunction}.
Its underlying functor is \(G_\EEE\), so \(G_\EEE(N)\) is complete.
By the same argument as for~\eqref{Eq:square-zero-fiber-reduction}, we obtain \((G_\EEE(p))^!G_\EEE(\BB)\mathrel{{\cong}} G_\EEE(\BB)\oplus G_\EEE(N)\), giving the asserted equivalence of analytic algebras.
\end{proof}
}

\begin{definition}[{\cite[Defs.~2.1.1 and 2.1.4]{RaksitHH}}]
\label{Def:derived-bicommutative-bialgebra}
Let \(\DDD\) be a symmetric monoidal {\(\infty\)-category}.
Define the {\(\infty\)-categories} of \emph{cocommutative coalgebra objects} and \emph{\(\alpha\)-comodule objects} by
\[
    \cCAlg(\DDD)
    \coloneqq
    \CAlg(\DDD^{\op})^{\op},
    \qquad
    \cMod_{\alpha}(\DDD)
    \coloneqq
    \Mod_{\alpha}(\DDD^{\op})^{\op},
\]
where \(\alpha\in\cCAlg(\DDD)\).
A \emph{bicommutative bialgebra object} of \(\DDD\) is an object
\[
    \beta\in\cCAlg(\CAlg(\DDD))
    \mathrel{{\cong}}
    \CAlg(\cCAlg(\DDD))
\]
\cite[Prop.~2.1.2]{RaksitHH}.
Its comodules in commutative algebras form the {\(\infty\)-category} \(\cMod_{\beta}(\CAlg(\DDD))\), and there is a canonical equivalence
\[
    \cMod_{\beta}(\CAlg(\DDD))
    \mathrel{{\cong}}
    \CAlg(\cMod_{\beta}(\DDD))
\]
by \cite[Prop.~2.2.10]{RaksitHH}.

If \(\EEE\) is a localized context, a \emph{derived bicommutative bialgebra} in \(\EEE\) is an object \(\gamma\in\cCAlg(\DAlg(\EEE))\); its comodules in derived algebras form \(\cMod_{\gamma}(\DAlg(\EEE))\).
If \(\gamma\) is a bicommutative bialgebra in \(\DDD\) and \(d\in\DDD\), then tensoring with \(\gamma\) defines a comonad on \(\DDD_{d/}\).
We write \(\cMod_{\gamma}(\DDD_{d/})\) for the {\(\infty\)-category} of comodules over this comonad.
We call a bicommutative bialgebra in \(\DDD\) \emph{dualizable} if its underlying object of \(\DDD\) is dualizable.
A derived bicommutative bialgebra in \(\EEE\) is called dualizable if its underlying object of \(\EEE\) is dualizable.
\end{definition}

\begin{lemma}
\label{Lem:localized-comodules}
Let \(L\colon\CCC\to\EEE\), with right adjoint \(i\), exhibit a localized context, and let \(T^\vee\in\cCAlg(\DAlg(\CCC))\) be dualizable, with dual \(T\in\CCC\).
There is an induced localization
\[
    \adjunction
    {\cMod_{T^\vee}(\DAlg(\CCC))}
    {\cMod_{L(T^\vee)}(\DAlg(\EEE))}
    {L^{T^\vee}}{i^{T^\vee}}
\]
which commutes with the functors that forget the comodule structure.
Moreover, the square
\[
\begin{tikzcd}[column sep=large]
    \cMod_{L(T^\vee)}(\DAlg(\EEE))
        \ar[r,hook,"i^{T^\vee}"] \ar[d]
    & \cMod_{T^\vee}(\DAlg(\CCC)) \ar[d] \\
    \DAlg(\EEE) \ar[r,hook,"i"']
    & \DAlg(\CCC)
\end{tikzcd}
\]
is a pullback, where the vertical functors forget the comodule structure.
\end{lemma}

\begin{proof}
For \(X\in\EEE\) and \(K\in\ker L\), duality gives
\[
    \CCC\bigl(K,T^\vee\otimes iX\bigr)
    \mathrel{{\cong}}\CCC\bigl(T\otimes K,iX\bigr)
    \mathrel{{\cong}} *,
\]
since \(\ker L\) is a tensor ideal.
Thus \(T^\vee\otimes iX\) is local.
The comonad \(T^\vee\otimes(-)\) on \(\DAlg(\CCC)\) therefore restricts to \(\DAlg(\EEE)\), where symmetric monoidality of \(L\) identifies it with \(L(T^\vee)\otimes(-)\).
Passing to comodules gives the pullback square and the fully faithful functor \(i^{T^\vee}\).

Symmetric monoidality of \(L\) induces \(L^{T^\vee}\), and the unit and counit of \(L\dashv i\) induce the adjunction \(L^{T^\vee}\dashv i^{T^\vee}\).
By construction, both functors commute with forgetting the comodule structure.
\end{proof}

\begin{proposition}
\label{Prop:localized-derived-bialgebra-change-of-context}
Retain Construction~\ref{Cons:localized-change-of-context}.
Let \(T\) be a dualizable bicommutative bialgebra object of \(\CCC\) whose dual \(T^\vee\) is equipped with the structure of a derived bicommutative bialgebra.
Then:
\begin{enumerate}[(i)]
    \item The images of \(T\) and \(T^\vee\) in \(\EEE\), \(\CCC'\), and \(\EEE'\) inherit the corresponding dual bialgebra structures.
    \item For every \(A\in\DAlg(\EEE)\) and \(B\coloneqq F_\EEE(A)\), there is an induced adjunction
    \[
        \adjunction
        {\cMod_{L(T^\vee)}(\DAlg_A(\EEE))}
        {\cMod_{L'F_\CCC(T^\vee)}
            (\DAlg_B(\EEE'))}
        {{F_A^{T^\vee}}}{{G_B^{T^\vee}}}
    \]
    which commutes with the functors that forget the comodule structure.
    \item Let \(\widetilde A\in\DAlg(\CCC)\), put \(A \coloneqq L(\widetilde A)\).
    Localization induces an adjunction
    \[
        \adjunction
        {\cMod_{T^\vee}(\DAlg_{\widetilde A}(\CCC))}
        {\cMod_{L(T^\vee)}(\DAlg_A(\EEE))}
        {L_{\widetilde A}^{T^\vee}}{i_{\widetilde A}^{T^\vee}}
    \]
    which commutes with the functors that forget the comodule structure.
    For \(B=F_\EEE(A)\), these adjunctions give a commutative square
    \[
    \begin{tikzcd}[column sep=large]
        \cMod_{T^\vee}(\DAlg_{\widetilde A}(\CCC))
            \ar[r,"{F_{\widetilde A}^{T^\vee}}"] \ar[d,"L_{\widetilde A}^{T^\vee}"']
        & \cMod_{F_\CCC(T^\vee)}(\DAlg_{F_\CCC(\widetilde A)}(\CCC'))
            \ar[d,"(L')_{F_\CCC(\widetilde A)}^{F_\CCC(T^\vee)}"] \\
        \cMod_{L(T^\vee)}(\DAlg_A(\EEE))
            \ar[r,"{F_A^{T^\vee}}"']
        & \cMod_{L'F_\CCC(T^\vee)}(\DAlg_B(\EEE')).
    \end{tikzcd}
    \]
\end{enumerate}
\end{proposition}

\begin{proof}
Since \(F_\CCC\), \(L\), and \(L'\) are symmetric monoidal, they preserve bicommutative bialgebras and duals of dualizable objects.
Since they also preserve derived algebras, they preserve derived bicommutative bialgebras.
This proves \textup{(i)}.

For \(A=\un_\EEE\), \textup{(ii)} follows from \cite[Rem.~4.2.34]{RaksitHH} and Lemma~\ref{Lem:localized-comodules}, since \(G_\CCC\) preserves local objects.
The general case follows by passing to undercategories via
\[
    \cMod_{L(T^\vee)}(\DAlg_A(\EEE))
    \mathrel{{\cong}}
    \cMod_{L(T^\vee)}(\DAlg(\EEE))_{A/},
\]
and the analogous equivalence for \(B\) in \(\EEE'\), where \(A\) and \(B\) carry the trivial coactions.

Similarly, the localization in \textup{(iii)} follows from Lemma~\ref{Lem:localized-comodules} by taking undercategories.
The commutative square follows by applying the symmetric monoidal equivalence \(F_\EEE L\mathrel{{\cong}} L'F_\CCC\) of~\eqref{Eq:localized-change-of-context-BC} to comodules and then passing to the undercategories of \(\widetilde A\) and \(B\).
\end{proof}

\begin{notation}
\label{Not:graded-filtered-objects}
We write
\[
    \Gr(\EEE)
    \coloneqq
    \Fun(\Z_{\disc},\EEE),
    \qquad
    \Fil(\EEE)
    \coloneqq
    \Fun((\Z,\leq)^{\op},\EEE).
\]
{By Lemma~\ref{lem:filtered-localized-context}, we regard these as localized contexts and write \(L^{\Gr}\dashv i^{\Gr}\) and \(L^{\Fil}\dashv i^{\Fil}\) for the associated pointwise localizations, respectively.
Likewise, we regard \(\Fil^{\geq0}(\EEE)\coloneqq\Fun((\N,\leq)^{\op},\EEE)\) as a localized context via the pointwise localization.}
\end{notation}

\begin{example}
\label{Ex:monoid-change-of-context}
Let \(j\colon\mathbb M\to\mathbb K\) be a morphism of ordered commutative monoids.
Restriction along \(j\) and left Kan extension give adjunctions
\[
    \adjunction
    {\CCC^{\mathbb M}}
    {\CCC^{\mathbb K}}
    {j_{!,\CCC}}{j_\CCC^*},
    \qquad
    \adjunction
    {\EEE^{\mathbb M}}
    {\EEE^{\mathbb K}}
    {j_{!,\EEE}}{j_\EEE^*}.
\]
The pointwise inclusions from Lemma~\ref{lem:filtered-localized-context} satisfy
\(
    i^{\mathbb M}j_\EEE^*\mathrel{{\cong}} j_\CCC^*i^{\mathbb K}
\), so passing to left adjoints gives
\[
    L^{\mathbb K}j_{!,\CCC}
    \mathrel{{\cong}}
    j_{!,\EEE}L^{\mathbb M}.
\]
By \cite[Cor.~2.2.2]{gardnerNoteIdealsDerived2025}, \(j_{!,\CCC}\) is a morphism of derived algebraic contexts.
Construction~\ref{Cons:localized-change-of-context} gives \(j_{!,\EEE}\dashv j_\EEE^*\) from \(j_{!,\CCC}\dashv j_\CCC^*\).
Hence Proposition~\ref{Prop:localized-change-of-context} induces an adjunction on derived algebras.
If \(j\) is fully faithful, then \(j_{!,\CCC}\), \(j_{!,\EEE}\), and the induced functors on derived algebras are fully faithful.
Indeed, the units \(\id\to j^*j_!\) are equivalences on \(\CCC^{\mathbb M}\) and \(\EEE^{\mathbb M}\), and the corresponding claim for derived algebras follows by applying their conservative forgetful functors.
We suppress the subscripts \(\CCC\) and \(\EEE\) when they are clear from context.
\end{example}

\begin{notation}
\label{Not:filtered-gr-colim-adjunctions}
Apply Construction~\ref{Cons:localized-change-of-context} to the following adjunctions.
In the first three cases, we use Example~\ref{Ex:monoid-change-of-context} for the indicated morphisms of ordered commutative monoids.
\begin{enumerate}[(i)]
    \item The unique morphism \((\Z,\leq)^{\op}\to\{0\}\) induces
    \[
        \adjunction{\Fil(\EEE)}{\EEE}{\colim}{\delta},
    \]
    where \(\delta\) is the constant filtration functor.
    \item The inclusion \(\{0\}\to(\Z,\leq)^{\op}\) induces an adjunction
    \[
        \adjunction
        {\EEE}{\Fil(\EEE)}
        {\ins^0}{\ev^0}.
    \]
    The left adjoint is fully faithful.
    Here \(\ev^0\) is evaluation in degree zero, while \(\ins^0(M)^k=M\) for \(k\leq0\) and is zero otherwise.
    \item We regard \(\Fil^{\geq0}(\EEE)\) as a full subcategory of \(\Fil(\EEE)\) via the morphism of derived algebraic contexts induced by \((\N,\leq)^{\op}\to(\Z,\leq)^{\op}\).
    Explicitly, \(X\in\Fil^{\geq0}(\EEE)\) is sent to the filtration
    \[
        k\longmapsto
        \begin{cases}
            X^k & k\geq0, \\
            X^0 & k<0.
        \end{cases}
    \]
    \item The associated graded functor gives an adjunction
    \[
        \adjunction
        {\Fil(\EEE)}{\Gr(\EEE)}
        {\gr}{\zeta},
    \]
    using {\cite[Rems.~3.2.11 and 4.3.6]{RaksitHH}}, where \(\gr^n(X^\bullet)=\cofib(X^{n+1}\to X^n)\) and \(\zeta(Y)^n=Y^n\) with zero transition maps.
\end{enumerate}
In \textup{(iv)}, the associated graded functor on \(\CCC\) is a morphism of derived algebraic contexts by \cite[Rem.~4.3.6]{RaksitHH}, while its right adjoint \(\zeta\) carries pointwise local objects to pointwise local objects.
Thus Proposition~\ref{Prop:localized-change-of-context} applies.
We also use the evident adjunction \(\ins^0\dashv\ev^0\) for graded objects, where \(\ins^0\) denotes concentration in degree zero.
We use the same notation for the induced functors on derived algebras.
\end{notation}

\begin{notation}
\label{Not:filtered-twists}
For \(M^\bullet\in\Fil(\EEE)\) and \(n\in\Z\), define \(M(n)^k\coloneqq M^{k-n}\).
The same definition applies to \(M^\bullet\in\Fil^{\geq0}(\EEE)\) and \(n\in\N\) after setting \(M^i\coloneqq M^0\) for \(i\leq0\).
If \(M\in\EEE\), write \(M(n)\coloneqq\ins^0(M)(n)\).
In each case, the Day convolution formula gives
\[
    M(n)^\bullet\mathrel{{\cong}} M^\bullet\otimes\un(n).
\]
We use the same notation for graded objects{, with \(\Gr^{\geq0}(\EEE)\subseteq\Gr(\EEE)\) given by the usual extension by zero}.
\end{notation}

\subsection{Filtrations and coactions for analytic \texorpdfstring{\(\EEE\)}{E}-algebras}
\label{Subsec:analytic-filtrations-coactions}

{For the remainder of this section, fix a pre-analytic \(\EEE\)-algebra \(\AA\) with underlying derived algebra \(A\).}
{Throughout this subsection, let \(T^\vee\in\cCAlg(\DAlg(\EEE))\) be a derived bicommutative bialgebra.}
Endow \(T^\vee\) with the trivial analytic structure.
{Algebras with trivial analytic structure are closed under pre-analytic tensor products.}
This exhibits \(\DAlg(\EEE)\) as a symmetric monoidal subcategory of both \(\AnAlg^\pr(\EEE)\) and \(\AnAlg(\EEE)\).
We therefore also regard \(T^\vee\) as a cocommutative coalgebra in \(\AnAlg^\pr(\EEE)\) and in \(\AnAlg(\EEE)\).

\begin{definition}
\label{Def:mixed-preanalytic-comodule-category}
Define
\[
    {\PPP}_{T^\vee,\AA}^\pr(\EEE)
    \coloneqq
    \AnAlg_\AA^\pr(\EEE)
    \times_{\DAlg_A(\EEE)}
    \cMod_{T^\vee}(\DAlg_A(\EEE)).
\]
Thus an object consists of a pre-analytic \(\EEE\)-algebra over \(\AA\) together with a \(T^\vee\)-coaction on its underlying derived algebra over \(A\), without the requirement that the coaction be pre-analytic.
\end{definition}

\begin{construction}
\label{Cons:coaction-operator}
Let \((\mathcal X,\rho)\in {\PPP}_{T^\vee,\AA}^\pr(\EEE)\), let \(X\) be its underlying derived algebra, and let \(\KKK_\mathcal X\subseteq\Mod_X(\EEE)\) be its pre-analytic fiber.
Write
\[
    \rho\colon X\to T^\vee\otimes X
\]
for the coaction and \(u\colon X\to T^\vee\otimes X\) for the map induced by the coaugmentation of \(T^\vee\).
{We call \(\rho\) \emph{pre-analytic} if it defines a morphism \(\mathcal X\to T^\vee\otimes^\pr\mathcal X\) of pre-analytic algebras.}
Define
\[
    \mathsf A_\rho(M)
    \coloneqq
    {\Bigl((T^\vee\otimes X)\otimes_{X,\rho}M\Bigr)\big|_{X,u}},
    \qquad M\in\Mod_X(\EEE).
\]
{Here \((-) |_{X,u}\) denotes restriction of scalars along \(u\).}
\end{construction}

\begin{lemma}
\label{Lem:preanalytic-coaction-kernel-criterion}
In Construction~\ref{Cons:coaction-operator}, the coaction \(\rho\) is {pre-analytic} if and only if
\[
    \mathsf A_\rho(\KKK_\mathcal X)
    \subseteq
    \KKK_\mathcal X.
\]
Consequently, there is a fully faithful functor
\[
    \upsilon\colon
    \cMod_{T^\vee}(\AnAlg_\AA^\pr(\EEE))
    \longrightarrow
    {\PPP}_{T^\vee,\AA}^\pr(\EEE)
\]
induced by the forgetful functors to \(\AnAlg_\AA^\pr(\EEE)\) and \(\cMod_{T^\vee}(\DAlg_A(\EEE))\), whose essential image consists of those \((\mathcal X,\rho)\) for which \(\rho\) is {pre-analytic}.
\end{lemma}

\begin{proof}
The pre-analytic tensor product \(T^\vee\otimes^\pr\mathcal X\) {carries} the {pre-analytic} structure on \(T^\vee\otimes X\) induced from \(\mathcal X\) along \(u\), by Example~\ref{Ex:induced_structure_base_change}.
Its fiber is
\[
    \Bigl\{
        N\in\Mod_{T^\vee\otimes X}(\EEE)
        \mid
        {N|_{X,u}}\in\KKK_\mathcal X
    \Bigr\}
\]
by Lemma~\ref{Lem:E_B_symmetric_monoidal}.
Hence Lemma~\ref{Lem:morphism_kernel_criterion} gives
\begin{align*}
    \rho\text{ is pre-analytic}
    &\Longleftrightarrow
    (T^\vee\otimes X)\otimes_{X,\rho}M
        \in\KKK_{T^\vee\otimes^\pr\mathcal X}
        \quad\text{for every }M\in\KKK_\mathcal X \\
    &\Longleftrightarrow
    \mathsf A_\rho(M)\in\KKK_\mathcal X
        \quad\text{for every }M\in\KKK_\mathcal X.
\end{align*}

If this condition holds, the cobar diagram of the given \(T^\vee\)-coaction is a diagram in \(\AnAlg_\AA^\pr(\EEE)\).
Indeed, its \(r\)-th term is \((T^\vee)^{\otimes r}\otimes^\pr\mathcal X\), and its {cosimplicial} structure maps are obtained from \(\rho\) and from morphisms between {algebras with trivial analytic structure}.
Thus the object belongs to the essential image of \(\upsilon\).
The converse follows by forgetting the pre-analytic structure.

It remains to prove full faithfulness.
Let \((\mathcal X,\rho_X)\) and \((\mathcal Y,\rho_Y)\) be objects of \(\cMod_{T^\vee}(\AnAlg_\AA^\pr(\EEE))\), with underlying derived algebras \(X\) and \(Y\).
Write
\[
\begin{aligned}
    {\mathbb{T}^\pr}(\mathcal Z)&\coloneqq
        T^\vee\otimes^\pr\mathcal Z,
    &{\mathbb{T}}(Z)&\coloneqq T^\vee\otimes Z,
\end{aligned}
\]
for the corresponding comonads.
For \(r\geq0\), set
\[
\begin{aligned}
    M_{\pr}^r
    &\coloneqq
    \AnAlg_\AA^\pr(\EEE)
    \bigl(\mathcal X,{(\mathbb{T}^\pr)^r}(\mathcal Y)\bigr), \\
    {M}^r
    &\coloneqq
    \DAlg_A(\EEE)
    \bigl(X,{\mathbb{T}}^r(Y)\bigr).
\end{aligned}
\]
These are cosimplicial spaces.
The dual of the canonical bar resolution in the proof of \cite[Lem.~4.7.3.13]{LurieHA} gives
\[
\begin{aligned}
    \cMod_{T^\vee}(\AnAlg_\AA^\pr(\EEE))
        \bigl((\mathcal X,\rho_X),(\mathcal Y,\rho_Y)\bigr)
    &\mathrel{{\cong}} \Tot(M_{\pr}^\bullet), \\
    \cMod_{T^\vee}(\DAlg_A(\EEE))
        \bigl((X,\rho_X),(Y,\rho_Y)\bigr)
    &\mathrel{{\cong}} \Tot({M}^\bullet).
\end{aligned}
\]
Moreover,
\[
\begin{aligned}
    &{\PPP}_{T^\vee,\AA}^\pr(\EEE)
        \bigl(\upsilon(\mathcal X,\rho_X),
              \upsilon(\mathcal Y,\rho_Y)\bigr) \\
    &\qquad\mathrel{{\cong}}
    \Tot({M}^\bullet)
    \times_{{M}^0}M_{\pr}^0.
\end{aligned}
\]

For every \(r\), the map \(M_{\pr}^r\to {M}^r\) is the inclusion of a union of connected components, since being pre-analytic is a property of a morphism of derived algebras.
Hence there is a monomorphism
\[
    \Tot(M_{\pr}^\bullet)
    \longrightarrow
    \Tot({M}^\bullet)
    \times_{{M}^0}M_{\pr}^0.
\]
{A point \(h\) of the target has pre-analytic image in \({M}^0\).
By naturality, all its images in \({M}^r\) lie in \(M_{\pr}^r\), since the coface maps preserve pre-analyticity.
They therefore assemble to a point of \(\Tot(M_{\pr}^\bullet)\) mapping to \(h\).}
The displayed monomorphism is thus an equivalence, proving that \(\upsilon\) is fully faithful.
\end{proof}

\begin{lemma}
\label{Lem:coaction-operator-base-change}
Let
\[
    h\colon(X,\rho_X)\to(Y,\rho_Y)
\]
be a morphism in \(\cMod_{T^\vee}(\DAlg_A(\EEE))\).
For every \(M\in\Mod_X(\EEE)\), there is a canonical equivalence
\[
    Y\otimes_X\mathsf A_{\rho_X}(M)
    \mathrel{{\cong}}
    \mathsf A_{\rho_Y}(Y\otimes_XM).
\]
In particular, if \((\mathcal X,\rho_X)\in \cMod_{T^\vee}(\AnAlg_\AA^\pr(\EEE))\), then the {pre-analytic} structure induced along \(h\) in Construction~\ref{Cons:preanalytic_fiber_functor} satisfies
\[
    (h_!(\mathcal X),\rho_Y)
    \in
    \cMod_{T^\vee}(\AnAlg_\AA^\pr(\EEE)).
\]
\end{lemma}

\begin{proof}
Write \(u_X\colon X\to T^\vee\otimes X\) and \(u_Y\colon Y\to T^\vee\otimes Y\) for the maps induced by the coaugmentation.
The square formed by \(u_X\), \(u_Y\), \(h\), and \(T^\vee\otimes h\) is a pushout square of derived algebras.
Consequently,
\begin{align*}
    Y\otimes_X\mathsf A_{\rho_X}(M)
    &\mathrel{{\cong}}
    {\Bigl(
        (T^\vee\otimes Y)\otimes_{T^\vee\otimes X}
        \bigl((T^\vee\otimes X)\otimes_{X,\rho_X}M\bigr)
    \Bigr)\big|_{Y,u_Y}} \\
    &\mathrel{{\cong}}
    {\Bigl(
        (T^\vee\otimes Y)\otimes_{X,\rho_Yh}M
    \Bigr)\big|_{Y,u_Y}} \\
    &\mathrel{{\cong}}
    \mathsf A_{\rho_Y}(Y\otimes_XM).
\end{align*}
Here the second equivalence uses \((T^\vee\otimes h)\rho_X\mathrel{{\cong}}\rho_Yh\).

Let \(\KKK\subseteq\Mod_Y(\EEE)\) be the {pre-analytic} fiber of \(h_!(\mathcal X)\).
By Construction~\ref{Cons:preanalytic_fiber_functor}, it is the smallest pre-analytic fiber containing \(Y\otimes_XM\) for every \(M\in\KKK_\mathcal X\).
Put
\[
    \LLL
    \coloneqq
    \{N\in\Mod_Y(\EEE)\mid\mathsf A_{\rho_Y}(N)\in\KKK\}.
\]
The subcategory \(\LLL\) is the {pre-analytic} fiber of \(\rho_Y^!\bigl(T^\vee\otimes^\pr h_!(\mathcal X)\bigr)\).
{For \(M\in\KKK_\mathcal X\), Lemma~\ref{Lem:preanalytic-coaction-kernel-criterion} gives \(\mathsf A_{\rho_X}(M)\in\KKK_\mathcal X\), and hence}
\[
    \mathsf A_{\rho_Y}(Y\otimes_XM)
    \mathrel{{\cong}}
    Y\otimes_X\mathsf A_{\rho_X}(M)
    \in\KKK.
\]
Thus \(\LLL\) contains the generators of \(\KKK\), and the minimality of \(\KKK\) gives \(\KKK\subseteq\LLL\).
Equivalently, \(\mathsf A_{\rho_Y}(\KKK)\subseteq\KKK\).
The final assertion follows from Lemma~\ref{Lem:preanalytic-coaction-kernel-criterion}.
\end{proof}

\begin{proposition}
\label{Prop:equivariant-preanalytic-envelope}
{The functor \(\upsilon\) of Lemma~\ref{Lem:preanalytic-coaction-kernel-criterion} admits a left adjoint}
\[
    (-)^{\mathrm{eq}}\colon
    {\PPP}_{T^\vee,\AA}^\pr(\EEE)
    \longrightarrow
    \cMod_{T^\vee}(\AnAlg_\AA^\pr(\EEE)).
\]
It commutes with the forgetful functors to \(\cMod_{T^\vee}(\DAlg_A(\EEE))\).
Explicitly, if \((\mathcal X,\rho)\in {\PPP}_{T^\vee,\AA}^\pr(\EEE)\) has pre-analytic fiber \(\KKK_\mathcal X\), then \((\mathcal X,\rho)^{\mathrm{eq}}\) has the same underlying derived algebra and coaction, and its pre-analytic fiber is the smallest \(\KKK_\mathcal X^{\mathrm{eq}}\) containing \(\KKK_\mathcal X\) and satisfying
\[
    \mathsf A_\rho(\KKK_\mathcal X^{\mathrm{eq}})
    \subseteq
    \KKK_\mathcal X^{\mathrm{eq}}.
\]
\end{proposition}

\begin{proof}
{
Extension and restriction of scalars preserve colimits, so \(\mathsf A_\rho\) does too.
Set \(\KKK^{(0)}\coloneqq\KKK_\mathcal X\), and let \(\KKK^{(r+1)}\) be the smallest pre-analytic fiber containing \(\KKK^{(r)}\) and \(\mathsf A_\rho(\KKK^{(r)})\).
It exists by Lemma~\ref{Lem:bounded_preanalytic_closure}: choose a small family \({\mathsf{S}}_r\) generating \(\KKK^{(r)}\) under colimits and apply that lemma to \({\mathsf{S}}_r\cup\mathsf A_\rho({\mathsf{S}}_r)\), after choosing a sufficiently large regular cardinal.
}

Let \(\KKK^{(\infty)}\) be the {pre-analytic} fiber of the colimit of this increasing sequence of pre-analytic ring structures on \(X\).
Proposition~\ref{Prop:AnAlgpr_colimits} gives
\[
    \KKK^{(\infty)}
    =
    \Bigl\langle\bigcup_{r\geq0}\KKK^{(r)}\Bigr\rangle^\otimes.
\]
{Since each \(\KKK^{(r)}\) is a tensor ideal, the closure of their union under colimits is again a tensor ideal.
Thus \(\KKK^{(\infty)}\) is generated under colimits by the subcategories \(\KKK^{(r)}\).}
Therefore
\[
    \mathsf A_\rho(\KKK^{(\infty)})
    \subseteq
    \KKK^{(\infty)},
\]
because \(\mathsf A_\rho\) preserves colimits and \(\mathsf A_\rho(\KKK^{(r)})\subseteq\KKK^{(r+1)}\) for every \(r\).

If \(\KKK\) is any pre-analytic fiber containing \(\KKK_\mathcal X\) and satisfying \(\mathsf A_\rho(\KKK)\subseteq\KKK\), then induction gives \(\KKK^{(r)}\subseteq\KKK\) for every \(r\).
Hence \(\KKK^{(\infty)}\subseteq\KKK\).
This proves the existence and the description of the smallest {pre-analytic} fiber \(\KKK_\mathcal X^{\mathrm{eq}}\coloneqq\KKK^{(\infty)}\).
Let \(\mathcal X^{\mathrm{eq}}\) be the pre-analytic structure on \(X\) with fiber \(\KKK_\mathcal X^{\mathrm{eq}}\).

It remains to verify the adjunction.
Let \((\mathcal Y,\rho_Y)\in \cMod_{T^\vee}(\AnAlg_\AA^\pr(\EEE))\) have underlying derived algebra \(Y\), and fix a morphism \(h\colon(X,\rho)\to(Y,\rho_Y)\) in \(\cMod_{T^\vee}(\DAlg_A(\EEE))\).
The fiber of the {pre-analytic} structure \(h^!(\mathcal Y)\) on \(X\) is
\[
    \KKK_h
    \coloneqq
    \{M\in\Mod_X(\EEE)\mid Y\otimes_XM\in\KKK_\mathcal Y\}.
\]
Lemma~\ref{Lem:coaction-operator-base-change} and the pre-analyticity of \(\rho_Y\) imply
\(
    \mathsf A_\rho(\KKK_h)\subseteq\KKK_h.
\)
Consequently,
\begin{align*}
    h\colon\mathcal X\to\mathcal Y\text{ is pre-analytic}
    &\Longleftrightarrow
    \KKK_\mathcal X\subseteq\KKK_h \\
    &\Longleftrightarrow
    \KKK_\mathcal X^{\mathrm{eq}}\subseteq\KKK_h \\
    &\Longleftrightarrow
    h\colon\mathcal X^{\mathrm{eq}}\to\mathcal Y
        \text{ is pre-analytic}.
\end{align*}
{We conclude by Lemma~\ref{Lem:preanalytic-coaction-kernel-criterion}.}
\end{proof}

\begin{proposition}
\label{Prop:dualizable-coaction-preserves-normalization}
Suppose that \(\AA\) is analytic and that the underlying object \(T^\vee\in\EEE\) is dualizable.
Then:
\begin{enumerate}[(i)]
    \item The comonad \(T^\vee\otimes^\pr(-)\) preserves analytic algebras.
    \item The inclusion
    \[
        \cMod_{T^\vee}(\AnAlg_\AA(\EEE))
        \longrightarrow
        \cMod_{T^\vee}(\AnAlg_\AA^\pr(\EEE))
    \]
    identifies its source with the full subcategory spanned by the objects whose underlying pre-analytic algebra is normalized.
    \item The inclusion in \textup{(ii)} admits a left adjoint
    \[
        (-)^{\mathrm{eqnorm}}\colon
        \cMod_{T^\vee}(\AnAlg_\AA^\pr(\EEE))
        \longrightarrow
        \cMod_{T^\vee}(\AnAlg_\AA(\EEE)).
    \]
\end{enumerate}
\end{proposition}

\begin{proof}
Let \(\mathcal X\in\AnAlg_\AA(\EEE)\) have underlying derived algebra \(X\) and {pre-analytic} fiber \(\KKK_\mathcal X\), and put \(T\coloneqq(T^\vee)^\vee\in\EEE\).
The pre-analytic structure on \(T^\vee\otimes X\) is induced from \(\mathcal X\) along \(u\colon X\to T^\vee\otimes X\).
By Lemma~\ref{Lem:E_B_symmetric_monoidal}, the module \(T^\vee\otimes X\) is complete for this induced {pre-analytic} structure if its restriction along \(u\) is \(\mathcal X\)-complete.
For every \(K\in\KKK_\mathcal X\), dualizability gives
\[
    \Mod_X(\EEE)
    \bigl(K,{(T^\vee\otimes X)|_{X,u}}\bigr)
    \mathrel{{\cong}}
    \Mod_X(\EEE)(T\otimes K,X)
    \mathrel{{\cong}} 0.
\]
Indeed, \(T\otimes K\in\KKK_\mathcal X\) because \(\KKK_\mathcal X\) is a tensor ideal, and \(X\) is \(\mathcal X\)-complete.
Remark~\ref{Rem:Verdier_orthogonality} now shows that \({(T^\vee\otimes X)|_{X,u}}\) is \(\mathcal X\)-complete.
Thus \(T^\vee\otimes^\pr\mathcal X\) is normalized, proving \textup{(i)}.

Part \textup{(ii)} is immediate from \textup{(i)}: for normalized \(\mathcal X\), the object \(T^\vee\otimes^\pr\mathcal X\) is analytic and agrees with \(T^\vee\otimes\mathcal X\).

{
For \textup{(iii)}, normalization is symmetric monoidal because it preserves coproducts, by Corollary~\ref{Cor:AnAlg_limits_colimits}.
Applying normalization to \((\mathcal X,\rho)\) therefore gives a comodule \((\mathcal X^\norm,\rho^\norm)\), since \(T^\vee\) with its trivial {analytic} structure is already normalized.
For every \(\mathcal Y\in\cMod_{T^\vee}(\AnAlg_\AA(\EEE))\), part \textup{(i)} and the normalization adjunction give
\[
    \AnAlg_\AA(\EEE)
    \bigl(\mathcal X^\norm,(T^\vee)^{\otimes r}\otimes\mathcal Y\bigr)
    \mathrel{{\cong}}
    \AnAlg_\AA^\pr(\EEE)
    \bigl(\mathcal X,(T^\vee)^{\otimes r}\otimes^\pr\mathcal Y\bigr)
\]
for all \(r\geq0\), compatibly with the cosimplicial structure maps.
Taking totalizations of these cosimplicial mapping spaces, as in Lemma~\ref{Lem:preanalytic-coaction-kernel-criterion}, gives the required adjunction.
In particular, \((\mathcal X,\rho)^{\mathrm{eqnorm}}=(\mathcal X^\norm,\rho^\norm)\).}
\end{proof}

\begin{notation}
\label{Not:equivariant-change-of-context}
{For the remainder of this subsection, we work in the situation of Construction~\ref{Cons:localized-change-of-context} and Propositions~\ref{Prop:localized-change-of-context} and \ref{Prop:localized-derived-bialgebra-change-of-context}.
Identify the fixed \(T^\vee\) with the resulting localized bialgebra in \(\EEE\), and put \(T'^\vee\coloneqq F_\EEE(T^\vee)\).}
Write
\[
    \adjunction
    {\AnAlg_\AA^\pr(\EEE)}
    {\AnAlg_{{F^\pr}(\AA)}^\pr(\EEE')}
    {{F^\pr}}{{G^\pr}}
\]
for the relative adjunction induced by Proposition~\ref{Prop:induced_preanalytic_adjunction}.
When \(\AA\) is analytic, write
\[
    \adjunction
    {\AnAlg_\AA(\EEE)}
    {\AnAlg_{{F^{\mathrm{an}}}(\AA)}(\EEE')}
    {{F^{\mathrm{an}}}}{{G^{\mathrm{an}}}}
\]
for the relative adjunction induced by Corollary~\ref{Cor:induced_analytic_adjunction}.
By construction, \(T'^\vee\) carries the trivial analytic structure.
{We leave the fixed base \(\AA\) implicit in the notation for relative functors.}
\end{notation}

\begin{theorem}
\label{Thm:equivariant-preanalytic-change-of-context}
{The adjunction \({F^\pr}\dashv {G^\pr}\) of Notation~\ref{Not:equivariant-change-of-context} lifts canonically to an adjunction}
\[
    \adjunction
    {\cMod_{T^\vee}(\AnAlg_\AA^\pr(\EEE))}
    {\cMod_{T'^\vee}
        (\AnAlg_{{F^\pr}(\AA)}^\pr(\EEE'))}
    {F_{T^\vee}^{\pr}}{G_{T^\vee}^{\pr}},
\]
{which commutes both with forgetting the coactions and with forgetting the pre-analytic structures.}
\end{theorem}
\begin{proof}
{Let \((\mathcal X,\rho_X)\in\cMod_{T^\vee}(\AnAlg_\AA^\pr(\EEE))\), with underlying derived algebra \(X\).}
Proposition~\ref{Prop:localized-derived-bialgebra-change-of-context} equips \(F_\EEE(X)\) with the coaction obtained by applying \(F_\EEE\) to \(\rho_X\).
Write \(u_X\colon X\to T^\vee\otimes X\) and \(u_{F_\EEE(X)}\colon F_\EEE(X)\to T'^\vee\otimes F_\EEE(X)\) for the maps induced by the coaugmentations.
{ \(F_X\colon\Mod_X(\EEE)\to\Mod_{F_\EEE(X)}(\EEE')\) denotes the functor on modules induced by \(F_\EEE\).}
For \(M\in\Mod_X(\EEE)\), compatibility of extension and restriction of scalars with \(F_\EEE\) gives
\begin{align}
    \mathsf A_{F_\EEE(\rho_X)}(F_X(M))
    &\mathrel{{\cong}}
    {F_{T^\vee\otimes X}
    \Bigl((T^\vee\otimes X)\otimes_{X,\rho_X}M\Bigr)\big|_{F_\EEE(X),u_{F_\EEE(X)}}} \notag\\
    &\mathrel{{\cong}}
    {F_X\Bigl(
        \bigl((T^\vee\otimes X)\otimes_{X,\rho_X}M\bigr)|_{X,u_X}
    \Bigr)} \notag\\
    &\mathrel{{\cong}}
    F_X\bigl(\mathsf A_{\rho_X}(M)\bigr).
    \label{Eq:A-rho-left-change-of-context}
\end{align}

{
By Proposition~\ref{Prop:induced_preanalytic_adjunction}\textup{(i)}, the {pre-analytic} fiber \(\KKK_F\) of \({F^\pr}(\mathcal X)\) is the smallest pre-analytic fiber containing \(F_X(\KKK_\mathcal X)\).
The full subcategory
\[
    \{N\in\Mod_{F_\EEE(X)}(\EEE')
      \mid\mathsf A_{F_\EEE(\rho_X)}(N)\in\KKK_F\}
\]
is the fiber {of the pre-analytic structure} obtained by pulling \(T'^\vee\otimes^\pr {F^\pr}(\mathcal X)\) back along \(F_\EEE(\rho_X)\).
By \eqref{Eq:A-rho-left-change-of-context}, it contains \(F_X(\KKK_\mathcal X)\).
Minimality therefore gives \(\mathsf A_{F_\EEE(\rho_X)}(\KKK_F)\subseteq\KKK_F\), and Lemma~\ref{Lem:preanalytic-coaction-kernel-criterion} shows that \(F_\EEE(\rho_X)\) is a pre-analytic coaction.
}

{Let \((\mathcal Y,\rho_Y)\in\cMod_{T'^\vee}(\AnAlg_{{F^\pr}(\AA)}^\pr(\EEE'))\), with underlying derived algebra \(Y\).}
Write \(\widetilde\rho_Y\) for the \(T^\vee\)-coaction on \(G_\EEE(Y)\) constructed in Proposition~\ref{Prop:localized-derived-bialgebra-change-of-context}, and let
\[
    \Phi_Y\colon
    \Mod_{G_\EEE(Y)}(\EEE)
    \longrightarrow
    \Mod_Y(\EEE')
\]
be the functor of \eqref{Eq:comparison_module_functor}.
{
We have \(\Phi_Y\mathrel{{\cong}} Y\otimes_{F_\EEE G_\EEE(Y)}F_{G_\EEE(Y)}(-)\).
The counit \(F_\EEE G_\EEE(Y)\to Y\) underlies the counit of the comodule adjunction in Proposition~\ref{Prop:localized-derived-bialgebra-change-of-context}\textup{(ii)}.
Hence \eqref{Eq:A-rho-left-change-of-context} and Lemma~\ref{Lem:coaction-operator-base-change} give
\begin{align}
    \Phi_Y\mathsf A_{\widetilde\rho_Y}(M)
    &\mathrel{{\cong}}
    Y\otimes_{F_\EEE G_\EEE(Y)}\mathsf A_{F_\EEE(\widetilde\rho_Y)}
        \bigl(F_{G_\EEE(Y)}(M)\bigr) \notag\\
    &\mathrel{{\cong}}
    \mathsf A_{\rho_Y}(\Phi_YM).
    \label{Eq:A-rho-right-change-of-context}
\end{align}
}

The {pre-analytic} fiber of \({G^\pr}(\mathcal Y)\) is
\[
    \mathscr J_Y
    \coloneqq
    \{M\in\Mod_{G_\EEE(Y)}(\EEE)\mid\Phi_Y(M)\in\KKK_\mathcal Y\}
\]
by {Proposition~\ref{Prop:induced_preanalytic_adjunction}\textup{(ii)}}.
Since \(\mathsf A_{\rho_Y}(\KKK_\mathcal Y)\subseteq\KKK_\mathcal Y\), equivalence~\eqref{Eq:A-rho-right-change-of-context} gives
\[
    \mathsf A_{\widetilde\rho_Y}(\mathscr J_Y)
    \subseteq
    \mathscr J_Y.
\]
Hence \({G^\pr}(\mathcal Y)\) inherits a pre-analytic \(T^\vee\)-coaction.

{The adjunction follows from Notation~\ref{Not:equivariant-change-of-context} and Lemma~\ref{Lem:preanalytic-coaction-kernel-criterion}, and commutes with the forgetful functors by construction.}
\end{proof}

\begin{corollary}
\label{Cor:equivariant-analytic-change-of-context}
{Suppose that \(\AA\) is analytic.}
{Then the adjunction \({F^{\mathrm{an}}}\dashv {G^{\mathrm{an}}}\) of Notation~\ref{Not:equivariant-change-of-context} lifts to an adjunction}
\[
    \adjunction
    {\cMod_{T^\vee}(\AnAlg_\AA(\EEE))}
    {\cMod_{T'^\vee}
        (\AnAlg_{{F^{\mathrm{an}}}(\AA)}(\EEE'))}
    {F_{T^\vee}^{\mathrm{an}}}{G_{T^\vee}^{\mathrm{an}}}.
\]
{The adjunction commutes with forgetting the coactions.
The right adjoint \(G_{T^\vee}^{\mathrm{an}}\) also commutes with forgetting the analytic structures.}
\end{corollary}

\begin{proof}
By Theorem~\ref{Thm:equivariant-preanalytic-change-of-context}, \(G_{T^\vee}^{\pr}\) carries a \(T'^\vee\)-coaction to a pre-analytic \(T^\vee\)-coaction.
Corollary~\ref{Cor:induced_analytic_adjunction} shows that it carries normalized underlying pre-analytic algebras to normalized ones.
{Proposition~\ref{Prop:dualizable-coaction-preserves-normalization}(ii) therefore shows that \(G_{T^\vee}^{\pr}\) restricts to a functor \(G_{T^\vee}^{\mathrm{an}}\) which commutes with both forgetful functors.}

{For \({(\mathcal X,\rho_X)}\in\cMod_{T^\vee}(\AnAlg_\AA(\EEE))\), put
\[
    {F_{T^\vee}^{\mathrm{an}}(\mathcal X,\rho_X)\coloneqq\bigl(F_{T^\vee}^{\pr}(\mathcal X,\rho_X)\bigr)^{\mathrm{eqnorm}}}.
\]
Here we apply Proposition~\ref{Prop:dualizable-coaction-preserves-normalization}(iii) over \(\un_{\EEE'}\) with its trivial analytic structure, then pass to the undercategories of \(F^\pr(\AA)\) and its normalization \(F^{\mathrm{an}}(\AA)\), both with trivial coactions.
Together with Theorem~\ref{Thm:equivariant-preanalytic-change-of-context}, this gives \(F_{T^\vee}^{\mathrm{an}}\dashv G_{T^\vee}^{\mathrm{an}}\).}
By Corollary~\ref{Cor:induced_analytic_adjunction}, the underlying analytic algebra is \({F^{\mathrm{an}}}(\mathcal X)\).
\end{proof}

\begin{notation}
\label{Not:analytic-right-adjoints}
{The functor \(G^{\mathrm{an}}\) is the restriction of \(G^\pr\), and both commute with forgetting the pre-analytic structures.
The same holds for \(G_{T^\vee}^{\mathrm{an}}\) and \(G_{T^\vee}^{\pr}\), which also commute with forgetting the coactions.
For right adjoints obtained by change of context, we therefore omit these superscripts.}
\end{notation}

\begin{remark}
\label{Rem:analytic-ins-zero-pointwise}
Let \(\mathbb K\) be either \((\Z,\leq)^{\op}\) or \(\Z_{\disc}\), so that \(\EEE^{\mathbb K}\) is respectively \(\Fil(\EEE)\) or \(\Gr(\EEE)\).
There is a canonical equivalence
\[
    \Mod_{\ins^0(A)}(\EEE^{\mathbb K})
    \mathrel{{\cong}}
    \Fun(\mathbb K,\Mod_A(\EEE)).
\]
{For the {pre-analytic} fiber \(\KKK_\AA\subseteq\Mod_A(\EEE)\) of \(\AA\), the full subcategory}
\[
    \KKK_\AA^{\mathbb K}
    \coloneqq
    \{P^\bullet\mid P^n\in\KKK_\AA\text{ for every }n\}
    \mathrel{{\cong}}
    \Fun(\mathbb K,\KKK_\AA)
\]
{defines a pre-analytic structure on \(\ins^0(A)\), called the \emph{pointwise pre-analytic structure}.}

Indeed, \(\KKK_\AA^{\mathbb K}\) is presentable and stable, and is closed under colimits computed pointwise.
{Since \(\KKK_\AA\) is a tensor ideal closed under colimits, the definition of Day convolution by left Kan extension along \(+\colon\mathbb K\times\mathbb K\to\mathbb K\) shows that \(\KKK_\AA^{\mathbb K}\) is a tensor ideal.}
Choose a small family \({\mathsf{G}}\) which generates \(\KKK_\AA\) under colimits.
For \(G\in{\mathsf{G}}\) and \(n\in\mathbb K\), the object \(G(n)\) is the left Kan extension of \(G\) along \(\{n\}\to\mathbb K\), and
\[
    \Fun(\mathbb K,\KKK_\AA)(G(n),P^\bullet)
    \mathrel{{\cong}}
    \KKK_\AA(G,P^n).
\]
Consequently, the objects \(G(n)\) generate \(\KKK_\AA^{\mathbb K}\) under colimits.
The argument of Lemma~\ref{lem:filtered-localized-context} gives
\[
    \LSym_{\ins^0(A)}^d(M(n))
    \mathrel{{\cong}}
    \LSym_A^d(M)(dn).
\]
For \(d>0\), the right-hand side belongs to \(\KKK_\AA^{\mathbb K}\) for \(M\in\KKK_\AA\).
Example~\ref{Ex:LSym_filtration_stability} and Proposition~\ref{Prop:LSym_condition_trick} therefore show that \(\KKK_\AA^{\mathbb K}\) is a pre-analytic fiber.

Every pre-analytic fiber on \(\ins^0(A)\) which contains \(\ins^0(M)\) for every \(M\in\KKK_\AA\) also contains all the twists \(M(n)\), and hence contains \(\KKK_\AA^{\mathbb K}\).
Thus the pointwise {pre-analytic} structure is the smallest such pre-analytic structure.
By {Proposition~\ref{Prop:induced_preanalytic_adjunction}\textup{(i)}}, it is precisely the {pre-analytic} structure {of} \({\ins^{0,\pr}}(\AA)\).
Evaluation in degree zero identifies the unit with an equivalence on both the underlying derived algebras and {the pre-analytic fibers}.
Hence \({\ins^{0,\pr}}\) is fully faithful.

If \(\AA\) is normalized, then \({\ins^{0,\pr}}(\AA)\) is normalized.
{To see this, it suffices to test orthogonality against \(M(n)\) for \(M\in\KKK_\AA\) and \(n\in\mathbb K\).}
By adjunction,
\[
    \Mod_{\ins^0(A)}(\EEE^{\mathbb K})
    \bigl(M(n),\ins^0(A)\bigr)
    \mathrel{{\cong}}
    \Mod_A(\EEE)\bigl(M,\ins^0(A)^n\bigr),
\]
which vanishes because \(\ins^0(A)^n\) is either \(A\) or zero.
Consequently,
\[
    {\ins^{0,\mathrm{an}}}(\AA)
    \mathrel{{\cong}}
    {\ins^{0,\pr}}(\AA).
\]
Thus \({\ins^{0,\mathrm{an}}}\) is the restriction of \({\ins^{0,\pr}}\) to analytic algebras and is again fully faithful.
\end{remark}

\subsection{Analytic filtered circle actions}

\begin{construction}
\label{Cons:filtered-circle-localized}
Raksit's dual filtered circle is a dualizable derived bicommutative bialgebra
\[
    \T_{\fil}^\vee
    \in
    \cCAlg(\DAlg(\Fil(\CCC))).
\]
This is \cite[Not.~6.1.4 and Thm.~6.1.5]{RaksitHH}.
By Proposition~\ref{Prop:localized-derived-bialgebra-change-of-context}\textup{(i)}, localizing along \(\Fil(\CCC)\to\Fil(\EEE)\) gives a dualizable derived bicommutative bialgebra, denoted by the same symbol, in \(\DAlg(\Fil(\EEE))\).
We likewise write \(\T^\vee\in\cCAlg(\DAlg(\EEE))\) and \(\D_+^\vee\in\cCAlg(\DAlg(\Gr(\EEE)))\) for the localizations of Raksit's objects \(\T^\vee\) and \(\D_+^\vee\).
Their underlying modules are
\[
    \un_\EEE\oplus\un_\EEE[-1]
    \qquad\text{and}\qquad
    \un_\EEE\oplus\un_\EEE[-1](-1),
\]
respectively, and there are canonical equivalences
\[
    \colim\T_{\fil}^\vee\mathrel{{\cong}}\T^\vee,
    \qquad
    \gr(\T_{\fil}^\vee)\mathrel{{\cong}}\D_+^\vee,
    \qquad
    \ev^0(\T_{\fil}^\vee)\mathrel{{\cong}}\un_\EEE.
\]
Before localization, the first two equivalences are \cite[Rems.~6.1.10 and 6.1.12]{RaksitHH}.
They remain equivalences by Proposition~\ref{Prop:localized-change-of-context}.

The third follows from the pointwise description of \(\ev^0\).
We equip these objects with the trivial analytic structures as in \S\ref{Subsec:analytic-filtrations-coactions}.
\end{construction}

\begin{notation}
\label{Not:filtered-circle-algebras}
Set
\[
\begin{aligned}
    \Fil\DAlg_A(\EEE)
    &\coloneqq
    \DAlg_{\ins^0(A)}(\Fil(\EEE)), \\
    \Gr\DAlg_A(\EEE)
    &\coloneqq
    \DAlg_{\ins^0(A)}(\Gr(\EEE)), \\
    \Fil_{S^1}\DAlg_A(\EEE)
    &\coloneqq
    \cMod_{\T_{\fil}^\vee}(\Fil\DAlg_A(\EEE)), \\
    \DG_+\DAlg_A(\EEE)
    &\coloneqq
    \cMod_{\D_+^\vee}(\Gr\DAlg_A(\EEE)).
\end{aligned}
\]
We write
\[
\begin{aligned}
    {U}&\colon
    \Fil_{S^1}\DAlg_A(\EEE)
    \longrightarrow
    \Fil\DAlg_A(\EEE), \\
    U_+&\colon
    \DG_+\DAlg_A(\EEE)
    \longrightarrow
    \Gr\DAlg_A(\EEE)
\end{aligned}
\]
for the forgetful functors.
\end{notation}

\begin{notation}
\label{Not:analytic-filtered-circle-algebras}
Define
\[
\begin{aligned}
    \Fil\AnAlg_\AA^\pr(\EEE)
    &\coloneqq
    \AnAlg_{{\ins^{0,\pr}}(\AA)}^\pr
        (\Fil(\EEE)), \\
    \Gr\!\AnAlg_\AA^\pr(\EEE)
    &\coloneqq
    \AnAlg_{{\ins^{0,\pr}}(\AA)}^\pr
        (\Gr(\EEE)), \\
    \Fil_{S^1}\AnAlg_\AA^\pr(\EEE)
    &\coloneqq
    \cMod_{\T_{\fil}^\vee}(\Fil\AnAlg_\AA^\pr(\EEE)), \\
    \DG_+\AnAlg_\AA^\pr(\EEE)
    &\coloneqq
    \cMod_{\D_+^\vee}(\Gr\!\AnAlg_\AA^\pr(\EEE)).
\end{aligned}
\]
{If \(\AA\) is normalized}, define \(\Fil\AnAlg_\AA(\EEE)\), \(\Gr\!\AnAlg_\AA(\EEE)\), \(\Fil_{S^1}\AnAlg_\AA(\EEE)\), and \(\DG_+\AnAlg_\AA(\EEE)\) by the same formulas with \(\AnAlg^\pr\) and \({\ins^{0,\pr}}\) replaced by \(\AnAlg\) and \({\ins^{0,\mathrm{an}}}\), respectively.
We write
\[
\begin{aligned}
    {U^\pr}&\colon
    \Fil_{S^1}\AnAlg_\AA^\pr(\EEE)
    \longrightarrow
    \Fil\AnAlg_\AA^\pr(\EEE), \\
    {U^{\mathrm{an}}}&\colon
    \Fil_{S^1}\AnAlg_\AA(\EEE)
    \longrightarrow
    \Fil\AnAlg_\AA(\EEE), \\
    U_+^\pr&\colon
    \DG_+\AnAlg_\AA^\pr(\EEE)
    \longrightarrow
    \Gr\!\AnAlg_\AA^\pr(\EEE), \\
    {U_+^{\mathrm{an}}}&\colon
    \DG_+\AnAlg_\AA(\EEE)
    \longrightarrow
    \Gr\!\AnAlg_\AA(\EEE)
\end{aligned}
\]
for the forgetful functors.
{These functors commute with forgetting the pre-analytic structures and with restriction to analytic algebras.
}
\end{notation}

For \(X\in\DAlg_A(\EEE)\), we write \(X^{S^1}\) for the limit of the constant \(S^1\)-diagram at \(X\), and likewise for \(\mathcal X^{S^1}\) in \(\AnAlg_\AA^\pr(\EEE)\).
Let \(p\colon X^{S^1}\to X\) be evaluation at the basepoint \(1\in S^1\).
The map \(S^1\to *\) induces the constant-loop section \(s\colon X\to X^{S^1}\) of \(p\).

\begin{lemma}
\label{Lem:circle-action-comodule-equivalence}
\begin{enumerate}[(i)]
\item There is a canonical equivalence
\[
    \Fun(\mathrm BS^1,\DAlg_A(\EEE))
    \mathrel{{\cong}}
    \cMod_{\T^\vee}(\DAlg_A(\EEE)),
\]
as in \cite[Rem.~6.1.3]{RaksitHH}.
\item The equivalence in \textup{(i)} restricts to
\[
    \Fun(\mathrm BS^1,\AnAlg_\AA^\pr(\EEE))
    \mathrel{{\cong}}
    \cMod_{\T^\vee}(\AnAlg_\AA^\pr(\EEE)).
\]
\item If \(\AA\) is normalized, the equivalence in \textup{(ii)} further restricts to
\[
    \Fun(\mathrm BS^1,\AnAlg_\AA(\EEE))
    \mathrel{{\cong}}
    \cMod_{\T^\vee}(\AnAlg_\AA(\EEE)).
\]
\end{enumerate}
\end{lemma}

{
\begin{proof}
\textup{(i)} This follows from \cite[Rem.~6.1.3]{RaksitHH} and Lemma~\ref{Lem:localized-comodules}.

\textup{(ii)} The construction and comparison argument of \cite[Rem.~6.1.3]{RaksitHH} apply to \(\AnAlg_\AA^\pr(\EEE)\) once we check that the equivalence \(\T^\vee\otimes X\mathrel{{\cong}} X^{S^1}\) identifies the pre-analytic structures carried by \(\T^\vee\otimes^\pr\mathcal X\) and \(\mathcal X^{S^1}\), for every \(\mathcal X\in\AnAlg_\AA^\pr(\EEE)\).
By Proposition~\ref{Prop:AnAlgpr_finite_limits}, the pullback \(\mathcal X^{S^1}\mathrel{{\cong}}\mathcal X\times_{\mathcal X\times\mathcal X}\mathcal X\) has pre-analytic fiber \(p^!(\KKK_\mathcal X)\), since its two projections to \(\mathcal X\) are equivalent.
This pullback identifies the fiber of \(p\colon X^{S^1}\to X\) in \(\Mod_{X^{S^1}}(\EEE)\) with the fiber of the diagonal \(X\to X\oplus X\), namely \(X[-1]\) with action through \(p\).
The argument for~\eqref{Eq:square-zero-fiber-reduction} therefore gives, for \(M\in\Mod_{X^{S^1}}(\EEE)\),
\[
    M|_{X,s}\in\KKK_\mathcal X
    \quad\Longleftrightarrow\quad
    X\otimes_{X^{S^1}} M\in\KKK_\mathcal X.
\]
These are the defining conditions for the pre-analytic fibers of \(\T^\vee\otimes^\pr\mathcal X\) and \(\mathcal X^{S^1}\), respectively, proving \textup{(ii)}.

\textup{(iii)} By Lemma~\ref{Lem:normalization_reflector} and Proposition~\ref{Prop:dualizable-coaction-preserves-normalization}\textup{(i)--(ii)}, the equivalence in \textup{(ii)} restricts to normalized objects.
\end{proof}
}

\begin{notation}
\label{Not:filtered-circle-adjunctions}
The equivalences
\[
    \colim\T_{\fil}^\vee\mathrel{{\cong}}\T^\vee,
    \qquad
    \gr(\T_{\fil}^\vee)\mathrel{{\cong}}\D_+^\vee
\]
and Proposition~\ref{Prop:localized-derived-bialgebra-change-of-context}\textup{(ii)} give the adjunctions {denoted by the same symbols}
\[
    \adjunction
    {\Fil_{S^1}\DAlg_A(\EEE)}
    {\Fun(\mathrm BS^1,\DAlg_A(\EEE))}
    {{\colim}}{\delta},
\]
\[
    \adjunction
    {\Fil_{S^1}\DAlg_A(\EEE)}
    {\DG_+\DAlg_A(\EEE)}
    {{\gr}}{\zeta}.
\]
{Here Lemma~\ref{Lem:circle-action-comodule-equivalence}\textup{(i)} identifies \(\cMod_{\T^\vee}(\DAlg_A(\EEE))\) with \(\Fun(\mathrm BS^1,\DAlg_A(\EEE))\).}

Theorem~\ref{Thm:equivariant-preanalytic-change-of-context} gives
\[
    \adjunction
    {\Fil_{S^1}\AnAlg_\AA^\pr(\EEE)}
    {\Fun(\mathrm BS^1,\AnAlg_\AA^\pr(\EEE))}
    {{\colim^\pr}}{\delta},
\]
\[
    \adjunction
    {\Fil_{S^1}\AnAlg_\AA^\pr(\EEE)}
    {\DG_+\AnAlg_\AA^\pr(\EEE)}
    {{\gr^\pr}}{\zeta}.
\]
{If \(\AA\) is normalized,} Corollary~\ref{Cor:equivariant-analytic-change-of-context} gives
\[
    \adjunction
    {\Fil_{S^1}\AnAlg_\AA(\EEE)}
    {\Fun(\mathrm BS^1,\AnAlg_\AA(\EEE))}
    {{\colim^{\mathrm{an}}}}{\delta},
\]
\[
    \adjunction
    {\Fil_{S^1}\AnAlg_\AA(\EEE)}
    {\DG_+\AnAlg_\AA(\EEE)}
    {{\gr^{\mathrm{an}}}}{\zeta}.
\]
{
The displayed adjunctions commute with forgetting the coactions.

On derived, pre-analytic, and analytic algebras without coactions, there are natural equivalences
\[
    \ev^0\delta\mathrel{{\cong}}\id,
    \qquad
    \ev^0\zeta\mathrel{{\cong}}\ev^0.
\]
Indeed, for derived algebras, \(\colim\ins^0\mathrel{{\cong}}\id\) and \(\gr\ins^0\mathrel{{\cong}}\ins^0\) by Notation~\ref{Not:filtered-gr-colim-adjunctions}.
For a pre-analytic algebra \(\mathcal X\), the pre-analytic fiber of \(\ins^{0,\pr}(\mathcal X)\) is generated by \(M(n)\) for \(M\in\KKK_\mathcal X\), by Remark~\ref{Rem:analytic-ins-zero-pointwise}.
Since \(\colim(M(n))\mathrel{{\cong}} M\) and \(\gr(M(n))\) is the corresponding graded twist, Proposition~\ref{Prop:induced_preanalytic_adjunction}\textup{(i)} gives natural equivalences
\[
    \colim^\pr\ins^{0,\pr}\mathrel{{\cong}}\id,
    \qquad
    \gr^\pr\ins^{0,\pr}\mathrel{{\cong}}\ins^{0,\pr}.
\]
These restrict to analytic algebras by Remark~\ref{Rem:analytic-ins-zero-pointwise}.
Passing to right adjoints gives \(\ev^0\delta\cong\id\) and \(\ev^0\zeta\cong\ev^0\).
}
\end{notation}

{
\begin{notation}
\label{Not:algebraic-cofree-h-plus}
The forgetful functor \(U_+\) in Notation~\ref{Not:filtered-circle-algebras} has a cofree right adjoint \(V_+\).
When \(\AA\) is normalized, we likewise write \(V_+^{\mathrm{an}}\) for the cofree right adjoint of \(U_+^{\mathrm{an}}\) from Notation~\ref{Not:analytic-filtered-circle-algebras}.
The dual of \cite[\S4.2.4]{LurieHA} gives
\[
    U_+V_+(C)\mathrel{{\cong}} C\otimes\D_+^\vee,
    \qquad
    U_+^{\mathrm{an}}V_+^{\mathrm{an}}(\mathcal D)\mathrel{{\cong}}\mathcal D\otimes\D_+^\vee.
\]
The coaugmentation and counit of \(\D_+^\vee\) give maps \(\id\to U_+V_+\to\id\).
\end{notation}

\begin{lemma}
\label{Cor:algebraic-cofree-square-zero}
\label{Lem:analytic-cofree-square-zero}
\begin{enumerate}[(i)]
    \item For \(C\in\Gr\DAlg_A(\EEE)\), there is a canonical equivalence
    \[
        U_+V_+(C)\mathrel{{\cong}} C\oplus C[-1](-1)
    \]
    in \(\DAlg_C(\Gr(\EEE))_{/C}\).
    Consequently, \(\ev^0U_+V_+(C)\mathrel{{\cong}} C^0\oplus C^1[-1]\) in \(\DAlg_A(\EEE)\).
    \item If \(\AA\) is normalized, then for \(\mathcal D\in\Gr\!\AnAlg_\AA(\EEE)\), with underlying graded derived algebra \(D\), the module \(D^1[-1]\) is complete over \(\ev^0(\mathcal D)\), and there is a canonical equivalence
    \[
        \ev^0U_+^{\mathrm{an}}V_+^{\mathrm{an}}(\mathcal D)\mathrel{{\cong}}\ev^0(\mathcal D)\oplus D^1[-1]
    \]
    in \(\AnAlg_\AA(\EEE)\).
\end{enumerate}
Under \textup{(i)}, the coaugmentation and counit induce
\[
    C^0\xrightarrow{(\id,0)}C^0\oplus C^1[-1]
    \xrightarrow{\operatorname{pr}_1}C^0,
\]
and similarly in \textup{(ii)}.
\end{lemma}

\begin{proof}
For \textup{(i)}, \cite[Rem.~5.1.9]{RaksitHH} and preservation of pullbacks by square-zero extensions \cite[Prop.~4.4.8]{RaksitHH} give canonical equivalences
\[
    \D_+^\vee
    \mathrel{{\cong}}\un\times_{\un\oplus\un(-1)}\un
    \mathrel{{\cong}}\un\oplus\un[-1](-1)
\]
in \(\DAlg(\Gr(\CCC))_{/\un}\).
By base change for square-zero extensions \cite[proof of Prop.~3.57]{BHBlowups}, tensoring with \(iC\) and applying the exact, symmetric monoidal pointwise localization \(\Gr(\CCC)\to\Gr(\EEE)\) gives \textup{(i)}.

For \textup{(ii)}, the pre-analytic structure on \(\mathcal D\otimes^\pr\D_+^\vee\) is induced along the coaugmentation, which \textup{(i)} identifies with the square-zero section \(D\to D\oplus D[-1](-1)\).
By Proposition~\ref{Prop:dualizable-coaction-preserves-normalization}\textup{(i)}, this pre-analytic algebra is analytic.
Its underlying \(D\)-module is complete over \(\mathcal D\), hence so is its direct summand \(D[-1](-1)\).
Thus \(U_+^{\mathrm{an}}V_+^{\mathrm{an}}(\mathcal D)\mathrel{{\cong}}\mathcal D\oplus D[-1](-1)\).
Applying Lemma~\ref{Lem:analytic-square-zero-change-of-context} to \(\ev^0\) gives \textup{(ii)}, including the completeness of \(D^1[-1]\) and compatibility with the canonical section and projection.
\end{proof}
}

\subsection{Filtered Hochschild homology for derived \texorpdfstring{\(\EEE\)}{E}-algebras}

\begin{proposition}
\label{Prop:filtered-HH-localized}
{The composite}
\[
    \Fil_{S^1}\DAlg_A(\EEE)
    \xrightarrow{{U}}
    \Fil\DAlg_A(\EEE)
    \xrightarrow{\ev^0}
    \DAlg_A(\EEE)
\]
admits a left adjoint
\[
    \HH_{\fil}(-/A)\colon
    \DAlg_A(\EEE)
    \to
    \Fil_{S^1}\DAlg_A(\EEE).
\]
\end{proposition}

{
\begin{proof}
As in \cite[Prop.~6.2.4]{RaksitHH}, we apply the adjoint functor theorem.
The forgetful functor \(\Fil\DAlg_A(\EEE)\to\Fil(\EEE)\) is conservative and preserves limits and filtered colimits.
Since \(\T_{\fil}^\vee\) is dualizable in \(\Fil(\EEE)\), the comonad \(\T_{\fil}^\vee\otimes(-)\) on \(\Fil\DAlg_A(\EEE)\) therefore preserves limits and filtered colimits.
By \cite[Prop.~6.84]{heineRestrictedLInfinityAlgebras2019}, \(\Fil_{S^1}\DAlg_A(\EEE)\) is presentable and \(U\) is accessible.
Moreover, \(U\) preserves limits by the categorical dual of \cite[Cor.~4.2.3.5]{LurieHA}, so it admits a left adjoint.
Since \(\ev^0\) has the left adjoint \(\ins^0\) by Notation~\ref{Not:filtered-gr-colim-adjunctions}\textup{(ii)}, the composite \(\ev^0U\) also has a left adjoint.
\end{proof}
}

\begin{definition}
\label{Def:derived-E-HH}
Restriction and left Kan extension along the basepoint give an adjunction
\[
    \adjunction
    {\DAlg_A(\EEE)}
    {\Fun(\mathrm BS^1,\DAlg_A(\EEE))}
    {\HH(-/A)}{U_{S^1}}.
\]
{For \(B\in\DAlg_A(\EEE)\), there is an equivalence \(U_{S^1}\HH(B/A)\mathrel{{\cong}} B\otimes_{B\otimes_A B}B\) in \(\DAlg_A(\EEE)\).}
These are the constructions of \cite[Def.~6.2.1 and Rem.~6.2.2]{RaksitHH} applied to \(\DAlg_A(\EEE)\).
{Under Lemma~\ref{Lem:circle-action-comodule-equivalence}\textup{(i)}, \(U_{S^1}\) forgets the \(\T^\vee\)-coaction.}
\end{definition}

{
\begin{construction}
\label{Def:derived-E-de-Rham}
By Notation~\ref{Not:filtered-circle-adjunctions}, \(\ev^0U\zeta\mathrel{{\cong}}\ev^0\zeta U_+\mathrel{{\cong}}\ev^0U_+\).
Composing \(\gr\dashv\zeta\) with \(\HH_{\fil}(-/A)\dashv\ev^0U\) from Proposition~\ref{Prop:filtered-HH-localized} gives an adjunction
\[
    \adjunction
    {\DAlg_A(\EEE)}
    {\DG_+\DAlg_A(\EEE)}
    {\mathrm L\Omega_{-/A}^{+,\bullet}}{\ev^0U_+}.
\]
Its value at \(B\) is \(\mathrm L\Omega_{B/A}^{+,\bullet}\mathrel{{\cong}}\gr\HH_{\fil}(B/A)\).
We call \(\mathrm L\Omega_{B/A}^{+,\bullet}\) the \emph{derived \(\EEE\)-algebraic de Rham complex}.
The unit \(B\to\ev^0U_+\mathrm L\Omega_{B/A}^{+,\bullet}\) transposes under \(\ins^0\dashv\ev^0\) to a map \(\ins^0(B)\to U_+\mathrm L\Omega_{B/A}^{+,\bullet}\).
We use this map to regard \(U_+\mathrm L\Omega_{B/A}^{+,\bullet}\) as an object of \(\Gr\DAlg_B(\EEE)\).
\end{construction}
}

\begin{notation}
\label{Not:equivariant-localizations}
Proposition~\ref{Prop:localized-derived-bialgebra-change-of-context}(iii), applied to \(\T_{\fil}^\vee\), gives a localization
\[
    \adjunction
    {\Fil_{S^1}\DAlg_{iA}(\CCC)}
    {\Fil_{S^1}\DAlg_A(\EEE)}
    {L_{S^1}^{\Fil}}{i_{S^1}^{\Fil}}.
\]
It satisfies \(\ev^0Ui_{S^1}^{\Fil}\cong i\ev^0U\).
\end{notation}

\begin{corollary}
\label{Cor:filtered-HH-localization}
For \(B\in\DAlg_A(\EEE)\), there is a canonical equivalence
\[
    L_{S^1}^{\Fil}\HH_{\fil}(iB/iA)
    \mathrel{{\cong}}
    \HH_{\fil}(B/A).
\]
\end{corollary}

\begin{proof}
For \(C\in\Fil_{S^1}\DAlg_A(\EEE)\), Notation~\ref{Not:equivariant-localizations} and Proposition~\ref{Prop:filtered-HH-localized} give
\[
\begin{aligned}
    &\Fil_{S^1}\DAlg_A(\EEE)
    \bigl(L_{S^1}^{\Fil}\HH_{\fil}(iB/iA),C\bigr)\\
    &\quad\mathrel{{\cong}}
    \DAlg_{iA}(\CCC)\bigl(iB,i\ev^0UC\bigr)\\
    &\quad\mathrel{{\cong}}
    \DAlg_A(\EEE)\bigl(B,\ev^0UC\bigr).
\end{aligned}
\]
This identifies \(L_{S^1}^{\Fil}\HH_{\fil}(iB/iA)\) with \(\HH_{\fil}(B/A)\).
\end{proof}

\subsection{The analytic HKR filtration}

\begin{construction}
\label{Cons:preanalytic-filtered-HH}
{Let \(\BB\in\AnAlg_\AA^\pr(\EEE)\) have underlying derived \(A\)-algebra \(B\).}
Let
\[
    c_B\colon
    \ins^0(B)
    \to
    {U}\HH_{\fil}(B/A)
\]
be the transpose, under \(\ins^0\dashv\ev^0\), of the unit in Proposition~\ref{Prop:filtered-HH-localized}.
{
The pre-analytic algebra \(c_{B,!}\ins^{0,\pr}(\BB)\) from Construction~\ref{Cons:preanalytic_fiber_functor}, together with the \(\T_{\fil}^\vee\)-coaction of \(\HH_{\fil}(B/A)\), defines an object of \(\PPP_{\T_{\fil}^\vee,\ins^{0,\pr}(\AA)}^\pr(\Fil(\EEE))\).
Define
\[
    \HH_{\fil}^\pr(\BB/\AA)
    \coloneqq
    \bigl(c_{B,!}\ins^{0,\pr}(\BB)\bigr)^{\mathrm{eq}}
    \in
    \Fil_{S^1}\AnAlg_\AA^\pr(\EEE).
\]
}
\end{construction}

\begin{proposition}
\label{Prop:preanalytic-filtered-HH}
{The composition}
\[
    \Fil_{S^1}\AnAlg_\AA^\pr(\EEE)
    \xrightarrow{{U^\pr}}
    \Fil\AnAlg_\AA^\pr(\EEE)
    \xrightarrow{\ev^0}
    \AnAlg_\AA^\pr(\EEE)
\]
admits a left adjoint
\[
    \HH_{\fil}^\pr(-/\AA)\colon
    \AnAlg_\AA^\pr(\EEE)
    \to
    \Fil_{S^1}\AnAlg_\AA^\pr(\EEE),
\]
which sends \(\BB\) to \(\HH_{\fil}^\pr(\BB/\AA)\).
\end{proposition}

{
\begin{proof}
Let \(\mathcal C\in\Fil_{S^1}\AnAlg_\AA^\pr(\EEE)\), and let \(C\in\Fil_{S^1}\DAlg_A(\EEE)\) be its image after forgetting the pre-analytic structure.
By Proposition~\ref{Prop:equivariant-preanalytic-envelope}, a map from \(\HH_{\fil}^\pr(\BB/\AA)\) to \(\mathcal C\) is a comodule map \(h\colon\HH_{\fil}(B/A)\to C\) such that \(U(h)\colon c_{B,!}\ins^{0,\pr}(\BB)\to U^\pr\mathcal C\) is a morphism in \(\Fil\AnAlg_\AA^\pr(\EEE)\).
By the universal property of the induced pre-analytic structure, this is equivalent to \(U(h)c_B\) underlying a morphism \(\ins^{0,\pr}(\BB)\to U^\pr\mathcal C\).
Under \(\ins^{0,\pr}\dashv\ev^0\), this is equivalent to the transpose \(B\to\ev^0UC\) underlying a morphism \(\BB\to\ev^0U^\pr\mathcal C\).
Lemma~\ref{Lem:preanalytic-coaction-kernel-criterion} therefore gives a pullback square
\[
\begin{tikzcd}[column sep=small]
    \Fil_{S^1}\AnAlg_\AA^\pr(\EEE)
    \bigl(\HH_{\fil}^\pr(\BB/\AA),\mathcal C\bigr)
        \ar[r] \ar[d]
    & \AnAlg_\AA^\pr(\EEE)
      \bigl(\BB,\ev^0U^\pr\mathcal C\bigr) \ar[d] \\
    \Fil_{S^1}\DAlg_A(\EEE)
    \bigl(\HH_{\fil}(B/A),C\bigr)
        \ar[r,"\mathrel{{\cong}}"']
    & \DAlg_A(\EEE)\bigl(B,\ev^0UC\bigr).
\end{tikzcd}
\]
The bottom horizontal map is an equivalence by Proposition~\ref{Prop:filtered-HH-localized}, hence so is the top horizontal map, proving the assertion.
\end{proof}
}

{
\begin{definition}
\label{Def:analytic-HH}
Suppose that \(\AA\) is normalized.
As in Definition~\ref{Def:derived-E-HH}, using Corollary~\ref{Cor:AnAlg_limits_colimits}, we obtain an adjunction
\[
    \adjunction
    {\AnAlg_\AA(\EEE)}
    {\Fun(\mathrm BS^1,\AnAlg_\AA(\EEE))}
    {\HH^{\mathrm{an}}(-/\AA)}{U_{S^1}^{\mathrm{an}}}.
\]
For \(\BB\in\AnAlg_\AA(\EEE)\), we have \(U_{S^1}^{\mathrm{an}}\HH^{\mathrm{an}}(\BB/\AA)\mathrel{{\cong}}\BB\otimes_{\BB\otimes_\AA\BB}\BB\).
\end{definition}
}

\begin{proposition}
\label{Prop:analytic-filtered-HH}
{If \(\AA\) is normalized, the composite}
\[
    \Fil_{S^1}\AnAlg_\AA(\EEE)
    \xrightarrow{{U^{\mathrm{an}}}}
    \Fil\AnAlg_\AA(\EEE)
    \xrightarrow{\ev^0}
    \AnAlg_\AA(\EEE)
\]
admits a left adjoint
\[
    \HH_{\fil}^{\mathrm{an}}(-/\AA)\colon
    \AnAlg_\AA(\EEE)
    \to
    \Fil_{S^1}\AnAlg_\AA(\EEE).
\]
For \(\BB\in\AnAlg_\AA(\EEE)\), there is a canonical equivalence
\[
    \HH_{\fil}^{\mathrm{an}}(\BB/\AA)
    \mathrel{{\cong}}
    \bigl(\HH_{\fil}^\pr(\BB/\AA)\bigr)^{\mathrm{eqnorm}},
\]
where the right-hand side is obtained by applying the left adjoint of Proposition~\ref{Prop:dualizable-coaction-preserves-normalization}\textup{(iii)}.
\end{proposition}

\begin{proof}
Let \(\mathcal C\in\Fil_{S^1}\AnAlg_\AA(\EEE)\).
Propositions \ref{Prop:dualizable-coaction-preserves-normalization}\textup{(iii)} and~\ref{Prop:preanalytic-filtered-HH} give
\begin{align*}
    &\Fil_{S^1}\AnAlg_\AA(\EEE)
    \Bigl(
        \bigl(\HH_{\fil}^\pr(\BB/\AA)\bigr)^{\mathrm{eqnorm}},
        \mathcal C
    \Bigr) \\
    &\qquad\mathrel{{\cong}}
    \Fil_{S^1}\AnAlg_\AA^\pr(\EEE)
    \bigl(\HH_{\fil}^\pr(\BB/\AA),\mathcal C\bigr) \\
    &\qquad\mathrel{{\cong}}
    \AnAlg_\AA^\pr(\EEE)
    \bigl(\BB,\ev^0{U^{\mathrm{an}}}\mathcal C\bigr) \\
    &\qquad\mathrel{{\cong}}
    \AnAlg_\AA(\EEE)
    \bigl(\BB,\ev^0{U^{\mathrm{an}}}\mathcal C\bigr).
\end{align*}
The last equivalence uses the full faithfulness of \(\AnAlg_\AA(\EEE)\subseteq\AnAlg_\AA^\pr(\EEE)\).
This proves both assertions.
\end{proof}

\begin{proposition}
\label{Prop:analytic-derived-de-Rham}
{If \(\AA\) is normalized, the composite}
\[
    \DG_+\AnAlg_\AA(\EEE)
    \xrightarrow{{U_+^{\mathrm{an}}}}
    \Gr\!\AnAlg_\AA(\EEE)
    \xrightarrow{\ev^0}
    \AnAlg_\AA(\EEE)
\]
admits a left adjoint, denoted
\[
    \mathrm{L}\Omega_{-/\AA}^{\mathrm{an},+,\bullet}\colon
    \AnAlg_\AA(\EEE)
    \to
    \DG_+\AnAlg_\AA(\EEE).
\]
It sends \(\BB\) to \({\gr^{\mathrm{an}}}\HH_{\fil}^{\mathrm{an}}(\BB/\AA)\).
\end{proposition}

\begin{proof}
For \(\mathcal C\in\DG_+\AnAlg_\AA(\EEE)\), the adjunctions of Notation~\ref{Not:filtered-circle-adjunctions} and Proposition~\ref{Prop:analytic-filtered-HH} give
\begin{align*}
    &\DG_+\AnAlg_\AA(\EEE)
    \bigl({\gr^{\mathrm{an}}}\HH_{\fil}^{\mathrm{an}}(\BB/\AA),
        \mathcal C\bigr) \\
    &\qquad\mathrel{{\cong}}
    \Fil_{S^1}\AnAlg_\AA(\EEE)
    \bigl(\HH_{\fil}^{\mathrm{an}}(\BB/\AA),\zeta\mathcal C\bigr) \\
    &\qquad\mathrel{{\cong}}
    \AnAlg_\AA(\EEE)
    \bigl(\BB,\ev^0{U^{\mathrm{an}}}\zeta\mathcal C\bigr) \\
    &\qquad\mathrel{{\cong}}
    \AnAlg_\AA(\EEE)
    \bigl(\BB,\ev^0{U_+^{\mathrm{an}}}\mathcal C\bigr).
\end{align*}
{The final equivalence follows from Notation~\ref{Not:filtered-circle-adjunctions}.}
This proves the claim.
\end{proof}

\begin{notation}
\label{Not:analytic-derived-de-Rham-B-structure}
{Suppose that \(\AA\) is normalized, and let \(\BB\in\AnAlg_\AA(\EEE)\).}
We call \(\mathrm{L}\Omega_{\BB/\AA}^{\mathrm{an},+,\bullet}\) the \emph{analytic derived de Rham algebra} of \(\BB\) over \(\AA\).
The unit of the adjunction in Proposition~\ref{Prop:analytic-derived-de-Rham} is a morphism
\[
    \BB
    \longrightarrow
    \ev^0{U_+^{\mathrm{an}}}\mathrm{L}\Omega_{\BB/\AA}^{\mathrm{an},+,\bullet}.
\]
Its transpose under \({\ins^{0,\mathrm{an}}}\dashv\ev^0\) equips \({U_+^{\mathrm{an}}}\mathrm{L}\Omega_{\BB/\AA}^{\mathrm{an},+,\bullet}\) with the structure of an object of \(\Gr\!\AnAlg_\BB(\EEE)\).
\end{notation}

\begin{theorem}
\label{Thm:analytic-HKR-comparisons}
{Suppose that \(\AA\) is normalized, and let \(\BB\in\AnAlg_\AA(\EEE)\).}
\begin{enumerate}[(i)]
    \item There is a canonical equivalence
    \[
        {\colim^{\mathrm{an}}}
        \HH_{\fil}^{\mathrm{an}}(\BB/\AA)
        \mathrel{{\cong}}
        \HH^{\mathrm{an}}(\BB/\AA)
    \]
    in \(\Fun(\mathrm BS^1,\AnAlg_\AA(\EEE))\).

    \item There is a canonical equivalence
    \[
        {U_+^{\mathrm{an}}}\mathrm L\Omega_{\BB/\AA}^{\mathrm{an},+,\bullet}
        \mathrel{{\cong}}
        \AnLSym_{{\ins^{0,\mathrm{an}}}(\BB)}
        \bigl(\LL_{\BB/\AA}[1](1)\bigr)
    \]
    in \(\Gr\!\AnAlg_\BB(\EEE)\).
\end{enumerate}
Here \(\AnLSym\) denotes the free analytic algebra functor of Remark~\ref{Rem:free_analytic_base_change}.
\end{theorem}

{
\begin{proof}
By Notation~\ref{Not:filtered-circle-adjunctions}, \(\ev^0U^{\mathrm{an}}\delta\mathrel{{\cong}} U_{S^1}^{\mathrm{an}}\).
Thus \(\colim^{\mathrm{an}}\HH_{\fil}^{\mathrm{an}}(-/\AA)\) and \(\HH^{\mathrm{an}}(-/\AA)\) have equivalent right adjoints, proving (i).

For (ii), we use the adjunction argument of \cite[Thm.~5.3.6]{RaksitHH}.
Let \(\mathcal D\in\Gr\!\AnAlg_\BB(\EEE)\), with underlying graded derived algebra \(D\) and degree-zero structure map \(f^0\colon\BB\to\ev^0(\mathcal D)\).
The adjunctions \(U_+^{\mathrm{an}}\dashv V_+^{\mathrm{an}}\) and \(\mathrm L\Omega_{-/\AA}^{\mathrm{an},+,\bullet}\dashv\ev^0U_+^{\mathrm{an}}\), followed by Lemma~\ref{Lem:analytic-cofree-square-zero}(ii), give
\begin{equation}
\label{Eq:analytic-HKR-mapping-equivalence}
\begin{aligned}
    &\Gr\!\AnAlg_\BB(\EEE)
    \bigl(U_+^{\mathrm{an}}\mathrm L\Omega_{\BB/\AA}^{\mathrm{an},+,\bullet},\mathcal D\bigr)\\
    &\quad\mathrel{{\cong}}
    \AnAlg_\AA(\EEE)\bigl(\BB,\ev^0(\mathcal D)\oplus D^1[-1]\bigr)
    \times_{\AnAlg_\AA(\EEE)(\BB,\ev^0(\mathcal D))}\{f^0\}\\
    &\quad\mathrel{{\cong}}
    \Der_\AA(\BB,D^1[-1])_{f^0}\\
    &\quad\mathrel{{\cong}}
    \Mod_{\BB}^{\wedge}(\EEE)\bigl(\LL_{\BB/\AA},D^1[-1]\bigr)\\
    &\quad\mathrel{{\cong}}
    \Mod_{\ins^{0,\mathrm{an}}(\BB)}^\wedge
    (\Gr(\EEE))
    \bigl(\LL_{\BB/\AA}[1](1),D\bigr).
\end{aligned}
\end{equation}
The map defining the fiber in~\eqref{Eq:analytic-HKR-mapping-equivalence} is induced by the square-zero projection \(\ev^0(\mathcal D)\oplus D^1[-1]\to\ev^0(\mathcal D)\), which Lemma~\ref{Lem:analytic-cofree-square-zero} identifies with \(\ev^0\) of the counit \(U_+^{\mathrm{an}}V_+^{\mathrm{an}}(\mathcal D)\to\mathcal D\).
That lemma also gives the completeness of \(D^1[-1]\) over \(\ev^0(\mathcal D)\), hence over \(\BB\) via \(f^0\).
The third equivalence is the universal property of \(\LL_{\BB/\AA}\).
The last uses the adjunction between \(M\mapsto M(1)\) and evaluation in degree one on complete modules, with the pointwise pre-analytic structure of Remark~\ref{Rem:analytic-ins-zero-pointwise}.
The free analytic algebra adjunction of Remark~\ref{Rem:free_analytic_base_change} and Yoneda now give (ii).
\end{proof}
}

\begin{corollary}
\label{Thm:derived-E-algebraic-HKR}
Let \(B\in\DAlg_A(\EEE)\).
There are canonical equivalences
\[
    {\colim}\HH_{\fil}(B/A)
    \mathrel{{\cong}}
    \HH(B/A)
\]
in \(\Fun(\mathrm BS^1,\DAlg_A(\EEE))\) and
\begin{equation}
\label{Eq:derived-E-algebraic-HKR}
    U_+\mathrm{L}\Omega_{B/A}^{+,\bullet}
    \mathrel{{\cong}}
    \LSym_{\ins^0(B)}\bigl(\LL_{B/A}[1](1)\bigr)
\end{equation}
{in \(\Gr\DAlg_B(\EEE)\).}
Moreover, \(\HH_{\fil}(B/A)\) is nonnegatively filtered.
\end{corollary}

\begin{proof}
The equivalences follow from Theorem~\ref{Thm:analytic-HKR-comparisons}, since the relevant constructions reduce to their algebraic counterparts for trivial analytic structures.

The right-hand side of \eqref{Eq:derived-E-algebraic-HKR} is nonnegatively graded, so Notation~\ref{Not:filtered-circle-adjunctions} gives
\[
    \gr^kU\HH_{\fil}(B/A)\mathrel{{\cong}}0
    \qquad(k<0).
\]
Thus \((U\HH_{\fil}(B/A))^{k+1}\to(U\HH_{\fil}(B/A))^k\) is an equivalence for every \(k<0\).
By Notation~\ref{Not:filtered-gr-colim-adjunctions}(iii), \(\HH_{\fil}(B/A)\) is nonnegatively filtered.
\end{proof}

\begin{remark}
\label{Rem:derived-E-de-Rham-first-differential}
For \(B\in\DAlg_A(\EEE)\), it follows from Lemma~\ref{Cor:algebraic-cofree-square-zero} that the map \(B\mathrel{{\cong}}\mathrm L\Omega_{B/A}^{+,0}\to\mathrm L\Omega_{B/A}^{+,1}[-1]\mathrel{{\cong}}\LL_{B/A}\) induced by the coaction is the universal derivation \(d_{B/A}\).
\end{remark}

\begin{remark}
\label{Rem:comparison-with-Raksit-filtered-HH}
Suppose that \(\EEE=\CCC\).
Write \(\Fil_{S^1}^{\geq0}\DAlg_A(\CCC)\) for the full subcategory of \(\Fil_{S^1}\DAlg_A(\CCC)\) whose underlying filtered object belongs to \(\Fil^{\geq0}(\CCC)\).
The restriction of \(\ev^0U\) to the full subcategory \(\Fil_{S^1}^{\geq0}\DAlg_A(\CCC)\) is the forgetful functor of \cite[Prop.~6.2.4]{RaksitHH}.
By Corollary~\ref{Thm:derived-E-algebraic-HKR}, \(\HH_{\fil}(B/A)\) belongs to this subcategory.
Its universal property therefore identifies it with Raksit's HKR-filtered Hochschild homology.
By \cite[Thm.~6.2.6]{RaksitHH}, \(\mathrm L\Omega_{B/A}^{+,\bullet}\) likewise agrees with Raksit's derived de Rham complex, with the category \(\Gr^{\geq0}(\CCC)\coloneqq\Fun(\N_{\disc},\CCC)\) regarded as a full subcategory of \(\Gr(\CCC)\) by extension by zero.
\end{remark}

\section{Comparison functors}
\label{sec:comparison-functors}

{
We compare the derived algebraic context \(\sCh(\Ind(\mathrm{Ban}_{\R}))\) of real Ind-Banach modules from Corollary~\ref{Cor:Ind_normed_contexts} with the localized contexts \(\mathrm{Cond}_{\R}\) and \(\mathrm{Cond}^{\mathcal M}_{\R}\).
Here \(\mathrm{Cond}_{\R}\) is the localized context of condensed \(\R\)-modules from Example~\ref{Ex:condensed_R_context}.
The quasi-abelian category \(\mathcal M\mathrm{Cpl}_{\R}\) consists of static \(\mathcal M\)-complete condensed \(\R\)-modules, as in Lemma~\ref{Lem:M_complete_exact_category}, and its derived \(\infty\)-category \(\mathrm{Cond}^{\mathcal M}_{\R}=\sCh(\mathcal M\mathrm{Cpl}_{\R})\) is the localized context of Proposition~\ref{Prop:cond_M_localized_context}.
We also include the comparison from \(p\)-liquid modules, for \(0<p\leq1\).
Throughout this section, we retain the cardinal \(\kappa\) and the size conventions of \S\ref{subsec:condensed-rational} and Corollary~\ref{Cor:Ind_normed_contexts}.
}

\subsection{Real Ind-Banach modules}

For a real Banach space \(V\), write \(\underline V\) for the static condensed module \(S\mapsto\operatorname{Cont}(S,V)\).
By \cite[Props.~1.2(2) and~3.4]{scholze2026lecturesanalyticgeometry}, this defines a fully faithful additive functor \(\mathrm{Ban}_{\R}\to\mathcal M\mathrm{Cpl}_{\R}\).
We use \(\otimes_\pi\) for the tensor product on \(\mathcal M\mathrm{Cpl}_{\R}\) and \(\otimes\) for the tensor product on \(\mathrm{Cond}^{\mathcal M}_{\R}\) from Proposition~\ref{Prop:cond_M_localized_context}.

\begin{lemma}\label{Lem:M_monomorphic_colimits}
The inclusion \(\mathcal M\mathrm{Cpl}_{\R}\to\mathrm{Cond}^{\mathcal M}_{\R}\) preserves filtered colimits whose transition maps are monomorphisms.
\end{lemma}
\begin{proof}
Let \((X_i)_{i\in I}\) be such a diagram, and put \(X\coloneqq\colim_i^{\mathcal M\mathrm{Cpl}_{\R}}X_i\).
Writing each \(X_i\) as a filtered union of Smith subspaces, \cite[Prop.~4.6]{scholze2026lecturesanalyticgeometry} shows that this colimit is computed in \(\mathrm{Cond}_{\R}^{\heartsuit}\).
For extremally disconnected \(S\in\ProFin\), the objects \(\mathcal M(S)\) are compact projective generators of \(\mathrm{Cond}^{\mathcal M}_{\R,\geq0}\) by Lemmas~\ref{Lem:M_complete_exact_category} and~\ref{lem:equivsiftedinfty}.
The colimit \(\colim_i X_i\) in \(\mathrm{Cond}^{\mathcal M}_{\R}\) is connective.
Mapping from such a generator gives
\[
\mathrm{Cond}^{\mathcal M}_{\R}\Bigl(\mathcal M(S),\colim_i X_i\Bigr)
\mathrel{{\cong}}\colim_i X_i(S)
\mathrel{{\cong}} X(S)
\mathrel{{\cong}}\mathrm{Cond}^{\mathcal M}_{\R}(\mathcal M(S),X),
\]
where the middle equivalence uses that evaluation on \(S\) preserves filtered colimits of condensed modules.
Thus the canonical map \(\colim_i X_i\to X\) is an equivalence.
\end{proof}

\begin{theorem}\label{Thm:real_IndBan_comparison}
There is a symmetric monoidal left adjoint
\[
F_{\mathrm{Ban}}\colon
\sCh(\Ind(\mathrm{Ban}_{\R}))
\longrightarrow\mathrm{Cond}^{\mathcal M}_{\R}
\]
whose restriction to the full subcategory of objects \(\ell^1_{\R}(I)\), for \(|I|<\kappa\), is \(V\mapsto\underline V\).
\end{theorem}
\begin{proof}
The objects \(\ell^1_{\R}(I)\), for \(|I|<\kappa\), form compact projective generators of \(\sCh(\Ind(\mathrm{Ban}_{\R}))_{\geq0}\) by Corollary~\ref{Cor:Ind_normed_contexts} and Lemma~\ref{lem:equivsiftedinfty}.
Indeed, the completed weighted free modules in the proof of Corollary~\ref{Cor:Ind_normed_contexts} are isometrically isomorphic to these spaces by the coordinate rescaling of Notation~\ref{Not:ell1_spaces}.
Their tensor products are \(\ell^1_{\R}(I)\otimes\ell^1_{\R}(J)\mathrel{{\cong}}\ell^1_{\R}(I\times J)\).
By Lemma~\ref{lem:equivsiftedinfty}, it suffices to construct a symmetric monoidal functor on their full subcategory, then extend by sifted colimits and stabilize by a similar argument as in the proof of Theorem~\ref{Thm:light_localized_context}.

The canonical bilinear maps give comparisons
\[
\underline{\ell^1_{\R}(I)}\otimes\underline{\ell^1_{\R}(J)}
\longrightarrow
\underline{\ell^1_{\R}(I)}\otimes_\pi\underline{\ell^1_{\R}(J)}
\cong\underline{\ell^1_{\R}(I\times J)},
\]
where the isomorphism is \cite[Prop.~4.10]{scholze2026lecturesanalyticgeometry}.
We show that the first map is an equivalence.

First take \(I=J=\mathbb N\), and put \(W\coloneqq\mathcal M(\mathbb N\cup\{\infty\})/\R[\infty]\).
The total-mass map splits \(\R[\infty]\to\mathcal M(\mathbb N\cup\{\infty\})\).
Consequently, Proposition~\ref{Prop:M_measure_flatness} gives \(W\otimes W\mathrel{{\cong}} W\otimes_\pi W\) by passage to retracts.
The underlying vector spaces of \(W\) and \(W\otimes_\pi W\) are \(\ell^1_{\R}(\mathbb N)\) and \(\ell^1_{\R}(\mathbb N^2)\), respectively.

By the proof of \cite[Prop.~4.10]{scholze2026lecturesanalyticgeometry}, there is a presentation \(\underline{\ell^1_{\R}(\mathbb N)}\cong\colim_\lambda W_\lambda\) in \(\mathcal M\mathrm{Cpl}_{\R}\), where each \(W_\lambda\) is a copy of \(W\) and \(\lambda=(\lambda_n)\) ranges over positive null sequences with \(\lambda_n\leq1\), ordered coordinatewise.
The transition map for \(\lambda\leq\lambda'\) sends \((x_n)\) to \((\lambda_nx_n/\lambda'_n)\), and the map to \(\underline{\ell^1_{\R}(\mathbb N)}\) sends \((x_n)\) to \((\lambda_nx_n)\).
These transition maps are monomorphisms, so Lemma~\ref{Lem:M_monomorphic_colimits} identifies this with the colimit in \(\mathrm{Cond}^{\mathcal M}_{\R}\).
Likewise, the transition map on \(W_\lambda\otimes_\pi W_\gamma\) multiplies the \((m,n)\)-coordinate by \(\lambda_m\gamma_n/(\lambda'_m\gamma'_n)\), and hence is a monomorphism.
Tensor products preserve colimits in each variable separately, so a second application of Lemma~\ref{Lem:M_monomorphic_colimits} gives
\[
\begin{aligned}
\underline{\ell^1_{\R}(\mathbb N)}\otimes\underline{\ell^1_{\R}(\mathbb N)}
&\mathrel{{\cong}}\colim_{\lambda,\gamma}(W_\lambda\otimes_\pi W_\gamma)\\
&\mathrel{{\cong}}\underline{\ell^1_{\R}(\mathbb N)}\otimes_\pi\underline{\ell^1_{\R}(\mathbb N)}.
\end{aligned}
\]

For arbitrary \(I,J\), compact subsets of \(\ell^1_{\R}(I)\) and \(\ell^1_{\R}(J)\) have countable support, as in the proof of \cite[Prop.~4.10]{scholze2026lecturesanalyticgeometry}.
Thus their condensed modules are filtered colimits of the corresponding spaces on countable subsets.
The coordinate inclusions split, so the transition maps and their tensor products are monomorphisms.
Lemma~\ref{Lem:M_monomorphic_colimits} reduces the comparison to the countable case.
The unit and associativity compatibilities are those of the canonical bilinear maps, so these comparisons give the required symmetric monoidal functor.
\end{proof}

\subsection{Condensed and liquid completion}

\begin{notation}\label{Not:liquid_context}
Fix \(0<p\leq1\).
Let \(\mathrm{Liq}_{\R,p}^{\heartsuit}\subseteq\mathrm{Cond}_{\R}^{\heartsuit}\) be the abelian category of \(p\)-liquid modules of \cite[Thm.~6.5]{scholze2026lecturesanalyticgeometry}, and put \(\mathrm{Liq}_{\R,p}\coloneqq\sCh(\mathrm{Liq}_{\R,p}^{\heartsuit})\).
The same theorem gives a symmetric monoidal localization
\[
\adjunction{\mathrm{Cond}_{\R}}{\mathrm{Liq}_{\R,p}}{\lambda_p}{j_p},
\qquad
\lambda_p(\R[S])\mathrel{{\cong}}\mathcal M_{<p}(S).
\]
Here \(\mathcal M_{<p}(S)\) is the free \(p\)-liquid module on \(S\in\ProFin\); for extremally disconnected \(S\), these are compact projective generators of \(\mathrm{Liq}_{\R,p}^{\heartsuit}\).
The formula for \(\lambda_p(\R[S])\) follows by Yoneda from \cite[Thm.~6.5(3)]{scholze2026lecturesanalyticgeometry}.
The inclusion \(j_p\) is \(t\)-exact.
For the fixed cardinal convention, see also \cite[Thm.~3.11]{clausen2026CondensedMathematicsComplex}.
\end{notation}

\begin{proposition}\label{Prop:liquid_localized_context}
Let \(\BBB_p\subseteq\mathrm{Liq}_{\R,p}^{\heartsuit}\) be the full subcategory of retracts of \(\mathcal M_{<p}(S)\), for \(S\in\ProFin\).
It is a projective algebraic core, and realization exhibits \(\mathrm{Liq}_{\R,p}\) as a localized context over \(\CCC_{\BBB_p}\).
\end{proposition}
\begin{proof}
Symmetric monoidality of \(\lambda_p\) and flatness of the free condensed modules \(\R[S]\), as in Example~\ref{Ex:condensed_R_context}, give
\[
\mathcal M_{<p}(S)\otimes\mathcal M_{<p}(T)
\mathrel{{\cong}}\lambda_p(\R[S\times T])
\mathrel{{\cong}}\mathcal M_{<p}(S\times T).
\]
These derived tensor products are static and agree with the ordinary liquid tensor products.
The category \(\BBB_p\) is additive, symmetric monoidal, \(\mathbb Q\)-linear, and closed under retracts, so it is a projective algebraic core by Proposition~\ref{prop:projcoreQ}.
It contains the compact projective generators of \(\mathrm{Liq}_{\R,p}^{\heartsuit}\).
Theorem~\ref{thm:monoidallocalization} and Corollary~\ref{Cor:exact_localized_context}, in the form of Remark~\ref{Rem:exact_localization_larger_core}, therefore give the asserted localized context.
\end{proof}

Every \(\mathcal M\)-complete module is \(p\)-liquid for every \(0<p\leq1\); see \cite[Lecture~VI]{scholze2026lecturesanalyticgeometry}.
Write \((-)^{\mathcal M}\) for the left adjoint to \(i_{\mathcal M}\colon\mathcal M\mathrm{Cpl}_{\R}\hookrightarrow\mathrm{Cond}_{\R}^{\heartsuit}\) from \cite[Cor.~4.15]{scholze2026lecturesanalyticgeometry}.
Its restriction \((-)^{\mathcal M}_p\) to \(\mathrm{Liq}_{\R,p}^{\heartsuit}\) is left adjoint to the inclusion \(i_{\mathcal M}^p\colon\mathcal M\mathrm{Cpl}_{\R}\hookrightarrow\mathrm{Liq}_{\R,p}^{\heartsuit}\).
In particular,
\[
(\R[S])^{\mathcal M}\cong\mathcal M(S),
\qquad
(\mathcal M_{<p}(S))^{\mathcal M}_p\cong\mathcal M(S).
\]

\begin{notation}\label{Not:derived_M_completion}
The adjunctions induced by \((-)^{\mathcal M}\dashv i_{\mathcal M}\) and \((-)^{\mathcal M}_p\dashv i_{\mathcal M}^p\) on chain complexes are Quillen for the projective model structures of Remark~\ref{rem:modelprops}.
Indeed, their left adjoints send the projective generators indexed by extremally disconnected \(S\) to \(\mathcal M(S)\).
We denote the resulting adjunctions on derived {\(\infty\)-categories} by
\[
\adjunction{\mathrm{Cond}_{\R}}{\mathrm{Cond}^{\mathcal M}_{\R}}{F_{\mathcal M}}{G_{\mathcal M}},
\qquad
\adjunction{\mathrm{Liq}_{\R,p}}{\mathrm{Cond}^{\mathcal M}_{\R}}{F_p}{G_p}.
\]
Composition of the adjunctions gives \(F_p\lambda_p\mathrel{{\cong}} F_{\mathcal M}\).
\end{notation}

\begin{theorem}\label{thm:Mcplmonoidal}
The functors \(F_{\mathcal M}\) and \(F_p\) are symmetric monoidal.
For every \(S\in\ProFin\), the canonical comparisons give
\[
F_{\mathcal M}(\R[S])\mathrel{{\cong}}\mathcal M(S),
\qquad
F_p(\mathcal M_{<p}(S))\mathrel{{\cong}}\mathcal M(S).
\]
\end{theorem}
\begin{proof}
We first compute \(F_{\mathcal M}(\R[S])\).
Choose a hypercover \(S_\bullet\to S\) with each \(S_n\) extremally disconnected.
The augmented complex
\[
\cdots\longrightarrow\R[S_1]\longrightarrow\R[S_0]\longrightarrow\R[S]\longrightarrow0
\]
is a projective resolution in \(\mathrm{Cond}_{\R}^{\heartsuit}\), obtained by applying the exact extension of scalars \(\R\otimes_\Z(-)\) to the integral resolution associated to the hypercover \cite[cf.~\href{https://stacks.math.columbia.edu/tag/01GF}{Tag 01GF}]{stacks-project}.
By \cite[Thm.~3.3]{scholze2026lecturescondensedmathematics}, the complex
\[
0\longrightarrow C(S,\R)\longrightarrow C(S_0,\R)\longrightarrow C(S_1,\R)\longrightarrow\cdots
\]
is strictly exact in Banach spaces.
Banach--Smith duality \cite[Thm.~4.7]{scholze2026lecturesanalyticgeometry} therefore makes
\[
\cdots\longrightarrow\mathcal M(S_1)\longrightarrow\mathcal M(S_0)\longrightarrow\mathcal M(S)\longrightarrow0
\]
an acyclic complex in \(\Ch(\mathcal M\mathrm{Cpl}_{\R})\).
Thus the canonical map \(F_{\mathcal M}(\R[S])\to(\R[S])^{\mathcal M}\cong\mathcal M(S)\) is an equivalence.
The comparison for \(F_p\) follows from \(F_p\lambda_p\mathrel{{\cong}} F_{\mathcal M}\).

Let \(L\colon\CCC_{\mathrm{cond},\R}\to\mathrm{Cond}_{\R}\) be the realization of Example~\ref{Ex:condensed_R_context}.
Its chosen core consists of retracts of modules \(\R[S]\), since finite sums and tensor products of free condensed modules are again free.
The functor \(\R[S]\mapsto\mathcal M(S)\) is symmetric monoidal on this core: its canonical tensor comparisons are equivalences by Proposition~\ref{Prop:M_measure_flatness} and passage to retracts.
Extending by sifted colimits and stabilizing gives a symmetric monoidal functor \(\CCC_{\mathrm{cond},\R}\to\mathrm{Cond}^{\mathcal M}_{\R}\), as in Proposition~\ref{Prop:DAC_envelope}.
The natural equivalences \(F_{\mathcal M}(\R[S])\cong\mathcal M(S)\) identify this functor with \(F_{\mathcal M}L\).
Since \(L\) is a symmetric monoidal localization, \(F_{\mathcal M}\) inherits a symmetric monoidal structure.
Similarly, \(F_p\lambda_p\mathrel{{\cong}} F_{\mathcal M}\) and symmetric monoidality of the localization \(\lambda_p\) give a symmetric monoidal structure on \(F_p\).
\end{proof}

\begin{corollary}\label{Cor:M_analytic_comparisons}
The adjunctions of Theorem~\ref{Thm:real_IndBan_comparison} and Notation~\ref{Not:derived_M_completion} induce adjunctions
\[
\begin{gathered}
\adjunction{\AnAlg\bigl(\sCh(\Ind(\mathrm{Ban}_{\R}))\bigr)}{\AnAlg(\mathrm{Cond}^{\mathcal M}_{\R})}{F_{\mathrm{Ban}}^{\mathrm{an}}}{G_{\mathrm{Ban}}^{\mathrm{an}}},\\
\adjunction{\AnAlg(\mathrm{Cond}_{\R})}{\AnAlg(\mathrm{Cond}^{\mathcal M}_{\R})}{F_{\mathcal M}^{\mathrm{an}}}{G_{\mathcal M}^{\mathrm{an}}},\\
\adjunction{\AnAlg(\mathrm{Liq}_{\R,p})}{\AnAlg(\mathrm{Cond}^{\mathcal M}_{\R})}{F_p^{\mathrm{an}}}{G_p^{\mathrm{an}}}.
\end{gathered}
\]
\end{corollary}
\begin{proof}
In these \(\mathbb Q\)-linear contexts, the comparison functors \(\Theta\colon\DAlg\to\CAlg\) are equivalences, so Theorems~\ref{Thm:real_IndBan_comparison} and~\ref{thm:Mcplmonoidal} make \(F_{\mathrm{Ban}}\), \(F_{\mathcal M}\), and \(F_p\) morphisms of \(\Theta\)-categories.
The result follows from Corollary~\ref{Cor:induced_analytic_adjunction}.
\end{proof}

\appendix

\section{Functional-analytic background}
\label{app:functional-analytic-background}

We use the categories and non-expanding coproducts of Notations~\ref{Not:contracting_categories} and~\ref{Not:contracting_coproducts}, without the cardinal bound of \S\ref{subsec:condensed-rational}.
The background on tensor products and projectives recalled below is from \cite[\S5.1]{DANG}.
Let \(R\) be a semi-normed ring.
We use \(\mathrm{XNrm}_R\) as a collective notation for any one of \(\mathrm{SNrm}_R\), \(\mathrm{Nrm}_R\), and \(\mathrm{Ban}_R\), and, when \(R\) is non-Archimedean, similarly for their non-Archimedean variants.

The definition in \cite[Def.~5.1.3]{DANG} allows \(\rho(rm)\leq C_M|r|\rho(m)\), whereas ours requires \(C_M=1\).
For \(|1|=1\), the equivalent semi-norm \(\rho_{\mathrm c}(m)=\sup_{|r|>0}\rho(rm)/|r|\) satisfies \(\rho\leq\rho_{\mathrm c}\leq C_M\rho\) and makes the action contractive; if \(|1|=0\), every module semi-norm vanishes.
Thus our categories with bounded maps are equivalent to those of \cite{DANG}, with the same exact and symmetric monoidal structures; this does not identify the categories with non-expanding maps.

\subsection{Tensor products and summable families}

\begin{definition}
Let \(X\) and \(Y\) be semi-normed \(R\)-modules.
Define the \emph{projective tensor semi-norm} on \(X\otimes_RY\) by
\[
\|v\|_{\pi}=\inf\biggl\{\sum_{j=1}^{n}\|x_j\|_X\|y_j\|_Y\ \Bigm|\ v=\sum_{j=1}^{n}x_j\otimes y_j\biggr\}.
\]
The \emph{projective tensor product} of \(X\) and \(Y\) is the algebraic tensor product \(X\otimes_RY\) equipped with this semi-norm.
For non-Archimedean \(R,X,Y\), replacing the sum by the maximum gives the non-Archimedean projective tensor product of \eqref{eq:contracting_tensor_semnorm}.
\end{definition}

\begin{definition}\label{def:IntHom}
Let \((X,\rho_X)\) and \((Y,\rho_Y)\) be semi-normed \(R\)-modules.
Define \(\underline{\Hom}_R(X,Y)\) to be the semi-normed \(R\)-module of bounded \(R\)-linear maps, with semi-norm
\[
\rho_{\underline{\Hom}_R(X,Y)}(T)=\inf\bigl\{C>0\mid \rho_Y(T(x))\leq C\rho_X(x)\text{ for all }x\in X\bigr\}.
\]
\end{definition}

The projective tensor product and \(\underline{\Hom}_R\) give a closed symmetric monoidal structure on \(\mathrm{SNrm}_R\), which restricts to \(\mathrm{SNrm}_R^{\leq1}\).
The same holds for the non-Archimedean categories when \(R\) is non-Archimedean.

\begin{proposition}
Let \(X\) be a semi-normed \(R\)-module.
\begin{enumerate}
\item If \(Y\) is normed, then \(\underline{\Hom}_R(X,Y)\) is normed.
\item If \(Y\) is Banach, then \(\underline{\Hom}_R(X,Y)\) is Banach.
\item If \(Y\) is non-Archimedean, then \(\underline{\Hom}_R(X,Y)\) is non-Archimedean.
\end{enumerate}
\end{proposition}
\begin{proof}
For (i), if \(\rho_{\underline{\Hom}_R(X,Y)}(T)=0\), then \(\rho_Y(T(x))=0\) for every \(x\in X\), and hence \(T=0\).
For (ii), a Cauchy sequence \((T_n)\) converges pointwise to a bounded linear map \(T\colon X\to Y\).
Passing to the limit in \(\rho_Y((T_n-T_m)(x))\leq\epsilon\rho_X(x)\), for sufficiently large \(m,n\), shows that \(T_n\to T\) in operator norm.
For (iii), if \(f,g\colon X\to Y\) have bounds \(C_f,C_g\), then
\[
\rho_Y((f+g)(x))\leq\max\{\rho_Y(f(x)),\rho_Y(g(x))\}\leq\max\{C_f,C_g\}\rho_X(x).
\]
Taking infima gives the ultrametric inequality for \(\underline{\Hom}_R(X,Y)\).
\end{proof}

\begin{corollary}\label{cor:Ainheritedmonoidalnrmban}
The categories \(\mathrm{Nrm}_R\) and \(\mathrm{Ban}_R\) inherit closed symmetric monoidal structures from \(\mathrm{SNrm}_R\), with tensor products computed by separation and separated completion of the semi-normed projective tensor product, respectively.
Their internal hom is \(\underline{\Hom}_R(X,Y)\) defined in Definition \ref{def:IntHom}.
These symmetric monoidal structures restrict to the non-expanding categories.
The same assertions hold for the non-Archimedean categories when \(R\) is non-Archimedean.
\end{corollary}

\begin{remark}\label{rem:tensorliterature}
    In the literature, the symmetric monoidal structures on \(\mathrm{SNrm}^{nA}_R\), \(\mathrm{Nrm}_R\), \(\mathrm{Nrm}^{nA}_R\), \(\mathrm{Ban}_R\), and \(\mathrm{Ban}^{nA}_R\) are denoted by \(\otimes_{R}^{nA}\), \(\overline{\otimes}_{R}\), \(\overline{\otimes}^{nA}_{R}\), \(\widehat{\otimes}_{R}\), and \(\widehat{\otimes}^{nA}_{R}\), respectively.
    The tensor products are the same for bounded and non-expanding maps (Corollary~\ref{cor:Ainheritedmonoidalnrmban}).
    The same notation is also used in the literature for the extensions to Ind-categories by filtered colimits in each variable, for instance \(\widehat{\otimes}_R\) on \(\Ind(\mathrm{Ban}_R)\).
    When all (semi)norms are understood to be non-Archimedean, the \(nA\) superscript is sometimes suppressed.
\end{remark}

\begin{notation}\label{Not:ell1_spaces}
Let \(R\) be a Banach ring and \(I\) a set.
We write
\[
\ell^1_R(I)\coloneqq\Bigl\{(a_i)_{i\in I}\in R^I\ \Bigm|\ \sum_{i\in I}|a_i|<\infty\Bigr\},
\qquad
\|(a_i)_{i\in I}\|_1=\sum_{i\in I}|a_i|,
\]
where the sum is the supremum of the sums over finite subsets of \(I\).
This is the completion of \(\bigoplusle_{i\in I}R\), and hence the coproduct of copies of \(R\) in \(\mathrm{Ban}_R^{\leq1}\).
For \(R=\R\) and positive weights \(\rho\colon I\to\R_{>0}\), using the rescaled modules \(R_\delta\) of Notation~\ref{Not:contracting_rescaling}, there is an isometric isomorphism
\[
\mathrm{Cpl}\Bigl(\bigoplusle_{i\in I}\R_{\rho(i)}\Bigr)
\longrightarrow\ell^1_{\R}(I),
\qquad
(a_i)_{i\in I}\longmapsto(\rho(i)a_i)_{i\in I}.
\]
Indeed, both norms are \(\sum_{i\in I}\rho(i)|a_i|\), and the inverse divides the \(i\)-th coordinate by \(\rho(i)\).
\end{notation}

\subsection{Projectives and flatness}

Here flatness means that tensoring preserves admissible short exact sequences in the quasi-abelian categories with bounded maps.
A flat object is \emph{strongly flat} if tensoring also preserves kernels; see \cite[Def.~3.1.33]{DANG}.

\begin{proposition}\label{prop:nonexpandingflat}
Let \(\widetilde R\) be the tensor unit of \(\mathrm{XNrm}_R\), namely \(R\), \(\mathrm{Sep}(R)\), or \(\mathrm{Cpl}(\mathrm{Sep}(R))\), respectively.
For any family of positive weights \((\epsilon_i)_{i\in I}\), the object \(\bigoplusle_{i\in I}\widetilde R_{\epsilon_i}\) is strongly flat.
The same holds in the non-Archimedean categories.
\end{proposition}
\begin{proof}
Tensoring with this object gives the functor
\[
M\longmapsto
\Bigl(\bigoplusle_{i\in I}\widetilde R_{\epsilon_i}\Bigr)\otimes_R M
\cong\bigoplusle_{i\in I}M_{\epsilon_i}.
\]
For a bounded map \(f\colon M\to N\), the induced map sends \((m_i)\) to \((f(m_i))\), so its kernel consists of the families with \(m_i\in\ker f\) for all \(i\).
Since \(\ker f\) has the semi-norm inherited from \(M\), this kernel is \(\bigoplusle_{i\in I}(\ker f)_{\epsilon_i}\) with its weighted semi-norm.
This remains true for completed sums: summability of \((\epsilon_i\|m_i\|)_i\), or convergence to zero in the non-Archimedean case, is unchanged.
Tensoring also preserves cokernels by the tensor--Hom adjunction, and hence preserves admissible short exact sequences.
\end{proof}

\begin{proposition}\label{Prop:seminormed_projectives}
Let \(P,P'\in\mathrm{XNrm}_R\) be projective.
Their tensor product is projective, and \(\Sym^n_{\mathrm{XNrm}_R}(P)\) is projective for every \(n\geq0\).
Moreover, projective objects are strongly flat.
The same assertions hold in \(\mathrm{XNrm}^{nA}_R\).
\end{proposition}
\begin{proof}
We recall the argument of \cite[Prop.~5.1.17]{DANG}.
Let \(\widetilde R\) denote \(R\), \(\mathrm{Sep}(R)\), or \(\mathrm{Cpl}(\mathrm{Sep}(R))\) in the semi-normed, normed, or Banach case, respectively.
Every projective is a retract of an object \(\bigoplusle_{i\in I}\widetilde R_{\epsilon_i}\), with \(\epsilon_i>0\).
Since the tensor product preserves non-expanding coproducts, we have
\[
\Bigl(\bigoplusle_{i\in I}\widetilde R_{\epsilon_i}\Bigr)\otimes_R
\Bigl(\bigoplusle_{j\in J}\widetilde R_{\delta_j}\Bigr)
\cong\bigoplusle_{(i,j)\in I\times J}\widetilde R_{\epsilon_i\delta_j}.
\]
Likewise,
\[
\Sym^n_{\mathrm{XNrm}_R}\Bigl(\bigoplusle_{i\in I}\widetilde R_{\epsilon_i}\Bigr)
\cong\bigoplusle_{[i_1,\ldots,i_n]\in I^n/\Sigma_n}\widetilde R_{\epsilon_{i_1}\cdots\epsilon_{i_n}}.
\]
These objects are projective, and the projectivity assertions follow by passage to retracts.
Proposition~\ref{prop:nonexpandingflat} gives strong flatness of \(\bigoplusle_i\widetilde R_{\epsilon_i}\), and hence of its retracts.
The same argument applies to the non-Archimedean categories.
\end{proof}

\begin{remark}
The assertion in the first arXiv version of \cite[Prop.~5.1.16]{DANG} does not hold for arbitrary families of strongly flat objects.
For example, let \(H_n=\R^n\) with its Euclidean norm, let \(S_n\) be its unit sphere, and let \(u_n\colon H_n\to C(S_n,\R)\) send \(x\) to \(\langle x,-\rangle\).
Each \(H_n\) is strongly flat, but \(F=\bigoplusle_{n\geq1}H_n\) in \(\mathrm{Ban}_{\R}\) is not flat: tensoring the admissible monomorphism \(\bigoplusle_{n\geq1}u_n\) with \(F\) does not give an admissible monomorphism.

Likewise, the exactness assertion in the first arXiv version of \cite[Prop.~5.1.8(1)]{DANG} needs uniform bounds on lifts, not only on the given maps.
The sequences \(0\to\R\xrightarrow{1/n}\R\to0\) are exact with uniformly bounded maps, but their non-expanding Banach sum \(\ell^1_{\R}(\N_{>0})\to\ell^1_{\R}(\N_{>0})\), \((a_n)\mapsto(a_n/n)\), is not surjective.
\end{remark}

\subsection{Some algebras}

Let \(R\) be a Banach ring and \(r_1,\ldots,r_n>0\).
Write \(\Sym_{\mathrm{Ban}_R^{\leq1}}\) for the free commutative algebra functor in \(\mathrm{Ban}_R^{\leq1}\), and put
\[
R\Bigl\{\frac{x_1}{r_1},\ldots,\frac{x_n}{r_n}\Bigr\}
\coloneqq\Sym_{\mathrm{Ban}_R^{\leq1}}\Bigl(\bigoplusle_{j=1}^{n}R_{r_j}\Bigr).
\]
If we endow formal power series \(f=\sum_{i_1,\ldots,i_n\geq0}a_{i_1,\ldots,i_n}x_1^{i_1}\cdots x_n^{i_n}\) with the quantity
\[
\|f\|=\sum_{i_1,\ldots,i_n\geq0}|a_{i_1,\ldots,i_n}|r_1^{i_1}\cdots r_n^{i_n}\in[0,\infty],
\]
then \(R\{x_1/r_1,\ldots,x_n/r_n\}\) is the subring on which this quantity is finite, equipped with this norm.

For a non-Archimedean Banach ring \(R\), write \(\Sym_{\mathrm{Ban}_R^{nA,\leq1}}\) for the corresponding functor in \(\mathrm{Ban}_R^{nA,\leq1}\), and put
\[
R\Bigl\langle\frac{x_1}{r_1},\ldots,\frac{x_n}{r_n}\Bigr\rangle
\coloneqq\Sym_{\mathrm{Ban}_R^{nA,\leq1}}\Bigl(\bigoplusle_{j=1}^{n}R_{r_j}\Bigr).
\]
Its elements are the formal power series satisfying \(|a_{i_1,\ldots,i_n}|r_1^{i_1}\cdots r_n^{i_n}\to0\) as \(i_1+\cdots+i_n\to\infty\), with norm
\[
\|f\|=\sup_{i_1,\ldots,i_n\geq0}|a_{i_1,\ldots,i_n}|r_1^{i_1}\cdots r_n^{i_n}.
\]

\subsection{K\"ahler differentials}

Given a non-expanding morphism \(A\to B\) of non-Archimedean semi-normed rings, Temkin considers \(\Omega^1_{B/A}=I/I^2\), where \(I\) is the kernel of multiplication on the algebraic tensor product \(B\otimes_AB\).
The universal derivation is \(d_{B/A}(b)=1\otimes b-b\otimes1\) modulo \(I^2\).
The semi-norm
\[
\|x\|_{\Omega^1_{B/A}}=\inf\Bigl\{\max_{1\leq j\leq n}|c_j||b_j|\ \Bigm|\ x=\sum_{j=1}^{n}c_jd_{B/A}b_j\Bigr\}
\]
is the maximal non-Archimedean \(B\)-semi-norm making \(d_{B/A}\) non-expanding \cite[\S4.1.1]{Temkin}.
Composition with \(d_{B/A}\) gives an isomorphism
\[
\mathrm{SNrm}_B^{nA,\leq1}(\Omega^1_{B/A},M)\cong\Der_A^{\leq1}(B,M)
\]
for every non-Archimedean semi-normed \(B\)-module \(M\) \cite[Lem.~4.1.3]{Temkin}.
Here \(\Der_A^{\leq1}(B,M)\) is the set of non-expanding \(A\)-derivations \(B\to M\).
Put \(\Omega^{1,\mathrm{sep}}_{B/A}\coloneqq\mathrm{Sep}(\Omega^1_{B/A})\) and \(\widehat\Omega^1_{B/A}\coloneqq\mathrm{Cpl}(\Omega^{1,\mathrm{sep}}_{B/A})\).
The induced maps \(d^{\mathrm{sep}}_{B/A}\colon B\to\Omega^{1,\mathrm{sep}}_{B/A}\) and \(\widehat d_{B/A}\colon B\to\widehat\Omega^1_{B/A}\) give natural isomorphisms
\[
\begin{aligned}
\mathrm{Nrm}_B^{nA,\leq1}(\Omega^{1,\mathrm{sep}}_{B/A},M)&\cong\Der_A^{\leq1}(B,M),\\
\mathrm{Ban}_B^{nA,\leq1}(\widehat\Omega^1_{B/A},N)&\cong\Der_A^{\leq1}(B,N)
\end{aligned}
\]
for normed \(M\) and Banach \(N\), respectively.

\section{Categorical preliminaries}
\label{app:categorical-preliminaries}

\subsection{Derived algebraic contexts}

We recall the definitions and reconstruction of derived algebraic contexts from \cite[\S4.2]{RaksitHH}.
For stable \(\infty\)-categories with \(t\)-structures, a functor \(F\colon\CCC\to\DDD\) is \emph{right \(t\)-exact} if \(F(\CCC_{\geq0})\subseteq\DDD_{\geq0}\), \emph{left \(t\)-exact} if \(F(\CCC_{\leq0})\subseteq\DDD_{\leq0}\), and \emph{\(t\)-exact} if both conditions hold.

\begin{definition}[{\cite[Def.~3.3.1]{RaksitHH}}]
\label{Def:compatible_t_structure}
Let \(\CCC\) be a stable, presentably symmetric monoidal \(\infty\)-category.
A \(t\)-structure on \(\CCC\) is \emph{compatible} if its connective objects contain the tensor unit and are closed under tensor products, and its coconnective objects are closed under filtered colimits in \(\CCC\).
\end{definition}
Closure of \(\CCC_{\leq0}\) under filtered colimits implies that \(\tau_{\geq0}\) preserves filtered colimits, by the truncation sequence \(\tau_{\geq0}\to\id_\CCC\to\tau_{\leq-1}\).
The other two conditions give the symmetric monoidal structure on \(\CCC^\heartsuit\) with \(X\otimes^\heartsuit Y=\pi_0(X\otimes Y)\) \cite[Ex.~2.2.1.10]{LurieHA}.

\begin{remark}
\label{rem:right_complete_objectwise}
    Let \(\CCC\) be a presentable stable \(\infty\)-category with \(t\)-structure such that \(\CCC_{\leq 0}\) is closed under filtered colimits in \(\CCC\). In this situation, Lurie's categorical notion of right-completeness agrees with the objectwise condition that, for every \(X\in\CCC\), the canonical map
    \[
        \colim_{n\geq 0}\tau_{\geq -n}X \to X
    \]
    is an equivalence. Indeed, the cofiber of this map is \(\colim_{n\geq0}\tau_{\leq -n-1}X\), which lies in \(\bigcap_m\CCC_{\leq m}\) by the closure of coconnective objects under filtered colimits. Thus the claim follows from the dual of \cite[Prop.~1.2.1.19]{LurieHA}.
\end{remark}

\begin{definition}[{\cite[Def.~4.2.1]{RaksitHH}}]
\label{dc--df--context}
A \emph{derived algebraic context} is a stable, presentably symmetric monoidal \(\infty\)-category \(\CCC\) with a compatible right-complete \(t\)-structure and a small full subcategory \(\CCC^0\subseteq\CCC^\heartsuit\) such that:
\begin{enumerate}
\item \(\CCC^0\) contains the tensor unit and is closed under tensor products and finite coproducts in \(\CCC\);
\item \(\Sym^n_{\CCC^\heartsuit}(X)\in\CCC^0\) for every \(X\in\CCC^0\) and \(n\geq0\);
\item the objects of \(\CCC^0\) are compact projective generators of \(\CCC_{\geq0}\).
\end{enumerate}
A \emph{morphism of derived algebraic contexts} \(F\colon\CCC\to\DDD\) is a colimit-preserving, right \(t\)-exact symmetric monoidal functor with \(F(\CCC^0)\subseteq\DDD^0\).
\end{definition}

\begin{remark}
\label{dc--df--context-determined}
The symmetric monoidal category \(\CCC^0\) determines the derived algebraic context \(\CCC\) \cite[Rem.~4.2.2]{RaksitHH}.
Indeed, compact projective generation and right completeness give, respectively,
\[
\CCC_{\geq0}\cong\PPP_\Sigma(\CCC^0),
\qquad
\CCC\cong\Sp\bigl(\PPP_\Sigma(\CCC^0)\bigr).
\]
The symmetric monoidal structures are obtained by Day convolution and stabilization \cite[Prop.~4.8.1.10]{LurieHA}, \cite[Rem.~C.3.1.5]{LurieSpectral}.
The heart is \(\mathrm P_\Sigma(\CCC^0)\), the category of finite-product-preserving, set-valued presheaves on \(\CCC^0\) \cite[Rem.~C.1.5.9]{LurieSpectral}.
\end{remark}

\begin{construction}[{cf.~\cite[Con.~4.3.7]{RaksitHH}}]
\label{dc--eg--localization}
Let \(\CCC\) be a derived algebraic context and \(\DDD\subseteq\CCC\) a full subcategory with the following properties:
\begin{enumerate}
\item\label{dc--eg--inclusion--pr} \(\DDD\) is stable and presentable, and its inclusion \(i\) admits a left adjoint \(L\).
\item\label{dc--eg--inclusion--t} \(\DDD\) is closed under the truncation functors of \(\CCC\), and \(L\) preserves connective objects for the restricted \(t\)-structure.
\item\label{dc--eg--inclusion--mon} \(\ker(L)\) is a tensor ideal, so \(\DDD\) has the induced presentably symmetric monoidal structure for which \(L\) is symmetric monoidal \cite[Prop.~2.2.1.9]{LurieHA}.
\item\label{dc--eg--inclusion--gen} The full subcategory \(\DDD^0\coloneqq L(\CCC^0)\) lies in \(\DDD^\heartsuit\), and its objects are compact projective generators of \(\DDD_{\geq0}\).
\end{enumerate}
Then \((\DDD,\DDD^0)\) is a derived algebraic context, \(L\) is a morphism of derived algebraic contexts, and the induced adjunction is a localization:
\[
\adjunction{\DAlg(\CCC)}{\DAlg(\DDD)}{L}{i}.
\]
\end{construction}
\begin{proof}
By \ref{dc--eg--inclusion--gen}, \(\DDD_{\geq0}\cong\PPP_\Sigma(\DDD^0)\), so \(\Sp(\DDD_{\geq0})\cong\Fun^\pi((\DDD^0)^\op,\Sp)\) by Construction~\ref{Cons:DAC_envelope}.
As in the proof of Lemma~\ref{Lem:lambda_induced_Sh}, stabilizing \(i_{\geq0}\) embeds \(\Sp(\DDD_{\geq0})\) fully faithfully in \(\Sp(\CCC_{\geq0})\cong\CCC\).
Its image contains \(i(\DDD)\), since \(\tau_{\geq0}((iY)[n])\cong i(\tau_{\geq0}(Y[n]))\) for \(Y\in\DDD\), so \(L\) restricts to a localization \(\Sp(\DDD_{\geq0})\to\DDD\).

Coproducts of representables in \(\PPP_\Sigma(\DDD^0)\) are discrete, and every object receives a map from such a coproduct that is surjective on \(\pi_0\).
Thus \(\DDD_{\geq0}\) is weakly \(0\)-complicial.
For \(0\ne X\in\Sp(\DDD_{\geq0})\), choose \(n\) with \(\pi_nX\ne0\).
By \cite[Ex.~C.5.7.9 and Prop.~C.5.7.11]{LurieSpectral}, \(X[-n]\) admits a map to some \(I\in\DDD^\heartsuit\) inducing a monomorphism \(\pi_nX\hookrightarrow I\).
The resulting nonzero map \(X\to I[n]\) has target in \(\DDD\), so \(LX\ne0\) by adjunction.
Thus the localization has zero kernel and is an equivalence, so the \(t\)-structure on \(\DDD\) is right complete and compatible with filtered colimits \cite[Rem.~C.1.2.10 and Prop.~C.1.4.1]{LurieSpectral}.

By Lemma~\ref{Lem:localized_heart_adjunction}, \(\DDD_{\geq0}\) contains the unit and is closed under tensor products, and \(L^\heartsuit\colon\CCC^\heartsuit\to\DDD^\heartsuit\) is a symmetric monoidal left adjoint.
Since \(L^\heartsuit\) agrees with \(L\) on \(\CCC^0\) by \ref{dc--eg--inclusion--gen} and preserves coinvariants, \(\Sym^n_{\DDD^\heartsuit}(LP)\cong L(\Sym^n_{\CCC^\heartsuit}(P))\in\DDD^0\) for \(P\in\CCC^0\).
As \(L\) also preserves the unit, tensor products and finite sums, \((\DDD,\DDD^0)\) is a derived algebraic context and \(L\) is a morphism of derived algebraic contexts.

The adjunction on derived algebras is a localization: for \(B\in\DAlg(\DDD)\), the forgetful functor \(U_\DDD\) detects equivalences and sends the counit at \(B\) to the equivalence \(Li(U_\DDD B)\to U_\DDD B\).
\end{proof}

\subsection{Presentability}
\label{Subsec:presentability_background}
We recall some terminology and results on accessible and presentable \(\infty\)-categories. Our conventions follow \cite[\S5.3--5.5]{LurieHTT}.

\begin{definition}
    An infinite cardinal \(\kappa\) is \emph{regular} if a union of fewer than \(\kappa\) sets, each of cardinality less than \(\kappa\), again has cardinality less than \(\kappa\). An \(\infty\)-category \(I\) is \emph{\(\kappa\)-filtered} if every \(\kappa\)-small diagram in \(I\) admits a cocone \cite[Def.~5.3.1.7]{LurieHTT}. If \(\CCC\) admits small \(\kappa\)-filtered colimits, an object \(X\in\CCC\) is \emph{\(\kappa\)-compact} if \(\CCC(X,-)\) preserves these colimits. We write \(\CCC^\kappa\subseteq\CCC\) for the full subcategory of \(\kappa\)-compact objects.
\end{definition}

\begin{construction}
\label{Cons:Ind_kappa}
    For a small \(\infty\)-category \(\AAA\), its \emph{\(\kappa\)-Ind-completion} is the full subcategory \(\Ind_\kappa(\AAA)\subseteq\PPP(\AAA)\) spanned by the small \(\kappa\)-filtered colimits of representable presheaves.
    The Yoneda functor \(\AAA\to\Ind_\kappa(\AAA)\) exhibits \(\Ind_\kappa(\AAA)\) as the free completion of \(\AAA\) under small \(\kappa\)-filtered colimits \cite[Prop.~5.3.5.10]{LurieHTT}.
\end{construction}

\begin{definition}
    An \(\infty\)-category \(\CCC\) is \emph{\(\kappa\)-accessible} if \(\CCC\mathrel{\cong}\Ind_\kappa(\AAA)\) for some small \(\infty\)-category \(\AAA\), and is \emph{accessible} if it is \(\kappa\)-accessible for some regular cardinal \(\kappa\). A functor between accessible \(\infty\)-categories is \emph{accessible} if it preserves \(\kappa\)-filtered colimits for some regular cardinal \(\kappa\). An \(\infty\)-category is \emph{presentable} if it is accessible and admits all small colimits. A presentable \(\infty\)-category is \emph{\(\kappa\)-compactly generated} if it is \(\kappa\)-accessible.
\end{definition}

\begin{remark}
\label{Rem:compact_generation_criterion}
    An \(\infty\)-category is \(\kappa\)-accessible if and only if it admits small \(\kappa\)-filtered colimits and has an essentially small full subcategory of \(\kappa\)-compact objects which generates it under such colimits \cite[Prop.~5.4.2.2]{LurieHTT}. Let \(\kappa\) be uncountable. If a presentable \(\infty\)-category \(\CCC\) is generated under small colimits by a small family \(\mathsf{G}\) of \(\kappa\)-compact objects, then \(\CCC\) is \(\kappa\)-compactly generated and \(\CCC^\kappa\) is generated under \(\kappa\)-small colimits by \(\mathsf{G}\); see \cite[Lem.~5.4.2.4, Thm.~5.5.1.1, and Rem.~5.5.7.9]{LurieHTT}. In particular, \(\CCC^\kappa\) is closed under \(\kappa\)-small colimits \cite[Cor.~5.3.4.15]{LurieHTT}.
\end{remark}

\begin{remark}
\label{Rem:accessible_enlargement}
    Every presentable \(\infty\)-category is \(\kappa\)-compactly generated for some regular cardinal \(\kappa\).
    Given a small family of objects and accessible functors between presentable \(\infty\)-categories, one may choose \(\kappa\) sufficiently large so that the \(\infty\)-categories are \(\kappa\)-compactly generated, the chosen objects are \(\kappa\)-compact, and the chosen functors preserve \(\kappa\)-compact objects \cite[Rem.~5.4.2.13]{LurieHTT}.
    Moreover, for an adjunction \(F\dashv G\) between presentable \(\infty\)-categories, preservation of \(\kappa\)-compact objects by \(F\) is equivalent to preservation of \(\kappa\)-filtered colimits by \(G\), provided that the source of \(F\) is \(\kappa\)-accessible \cite[Prop.~5.5.7.2]{LurieHTT}.
\end{remark}

\begin{remark}
\label{Rem:PrL_kappa}
    For an uncountable regular cardinal \(\kappa\), let \(\PrL_\kappa\) be the \(\infty\)-category of \(\kappa\)-compactly generated presentable \(\infty\)-categories and colimit-preserving functors which preserve \(\kappa\)-compact objects.
    Write \(\PrR_\kappa\) for the same objects, with right adjoints preserving \(\kappa\)-filtered colimits as morphisms.
    Taking \(\kappa\)-compact objects identifies \(\PrL_\kappa\) with the \(\infty\)-category of essentially small \(\infty\)-categories admitting \(\kappa\)-small colimits and functors preserving them \cite[Props.~5.5.7.8 and 5.5.7.10]{LurieHTT}.

    The \(\infty\)-category \(\PrL_\kappa\) admits small colimits, and the inclusion \(\PrL_\kappa\to\PrL\) preserves them. Indeed, \(\PrR_\kappa\) and \(\PrR\) admit small limits which are computed in \(\Cat\) \cite[Prop.~5.5.7.6 and Thm.~5.5.3.18]{LurieHTT}. Hence \(\PrR_\kappa\to\PrR\) preserves small limits, and the assertion follows by passing to left adjoints.

    If \(I\) is a small \(\kappa\)-filtered \(\infty\)-category and \(i\mapsto\CCC_i\) is a diagram in \(\PrL_\kappa\), then \cite[Prop.~5.5.7.11]{LurieHTT} gives
    \[
        \Bigl(\colim_{i\in I}^{\PrL_\kappa}\CCC_i\Bigr)^\kappa
        \mathrel{\cong}
        \colim_{i\in I}^{\Cat}\CCC_i^\kappa.
    \]
    Here the right-hand side is a colimit in \(\Cat\) of the \(\infty\)-categories of \(\kappa\)-compact objects.
\end{remark}

Write \(\Cat^{\mathrm{ex}}\) for the \(\infty\)-category of stable \(\infty\)-categories and exact functors.

\begin{lemma}
\label{Lem:presentable_Verdier_PrL}
    Let \(\CCC\) be a presentable stable \(\infty\)-category and let \(\KKK\subseteq\CCC\) be a full presentable stable subcategory closed under colimits in \(\CCC\). Then the Verdier quotient is a cofiber sequence in \(\PrL\):
    \[
        \KKK\longrightarrow\CCC\longrightarrow\CCC/\KKK.
    \]
    In particular, \(\CCC/\KKK\) is presentable.

    Suppose, moreover, that \(\kappa\) is an uncountable regular cardinal, that \(\CCC\) is \(\kappa\)-compactly generated, and that \(\KKK\) is generated under colimits by \(\kappa\)-compact objects of \(\CCC\). Then \(\KKK\) and \(\CCC/\KKK\) are \(\kappa\)-compactly generated, the inclusion and quotient functors preserve \(\kappa\)-compact objects, and the displayed sequence is a cofiber sequence in \(\PrL_\kappa\). Moreover, \((\CCC/\KKK)^\kappa\) is generated under \(\kappa\)-small colimits by the images of objects of \(\CCC^\kappa\).
\end{lemma}

\begin{proof}
    By definition, \(\KKK\to\CCC\to\CCC/\KKK\) is a cofiber sequence in \(\Cat^{\mathrm{ex}}\). Write \(r\colon\CCC\to\KKK\) for the right adjoint to the inclusion. By \cite[Lem.~A.2.5]{CalmesHermitian}, the quotient functor admits a fully faithful right adjoint \(i\), and passing to right adjoints gives a pullback square in \(\Cat^{\mathrm{ex}}\), hence in \(\Cat\),
    \[
        \begin{tikzcd}
            \CCC/\KKK \ar[r,"i"] \ar[d] & \CCC \ar[d,"r"] \\
            0 \ar[r] & \KKK.
        \end{tikzcd}
    \]
    Limits in \(\PrR\) are computed in \(\Cat\) \cite[Thm.~5.5.3.18]{LurieHTT}. Thus \(\CCC/\KKK\) is presentable, the displayed square is a pullback in \(\PrR\), and passing to left adjoints gives the asserted cofiber sequence in \(\PrL\).

    Now impose the additional hypotheses involving \(\kappa\). By Remark~\ref{Rem:compact_generation_criterion}, the \(\infty\)-category \(\KKK\) is \(\kappa\)-compactly generated and its \(\kappa\)-compact objects are generated under \(\kappa\)-small colimits by any chosen family of \(\kappa\)-compact generators. Since the inclusion \(\KKK\to\CCC\) preserves colimits and \(\CCC^\kappa\) is closed under \(\kappa\)-small colimits, it preserves \(\kappa\)-compact objects. Equivalently, its right adjoint \(r\) preserves \(\kappa\)-filtered colimits \cite[Prop.~5.5.7.2]{LurieHTT}.

    By \cite[Prop.~5.5.7.6]{LurieHTT}, the preceding square is therefore a pullback in \(\PrR_\kappa\), so \(\CCC/\KKK\in\PrR_\kappa\). Passing to left adjoints shows that the displayed sequence is a cofiber sequence in \(\PrL_\kappa\). In particular, the quotient preserves \(\kappa\)-compact objects. Finally, the images of \(\CCC^\kappa\) generate \(\CCC/\KKK\) under colimits, so Remark~\ref{Rem:compact_generation_criterion} shows that they generate \((\CCC/\KKK)^\kappa\) under \(\kappa\)-small colimits.
\end{proof}

\IfFileExists{ArXiv-v1/refs.bib}{%
  \bibliographystyle{ArXiv-v1/dary}%
  \bibliography{ArXiv-v1/refs}%
}{%
  \bibliographystyle{dary}%
  \bibliography{refs}%
}

\end{document}